\RequirePackage{fix-cm}
\documentclass[10pt]{article}
\usepackage{anyfontsize}
\usepackage[fontsize=10pt]{fontsize}
\usepackage[utf8]{inputenc}

\usepackage{tikz-cd}
\usepackage{float}
\usepackage{bbm}
\usepackage{adjustbox}
\usepackage{tikz-cd}
\usepackage{amsxtra}
\usepackage{amsmath}
\usepackage{amssymb}
\usepackage{amsfonts}
\usepackage{amscd}
\usepackage{extarrows}
\usepackage{mathtools}
\usepackage[all,2cell]{xy}
\usepackage{amsthm}
\usepackage[shortlabels]{enumitem}
\usepackage[unicode, psdextra]{hyperref}
\usepackage{cleveref}
\usepackage{subfigure}
\usepackage{euscript}
\usepackage[a4paper, margin=3.5cm, marginparwidth=2cm]{geometry}
\usepackage[bbgreekl]{mathbbol}
\usepackage{mathabx}
\usepackage{graphicx}
\graphicspath{{pics/}}
\usepackage{booktabs}

\usepackage[textsize=tiny, disable]{todonotes}
\setuptodonotes{color=blue!30}
\usepackage{chngcntr}
\counterwithin{figure}{subsection}

\usepackage{xstring} 

\usepackage[toc,page]{appendix}
\usepackage[
maxbibnames=9,
backend=biber,
style=alphabetic,
sorting=nyt,
backref=true
]{biblatex}
\DeclareSourcemap{ 
	\maps[datatype=bibtex, overwrite]{
		\map{
			\step[fieldset=address, null]
			\step[fieldset=location, null]
			\step[fieldset=abstract, null]
			\step[fieldset=doi, null]
			\step[fieldset=issn, null]
			\step[fieldset=isbn, null]
			\step[fieldset=note, null]
			\step[fieldset=urldate, null]
			\step[fieldset=langid, null]
			\step[fieldset=keywords, null]
			\step[fieldset=url, null]
		}
	}
}

\makeatletter
\g@addto@macro\th@definition{\advance\thm@preskip by 4pt\relax}
\makeatother

\theoremstyle{plain}
\theoremstyle{definition}
\usetikzlibrary{decorations.markings}

\numberwithin{equation}{section}
\newtheorem{definition}[equation]{Definition}
\newtheorem{theorem}[equation]{Theorem}
\newtheorem{remark}[equation]{Remark}
\newtheorem{construction}[equation]{Construction}

\newtheorem{question}[equation]{Question}

\newtheorem{kong}[equation]{}
\newtheorem*{thm*}{Theorem}

\newtheorem{corollary}[equation]{Corollary}
\newtheorem{lemma}[equation]{Lemma}
\newtheorem{example}[equation]{Example}
\newtheorem{proposition}[equation]{Proposition}
\theoremstyle{plain}
\usepackage{array}

\usepackage{xcolor}%
\hypersetup{%
    colorlinks,%
    linkcolor={red},%
    citecolor={red},%
    urlcolor={red!30!black}%
}

\setlist[enumerate,1]{label=(\arabic{*})}
\setlist[enumerate,2]{label=(\alph{*})}
\setlist[enumerate,3]{label=(\roman{*})}

\usepackage{subfiles}

\title{\textbf{On Relative Hochschild Cohomology}} 
\author{\href{https://mathxray.github.io/}{\textcolor{black}{Xiangrui Shen}}}
\date{}

\begin{document}

\newcommand{\statelabel}[1]{\label{#1}} 

\newcommand{\pflabel}[1]{\label{5+#1}
    \fbox{\ref{#1}} }

\newcommand{\morphism}[5]{\begin{align*}
   #1: #2  &\ra #3 \\
    #4  &\mapsto #5
\end{align*}}
\newcommand{\op}[1]{\operatorname{#1}}
\newcommand{\cnpart}[1]{#1_{\geq 0}}
\newcommand{\cocnpart}[1]{#1_{\leq 0}}
\newcommand{\maps}[2]{\operatorname{Maps}_{#1}(#2)}
\newcommand{\pn}{\mathbb{P}^n}
\newcommand{\pnn}{\mathbb{P}^n_{nc}}
\newcommand{\an}{\mathbb{A}^n}
\newcommand{\ann}{\mathbb{A}^n_{nc}}
\newcommand{\cat}[1]{\operatorname{#1}}
\newcommand{\Der}{\operatorname{{\mathbb{D} er}}}
\newcommand{\ra}{\operatorname{{\rightarrow}}}
\newcommand{\lra}{\operatorname{{\longrightarrow}}}
\newcommand{\pone}{\mathbb{P}^1}
\newcommand{\aone}{\mathbb{A}^1}
\newcommand{\gm}{\mathbb{G}_m}
\newcommand{\ktk}{k[t]\raf{f}k}
\newcommand{\ktt}{k[t]\raf{f}T}
\newcommand{\rts}{R\raf{f}S}
\newcommand{\lraf}[1]{\stackrel{#1}{\lra}}
\newcommand{\raf}[1]{\stackrel{#1}{\ra}}
\newcommand{\dpt}{\mathop{\otimes}\limits_{R}^{\mathbb{L}}}
\newcommand{\ncf}[1]{\Omega_{\mathrm{nc}}^{1}(#1)}

\newcommand{\der}[1]{\textbf{Der}(#1)}
\newcommand{\derr}[1]{\textbf{Der}_R(#1)}

\newcommand{\dfib}[1]{\cat{dfib}_{\cat{#1}}}
\newcommand{\dfibs}{\rder_{S}}

\newcommand{\psigma}{\mathcal{P}_{\Sigma}}

\newcommand{\adjun}[2]{
\[\begin{tikzcd}[ampersand replacement=\&,cramped]
	#1 \& #2
	\arrow[""{name=0, anchor=center, inner sep=0}, shift left=2, from=1-1, to=1-2]
	\arrow[""{name=1, anchor=center, inner sep=0}, shift left=2, from=1-2, to=1-1]
	\arrow["\dashv"{anchor=center, rotate=-90}, draw=none, from=0, to=1]
\end{tikzcd}\]}

\newcommand{\adjunloc}[2]{
\[\begin{tikzcd}[ampersand replacement=\&,cramped]
	#1 \& #2
	\arrow[""{name=0, anchor=center, inner sep=0}, shift left=2, from=1-1, to=1-2]
	\arrow[""{name=1, anchor=center, inner sep=0}, shift left=2, hook', from=1-2, to=1-1]
	\arrow["\dashv"{anchor=center, rotate=-90}, draw=none, from=0, to=1]
\end{tikzcd}\]}

\newcommand{\pull}[3]{\cat{#1} \mathop{\times}\limits_{\cat{#3}}\cat{#2}}

\newcommand{\hz}[1]{\mathrm{H_{0}}(#1)}
\newcommand{\ho}[1]{\mathrm{H_{1}}(#1)}
\newcommand{\htwo}[1]{\mathrm{H_{2}}(#1)}

\newcommand{\hzc}[1]{\mathrm{H^{0}}(#1)}
\newcommand{\hoc}[1]{\mathrm{H^{1}}(#1)}
\newcommand{\htwoc}[1]{\mathrm{H^{2}}(#1)}

\newcommand{\hhtwo}[1]{\mathrm{HH_{2}(#1)}}
\newcommand{\hhtwoc}[1]{\mathrm{HH^{2}(#1)}}
\newcommand{\hhoc}[1]{\mathrm{HH^{1}(#1)}}
\newcommand{\hhzc}[1]{\mathrm{HH}^{0}(#1)}
\newcommand{\hho}[1]{\mathrm{HH_{1}(#1)}}
\newcommand{\hhz}[1]{\mathrm{HH_{0}(#1)}}
\newcommand{\hhc}[1]{\mathbf{HH}^{*}(\cat{#1})}

\newcommand{\hhsc}[1]{\mathrm{HH_{sm}^{*}}(#1)}
\newcommand{\hhs}[1]{\mathrm{HH^{sm}_{*}}(#1)}
\newcommand{\hcm}[1]{\mathbf{HC}_{*}^{-}(\cat{#1})}
\newcommand{\hh}[1]{\mathbf{HH}_{*}(\cat{#1})}
\newcommand{\rhh}{\hhc{R\ra S}}
\newcommand{\ctd}{C\raf{F} D}
\newcommand{\cy}{Calabi-Yau}
\newcommand{\qis}{\stackrel{\sim}{\longrightarrow}}
\newcommand{\ef}{\mathrm{End(f)}}
\newcommand{\fib}[1]{\cat{fib}_{\cat{#1}}}
\newcommand{\repd}{\mathrm{Rep}_{\mathbf d}(\kq)}
\newcommand{\prl}{\db{Pr}^{\cat{L}}}
\newcommand{\li}[1]{\mathop{\operatorname{lim}}\limits_{#1}}
\newcommand{\coli}[1]{\mathop{\operatorname{colim}}\limits_{#1}}

\newcommand*{\fullref}[1]{\hyperref[{#1}]{\autoref*{#1} \nameref*{#1}}}
\newcommand{\db}[1]{\makebox[0pt][l]{\textbf{#1}}\textbf{#1}}
\newcommand{\doublebold}[1]{%
  \sbox0{\textbf{#1}}
  \makebox[0pt][l]{\hspace{-0.13em}\usebox{0}}
  \textbf{#1}
}

\newcommand{\pullb}[4]{\xymatrix{
#1 \ar[d] \ar[r] &#2 \ar[d]\\
#3 \ar[r] & #4 }}

\newcommand{\sudo}[3]{\xymatrix{\cat{#3[-1]}\ar[r]\ar[d]&\fib{#2} \ar[d]\ar[r] &\cat{#1}\ar[d]\\ \fib{#1}\ar[d]\ar[r]
&\cat{#1} \mathop{\times}\limits_{\cat{#3}}\cat{#2} \ar[d] \ar[r] &\cat{#1}\ar[d]\\
\cat{#2}\ar[r]&\cat{#2} \ar[r] &0 }}

\newcommand{\sudor}[4]{\xymatrix{\cat{#3[-1]}\ar[r]\ar[d]&\fib{#2} \ar[d]\ar[r] &\cat{#1}\ar[d]\\ \fib{#1}\ar[d]\ar[r]
& #4 \ar[d] \ar[r] &\cat{#1}\ar[d]\\
\cat{#2}\ar[r]&\cat{#2} \ar[r] &0 }}
\newcommand{\aut}[1]{\text{Aut}_{\varepsilon}(#1)}
\newcommand{\A}{\textbf{A}}
\newcommand{\xym}[1]{\xymatrix{#1}}
\newcommand{\rh}{\text{RHom}}
\newcommand{\rhc}[2]{\text{Hom}_{#1}(#2)}
\newcommand{\la}{\text{Lincat}_{\cat A}}
\newcommand{\ha}{\underline{\text{Hom}}}
\newcommand{\rcirc}{\lhd}
\newcommand{\lcd}{\cat{Pr^{dual}_{\textbf{A}}}}
\newcommand{\idn}[1]{\id{\cat{C}}^{\cat{E_{#1}}}}
\newcommand{\hhn}[1]{\mathrm{HH}_{*}^{\cat{E_{#1}}}(\cat{C})}
\newcommand{\hhnc}[1]{\mathrm{HH}^{*}_{\cat{E_{#1}}}(\cat{C})}
\newcommand{\en}[1]{\underline{\text{End}}_{\cat{#1}}}
\newcommand{\hm}[2]{\text{Hom}_{\cat{#1}}(\cat{#2})}
\newcommand{\hmf}[2]{\text{Fun}_{\cat{#1}}(\cat{#2})}
\newcommand{\cotan}[1]{\mathbb{L}_{#1}}
\newcommand{\hmlf}[2]{\text{Fun}^{L}_{\cat{#1}}(\cat{#2})}
\newcommand{\pq}{\textbf{p}_Q}
\newcommand{\kq}{k \overline{Q}}
\newcommand{\nq}{\mathfrak{n}_{Q}}
\newcommand{\comm}{\cat{Comm^{\otimes}}}
\newcommand{\ena}{\underline{\text{End}}_{\textbf{A}}}
\newcommand{\opn}[1]{\mathcal{O}^{\otimes}_{\langle #1\rangle}}
\newcommand{\alg}[1]{\cat{Alg}(\cat{#1})}
\newcommand{\calg}[1]{\cat{CAlg}(\cat{#1})}
\newcommand{\algo}{\text{Alg}_{\mathcal{O}}(\cat{C})}
\newcommand{\wqo}[1]{\infty\text{-operad } \mathcal{#1}}
\newcommand{\wqop}{\infty\text{-operad}} 
\newcommand{\wqc}{\infty\text{-category}} 
\newcommand{\wq}[1]{\infty\text{-category } \cat{#1}}
\newcommand{\inc}{\cat{Cat_{\infty}}}
\newcommand{\incp}{\cat{Cat_{Prs}}}
\newcommand{\plc}{\cat{Pr^{L,\omega}_{st}}}
\newcommand{\pllc}{\cat{Pr^{LL,\omega}_{st}}}
\newcommand{\pl}{\cat{Pr^L}}
\newcommand{\pll}{\cat{Pr^{LL}_{st}}}
\newcommand{\plp}{\cat{Pr^L_{*}}}
\newcommand{\pls}{\cat{Pr^{L}_{st}}}
\newcommand{\plps}{\cat{Pr^{L}_{ps}}}
\newcommand{\pld}{\cat{Pr^{dual}_{st}}}
\newcommand{\lca}{\cat{Pr^{L}_{\textbf{A}}}}
\newcommand{\lcatwo}{\cat{LinCat_{A}^{2\text{-}cat}}}

\newcommand{\calk}[1]{\cat{Calk(#1)}}

\newcommand{\lcac}{\cat{LinCat_{A}^{cg}}}
\newcommand{\lc}[1]{\cat{LinCat_{#1}}}
\newcommand{\dg}[1]{\cat{DGCat_{#1}}}
\newcommand{\rtp}{\mathop{\otimes}\limits_{\textbf{A}} }

\newcommand{\er}{\cat{E_{\infty}}\text{-ring spectrum}}
\newcommand{\ers}{\cat{E_{\infty}}\text{-ring spectra}}
\newcommand{\e}{\cat{E_{\infty}}}
\newcommand{\ea}{\cat{E_{\infty}}\text{-algebra}}
\newcommand{\mods}[1]{\cat{#1\text{-}Mod}}
\newcommand{\id}[1]{\cat{Id}_{#1}}
\newcommand{\idd}[1]{\cat{Id}^!_{#1}}
\newcommand{\ids}[1]{\cat{Id}^{\vee}_{#1}}

\newcommand{\cilc}{\cat{C} \in \lc{A}}

\newcommand{\cond}[1]{\cat{Cond(#1)}}
\newcommand{\comdig}[4]{\xymatrix{\cat{#1} \ar[r]\ar[d] & \cat{#2}\ar[d] \\ \cat{#3} \ar[r] & \cat{#4 } }}

\newcommand{\aff}{\cat{Aff}}
\newcommand{\cdga}[1]{\calg{{#1}^{\leq 0}}}

\newcommand{\aaff}{\cat{Aff^{A}}}

\newcommand{\psk}{\cat{Prstk}}
\newcommand{\apsk}{\cat{Prstk^{A}}}
\newcommand{\yina}{\mathcal{Y}\in \apsk}   
\newcommand{\nco}[2]{\cat{^{\leq #1} #2}}
\newcommand{\evcoa}{^{<\infty}\aaff}
\newcommand{\evcop}{^{<\infty}\apsk}
\newcommand{\aafft}{\cat{Aff^{A}_{ft}}}
\newcommand{\laft}{\cat{Prstk^{A}_{laft}}}
\newcommand{\qcy}{\qc{\mathcal{Y}}}
\newcommand{\qc}[1]{\cat{QCoh(#1)}}
\newcommand{\perf}[1]{\cat{Perf(\mathcal{#1)}}}
\newcommand{\nuc}[1]{\cat{Nuc(\mathcal{#1)}}}
\newcommand{\spe}[1]{\cat{Spec}(#1)}
\newcommand{\avp}{\cat{A}\text{-valued prestack}}
\newcommand{\mdc}{\mathcal{M}_{\cat{C}}}
\newcommand{\mds}[1]{\mathcal{M}_{\cat{C}}}
\newcommand{\my}{\mathcal{Y}}
\newcommand{\intwo}{(\infty,2)\text{-category}}

\maketitle

\begin{abstract}

In this paper, we develop a theory of relative Hochschild cohomology for algebra morphisms.
We establish several long exact sequences that facilitate computations
and give interpretations of the low-degree cohomology groups.
And we also construct relative versions of the cup product, cap product, Gerstenhaber bracket and BV operator, whose existence is predicted by the relative Deligne conjecture.

In the second part of the paper, we introduce the preprojective algebra morphism $\pq$
and compute its relative Hochschild cohomology for every finite quiver $Q$. 
Finally, we show that there is an action of the Lie algebra
$\hhoc{\pq}$ by vector fields on the affine quiver varieties
$\mathcal M(Q,\mathbf d)$.

\end{abstract}
\begingroup
\hypersetup{linkcolor={blue!70!black}}
\tableofcontents
\endgroup

\listoftodos
\noindent\\
\section{Introduction}\label{sectionintroduction}
\subsection{Motivations}
Hochschild cohomology is a fundamental invariant of associative algebras. Its low-degree cohomology groups describe the center, infinitesimal symmetries and infinitesimal deformations of an algebra. Moreover, Hochschild cohomology carries a rich algebraic structure, including the cup product and the Gerstenhaber bracket and so on. It is therefore natural to ask the following question:

\begin{question}
What is the Hochschild cohomology of an algebra morphism?
\end{question}

Things are clear for Hochschild homology, given an algebra morphism $f:R\to S$, the functoriality of Hochschild homology gives a natural morphism:
\[
f_*:\hh{R}\longrightarrow\hh{S}
\]
We can define the relative Hochschild homology of $f$ as the cofiber of the above morphism.

The situation is more subtle for Hochschild cohomology, since it is in general neither covariant nor contravariant with respect to algebra morphisms. There is no morphism from Hochschild cohomology of $R$ to Hochschild cohomology of $S$, this can already be seen in degree zero, since an algebra morphism $f:R\to S$ need not send the center of $R$ into the center of $S$. Nevertheless, we have two morphisms
\[
\hhc{R}\xrightarrow{f_*}\hhc{R;S}
\xleftarrow{f^*}\hhc{S}
\]
 
This suggests considering the following pullback as the definition of $\hhc{\rts}$:
\[
\hhc{R}\times_{\hhc{R;S}}\hhc{S}
\]

Another motivation for studying the Hochschild cohomology of a functor comes from the theory of Calabi--Yau structures.

Recall that a left Calabi--Yau structure of dimension $d$ on a smooth category $C$ induces an equivalence between its Hochschild cohomology and Hochschild homology up to a shift
\[
\hhc{C}\simeq\hh{C}[-d]
\]
This is often referred to as noncommutative Poincar\'e duality. Brav and Dyckerhoff \cite{rcys,brav2021relative} introduced the notion of relative Calabi--Yau structures on functors, motivated by examples from topology, algebraic geometry and representation theory. There is also a relative version of noncommutative Poincar\'e duality.
\[
\hhc{\ctd}\xrightarrow{\theta\cap-}\hh{\ctd}[-d]
\]

\begin{definition}
Let $F:C\to D$ be a continuous $\A$-linear functor between presentable stable $\A$-linear categories. We define the relative Hochschild cohomology of $F$ by the pullback
\[
\hhc{\ctd}:=\hhc{C}\times_{\op{End}(F)}\hhc{D}
\]
where $\op{End}(F)$ denotes the internal endomorphism object of $F$ in $\op{Fun}^{L}_{\A}(C,D)$.

For an algebra morphism $f:R\to S$, let $f^*:\mathrm{D}(R)\to\mathrm{D}(S)$ denote the induction functor. We can set
\[
\hhc{\rts}:=\hhc{f^*}
\]
\end{definition}

This definition recovers the pullback description given above.
In view of the rich theory of $\hhc{R}$, we expect many of its
properties and algebraic structures to extend to $\hhc{\rts}$.
This leads us to the following questions.

\begin{question}\label{question}
 For the $\rhh$ defined above:
\begin{enumerate}
    \item Since relative Hochschild cohomology is defined abstractly as a pullback diagram, how can one compute it in practice?
    \item For an algebra $R$, the low-degree cohomology groups of $\mathbf{HH}^*(R)$ admits well-known interpretations, how should we interpret the low-degree relative Hochschild cohomology groups?
    \item What algebraic structures exist on the relative Hochschild cochain complex, and how can they be explicitly constructed?
    \item Are there non-trivial, concrete examples where these relative cohomology groups and algebraic structures can be explicitly computed?
\end{enumerate}
\end{question}

The main goal of this paper is to address these questions.

\subsection{Main Results}

\begin{kong}
\textbf{Answer to the question $(1)$} of \ref{question}

As a fiber product, the complex $\rhh$ acts on the $\hhc{R}$ and $\hhc{S}$, we compute the cofiber of the action as following: (see Lemma \ref{sudoku})
   \[\begin{tikzcd}[ampersand replacement=\&,cramped]
	{\hhc{\rts}} \& {\hhc{S}} \& {\hhc{R;S/R}} \\
	{\hhc{R}} \& {\hhc{R;S}} \& {\hhc{R;S/R}} \\
	{\op{\textbf{Der}_{R}(S)}} \& {\op{\textbf{Der}_{R}(S)}} \& 0
	\arrow[from=1-1, to=1-2]
	\arrow[from=1-1, to=2-1]
	\arrow[from=1-2, to=1-3]
	\arrow[from=1-2, to=2-2]
	\arrow[from=1-3, to=2-3]
	\arrow[from=2-1, to=2-2]
	\arrow[from=2-1, to=3-1]
	\arrow[from=2-2, to=2-3]
	\arrow[from=2-2, to=3-2]
	\arrow[from=2-3, to=3-3]
	\arrow[from=3-1, to=3-2]
	\arrow[from=3-2, to=3-3]
\end{tikzcd}\]

Note in the above diagram, all the rows and columns are fiber sequence of complex, we can induce the long exact sequence from them, hence there are two long exact sequences related to $\hhc{R\ra S}$ (see Corollary \ref{sequence}):

      \begin{enumerate}
          \item Long exact sequence relating $\rhh$ with $\hhc{S}$:
          \begin{equation*}
              0 \ra \mathrm{HH}^{-1}(R;S/R) \ra \hhzc{R\ra S} \ra \hhzc{S} \ra \hhzc{R;S/R} \ra \hhoc{R\ra S} \ra ..
          \end{equation*} 
          \item Long exact sequence relating $\rhh$ with $\hhc{R}$:
          \begin{equation*}
\begin{aligned}
&0 \ra \hhzc{R \ra S} \ra \hhzc{R} \ra H^0(\cat{\textbf{Der}}_R(S))  \\
&\quad \ra \hhoc{R \ra S} \ra \hhoc{R} \ra H^1(\cat{\textbf{Der}}_R(S)) \ra \dots
\end{aligned}
\end{equation*}
\end{enumerate}

To gain a better understanding and to facilitate computations, we introduce the notion of relative derivations $\der{\rts}$  (see Definition \ref{relder}), by analogy with relative Hochschild cohomology, and there is a natural action of $\der{\rts}$ on $\hhc{\rts}[1]$. By computing the cofiber of each action and formal property of fiber product, we have the following $3*3*3$ commutative diagram where all the sequence are fiber sequence.(See \ref{bigd})

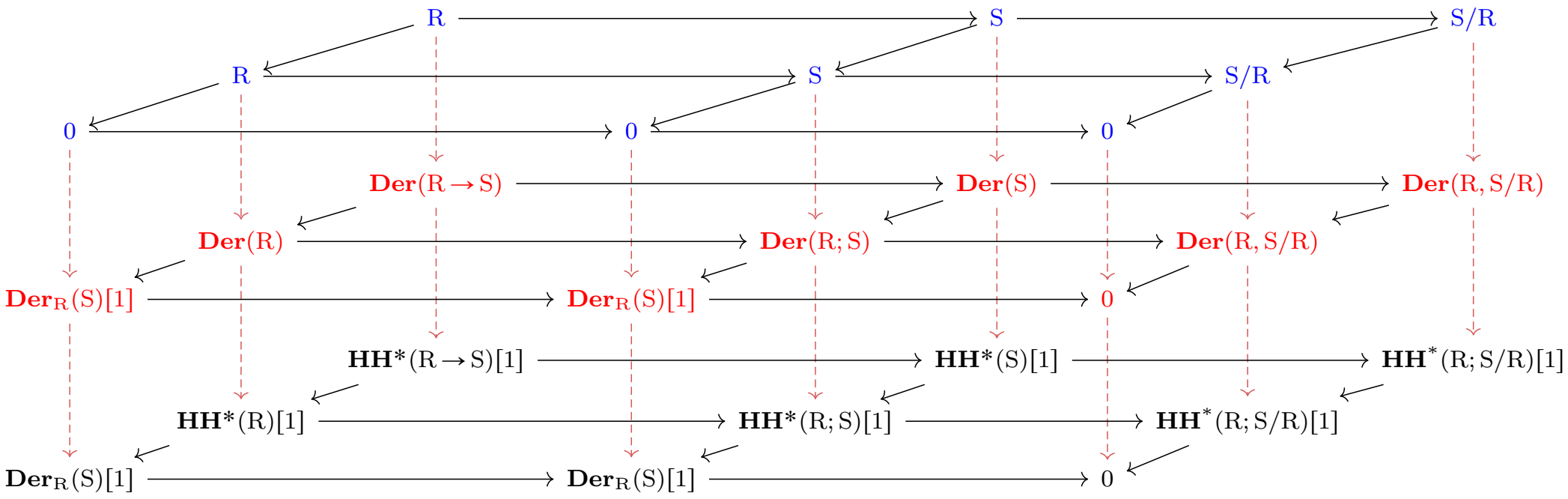
\begin{figure}[htbp]
    \centering
    \begin{adjustbox}{angle=0, max size={\textwidth}{\textheight}}
        \begin{tikzcd}[
            ampersand replacement=\&,
            column sep=tiny,
            row sep=tiny,
            every cell/.append style={font=\footnotesize}
        ]
            \&\& {\cat{\textcolor{blue}{R}}} \&\&\& {\cat{\textcolor{blue}{S}}} \&\&\& {\cat{\textcolor{blue}{S/R}}} \\
            \& {\cat{\textcolor{blue}{R}}} \&\&\& {\cat{\textcolor{blue}{S}}} \&\&\& {\cat{\textcolor{blue}{S/R}}} \\
            \textcolor{blue}{0} \&\&\& \textcolor{blue}{0} \&\&\& \textcolor{blue}{ 0} \\
            \&\& {\cat{\textcolor{red}{\textbf{Der}(R\ra S)}}} \&\&\& \cat{\textcolor{red}{\textbf{Der}(S)}}  \&\&\& \cat{\textcolor{red}{\op{\textbf{Der}(R,S/R)}}} \\
            \& \cat{\textcolor{red}{\textbf{Der}(R)}} \&\&\& \cat{\textcolor{red}{\textbf{Der}(R;S)}} \&\&\& \cat{\textcolor{red}{\op{\textbf{Der}(R,S/R)}}} \\
            \cat{\textcolor{red}{\op{\textbf{Der}_{R}(S)}[1]}} \&\&\& \cat{\textcolor{red}{ \op{\textbf{Der}_{R}(S)[1]} }} \&\&\& \textcolor{red}{0} \\
            \&\& \rhh[1] \&\&\& \hhc{S}[1] \&\&\& \cat{\hhc{R;S/R}}[1] \\
            \& \hhc{R}[1] \&\&\& \hhc{R;S}[1] \&\&\& \cat{\hhc{R;S/R}[1]} \\
            \op{\textbf{Der}_{R}(S)[1]} \&\&\& \op{\textbf{Der}_{R}(S)[1]} \&\&\& 0
            \arrow[from=1-3, to=1-6]
            \arrow[from=1-3, to=2-2]
            \arrow[color={rgb,255:red,214;green,92;blue,92}, dashed, from=1-3, to=4-3]
            \arrow[from=1-6, to=1-9]
            \arrow[from=1-6, to=2-5]
            \arrow[color={rgb,255:red,214;green,92;blue,92}, dashed, from=1-6, to=4-6]
            \arrow[from=1-9, to=2-8]
            \arrow[color={rgb,255:red,214;green,92;blue,92}, dashed, from=1-9, to=4-9]
            \arrow[from=2-2, to=2-5]
            \arrow[from=2-2, to=3-1]
            \arrow[color={rgb,255:red,214;green,92;blue,92}, dashed, from=2-2, to=5-2]
            \arrow[from=2-5, to=2-8]
            \arrow[from=2-5, to=3-4]
            \arrow[color={rgb,255:red,214;green,92;blue,92}, dashed, from=2-5, to=5-5]
            \arrow[from=2-8, to=3-7]
            \arrow[color={rgb,255:red,214;green,92;blue,92}, dashed, from=2-8, to=5-8]
            \arrow[from=3-1, to=3-4]
            \arrow[color={rgb,255:red,214;green,92;blue,92}, dashed, from=3-1, to=6-1]
            \arrow[from=3-4, to=3-7]
            \arrow[color={rgb,255:red,214;green,92;blue,92}, dashed, from=3-4, to=6-4]
            \arrow[color={rgb,255:red,214;green,92;blue,92}, dashed, from=3-7, to=6-7]
            \arrow[from=4-3, to=4-6]
            \arrow[from=4-3, to=5-2]
            \arrow[color={rgb,255:red,214;green,92;blue,92}, dashed, from=4-3, to=7-3]
            \arrow[from=4-6, to=4-9]
            \arrow[from=4-6, to=5-5]
            \arrow[color={rgb,255:red,214;green,92;blue,92}, dashed, from=4-6, to=7-6]
            \arrow[from=4-9, to=5-8]
            \arrow[color={rgb,255:red,214;green,92;blue,92}, dashed, from=4-9, to=7-9]
            \arrow[from=5-2, to=5-5]
            \arrow[from=5-2, to=6-1]
            \arrow[color={rgb,255:red,214;green,92;blue,92}, dashed, from=5-2, to=8-2]
            \arrow[from=5-5, to=5-8]
            \arrow[from=5-5, to=6-4]
            \arrow[color={rgb,255:red,214;green,92;blue,92}, dashed, from=5-5, to=8-5]
            \arrow[from=5-8, to=6-7]
            \arrow[color={rgb,255:red,214;green,92;blue,92}, dashed, from=5-8, to=8-8]
            \arrow[from=6-1, to=6-4]
            \arrow[color={rgb,255:red,214;green,92;blue,92}, dashed, from=6-1, to=9-1]
            \arrow[from=6-4, to=6-7]
            \arrow[color={rgb,255:red,214;green,92;blue,92}, dashed, from=6-4, to=9-4]
            \arrow[color={rgb,255:red,214;green,92;blue,92}, dashed, from=6-7, to=9-7]
            \arrow[from=7-3, to=7-6]
            \arrow[from=7-3, to=8-2]
            \arrow[from=7-6, to=7-9]
            \arrow[from=7-6, to=8-5]
            \arrow[from=7-9, to=8-8]
            \arrow[from=8-2, to=8-5]
            \arrow[from=8-2, to=9-1]
            \arrow[from=8-5, to=8-8]
            \arrow[from=8-5, to=9-4]
            \arrow[from=8-8, to=9-7]
            \arrow[from=9-1, to=9-4]
            \arrow[from=9-4, to=9-7]
        \end{tikzcd}
    \end{adjustbox}
\end{figure}

Thus we have another new useful long exact sequence relating $\rhh$ with $\der{\rts}$
\begin{equation*}
\begin{aligned}
&0\ra \hhzc{\rts}\ra \mathrm{H^0}(R) \ra \mathrm{H^0}(\der{R\ra S})  \\
&\quad \ra \hhoc{\rts}\ra \mathrm{H^1}(R) \ra \mathrm{H^1}(\der{R\ra S}) \ra \dots
\end{aligned}
\end{equation*}    
\end{kong}

\begin{kong}
\textbf{Answer to the question $(2)$} of \ref{question}: 

We have the following interpretation of the low degree cohomology group:
 \begin{itemize}
     \item The $0$th cohomology group: $$\hhzc{R \ra S} \simeq  Z_f(R)$$ where $Z_f(R)$ is the relative center of $\rts$ (See Proposition \ref{hh0})
     \item The $1$st cohomology group:$$\hhoc{\rts}\simeq\text{OutAut}_{\varepsilon}(\rts)$$ where $\text{OutAut}_{\varepsilon}(\rts)$ is the outer infinitesimal automorphism group of $\rts$.  (See Proposition \ref{hh1})
     \item The $2$nd cohomology group:
$$ \hhtwoc{\rts} \simeq \text{Def}_{\varepsilon}(\rts) /_\sim  $$ 

Where $\text{Def}_{\varepsilon}(\rts) /_\sim$ is the equivalence class of infinitesimal deformation of $\rts$ (See Theorem \ref{hh2})
 \end{itemize}
 
\end{kong}

\begin{kong}

\textbf{Answer to the question $(3)$} of \ref{question}: 

According to the relative Deligne conjecture \cite[Theorem 1.0.1]{br23}, $\rhh$ is an $E_2$ algebra, which means it has a well-behaved cup-product $\cup$ and a Lie bracket $[-,-]$. Let $C^i(f)$ denote the $i$th cochain of $\rhh$, Here is our construction:

\begin{construction}[relative cup product]
    We define the relative cup product:  \morphism{\cup}{ C^i(f) \times  C^j(f)}{ C^{i+j}(f)}{(\alpha_1, \beta_1, \gamma_1) \cup (\alpha_2, \beta_2, \gamma_2)}{(\alpha_1 \cup \alpha_2, \beta_1 \cup \beta_2, \gamma_1 \cup f^*(\beta_2) + (-1)^i f_*(\alpha_1) \cup \gamma_2 )}
  
   where $f^*\beta =\beta \circ f$, $f_*(\alpha)= f \circ \alpha$,  explicitly it sends $(r_1, r_2,..,r_{i+j-1})$ to  $$\gamma_1(r_1, \dots, r_{i-1}) \cdot \beta_2(f(r_i), \dots, f(r_{i+j-1}))  + (-1)^i f\Bigl(\alpha_1(r_1, \dots, r_i)\Bigr) \cdot \gamma_2(r_{i+1}, \dots, r_{i+j-1})$$
\end{construction}

\begin{construction}[Relative Gerstenhaber Bracket]
Given
\[
(\alpha_1,\beta_1, \gamma_1) \in C^i(f),  (\alpha_2,\beta_2, \gamma_2)\in C^j(f),
\]
the relative Gerstenhaber bracket is defined by the rule:
\[
[(\alpha_1, \beta_1, \gamma_1), (\alpha_2, \beta_2, \gamma_2)] = (A, B, \Gamma)
\]

Where the first two component $A$, $B$  are given by Gerstenhaber bracket with a sign:
\begin{align*}
    A =  [\alpha_1, \alpha_2]_G \quad    B=[\beta_1, \beta_2]_G
\end{align*}

The third term $\Gamma$ consists of the actions of the algebras on the morphism and the commutator of the cup product:

\begin{align*}
   \Gamma = \;& \beta_1\circ\gamma_2 - (-1)^{(i-1)(j-1)}\beta_2\circ\gamma_1 + (-1)^{j+1}\gamma_1\circ\alpha_2 \\
& + (-1)^{ij-j+1}\gamma_2\circ\alpha_1 + (-1)^{(i-1)(j-1)}\gamma_1\cup\gamma_2 - \gamma_2\cup\gamma_1
\end{align*}
\end{construction}

While this construction may initially seem unmotivated or even mysterious, it actually stems from brace algebra techniques and computations, we provide full details in the body of the paper and rigorously verify that it is well-defined.
\end{kong}

\smallskip
\noindent\textbf{Answer to question $(4)$ of \ref{question}.}
For a finite quiver $Q$, we compute the relative Hochschild cohomology of the preprojective algebra morphism of Definition~\ref{preprojectivemorphism}
\[
\pq:\prod_{i\in Q_0}k[t_i]\longrightarrow\kq,
\qquad t_i\longmapsto\mu_i=e_i\mu e_i,
\qquad \mu=\sum_{a\in Q_1}[a,a^*]
\]
If $Q^{(1)},\ldots,Q^{(r)}$ are the connected components of $Q$, then Lemma~\ref{relativeproduct} gives
\[
\hhc{\pq}\simeq\prod_{\alpha=1}^{r}\hhc{\mathbf p_{Q^{(\alpha)}}}
\]
We may therefore assume that $Q$ is connected. Write $\nq=\kq/[\kq,\kq]$ for its necklace Lie algebra. 

\begin{theorem}\label{preprojectivemain}
Let $Q$ be a finite connected quiver.
\begin{enumerate}
\item[(1)] Suppose that $Q$ is neither of type $A_1$ nor of type $A_2$. By Proposition~\ref{computation}, we have the following isomorphisms of $k$-modules
\[
\op{HH}^i(\pq)\cong
\begin{dcases}
k & i=0,\\
(\nq/\mathfrak c)\rtimes_{\widetilde{\delta}_E}k & i=1,\\
\nq/\mathfrak c & i=2,\\
0 & i\geq3
\end{dcases}
\]
In degree one, Theorem~\ref{necklie} gives the Lie algebra isomorphism
\[
\begin{array}{c@{\quad}c@{\quad}c}
\bigl(\hhoc{\pq},[-,-]_{RG}\bigr)
& \xrightarrow{\sim} &
\bigl((\nq/\mathfrak c)\rtimes_{\widetilde{\delta}_E}k,[-,-]_{\rtimes}\bigr) 
\end{array}
\]

\noindent\textbf{The relative BV operator.}
We also compute the BV operator in Proposition~\ref{pq-bv-degrees}. For $c\in k$, $u,z\in\nq/\mathfrak c$ and $\lambda\in k$, we obtain
\[
\Delta_{\mathrm{rel}}(c)=0,\qquad
\Delta_{\mathrm{rel}}(u,\lambda)=-\lambda,\qquad
\Delta_{\mathrm{rel}}(z)=(-z,0)
\]
In Proposition~\ref{pq-bv-identity}, we verify the BV identity \eqref{pq-bv-identity-formula} and show that $\Delta_{\mathrm{rel}}$ generates the relative Gerstenhaber bracket.

\item[(2)] Suppose that $Q$ is of type $A_1$.By Proposition~\ref{aonecomputation},
\[
\op{HH}^i(\pq)\cong
\begin{dcases}
k[t] & i=0,\\
tk[t]\partial_t & i=1,\\
0 & i\geq2
\end{dcases}
\]

\item[(3)] Suppose that $Q$ is of type $A_2$ with arrow $a:1\to2$. Put $z=aa^*+a^*a$. By Proposition~\ref{atworelativegroups},
\[
\op{HH}^i(\pq)\cong
\begin{dcases}
k[z] & i=0,\\
k[z]\mu\cong k[z] & i=1,\\
0 & i\geq2
\end{dcases}
\]
 
 This is the only case in which the canonical projection $\hhc{\pq}\to\hhc{\kq}$ is an equivalence (Theorem~\ref{atwocomputation}).
\end{enumerate}
\end{theorem}

\begin{kong}
\textbf{Application to quiver varieties.}
Let $Q$ be a finite connected quiver other than $A_1$ or $A_2$. For every dimension vector $\mathbf d$, Theorem~\ref{quiveraction} gives a Lie algebra homomorphism
\[
\Psi_{\mathbf d}:\hhoc{\pq}\longrightarrow\op{Vect}\!\left(\mathcal M(Q,\mathbf d)\right),
\qquad (u,\lambda)\longmapsto H_{F_u}+\lambda E
\]
Here $H_{F_u}$ is the Hamiltonian vector field of the trace function of a representative of $u$ (Proposition~\ref{necklacehamiltonian}), and $E$ is induced by $A\mapsto\tfrac12 A$ on the representation space.
\end{kong}

\begin{kong}
\textbf{Two byproducts.}
The following two results enter our computation of $\hhc{\pq}$ and may be of independent interest.
The first can be used to prove the second.
\end{kong}

\begin{proposition}[Theorem~\ref{necklaceinnercriterion}]
Let $Q$ be a finite connected quiver and let $\delta$ be a $k$-derivation of $\kq$.
The following conditions are equivalent.
\begin{enumerate}
\item $\delta$ is inner.
\item $\delta(u)\in[\kq,\kq]$ for every $u\in\kq$.
\item $\delta(c)\in[\kq,\kq]$ for every closed path $c$ in $\overline Q$.
\end{enumerate}
\end{proposition}

\begin{proposition}[Proposition~\ref{necklacecenter}]
Let $Q$ be a finite connected quiver. The center of the necklace Lie algebra $\nq$ is
\[
\mathfrak c=Z(\nq)=\op{span}_k\bigl\{[e_i],[\mu_i^r]\mid i\in Q_0,\ r\geq1\bigr\}
\]
\end{proposition}
\subsection{Notation and Summary}

Throughout this paper, we adopt the following standard notations from higher category theory \cite{ha}, the \textit{category} means $(\infty,1)$-category, and we work over an algebraically closed field $k$ of characteristic zero:
 \begin{itemize}

    \item $\mathrm{Sp}$: The stable $\infty$-category of spectra.
    \item  $\mathrm{D}(R)$: The derived $\infty$-category of complexes of $R$ left-modules, where $R$ is a associate ring.
    \item For an associative $k$-algebra $R$, $\cotan{R}$ denotes its \textbf{noncommutative cotangent complex} over $k$, the fiber of multiplication $R\otimes_k^{\mathbb L}R\to R$ in $\mathrm{D}(R^e)$. Even when $R$ is commutative, we take its cotangent complex as an associative algebra, which is different from the commutative cotangent complex.
    \item For an ordinary associative $k$-algebra $R$, we write $\op{Der}(R)$ for the $k$-linear derivations $R\to R$ and $\der{R}$ for the derived derivation complex of Definition~\ref{derivation}. Under the identification $\op{Der}(R)\cong\hzc{\der{R}}$, we use $\op{Der}(R)$ and $\hzc{\der{R}}$ interchangeably.
    
    \item \textbf{$\pl$}: The category of presentable $\infty$-categories, where morphisms are colimit-preserving functors.
    
    \item \textbf{$\pls$}: The full subcategory of $\pl$ consisting of stable presentable $\infty$-categories, with colimit-preserving functors between them as morphisms.
    
    \item $\lca$: The category of $\textbf{A}$-linear presentable stable $\infty$-categories, where morphisms are colimit-preserving $\textbf{A}$-linear functors, where $\textbf{A}$ is a symmetric monoidal presentable stable category.
    \item $\lcd$ denotes the subcategory of $\lca$ whose objects are dualizable $\A$-linear categories and whose morphisms are internal left adjoints.

    \item $\hh{-}$: Hochschild homology.
    \item $\hhc{-}$: Hochschild cohomology.
    \item $\hcm{-}$: Negative cyclic homology
    \item $C^n(f)$: the n-th cochain of relative Hochschild cohomology complex.
    \item For an algebra morphism $f:R\to S$, we use $\hhc{f}$ and $\hhc{f^*}$ interchangeably, where $f^*:\mathrm{D}(R)\to\mathrm{D}(S)$ denotes the induction functor, likewise, by a relative Calabi--Yau structure on $f$, we mean a relative Calabi--Yau structure on its induction functor $f^*$.
    \item The relative Calabi-Yau structure always means left relative Calabi-Yau structure.
\end{itemize}

Section~\ref{sectionintroduction} introduces the questions and states the main results. In Section~\ref{sectionrelativehochschild}, we describe the Hochschild cohomology of an $\A$-linear functor as a pullback and recall its relation to noncommutative orientations. In Section~\ref{sectionalgebramorphisms}, we introduce relative derivations for algebra morphisms and derive the fundamental and relative Quillen sequences. In Section~\ref{sectionlowdegrees}, we identify the groups in degrees zero, one and two with the relative center, outer infinitesimal automorphisms and equivalence classes of first-order deformations, respectively. Section~\ref{sectionalgebrastructure} gives formulas for the relative cup product, cap product and Gerstenhaber bracket, and constructs the BV operator from a noncommutative orientation.

In Section~\ref{sectionpreprojective}, we compute $\hhc{\pq}$ for finite connected quivers other than $A_1$ and $A_2$ in terms of the necklace Lie algebra and verify that the BV operator generates the relative bracket. Section~\ref{sectionexceptionalcases} identifies $\hhoc{\pq}$ for $A_1$ with vector fields on $\mathbb A^1$ vanishing at the origin, and $\hhc{\pq}$ for $A_2$ with $\hhc{\kq}$. In Section~\ref{sectionquivervarieties}, we construct the Lie algebra action of $\hhoc{\pq}$ on $\mathcal M(Q,\mathbf d)$ and compute the image of $\Psi_{\mathbf1}$ on $\mathbb A^2$.

Appendix~\ref{appendix} proves the differential formula for circle products, Appendix~\ref{appendixx} constructs the map between small Hochschild complexes for $\pq$, and Appendix~\ref{appendixinnerderivations} gives a criterion for a derivation of $\kq$ to be inner.

\subsection{Acknowledgments}
I am deeply grateful to my thesis advisor, Chris Brav, for suggesting this problem, as well as for his continuous guidance and encouragement throughout these years. 

I thank Aron Heleodoro for several meetings to discuss this paper, especially about the arrow category and criterion for inner derivation. I thank Alexey Gorodentsev for reading a very early draft of this work and for his helpful comments. I also thank Maxim Kontsevich for his helpful explanations concerning necklace Lie algebras.
I thank Meiliang Liu for asking me about the computations for general quivers, this question motivated me to study the preprojective algebra morphism and extend my computations from the one-vertex case to general quivers. I thank Zhengfang Wang for helpful discussions on the computations and algebraic structures.

I also thank Emile Bouaziz, Yuan Gao, Jingbang Guo, Zhengping Gui,
Yong Jiao, Bernhard Keller, Wenyuan Li, Zhuyang Li, Mauricio Romo, Junwu Tu,
Yilin Wu, Jieheng Zeng, Bingyu Zhang, and Hu Zhao
for helpful discussions, inspiring questions, and for suggesting
useful references.

I am especially grateful to Xiaojun Chen and Guozhen Wang for
generously hosting me for an extended period, during which part
of this research was carried out.

\subsection*{History of the project and use of AI}

I began working on this project in 2023 during my master's
studies. Initially, my computations were restricted to quivers
with a single vertex. By the summer of 2026, I had nearly
finished writing the paper in this setting. Extending these computations to arbitrary finite quivers presented a number of technical difficulties. I had originally
planned to treat the general case in a separate paper and had
allowed myself the rest of my life to write it.

However, the rapid advances in AI
made me realize that this long-term goal might be closer than
I had anticipated. I therefore decided to pursue the general
case and include it in the present paper.

In the course of this generalization and the subsequent
revision of the manuscript, I used ChatGPT to help locate references, explore examples and proof strategies, check computations and sign conventions, and
improve the exposition.

I take full responsibility for the contents of this paper.

\clearpage
\section{Relative Hochschild Cohomology}\label{sectionrelativehochschild}

\subsection{Dualizable Linear Category}
The linear category is presentable version of the enriched category, we briefly mention
it to give us the right language to phrase the Non-commutative orientations, the standard reference is \cite{ha}  \cite{ramzi2024dualizable}, and see \cite{br23} for the relative Calabi-Yau structure/Non-commutative orientations in the linear category setting:
\begin{kong}
   \textbf{Setting:} Let $\textbf{A}$ be a presentable symmetric monoidal stable $\wqc$ i.e $\textbf{A}$ is a commutative algebra object in $\pls$, write $\textbf{A}\in \cat{CAlg(\pls)}$, then we can consider the module over $\textbf{A}$ inside $\pls$, let $$\lca:= \cat{Mod_{\A}}(\pls) $$ denote the category of $\lca$ the category of $\textbf{A}$-linear categories with continuous $\textbf{A}$-linear functors. 

  $\lca$ has relative tensor product $\rtp$ and internal hom $\cat{Fun^{L}_{\A}(-,-)}$ induced from ($\cat{\pls,\mathop{\otimes}\limits_{Sp}}$) (hence from $\pl$), given $\cat{C,D \in \lca}$, the bar construction $\cat{Bar^{\bullet}_{\A}(C,D)}$ of $\cat{C,D}$ over $\textbf{A}$ is a simplicial object in $\pls$, where $\cat{Bar^{n}_{\A}(C,D):= C \mathop{\otimes}\limits_{Sp} \A^{\otimes n} \mathop{\otimes}\limits_{Sp} D}$ 

  $$\cat{C \rtp D:= |Bar^{\bullet}_{\A}(C,D)|= \coli{\Delta}{(...C \mathop{\otimes}\limits_{Sp} \A^2 \mathop{\otimes}\limits_{Sp} D \mathop{}^{\rightrightarrows}_{\rightarrow} C \mathop{\otimes}\limits_{Sp} \A \mathop{\otimes}\limits_{Sp} D \rightrightarrows C \mathop{\otimes}\limits_{Sp} D)}} \in \lca$$
  
  $$\cat{Fun^{L}_{\A}(C,D) := \li{\Delta}{(Fun(C,D)\rightrightarrows Fun(\A,Fun(C,D) ... )} \in \lca} $$

For $x, y \in C$, we have $\hm{C}{x,y} \in \textbf{A}$, thus we know $C \in \lca$ is enriched over $\textbf{A}$, and we call the dualizable object in $(\lca,\rtp)$ as the dualizable $\textbf{A}$-linear category, and a functor $F$ in $\lca$ is called \textbf{dualizable/internal left adjoint} if the right adjoint $F^r$ is also $\textbf{A}$-linear and colimit-preserving.
\end{kong}

Recall that an object of the \emph{lax pullback} $C\overrightarrow{\times}_{E}D$ of $F:C\to E$ and $G:D\to E$ is a triple $(c,d,\gamma)$ with $c\in C$, $d\in D$ and a chosen morphism $\gamma:F(c)\to G(d)$ in $E$, and it's universal in the sense any square with the same functors \(F\) and \(G\) and a specified natural transformation \(\alpha:FU\Rightarrow GV\) factors through it, the following lemma told us that $\lca$ admits lax pullbacks.

\begin{lemma}\label{linearlaxpullbacks}
The $\lca$ admits all small limits, and lax pullbacks.
\end{lemma}
\begin{proof}
By \cite[Proposition~5.5.3.13]{HTT}, small limits in $\pl$ exist and are computed in the underlying $\infty$-categories. The full subcategory $\pls$ is closed under these limits since finite limits and colimits are computed pointwise. Hence $\lca=\cat{Mod_{\A}}(\pls)$ admits all small limits by \cite[Corollary~4.2.3.3]{ha}.

Note the lax pullback $C\overrightarrow{\times}_{E}D$ can be written as the following pullback:
\[
\begin{tikzcd}[row sep=large,column sep=large]
C\overrightarrow{\times}_{E}D \arrow[r] \arrow[d]
  & {\op{Fun}([1],E)} \arrow[d,"{(\op{ev}_0,\op{ev}_1)}"] \\
C\times D \arrow[r,"{F\times G}"'] & E\times E
\end{tikzcd}
\]
The $\op{Fun}([1],E)$ is presentable by \cite[Proposition~5.5.3.6]{HTT} and inherits its stable structure and $\A$-action pointwise. This is therefore a pullback in $\lca$, it exists by the first assertion.
\end{proof}

\begin{definition}        
Let $\lcd$ denote the non-full subcategory of $\lca$ consist of dualizable $\textbf{A}$-linear categories with dualizable $\textbf{A}$-linear functors.
\end{definition}

\begin{definition}\label{atomicobjects}
Let $C\in\lca$. An object $x\in C$ is called \textbf{$\A$-atomic} if the functor $\hm{C}{x,-}:C\to\A$ preserves colimits and $\A$-linear.

We say that $C$ is \textbf{$\A$-atomically generated} if its $\A$-atomic objects generate $C$ under small colimits and tensoring with objects of $\A$ \cite[Definitions~1.22 and~1.27]{ramzi2024dualizable}.
\end{definition}

Every $\A$-atomically generated category is dualizable in $(\lca,\rtp)$ by \cite[Proposition~1.40]{ramzi2024dualizable}. More precisely, $C$ is dualizable if and only if it is a retract in $\lca$ of an $\A$-atomically generated category $D$ \cite[Theorem~1.49]{ramzi2024dualizable}. This means that there are continuous $\A$-linear functors $i:C\to D$ and $p:D\to C$ with $p\circ i\simeq\id{C}$.

Given a dualizable $\textbf{A}$-linear category $C \in \lcd$, there are two important invariants we can associate with called Hochschild homology and Hochschild cohomology, they both defined using $\id{C}$ which is the monoidal unit $\id{C}$ of $\text{End}(C) \in \lca$.

\begin{definition}
For $\cat{C} \in \lcd$, the Hochschild chains/cochains are defined as

$$\hhc{\cat{C}}:= \ena (\text{Id}_C)$$ 
$$\hh{\cat{C}}:=\text{Tr}(\text{Id}_C)$$
\end{definition}

Note the $\id{C}$ is the monoidal unit of $\text{End}(C) \in \lca$, thus $\hhc{C} \in \textbf{A}$ by the enriched structure. One typical example of $\textbf{A}= \cat{Ch_k}$, the category of chain complex, we get the Hochschild cochain complex.

\begin{kong}
Let's explain the definition of $\hh{C}$, let $\mathcal{B}$ be a symmetric monoidal $(\infty,2)$-category, for an endomorphism $F: C \to C$ of a dualizable object $C \in \mathcal{B}$, the trace of $F$ in $\mathcal{B}$ is given by the composition:

$$ \op{Tr}_{\mathcal{B}}(F) : \mathbbm{1}_{\mathcal{B}} \xrightarrow{\op{coev}} C \otimes C^\vee \xrightarrow{F \otimes \op{Id}} C \otimes C^\vee \xrightarrow{\simeq} C^\vee \otimes C \xrightarrow{\op{ev}} \mathbbm{1}_{\mathcal{B}} $$

Where $\mathbbm{1}_{\mathcal{B}}$ denotes the monoidal unit of $\mathcal{B}$. In other words, $\op{Tr}_{\mathcal{B}}(F) \in \op{End}_{\mathcal{B}}(\mathbbm{1}_{\mathcal{B}}) =: \Omega\mathcal{B}$. In our case $\mathcal{B} = \lca$, $\mathbbm{1}_{\lca} = \textbf{A}$, and the chosen endomorphism is the identity functor $\id{C}: C \to C$. Consequently, the categorical trace $\op{Tr}_{\lca}(\id{C})$ lives in $\op{End}_{\lca}(\textbf{A})\simeq \textbf{A}$, we know  $\hh{C} \in \textbf{A}$.

We know this trace is completely determined by the image of $1_{\textbf{A}}$, hence $\hh{C}\simeq \op{ev}\circ \op{coev}(1_{\textbf{A}})$. In the case where the dualizable $\textbf{A}$-linear category $C$ is \textbf{smooth} i.e the evaluation functor admits an $\textbf{A}$-linear continuous left adjoint $\text{ev}^l$, we can write:
$$ \hh{C} \simeq \text{Hom}(\text{ev}^l(\mathbf{1}_{\mathbf{A}}), \text{coev}(\mathbf{1}_{\mathbf{A}})) \simeq \text{Hom}(\text{Id}_C^!, \text{Id}_C) $$
where $\text{Id}_C^!:=\text{ev}^l(\mathbf{1}_{\mathbf{A}})$ denotes the inverse dualizing bimodule of $C$. This identification is essential for the Calabi-Yau structures and noncommutative orientations. There is a $S^1$-action on the $\hh{C}$, and we denote the homotopy invariant as negative cyclic homology: $\hcm{C}:=\hh{C}^{hS^1}$.
\end{kong}

Since the Hochschild homology is a localizing invariant, to define a well-defined  $\hh{\cat{C} \stackrel{F}{\ra} \cat{D}}$, we can just take the cofiber in the following way:

\begin{definition}
Let $F:C\to D$ be a morphism in $\lcd$. We define the relative Hochschild homology of $F$ by

$$\hh{\cat{C} \stackrel{F}{\ra} \cat{D}}:= \text{cofib}(\hh{\cat{C}}\ra \hh{\cat{D}}) $$

By the property of categorical trace, $\hh{C}$ and $\hh{D}$ live in $\textbf{A}$, and the cofiber is also taken in the \A, we have the following fiber sequence:

\begin{equation}
    \hh{C}\ra \hh{D} \ra \hh{C\ra D}
\end{equation}

\end{definition}

The internal left adjoint hypothesis is used to construct the map $\hh{C}\to\hh{D}$. Since $F^r$ is continuous and $\A$-linear, the adjunction $F\dashv F^r$ takes place in $\lca$. Its unit $\eta:\id{C}\Rightarrow F^r F$ and counit $\epsilon:FF^r\Rightarrow\id{D}$ give the first and last arrows in the composite
\[
\hh{C}=\op{Tr}(\id{C})
\xrightarrow{\op{Tr}(\eta)}\op{Tr}(F^r F)
\simeq\op{Tr}(FF^r)
\xrightarrow{\op{Tr}(\epsilon)}\op{Tr}(\id{D})=\hh{D}
\]
The middle equivalence is the cyclicity of the trace.

\subsection{Relative Hochschild Cohomology}

Since the Hochschild cohomology of a dualizable linear category $C$ \newline is defined as $\ena (\text{Id}_C)$, it's natural to define the Hochschild cohomology theory ofa functor $F$ as endomorphism of $\id{F}$. But to state the definition rigorously, we must work within the lax arrow category.

\begin{kong} 
\label{arrowendomorphismcategory}
The \textbf{lax arrow} category $\op{LaxArr}(\lca)$ is introduced in \cite{hss17}, another good reference for this part is \cite[Section 1.2]{grv26}, let us review that:

Given an $(\infty, 2)$-category $\mathcal{B}$, an object in $\op{LaxArr}(\mathcal{B})$ is a morphism $f: X \to Y$ in $\mathcal{B}$, and morphisms are lax-commutative diagrams:

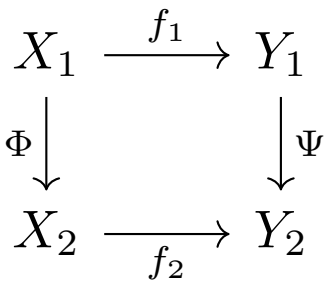
\begin{equation*} 
\begin{tikzcd}[ampersand replacement=\&]
	{X_1} \& {Y_1} \\
	{X_2} \& {Y_2}
	\arrow["{f_1}", from=1-1, to=1-2]
	\arrow["\Phi"', from=1-1, to=2-1]
	\arrow["\Psi", from=1-2, to=2-2]
	\arrow["{f_2}"', from=2-1, to=2-2]
\end{tikzcd}
\end{equation*}

equipped with a (not necessarily invertible) 2-morphism $\alpha: f_2 \circ \Phi \Rightarrow \Psi \circ f_1$. And the composition of morphisms is given by the following lax-commutative squares:
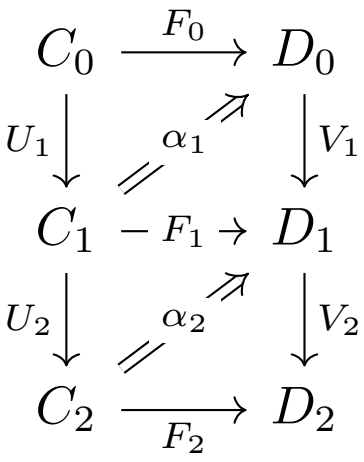
\begin{equation*}
\begin{tikzcd}[ampersand replacement=\&]
    C_0 \arrow[r, "F_0"] \arrow[d, "U_1"'] \& D_0 \arrow[d, "V_1"] \\
    C_1 \arrow[r, "F_1" description] \arrow[d, "U_2"'] \arrow[ru, Rightarrow, "\alpha_1" description] \& D_1 \arrow[d, "V_2"] \\
    C_2 \arrow[r, "F_2"'] \arrow[ru, Rightarrow, "\alpha_2" description] \& D_2
\end{tikzcd}
\end{equation*}

Explicitly, the composition $2$-cell $\alpha_2 \circ \alpha_1$ is given by:
$$ \alpha_2 \circ \alpha_1 : F_2 \circ U_2 \circ U_1 \xRightarrow{\alpha_2 \circ \op{id}_{U_1}} V_2 \circ F_1 \circ U_1 \xRightarrow{\op{id}_{V_2} \circ \alpha_1} V_2 \circ V_1 \circ F_0 $$

Taking $f_1=f_2=F:C\ra D$ in the lax square above, we see that an endomorphism of the arrow $F$ in $\op{LaxArr}(\mathcal B)$ is a triple
\[
(\Phi,\Psi,\alpha),\qquad
\Phi:C\ra C,\quad \Psi:D\ra D,\quad
\alpha:F\circ\Phi\Rightarrow\Psi\circ F
\]
The identity endomorphism takes the identity on each side of the square. Thus we can write the $\id{F}$ as:
\[
\id{F}=(\id{C},\id{D},\op{id}_F),\qquad \op{id}_F:F\Rightarrow F
\]

\end{kong}
\begin{definition}
    
\label{laxarrowendomorphisms}
Let $F:C\to D$ be a morphism in $\lca$. Regard $F$ as an object of $\op{LaxArr}(\lca)$ and write
\[
\mathcal E_F:=\op{End}_{\op{LaxArr}(\lca)}(F)
\]
An object of this category is a square
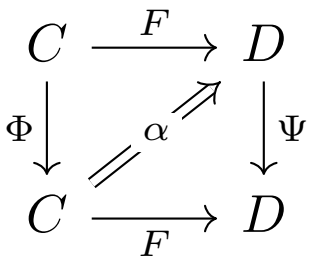
\[
\begin{tikzcd}
    C \arrow[r, "F"] \arrow[d, "\Phi"'] & D \arrow[d, "\Psi"] \\
    C \arrow[r, "F"'] \arrow[ru, Rightarrow, "\alpha" description] & D
\end{tikzcd}
\]
with an arbitrary natural transformation $\alpha:F\Phi\Rightarrow\Psi F$. Composition(pasting squares) gives the monoidal product on $\mathcal E_F$, with unit $\id{F}=(\id{C},\id{D},\op{id}_F)$.

 A morphism from $(\Phi,\Psi,\alpha)$ to $(\Phi',\Psi',\alpha')$ consists of natural transformations $\eta:\Phi\Rightarrow\Phi'$ and $\zeta:\Psi\Rightarrow\Psi'$ together with a specified homotopy
\[
(\zeta F)\circ\alpha\simeq\alpha'\circ(F\eta)
\]
We can draw this morphism as a cube with $(\Phi,\Psi,\alpha)$ on the left and $(\Phi',\Psi',\alpha')$ on the right. The dashed edges are identity functors.
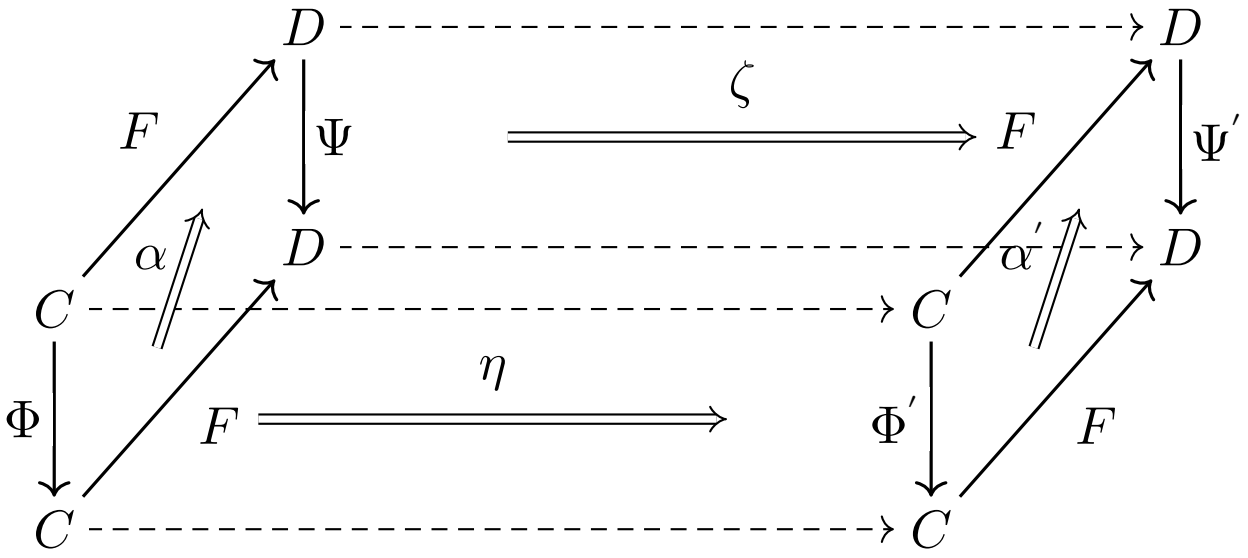
\[
\begin{tikzpicture}[
  x=1cm,y=.91cm,
  vertex/.style={inner sep=2.5pt,fill=white},
  functor/.style={->,semithick},
  identity/.style={->,thin,densely dashed},
  transformation/.style={double,double distance=1.35pt,-Implies},
  tag/.style={fill=white,inner sep=1.5pt}]
  \foreach \side/\shiftx in {l/0,r/5.8}{
    \coordinate (\side CT) at (\shiftx,1.60);
    \coordinate (\side CB) at (\shiftx,0);
    \coordinate (\side DT) at (\shiftx+1.65,3.65);
    \coordinate (\side DB) at (\shiftx+1.65,2.05);
    \path (\side CT)--(\side CB) coordinate[midway] (\side Phi);
    \path (\side DT)--(\side DB) coordinate[midway] (\side Psi);
  }
  \foreach \corner in {CT,CB,DT,DB}{
    \draw[identity,shorten <=6pt,shorten >=7pt] (l\corner)--(r\corner)
      ;
  }
  \foreach \side/\shiftx/\primeflag in {l/0/{},r/5.8/{'}}{
    \node[vertex] (\side Ct) at (\side CT) {$C$};
    \node[vertex] (\side Cb) at (\side CB) {$C$};
    \node[vertex] (\side Dt) at (\side DT) {$D$};
    \node[vertex] (\side Db) at (\side DB) {$D$};
    \draw[functor] (\side Ct)--(\side Dt) node[midway,above left] {$F$};
    \draw[functor] (\side Cb)--(\side Db) node[midway,below right] {$F$};
    \draw[functor] (\side Ct)--(\side Cb) node[midway,left,tag] {$\Phi^{\primeflag}$};
    \draw[functor] (\side Dt)--(\side Db) node[midway,right,tag] {$\Psi^{\primeflag}$};
    \draw[transformation] (\shiftx+.68,1.32)--(\shiftx+.98,2.33)
      node[midway,above left,inner sep=1.5pt] {$\alpha^{\primeflag}$};
  }
  \draw[transformation,shorten <=1.35cm,shorten >=1.35cm] (lPhi)--(rPhi) node[midway,above=2pt] {$\eta$};
  \draw[transformation,shorten <=1.35cm,shorten >=1.35cm] (lPsi)--(rPsi) node[midway,above=2pt] {$\zeta$};
\end{tikzpicture}
\]

The condition $(\zeta F)\circ\alpha\simeq\alpha'\circ(F\eta)$ tells us the following diagram of natural transformations commutes:
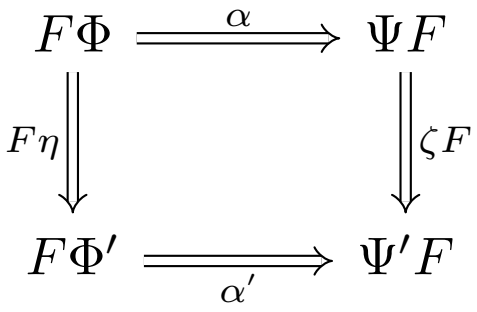
\[
\begin{tikzcd}[row sep=large,column sep=large]
F\Phi \arrow[r,Rightarrow,"\alpha"] \arrow[d,Rightarrow,"F\eta"']
  & \Psi F \arrow[d,Rightarrow,"\zeta F"] \\
F\Phi' \arrow[r,Rightarrow,"\alpha'"'] & \Psi'F
\end{tikzcd}
\]

\end{definition}

To define the Hochschild Cohomology of a category $C$ we took endomorphisms of the identity functor $\id{C}$. For a functor $F$ we take endomorphisms of the identity square $\id{F}$ in the $\mathcal E_F$.

\begin{definition}
Let $F:C\to D$ be a morphism in $\lca$. The \textbf{relative Hochschild cohomology} of $F$ is the internal endomorphism object of the monoidal unit $\id{F}=(\id{C},\id{D},\op{id}_F)$ in $\mathcal E_F$
\[
\hhc{\ctd}:=\underline{\op{End}}_{\mathcal E_F}(\id{F})\in\A
\]
\end{definition}

\begin{kong}
Recall the reason $\hhc{C}$ belongs to $\A$ is the category $\op{End}(C)=\op{Fun}^{L}_{\A}(C,C)$ is presentable and $\A$-linear, so its internal Hom $\hhc{C} $ takes values in $\A$. For the functor $F:C \ra D$, we can write the $\mathcal E_F=\op{End}_{\op{LaxArr}(\lca)}(F)$ as the lax pullback diagram:
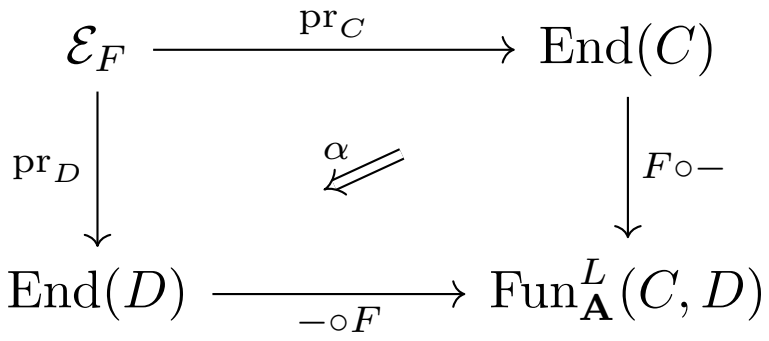
\[
\begin{tikzcd}[row sep=large,column sep=huge]
\mathcal E_F \arrow[r,"\op{pr}_C"] \arrow[d,"\op{pr}_D"'] &
\op{End}(C) \arrow[d,"F\circ-"]
\arrow[dl,phantom,""{name=laxfrom,coordinate,pos=.38},""{name=laxto,coordinate,pos=.62}] \\
\op{End}(D) \arrow[r,"-\circ F"'] & \op{Fun}^{L}_{\A}(C,D)
\arrow[Rightarrow,from=laxfrom,to=laxto,"\alpha"']
\end{tikzcd}
\]
The two arrows are given by postcomposition and precomposition with $F$. By Lemma~\ref{linearlaxpullbacks}, this lax pullback belongs to $\lca$, so $\mathcal E_F$ is a presentable $\A$-linear category, thus as an internal Hom object, we know $\hhc{\ctd} \in \textbf{A}$.
\end{kong}

\begin{kong}
 
 Let's test $\hhc{\ctd}$ via $a \in \textbf{A}$, by the adjunction we have:
\[
\op{Map}_{\A}\bigl(a,\hhc{\ctd}\bigr)
\simeq \op{Map}_{\mathcal E_F}\bigl(a\otimes\id{F},\id{F}\bigr)
\]
To describe the right-hand side, recall that $\id{F}=(\id{C},\id{D},\op{id}_F)$. The two components of a morphism $a\otimes\id{F}\to\id{F}$ are natural transformations
\[
\eta:a\otimes\id{C}\Rightarrow\id{C},
\qquad
\zeta:a\otimes\id{D}\Rightarrow\id{D}
\]
Postcomposing $\eta$ with $F$ gives $F\eta$, and precomposing $\zeta$ with $F$ gives $\zeta F$. Since $F$ is $\A$-linear, we have $F\circ(a\otimes\id{C})\simeq a\otimes F\simeq(a\otimes\id{D})\circ F$. Thus both $F\eta$ and $\zeta F$ are natural transformations $a\otimes F\Rightarrow F$. A morphism in the lax pullback $\mathcal E_F$ consists of $\eta,\zeta$ together with a specified homotopy $F\eta\simeq\zeta F$. Write $\op{End}(F)=\underline{\op{End}}_{\op{Fun}^{L}_{\A}(C,D)}(F)$. By the defining property of internal endomorphisms, $\eta$ and $\zeta$ correspond to maps from $a$ to $\hhc{C}$ and $\hhc{D}$, respectively. Their images under postcomposition and precomposition with $F$ lie in $\op{Map}_{\A}(a,\op{End}(F))$. Choosing a path between these images is precisely the homotopy above. Hence
\[
\op{Map}_{\A}\bigl(a,\hhc{\ctd}\bigr)
\simeq \op{Map}_{\A}(a,\hhc{C})
\times_{\op{Map}_{\A}(a,\op{End}(F))}
\op{Map}_{\A}(a,\hhc{D})
\]
This equivalence is natural in $a$. Since $\op{Map}_{\A}(a,-)$ preserves pullbacks, the right-hand side is represented by the fiber product in $\A$. The Yoneda lemma therefore gives

\begin{equation}\label{co}
    \hhc{\ctd}\simeq\hhc{C}\times_{\op{End}(F)}\hhc{D}
\end{equation}

We can also take the above as the definition of $\hhc{\ctd}$.
\end{kong}

\begin{remark}
In the above, we consider two different types of Endomorphism of the functor $F$, one regard $F$  as an object of $\op{LaxArr}(\lca)$. Its endomorphisms form the monoidal $\A$-linear category $\mathcal E_F=\op{End}_{\op{LaxArr}(\lca)}(F)$.

While the second one regard $F$ as an object of $\op{Fun}^{L}_{\A}(C,D)$ and taking endomorphism as internal Hom object: $\op{End}(F)=\underline{\op{End}}_{\op{Fun}^{L}_{\A}(C,D)}(F)\in\A$
\end{remark}

Relative Hochschild cohomology is defined for every morphism \(F:C\to D\) in \(\lca\). If \(F\) is an internal left adjoint, Proposition~\ref{relativecohomologyrightadjoint} shows that we can also compute it by passing to the right adjoint \(F^r:D\to C\).

\begin{lemma}\label{endf}
Let $F:C\ra D$ be an internal left adjoint in $\lca$ with right adjoint $F^r$. Taking right mates gives an equivalence in $\A$
\[
(-)^R:\op{End}(F)\xrightarrow{\sim}\op{End}(F^r)
\]
\end{lemma}
\begin{proof}
Write $\eta:\id{C}\Rightarrow F^rF$ and $\epsilon:FF^r\Rightarrow\id{D}$ for the unit and counit. The right mate of $\alpha:F\Rightarrow F$ is the composite \cite[\S B.3]{RiehlVerityElements}
\begin{equation*}\tag{\ref*{endf}a}\label{rightmateformula}
\alpha^R:\ F^r\xrightarrow{\eta F^r}F^rFF^r
\xrightarrow{F^r\alpha F^r}F^rFF^r
\xrightarrow{F^r\epsilon}F^r
\end{equation*}
This construction defines $(-)^R$ on internal endomorphisms. The left mate sends $\beta:F^r\Rightarrow F^r$ to $(\epsilon F)\circ(F\beta F)\circ(F\eta)$. It gives a morphism in $\A$ in the opposite direction, and the two triangle identities make these morphisms inverse to one another.
\end{proof}

\begin{proposition}\label{relativecohomologyrightadjoint}
    $\hhc{C\raf{F}D} \simeq \hhc{D\raf{F^r} C}$
\end{proposition}
\begin{proof}
By \eqref{co}, the two sides are the pullbacks of the following rows. The middle vertical arrow is the equivalence of Lemma~\ref{endf}
\[
\begin{tikzcd}[row sep=large,column sep=large]
\hhc{C} \arrow[r,"{F\circ-}"] \arrow[d,equal]
  & \op{End}(F) \arrow[d,"{(-)^R}","\simeq"']
  & \hhc{D} \arrow[l,"{-\circ F}"'] \arrow[d,equal] \\
\hhc{C} \arrow[r,"{-\circ F^r}"']
  & \op{End}(F^r)
  & \hhc{D} \arrow[l,"{F^r\circ-}"]
\end{tikzcd}
\]
Write $\xi:\id{C}\Rightarrow\id{C}$ and $\zeta:\id{D}\Rightarrow\id{D}$ for endomorphisms of the identity functors. The lower pullback requires a homotopy $\xi F^r\simeq F^r\zeta$. To obtain it, take the right mate of the homotopy $h:F\xi\simeq\zeta F$ in the upper pullback.

We first identify $(F\xi)^R$ with $\xi F^r$. At $d\in D$, the component of $\xi F^r$ is $\xi_{F^r d}:F^r d\to F^r d$. Since $(F\xi)_c=F(\xi_c)$ for $c\in C$, formula \eqref{rightmateformula} gives $\bigl((F\xi)^R\bigr)_d$ as the composite
\[
F^r d \xrightarrow{\eta_{F^r d}} F^r F F^r d
      \xrightarrow{F^r F(\xi_{F^r d})} F^r F F^r d
      \xrightarrow{F^r(\epsilon_d)} F^r d
\]
To simplify the first two arrows, apply naturality of the unit $\eta:\id{C}\Rightarrow F^r F$ to $\xi_{F^r d}$. This gives the commutative square
\[
\begin{tikzcd}[row sep=large,column sep=large]
F^r d \arrow[r,"{\eta_{F^r d}}"] \arrow[d,"{\xi_{F^r d}}"']
  & F^r F F^r d \arrow[d,"{F^r F(\xi_{F^r d})}"] \\
F^r d \arrow[r,"{\eta_{F^r d}}"'] & F^r F F^r d
\end{tikzcd}
\]
The first two arrows in the mate follow the top and right sides of the square. Following the left and bottom sides instead gives
\[
\bigl((F\xi)^R\bigr)_d
\simeq \bigl(F^r(\epsilon_d)\circ\eta_{F^r d}\bigr)\circ\xi_{F^r d}
\simeq \xi_{F^r d}
\]
The last equivalence is the triangle identity $F^r(\epsilon_d)\circ\eta_{F^r d}\simeq\op{id}_{F^r d}$. Thus $(F\xi)^R\simeq\xi F^r$. very similar computation shows: $(\zeta F)^R\simeq F^r\zeta$.

These identifications are natural in $d$, so the right mate of $h$ gives precisely the homotopy required in the lower pullback
\[
\xi F^r\simeq(F\xi)^R\overset{h^R}{\simeq}(\zeta F)^R\simeq F^r\zeta
\]
Taking left mates gives the inverse by Lemma~\ref{endf}, so the two cospans have equivalent pullbacks in $\A$.
\end{proof}

\subsection{The Action and Relative Calabi-Yau Structure}

Let's discuss the action of $\hhc{C\ra D}$ on $\hh{C\ra D}$ in this subsection, we start from the absolute case first:

\begin{kong}
    By definition, $\hhc{C}:=\op{End}(\id{C})$. Given an element $(\alpha: \id{C} \ra \id{C}) \in \hhc{C}$, we can take its trace:
$$\op{Tr}(\alpha): \op{Tr}(\id{C})\ra \op{Tr}(\id{C})$$

We know $\op{Tr}(\id{C})=\hh{C}$, hence $\op{Tr}(\alpha)$ gives an endomorphism of $\hh{C}$. We can regard $\hh{C}$ as an $\hhc{C}$-module. Assume we have a degree $d$ class:
$$\theta: 1_{\A} \ra \hh{C}[-d]$$

We apply $\op{Tr}(\alpha)[-d]$ to get $\op{Tr}(\alpha)[-d](\theta) \in \hh{C}[-d]$:

\[\begin{tikzcd}[ampersand replacement=\&,cramped]
	{1_{\A}} \& {\hh{C}[-d]} \\
	\& {\hh{C}[-d]}
	\arrow["\theta", from=1-1, to=1-2]
	\arrow[from=1-1, to=2-2]
	\arrow["{\op{Tr}(\alpha)[-d]}", from=1-2, to=2-2]
\end{tikzcd}\]
\end{kong}

\begin{definition}
    Given $\theta \in \hh{C}[-d]$, we define the \textbf{cap product}:
    \begin{align*}
        \hhc{C}&\lraf{\theta\cap-} \hh{C}[-d]\\
        \alpha &\mapsto \theta \cap \alpha := \operatorname{Tr}(\alpha)[-d](\theta)
    \end{align*}
\end{definition}

To establish a relative version of the cap product, we start from the action of $\hhc{\ctd}$ on $\hh{\ctd}$:

\begin{kong}

Now $F$ is an plain object in $\op{LaxArr}(\lca)$, note we can only take trace of an endomorphism of a dualizable object, the question becomes whether $F$ is dualizable object in $\op{LaxArr}(\lca)$? by \cite[Lemma 2.4]{hss17}, $F:\ctd$ is dualizable if and only if $C$, $D$ are dualizable in $\lca$ and $F$ is an internal left adjoint, which is exactly our assumption for $F$, by \cite[Lemma 2.4]{hss17}, the dual of $F$ in $\op{LaxArr}(\lca)$ is given by taking the right adjoint and then passing to the dual morphism:
$$ (F^r)^\vee: C^\vee \to D^\vee $$

Where $C^\vee$ and $D^\vee$ are dual of $C,D$ in $\lca$. Since the symmetric monoidal structure of $\op{LaxArr}(\lca)$ is given by point-wise tensor product i.e given $F_1: C_1 \to D_1 $ and $ F_2: C_2 \to D_2$,  the tensor product is $F_1 \otimes_{\op{}} F_2 : C_1 \rtp C_2 \longrightarrow D_1 \rtp D_2$, we know the monoidal unit is $\id{\textbf{A}}: \textbf{A}\ra \textbf{A}$.

Hence the coevaluation map $\op{coev}_F: \id{\textbf{A}} \longrightarrow F \otimes (F^r)^\vee$ is a lax-commutative square:
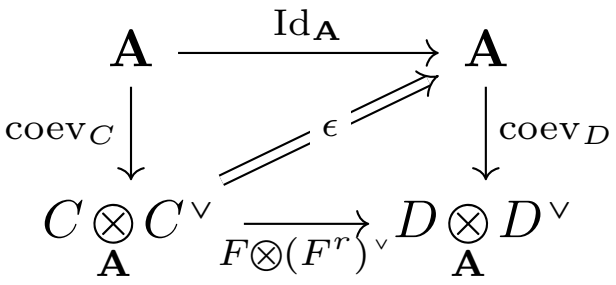
\[
\begin{tikzcd}[ampersand replacement=\&]
    \textbf{A} \arrow[r, "\id{\textbf{A}}"] \arrow[d, "\op{coev}_C"'] \& \textbf{A} \arrow[d, "\op{coev}_D"] \\
    C \rtp C^\vee \arrow[r, "F \otimes (F^r)^\vee"'] \arrow[ru, Rightarrow, "\epsilon" description] \& D \rtp D^\vee
\end{tikzcd}
\]

The  2-cell $(F \otimes (F^r)^\vee) \circ \op{coev}_C \Rightarrow \op{coev}_D$ is given by the counit $\epsilon$:
$$ (F \otimes (F^r)^\vee) \circ \op{coev}_C \simeq (F F^r \otimes \id{D^\vee}) \circ \op{coev}_D \xRightarrow{\epsilon} \op{coev}_D $$

Similarly, the evaluation map $\op{ev}_F: (F^r)^\vee \otimes F \longrightarrow \id{\textbf{A}}$ is the following lax-commutative square:

 
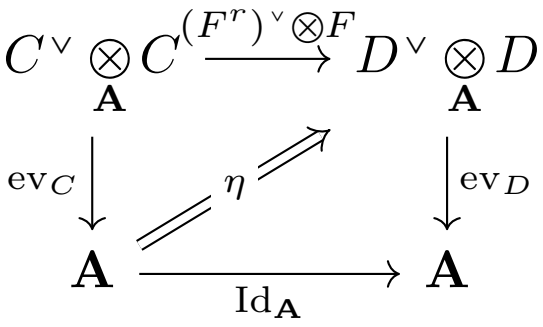
\[
\begin{tikzcd}[ampersand replacement=\&]
    C^\vee \rtp C \arrow[r, "(F^r)^\vee \otimes F"] \arrow[d, "\op{ev}_C"'] \& D^\vee \rtp D \arrow[d, "\op{ev}_D"] \\
    \textbf{A} \arrow[r, "\id{\textbf{A}}"'] \arrow[ru, Rightarrow, "\eta" description] \& \textbf{A}
\end{tikzcd}
\]
 
 The corresponding 2-cell $\op{ev}_C \Rightarrow \op{ev}_D \circ ((F^r)^\vee \otimes F)$ is induced by the unit $\eta$:
$$ \op{ev}_C \xRightarrow{\eta} \op{ev}_C \circ (\id{C^\vee} \otimes F^r F) \simeq \op{ev}_D \circ ((F^r)^\vee \otimes F) $$

Now we can compute the trace $\op{Tr}_{\op{LaxArr}(\lca)}(\id{F}) $ as the composition of coevaluation map with evaluation map acting on the $1_{\textbf{A}}$:
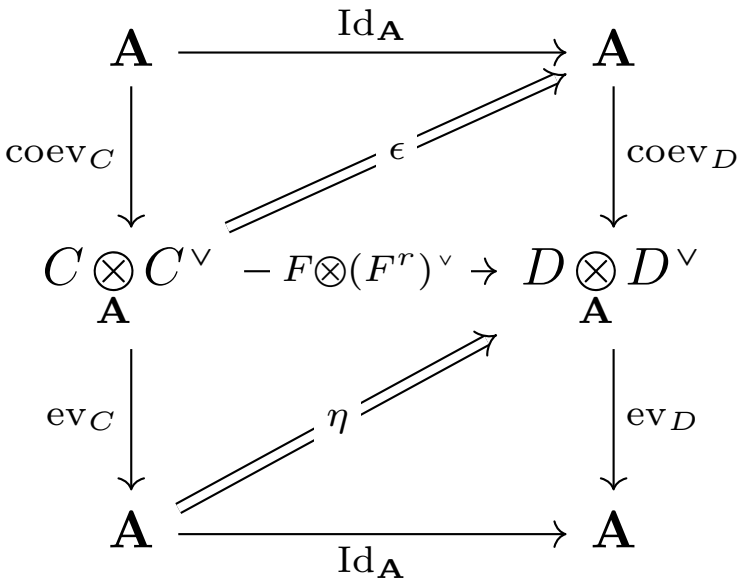
\[
\begin{tikzcd}[ampersand replacement=\&, row sep=large, column sep=huge]
    \textbf{A} \arrow[r, "\id{\textbf{A}}"] \arrow[d, "\op{coev}_C"'] \& \textbf{A} \arrow[d, "\op{coev}_D"] \\
    C \rtp C^\vee \arrow[r, "F \otimes (F^r)^\vee" description] \arrow[d, "\op{ev}_C "'] \arrow[ru, Rightarrow, "\epsilon" description] \& D \rtp D^\vee \arrow[d, "\op{ev}_D"] \\
    \textbf{A} \arrow[r, "\id{\textbf{A}}"'] \arrow[ru, Rightarrow, "\eta" description] \& \textbf{A}
\end{tikzcd}
\]

By definition, we have:

\begin{align*}
    \op{Tr}_{\op{LaxArr}(\lca)}(\id{F}) &= \Big( \op{Tr}(\id{C}) \xrightarrow{\op{Tr}(\eta)} \op{Tr}(F^r F) \simeq \op{Tr}(F F^r) \xrightarrow{\op{Tr}(\epsilon)} \op{Tr}(\id{D}) \Big) \\
    &= \Big( \hh{C} \xrightarrow{} \hh{D} \Big)
\end{align*}

It's weird at first glance that the trace of $\id{F}$ is a morphism $\hh{C}\ra \hh{D}$, by definition we have:
$$ \op{Tr}_{\op{LaxArr}(\lca)}(\id{F}) \in \Omega \op{LaxArr}(\lca) $$
And there is a natural equivalence by \cite[Proposition 2.6.]{hss17}:
$$ \Omega \op{LaxArr}(\lca) \simeq \op{LaxArr}(\Omega \lca) $$

As we discussed before $\Omega \lca \simeq \textbf{A}$, we know the trace lives in $\op{LaxArr}(\textbf{A})$, which is an arrow in the category $\textbf{A}$.
\end{kong}

\begin{kong}
Now given $(\alpha: \id{F} \ra \id{F}) \in \hhc{\ctd}$, taking trace gives us $$\op{Tr}_{\op{LaxArr}(\lca)}(\id{F})\ra \op{Tr}_{\op{LaxArr}(\lca)}(\id{F})$$

From the previous discussion, we have the following diagram:
\[\begin{tikzcd}
	{\hh{C}} & {\hh{C}} \\
	{\hh{D}} & {\hh{D}} \\
	{\hh{\ctd}} & {\hh{\ctd}}
	\arrow[from=1-1, to=1-2]
	\arrow[from=1-1, to=2-1]
	\arrow[from=1-2, to=2-2]
	\arrow[from=2-1, to=2-2]
	\arrow[from=2-1, to=3-1]
	\arrow[from=2-2, to=3-2]
	\arrow["{\op{cTr}(\alpha)}", dashed, from=3-1, to=3-2]
\end{tikzcd}\]
Thus there is an induced endomorphism of $\hh{\ctd}$ denoted as $\operatorname{cTr}(\alpha)$, we can regard $\hh{\ctd}$ as $\hhc{\ctd}$-module. Assume we have a degree $d$ class: $\theta: 1_{\A} \ra \hh{\ctd}[-d]$, there is a commutative diagram:

\[\begin{tikzcd}[ampersand replacement=\&,cramped]
	{1_{\A}} \& {\hh{\ctd}[-d]} \\
	\& {\hh{\ctd}[-d]}
	\arrow["\theta", from=1-1, to=1-2]
	\arrow[from=1-1, to=2-2]
	\arrow["{\op{cTr}(\alpha)[-d]}", from=1-2, to=2-2]
\end{tikzcd}\]
\end{kong}

\begin{definition}\label{relcap}
    Given $\theta \in \hh{\ctd}[-d]$, we define the \textbf{cap product}:
    \begin{align*}
        \hhc{\ctd}&\lraf{\theta\cap-} \hh{\ctd}[-d]\\
        \alpha &\mapsto \theta \cap \alpha := \operatorname{cTr}(\alpha)[-d](\theta)
    \end{align*}
\end{definition}

It's nature to ask which kind of class $\theta$ will induce an equivalence:

\begin{definition}
For a dualizable functor $F: C \to D$, a \textbf{non-commutative orientation} of dimension $d$ on $F$ is a circle-invariant class:
$$ \theta \in \hcm{\ctd}[-d] $$
such that capping induces an equivalence:
$$ \hhc{\ctd} \xrightarrow{\theta\cap-} \hh{\ctd}[-d] $$

And we say the non-commutative orientation on $F$ is \textbf{non-degenerate}, if the induced class $\bar{\theta}\in \hcm{C}[d-1]$ gives non-commutative orientation on $C$ i.e $$ \hhc{C} \xrightarrow{\bar{\theta}\cap-} \hh{C}[-d] $$
\end{definition}

Since the non-degenerate orientation asks the source of a functor has non-commutative orientation, we discuss the following extension problem: given a dualizable functor $F: C\ra D$, assume $C$ has a noncommutative orientation, when can this orientation extend to an orientation on $F$?

Now we study the extension problem, assume there exists a circle-invariant class $\widetilde{\theta}\in\hcm{C\ra D}[-d]$
with $\partial\widetilde{\theta}=\theta$, where $\partial:\hcm{C\ra D}[-d]\ra\hcm{C}[1-d]$
is the boundary map.

\begin{proposition}
Let $F:C\ra D$ be a dualizable $\textbf{A}$-linear functor, and let
$\theta\in\hcm{C}[1-d]$ be a noncommutative orientation of
dimension $d-1$ on $C$.
Write $\epsilon:FF^r\ra\id{D}$ for the counit.
The following are equivalent:
\begin{enumerate}
    \item $\widetilde{\theta}$ is a noncommutative orientation of dimension $d$ on $F$.

    \item The morphism induced on fibers by capping with $\widetilde{\theta}$:
    \[
    \operatorname{Hom}(\op{cof}(\epsilon),\id{D})
    \longrightarrow \hh{D}[-d],
    \]
    is an equivalence.
\end{enumerate}
\end{proposition}

\begin{proof}
By the pullback diagram in \ref{co}, there is a natural equivalence
\[
\op{fib}\bigl(\hhc{C\ra D}\ra\hhc{C}\bigr)
\simeq
\op{fib}\bigl(\hhc{D}\ra\op{End}(F)\bigr)
\]
To identify this fiber, apply $\operatorname{Hom}(-,\id{D})$
to the fiber sequence of endofunctors
\[
FF^r\xrightarrow{\epsilon}\id{D}
\longrightarrow\op{cof}(\epsilon)
\]
This gives a fiber sequence in $\textbf{A}$:
\[
\operatorname{Hom}(\op{cof}(\epsilon),\id{D})
\longrightarrow
\hhc{D}
\longrightarrow
\operatorname{Hom}(FF^r,\id{D})
\]
By adjunction and \ref{endf},
\[
\operatorname{Hom}(FF^r,\id{D})
\simeq
\operatorname{Hom}(F^r,F^r)
\simeq
\op{End}(F)
\]
Under these identifications, the map from $\hhc{D}$ is the
one appearing in \ref{co}. Hence we obtain the fiber sequence
\[
\operatorname{Hom}(\op{cof}(\epsilon),\id{D})
\longrightarrow
\hhc{C\ra D}
\longrightarrow
\hhc{C}
\]

Now suppose that
$\widetilde{\theta}\in\hcm{C\ra D}[-d]$
is a circle-invariant lift of $\theta$.
The compatibility of the cap product with the boundary map gives
a commutative square
\[
\begin{tikzcd}[ampersand replacement=\&, row sep=large]
{\hhc{C\ra D}}
    \arrow[r]
    \arrow[d, "{\widetilde{\theta}\cap-}"']
\&
{\hhc{C}}
    \arrow[d, "{\theta\cap-}"]
\\
{\hh{C\ra D}[-d]}
    \arrow[r]
\&
{\hh{C}[1-d]}
\end{tikzcd}
\]
Taking fibers of the horizontal maps produces the left vertical
morphism in the following commutative diagram of fiber sequences:
\[
\begin{tikzcd}[
    ampersand replacement=\&,
    column sep=small,
    row sep=large
]
{\operatorname{Hom}(\op{cof}(\epsilon),\id{D})}
    \arrow[r]
    \arrow[d]
\&
{\hhc{C\ra D}}
    \arrow[r]
    \arrow[d, "{\widetilde{\theta}\cap-}"]
\&
{\hhc{C}}
    \arrow[d, "{\theta\cap-}", "\simeq"']
\\
{\hh{D}[-d]}
    \arrow[r]
\&
{\hh{C\ra D}[-d]}
    \arrow[r]
\&
{\hh{C}[1-d]}
\end{tikzcd}
\]
The right vertical morphism is an equivalence because $\theta$
is a noncommutative orientation on $C$.
Therefore the middle vertical morphism is an equivalence
if and only if the left vertical morphism is an equivalence. Hence we know $(1)$ and $(2)$ are two equivalent conditions.
\end{proof}

Now we state the definition of relative Calabi-Yau structure, we will see later it induces the noncommutative orientation.
\begin{kong}
Suppose we are given a relative Hochschild class $\theta \in \hh{C \ra D}[-d]$ of degree $d$, which is represented by a morphism:
$$\theta: 1_{\textbf{A}}[d] \longrightarrow \mathbf{HH}_*(C \to D)$$

By applying the shift functor $[-1]$ to the morphism $\theta$, we get:
$$\theta[-1]: 1_{\textbf{A}}[n-1] \longrightarrow \mathbf{HH}_*(C \to D)[-1]\xrightarrow{\partial} \mathbf{HH}_*(C) \xrightarrow{F_*} \mathbf{HH}_*(D) $$
  
It provides us the following two pieces of data:
\begin{enumerate}
    \item A degree $d-1$ absolute Hochschild class $\bar{\theta} \in \hh{C}[1-d]$, which is represented by $$\xi:=\partial \circ \theta[-1]: 1_{\textbf{A}}[d-1] \to \mathbf{HH}_*(C)$$
    
    Assume the  category $C$ is smooth, we have
    $\hh{C}\simeq \text{Hom}(\idd{C},\id{C})$, hence we can write the $\xi$ as $\idd{C}[d-1]\ra \id{C}$.
    \item A null-homotopy of the composition $1_{\textbf{A}}[d-1] \xrightarrow{\xi} \mathbf{HH}_*(C) \xrightarrow{F_*} \mathbf{HH}_*(D)$, by \cite[Proposition 4.4]{brav2021relative}, when both $C,D$ are smooth, there is a morphism: $\widetilde{\eta}:\idd{D} \ra F \idd{C} F^r $, and the $F_*(\xi)$ can be computed as the following composition of solid arrows:

\begin{equation}\label{lcy}
\begin{tikzcd}
    \idd{D}[d-1] \arrow[r, "\widetilde{\eta}"]\arrow[d,dashed]  & F \idd{C}[d-1] F^r \arrow[d] \arrow[r] & \op{cof}(\widetilde{u}) \arrow[d,dashed] \\ \op{fib(\epsilon)}\arrow{r}
    & F \id{C} F^r \arrow[r, "\varepsilon{}"] & \id{D}
\end{tikzcd}
\end{equation}
\end{enumerate}

\end{kong}
 
And $\epsilon: F F^r \to \mathrm{Id}_{D}$ is the counit, $F_*(\xi)$ is null-homotopy means there is a morphism form $\idd{D}[d-1]\dashrightarrow  \op{fib}(\epsilon)$, and a morphism $\operatorname{cofib}(\widetilde{u}) \dashrightarrow \id{D}$.

\begin{definition}\label{defleftcy}
Given a $\mathbf{A}$-linear functor $F:\ctd$ between smooth categories $C, D$, a degree $d$ $S^1$-invariant class $\theta \colon 1_{\A}[d] \to \hh{C\ra D}^{hS^1}:=\hcm{C\ra D}$ is called A \textbf{Calabi-Yau structure}, if all the vertical maps in the diagram \ref{lcy} are equivalences.
   
 We call the degree $d$ as the dimension of this extra structure, and these structure are \textbf{Non-degenerate} if the induced class $\Bar{\theta}\in \hcm{C}[d-1]$ gives the Calabi-Yau structure of dimension $d-1$ on $C$ which means $\Bar{\theta}$ is also circle invariant: 
    $$\idd{C}[d-1]\simeq \id{C}$$
\end{definition}

\begin{remark}
In the above diagram, we have the following equivalence: $$F \idd{C}[d-1]F^r \simeq F \id{C} F^r \simeq F F^r$$

Note it doesn't imply $C$ is Calabi-Yau of dimension $d-1$ directly, but it will be true under the condition of $F$ is fully-faithful i.e $C$ is a full subcategory of $D$. Thus the non-degenerate condition is not automatically.
\end{remark}

\begin{remark}\label{ncorcy}
It's clear that relative Calabi-Yau structure induces a non-commutative relative orientation by applying $\hm{\textbf{A}}{-,Id}$ to the diagram \ref{lcy}, then comparing with the diagram in the above proof. But the converse is not true, unless the functor $\hm{\textbf{A}}{-,Id}$ is conservative. We will present a counter example in \ref{ccex} when we develop sufficient tools to do the computation.
\end{remark}

\clearpage
\section{On Algebra Morphism}\label{sectionalgebramorphisms}
\subsection{Sudoku diagram of HH}
\begin{kong}
In this section we apply the constructions above to algebra morphisms. Let $\A$ be a symmetric monoidal presentable stable category and let $f:R\ra S$ be a morphism in $\alg{\A}$. On categories of left modules, $f$ gives three functors
\[
\begin{tikzcd}[ampersand replacement=\&,column sep=6em]
\op{LMod}_R(\A)
  \arrow[r,shift left=3,"{f^*}"]
  \arrow[r,shift right=3,"{f^\times}"']
  \& \op{LMod}_S(\A) \arrow[l,"{f_*}" description]
\end{tikzcd}
\qquad f^*\dashv f_*\dashv f^\times
\]
The middle arrow restricts scalars. For a left $S$-module $N$, the underlying object of $f_*N$ is $N$, with $R$ acting through $f$. The upper and lower arrows are its left and right adjoints, respectively. On a left $R$-module $M$, they are given by
\[
f^*(M)=S\otimes_R M,
\qquad
f^\times(M)=\underline{\op{Hom}}_R(f_*S,M)
\]
The first is induction and the second is coinduction. Here $\underline{\op{Hom}}_R$ denotes the $\A$-valued internal Hom of left $R$-modules. Right multiplication on $S$ induces the left $S$-action on $f^\times(M)$ by precomposition. When $\A=\mathrm{D}(k)$, the latter formula reads $f^\times(M)\simeq\rh_R(S,M)$.
\end{kong}

\begin{lemma}\label{inductionrestriction}
The induction functor $f^*$ is an internal left adjoint in $\lca$, and $$\hhc{f^*}\simeq\hhc{f_*}$$ Restriction $f_*$ is an internal left adjoint if and only if $S$ is $\A$-atomic as a $R$-module, in this case:

\[
\hhc{f^*}\simeq\hhc{f_*}\simeq\hhc{f^\times}
\]
\end{lemma}
\begin{proof}
Induction is an internal left adjoint by \cite[Example~1.16]{ramzi2024dualizable}. The right adjoint of restriction is $f^\times$, whose underlying functor is $\underline{\op{Hom}}_R(f_*S,-)$. Colimits and the $\A$-action on $S$-modules are computed on underlying objects, so by Definition~\ref{atomicobjects}, $f^\times$ preserves colimits and is $\A$-linear exactly when $f_*S$ is $\A$-atomic. Then applying Proposition~\ref{relativecohomologyrightadjoint} we get the equivalence.
\end{proof}

\begin{definition}
For an algebra morphism $f:R\ra S$ in $\alg{\A}$, we define its relative Hochschild cohomology by
\[
\hhc{\rts}:=\hhc{f^*}\simeq\hhc{f_*}
\]
By Lemma~\ref{inductionrestriction}, either induction or restriction of scalars computes this object. We define its relative Hochschild homology using the map induced by $f^*$
\[
\hh{\rts}:=\hh{f^*}\simeq\op{cofib}\bigl(\hh{R}\longrightarrow\hh{S}\bigr)
\]
\end{definition}

\begin{kong}
To provide a clean treatment of $\hhc{\rts}$, relative derivations (which we define in the next subsection), and the morphism between them, we formally introduce the notion of a Sudoku diagram for fiber products in stable $\infty$-categories, consider the the fiber product  $\cat{C} \mathop{\times}\limits_{\cat{E}}\cat{D} $ in a stable $\wqc$, then we can add 0 on the left-bottom and right-top, then pullback each two again, denote the resulting fiber product as $\fib{C}$ and $\fib{D}$ we get a diagram:

\[\begin{tikzcd}[ampersand replacement=\&,cramped]
	\& {\cat{fib_{D}}} \& 0 \\
	{\cat{fib_{C}}} \& {\cat{C} \mathop{\times}\limits_{\cat{E}}\cat{D}} \& {\cat{D}} \\
	0 \& {\cat{C}} \& {\cat{E}}
	\arrow[from=1-2, to=1-3]
	\arrow[from=1-2, to=2-2]
	\arrow[from=1-3, to=2-3]
	\arrow[from=2-1, to=2-2]
	\arrow[from=2-1, to=3-1]
	\arrow[from=2-2, to=2-3]
	\arrow[from=2-2, to=3-2]
	\arrow[from=2-3, to=3-3]
	\arrow[from=3-1, to=3-2]
	\arrow[from=3-2, to=3-3]
\end{tikzcd}\]

Note the pullback of pullback is still pullback, so the following sequences are fiber sequences:

    $$\fib{C}\ra\cat{D}\ra \cat{E}$$
    $$\fib{D}\ra\cat{C}\ra \cat{E}$$

Finally we can fit everything into following diagram:

\begin{equation}
    \xymatrix{\cat{E[-1]}\ar[r]\ar[d]&\fib{D} \ar[d]\ar[r] &\cat{C}\ar[d]\\ \fib{C}\ar[d]\ar[r]
&\cat{C} \mathop{\times}\limits_{\cat{E}}\cat{D} \ar[d] \ar[r] &\cat{C}\ar[d]\\
\cat{D}\ar[r]&\cat{D} \ar[r] &0 }
\end{equation}
\end{kong}

\begin{remark}
    Note all the rows and columns are fiber sequences in this diagram, in practice if we want to compute the fiber product like
\[
\hhc{R \stackrel{f}{\ra} S}=\hhc{R} \mathop{\times}\limits_{\ef}\hhc{S},
\]
this is usually difficult, but we can compute the terms surrounding it first, and then using the long exact sequence to get the result, this process is like playing Sudoku game, so we call it the Sudoku diagram of $\cat{C} \mathop{\times}\limits_{\cat{E}}\cat{D}$, written as $\cat{Sudo(\cat{C} \mathop{\times}\limits_{\cat{E}}\cat{D})}$. 

    Actually we don't have to put the fiber-product in the middle, and shift $\cat{E}$ by $[-1]$, there are many equivalent ways to write the Sudoku diagram, note $\cat{cofib_C\simeq fib_C[1]}$, equivalent we can also write:

\[\begin{tikzcd}[ampersand replacement=\&,cramped]
	0 \& {\cat{fib_{D}}} \& {\cat{fib_{D}}} \&\& {\cat{C} \mathop{\times}\limits_{\cat{E}}\cat{D}} \& {\cat{D}} \& {\cat{cofib_{D}}} \\
	{\cat{fib_{C}}} \& {\cat{C} \mathop{\times}\limits_{\cat{E}}\cat{D}} \& {\cat{D}} \&\& {\cat{C}} \& {\cat{E}} \& {\cat{cofib_{D}}} \\
	{\cat{fib_{C}}} \& {\cat{C}} \& {\cat{E}} \&\& {\cat{cofib_{C}}} \& {\cat{cofib_{C}}} \& 0
	\arrow[from=1-1, to=1-2]
	\arrow[from=1-1, to=2-1]
	\arrow[from=1-2, to=1-3]
	\arrow[from=1-2, to=2-2]
	\arrow[from=1-3, to=2-3]
	\arrow[from=1-5, to=1-6]
	\arrow[from=1-5, to=2-5]
	\arrow[from=1-6, to=1-7]
	\arrow[from=1-6, to=2-6]
	\arrow[from=1-7, to=2-7]
	\arrow[from=2-1, to=2-2]
	\arrow[from=2-1, to=3-1]
	\arrow[from=2-2, to=2-3]
	\arrow[from=2-2, to=3-2]
	\arrow[from=2-3, to=3-3]
	\arrow[from=2-5, to=2-6]
	\arrow[from=2-5, to=3-5]
	\arrow[from=2-6, to=2-7]
	\arrow[from=2-6, to=3-6]
	\arrow[from=2-7, to=3-7]
	\arrow[from=3-1, to=3-2]
	\arrow[from=3-2, to=3-3]
	\arrow[from=3-5, to=3-6]
	\arrow[from=3-6, to=3-7]
\end{tikzcd}\]

\end{remark}

\begin{example}\label{recolle}[\textbf{Sudoku Diagram of Identity functor}]

Given a recollement of stable $\wqc$:
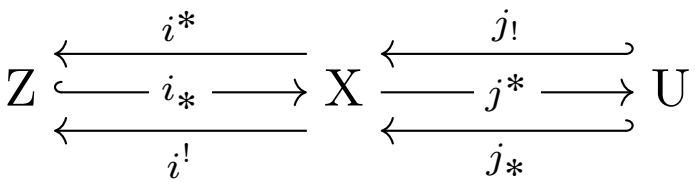
\[\begin{tikzcd}[ampersand replacement=\&,cramped]
	{\cat{Z}} \&\& {\cat{X}} \&\& {\cat{U}}
	\arrow["{i_*}"{description}, hook, from=1-1, to=1-3]
	\arrow["{i^*}"', shift right=3, from=1-3, to=1-1]
	\arrow["{i^!}", shift left=3, from=1-3, to=1-1]
	\arrow["{j^*}"{description}, from=1-3, to=1-5]
	\arrow["{j_!}"', shift right=3, hook', from=1-5, to=1-3]
	\arrow["{j_*}", shift left=3, hook', from=1-5, to=1-3]
\end{tikzcd}\]

We have a pullback square in the stable $\wqc$ $\cat{End(X)}$ called fracture square:
\[\begin{tikzcd}[ampersand replacement=\&,cramped]
	{\op{Id_X}} \& {j_*j^*} \\
	{i_*i^*} \& {i_*i^*j_*j^*}
	\arrow[from=1-1, to=1-2]
	\arrow[from=1-1, to=2-1]
	\arrow[from=1-2, to=2-2]
	\arrow[from=2-1, to=2-2]
\end{tikzcd}\]

We can compute the fiber of actions using the following two sequences:
    $$j_!j^* \ra \op{Id_X} \ra i_*i^* $$
    $$ i_*i^! \ra \op{Id_X} \ra j_*j^* $$
Hence the Sudoku diagram of identity functor $\cat{Sudo(\op{Id_X})}$ is:
\[\begin{tikzcd}[ampersand replacement=\&,cramped]
	0 \& {j_!j^*} \& {j_!j^*} \\
	{i_*i^!} \& {\op{Id_X}} \& {j_*j^*} \\
	{i_*i^!} \& {i_*i^*} \& {i_*i^*j_*j^*}
	\arrow[from=1-1, to=1-2]
	\arrow[from=1-1, to=2-1]
	\arrow[from=1-2, to=1-3]
	\arrow[from=1-2, to=2-2]
	\arrow[from=1-3, to=2-3]
	\arrow[from=2-1, to=2-2]
	\arrow[from=2-1, to=3-1]
	\arrow[from=2-2, to=2-3]
	\arrow[from=2-2, to=3-2]
	\arrow[from=2-3, to=3-3]
	\arrow[from=3-1, to=3-2]
	\arrow[from=3-2, to=3-3]
\end{tikzcd}\]
    
\end{example}

\begin{remark}\label{fibsudo}
Giving a morphism of two fiber-products $f: C \mathop{\times}\limits_{E}D \ra C' \mathop{\times}\limits_{E'}D'$ in the stable $\wqc$,  there is an evident morphism of corresponding Sudoku diagrams: $\cat{Sudo}(C \mathop{\times}\limits_{E} D) \ra \cat{Sudo}( C' \mathop{\times}\limits_{E'}D')$, we can consider the fiber object-wise, which is another $\cat{3 \times 3}$-diagrams.
 
On the other hand we can consider the fiber of $f$, since limits commute with limits, we know $\cat{fib}(f)=\cat{fib}(C\ra C') \mathop{\times}\limits_{\cat{fib}(E\ra E')}\cat{fib}(D\ra D')$ is again a fiber product, so we can also consider the Sudoku diagram of it, it's easy to check this new $3\times3$ diagram coincide with the fiber of Sudoku diagram, in short "the fiber of Sudoku is the Sudoku of fiber", we will use this observation later when we consider the morphism from relative derivation to relative Hochschild cohomology.
\end{remark}

The first goal of this subsection is to compute the Sudoku diagram of $\hhc{\rts}$. 

\noindent\textbf{Convention.} Since all of our main examples involve ordinary associative $k$-algebras, we state the computations below in this setting. We still take cofibers in the derived category of bimodules. The general construction also applies to differential graded $k$-algebras in $\mathrm{D}(k)$ and to associative ring spectra in $\mathrm{Sp}$.

\begin{kong}\label{S/R}
    
For an algebra morphism $f: R \to S$, we write $S/R$ to denote its (derived) cofiber in the stable $\infty$-category of $R$-bimodules, rather than the classical quotient module. 

Concretely, $S/R$ is represented by the mapping cone $\text{Cone}(f)$, which is a chain complex concentrated in degrees $-1$ and $0$:
$$ S/R \simeq \big( \dots \to 0 \to \underset{(\text{degree } -1)}{R} \xrightarrow{\ f \ } \underset{(\text{degree } 0)}{S} \to 0 \to \dots \big) $$

In particular, we can see: $H^0(S/R) = S/\text{Im}(f)$ and $H^{-1}(S/R) = \text{Ker}(f)$, if we just use $\text{Ker}(f)$ as the quotient, we will loss the information of $H^{-1}$, even $R,S$ are both classical, we can't get the right long exact sequence from that, hence it's important to consider this mapping cone.

\end{kong}

\begin{lemma}\label{sudoku}
    (The Sudoku diagram of $\hhc{\rts}$) We have a $3 \times 3$ diagram in which all rows and columns are fiber sequences:

\[\begin{tikzcd}[ampersand replacement=\&,cramped]
	{\hhc{\rts}} \& {\hhc{S}} \& {\hhc{R;S/R}} \\
	{\hhc{R}} \& {\hhc{R;S}} \& {\hhc{R;S/R}} \\
	{\op{\textbf{Der}_{R}(S)}} \& {\op{\textbf{Der}_{R}(S)}} \& 0
	\arrow[from=1-1, to=1-2]
	\arrow[from=1-1, to=2-1]
	\arrow[from=1-2, to=1-3]
	\arrow[from=1-2, to=2-2]
	\arrow[from=1-3, to=2-3]
	\arrow[from=2-1, to=2-2]
	\arrow[from=2-1, to=3-1]
	\arrow[from=2-2, to=2-3]
	\arrow[from=2-2, to=3-2]
	\arrow[from=2-3, to=3-3]
	\arrow[from=3-1, to=3-2]
	\arrow[from=3-2, to=3-3]
\end{tikzcd}\]
\end{lemma}

Where $\cat{\textbf{Der}}_{R}(S)$ is the complex of derived derivations of $S$ relative to a base $R$, we will discuss it in more details in next subsections.

\begin{proof}
By definition the relative Hochschild cohomology is following pullback diagram: $$\pullb{\hhc{\rts}}{\hhc{S}}{\hhc{R}}{\text{End}(f^*)}$$
 
To construct its Sudoku diagram, it suffices to compute the middle horizontal and vertical fiber sequences intersecting at $\text{End}(f^*)$, note
\[
\text{End}(f^*)=\text{Hom}(f^*,f^*)=\text{Hom}(\id{R},f_*f^*)=\hhc{R;S},
\]
where $f^*\dashv f_*$ is the adjunction of Lemma~\ref{inductionrestriction}.

    Applying $\text{RHom}_{R^e}(R,-)$ to the fiber sequence of $R$-bimodule:
\[
\begin{aligned}
 \text{fib}(\eta)\lra &\id{R} \lraf{\eta} f_*f^* \lra \text{cofib}(\eta) \\&R\lra S\lra S/R
\end{aligned}
\]

We get $\hhc{R}\lra \hhc{R;S} \lra \hhc{R;S/R}$ as the middle horizontal sequence of Sudoku diagram, for the vertical sequence, by lemma \ref{endf}: $$\text{End}(f^*) \simeq \text{End}(f_*) \simeq \text{Hom}(f_*,f_*) \simeq \text{Hom}(f^*f_*,\id{S}) \simeq \rh_{S^e}(S\dpt S,S)$$

Applying $\rh_{S^e}(-,S)$ to (\ref{counit}),

\begin{equation}\label{counit}
\begin{aligned}
&\text{fib}(\epsilon)\lra f^*f_* \lraf{\epsilon} \id{S} \lra\text{cofib}(\epsilon) \\& \cotan{S/R}\ra S\dpt{S} \ra S 
\end{aligned}
\end{equation}

By definition $\op{\textbf{Der}_R(S)}:= \cat{\rh_{S^e}(\cotan{S/R} ,S)}$ (which we will discuss in next subsection \ref{derivation}), hence we get the vertical sequence in Sudoku diagram:
\[
\hhc{S}\lra \hhc{R;S} \ra \textbf{Der}_{R}(S).
\]

\end{proof}

\begin{corollary}\label{sequence}

    There are two long exact sequences related to $\hhc{R\ra S}$:

      \begin{enumerate}
          \item (Fundamental sequence) \begin{equation}
              0 \ra \mathrm{HH}^{-1}(R;S/R) \ra \hhzc{R\ra S} \ra \hhzc{S} \ra \hhzc{R;S/R} \ra \hhoc{R\ra S} \ra ..
          \end{equation} 
          \item (Derivation sequence):
\begin{equation}\label{derivation_seq}
\begin{aligned}
&0 \ra \hhzc{R \ra S} \ra \hhzc{R} \ra H^0(\cat{\textbf{Der}}_R(S))  \\
&\quad \ra \hhoc{R \ra S} \ra \hhoc{R} \ra H^1(\cat{\textbf{Der}}_R(S)) \ra \dots
\end{aligned}
\end{equation}
\end{enumerate}    
\end{corollary} 

\begin{proof}
    
  Induce long exact sequence directly from the Sudoku diagram of $\rhh$. 
\end{proof}

\begin{remark}
Note that $\mathrm{HH}^{-1}(R;S/R)$ exists because the derived cofiber $S/R$ lives in degrees $-1$ and $0$, whereas the second sequence naturally has no negative degree terms since the objects involved contain no negative homological degrees. It's surprising to encounter a negative-degree Hochschild cohomology group. Let us now explicitly compute this $\mathrm{HH}^{-1}(R;S/R)$:
\end{remark}

\begin{proposition}\label{hh-1}
Let $f: R \ra S$ be an algebra morphism and $S/R$ be its derived cofiber as $R$-bimodule, then we have the natural isomorphism:
$$ \mathrm{HH}^{-1}(R;S/R) \cong \cat{Ker}(f) \cap Z(R) $$
\end{proposition}

\begin{proof}
We compute this via the middle horizontal sequence in Sudoku diagram \ref{sudoku}: $$\hhc{R}\lra \hhc{R;S} \lra \hhc{R;S/R}$$

By the standard identification, we have $\mathrm{HH}^0(R) = Z(R)$ the center and $\mathrm{HH}^0(R; S) = S^R$ the relative center. The connecting homomorphism $f_*: Z(R) \ra S^R$ is exactly the map $f$, thus long exact sequence looks like:
$$ 0 \ra \mathrm{HH}^{-1}(R; S/R) \xrightarrow{} Z(R) \xrightarrow{\ f_*\ } S^R $$

The kernel of $f_*$ consists of elements in $Z(R)$ that are mapped to $0$ by $f$, which yields:
$$ \mathrm{HH}^{-1}(R; S/R) \cong \cat{Ker}(f_*) = \cat{Ker}(f) \cap Z(R) $$
\end{proof}

\begin{proof}[Second proof]
    Recall that for a given ring $A$, an $A$-module $N$, and a chain complex $M$,  there is a standard hyper-Ext spectral sequence:
$$ E_2^{p,q} = \text{Ext}_{A}^p(N, H^q(M)) \implies \mathbb{E}\text{xt}_{A}^{p+q}(N, M) $$

It comes from the spectral sequence of the right derived functor $\text{Hom}_A(N, -)$ applied to a complex \cite[Theorem 5.7.9]{Weibel}

In our context of Hochschild cohomology, we take the base ring to be the enveloping algebra $A = R^e$ and set the first variable to be $N = R$, this translates to the spectral sequence:
$$ E_2^{p,q} = \mathrm{HH}^p(R; H^q(M)) \implies \mathrm{HH}^{p+q}(R; M) $$

Recall the derived cofiber $S/R$ is concentrated in degrees $-1$ and $0$, with its degree $-1$ term being  $H^{-1}(S/R) = \cat{Ker}(f)$ by \ref{S/R}. 
To compute the total degree $p+q = -1$, since $p \ge 0$, the only non-vanishing contribution comes from $p=0$ and $q=-1$. Therefore:
$$ \mathrm{HH}^{-1}(R; S/R) = \mathrm{HH}^0(R; H^{-1}(S/R)) = \mathrm{HH}^0(R; \cat{Ker}(f)) $$
For any $R$-bimodule $M$, $\mathrm{HH}^0(R; M)$ computes its relative center $M^R$:

$$\text{Ker}(f)^R = \{ x \in \text{Ker}(f) \mid r x = x r, \text{ for all } r \in R \}= \cat{Ker}(f) \cap Z(R)$$ 
Thus we conclude:
$$ \mathrm{HH}^{-1}(R; S/R) = \cat{Ker}(f) \cap Z(R) $$
\end{proof}

In certain cases, relative Hochschild cohomology reduces to
absolute Hochschild cohomology. The following proposition gives
useful sufficient conditions for this reduction. More generally,
the relevant comparison map is an equivalence if and only if
its fiber in the Sudoku diagram vanishes.

\begin{proposition}\label{reducetoab}
We have the following identifications:
\begin{enumerate}

\item If $F$ is a localization functor, then the projection
\[
\hhc{C\xrightarrow{F}D}\longrightarrow\hhc{C}
\]
is an equivalence.
\item If $F$ is fully faithful, then the projection
\[
\hhc{C\xrightarrow{F}D}\longrightarrow\hhc{D}
\]
is an equivalence.
\end{enumerate}
\end{proposition}

\begin{proof}
If $F$ is a localization, the counit gives $FF^r\simeq\op{Id}_D$, hence by Lemma \ref{endf} and adjunction, we have
$$
\operatorname{End}(F)\simeq\operatorname{End}(F^r)
\simeq\operatorname{Hom}(FF^r,\op{Id}_D)
\simeq\hhc{D}
$$
If $F$ is fully faithful, the unit gives $\op{Id}_C\simeq F^rF$, and we get
$$
\operatorname{End}(F)=\operatorname{Hom}(F,F)
\simeq\operatorname{Hom}(\op{Id}_C,F^rF)
\simeq\hhc{C}
$$

So in both cases the result follows from the definition:
$$
\hhc{C\xrightarrow{F}D}
=\hhc{C}\mathop{\times}\limits_{\operatorname{End}(F)}\hhc{D}
$$
\end{proof}

The following example tells us the converse of the above statement doesn't hold.
\begin{example}\label{cex}
Let $k$ be a field and let $\Delta :k\ra k\times k$ be the diagonal embedding $\lambda \mapsto (\lambda, \lambda)$,
Let $e_1=(1,0)$ and $e_2=(0,1)$ be the two orthogonal
idempotents of $k\times k$. Consider the multiplication morphism
of $(k\times k)^e$-modules
\[
\mu:(k\times k)^e
=(k\times k)\otimes_k(k\times k)^{\mathrm{op}}
\longrightarrow k\times k,
\qquad a\otimes b\longmapsto ab
\]
It admits an $(k\times k)^e$-linear section:
\[
\sigma:k\times k\longrightarrow (k\times k)^e,
\qquad
\sigma(e_i)=e_i\otimes e_i
\]
Indeed, $\mu\circ\sigma=\operatorname{id}_{k\times k}$. Hence the
short exact sequence
\[
0\longrightarrow\ker(\mu)
\longrightarrow (k\times k)^e
\xrightarrow{\mu}k\times k
\longrightarrow 0
\]
splits as a sequence of $(k\times k)^e$-modules, and therefore $(k\times k)^e \cong \ker(\mu)\oplus \sigma(k\times k) $. As a direct summand of the  $(k\times k)^e$, we know  $k\times k$ is projective as an $(k\times k)^e$-module, hence all the higher Ext vanishes, we know $\hhc{k \times k}$ concentrate in degree-zero, which is isomorphic to the center $Z(k \times k)[0] \simeq k\times k$.

For the $\hhc{k,k\times k}$, $k$ is also projective as $k^e$-module, hence $\hhc{k,k\times k} \simeq \hhzc{k,k\times k} \simeq k\times k$, we find $\hhc{k \times k}\cong \hhc{k;k\times k}$, thus we know:

$$\hhc{k\raf{\Delta} k\times k } \simeq \hhc{k} \simeq k $$

Recall an algebra morphism $f: R \ra S $ is called \textbf{homological epimorphism}, if $f^*$ is a localization functor, equivalently, it asks there is an equivalence of $S$-bimodules: $S \otimes^{\mathbb{L}}_R S \simeq S$. In our case, we know $k\times k$ is flat over $k$, thus $(k\times k) \otimes^{\mathbb{L}}_k (k\times k) \simeq (k\times k) \otimes_k (k\times k)$ which has dimension $4$, but $k \times k$ has dimension $2$, for the dimension reason, we know the above can't be an isomorphism, which means $\Delta$ is not a homological epimorphism. Hence we know the converse of \ref{reducetoab} $(1)$ is not true.
\end{example}

\begin{remark}
    Given a recollement in the sense of \ref{recolle}, 
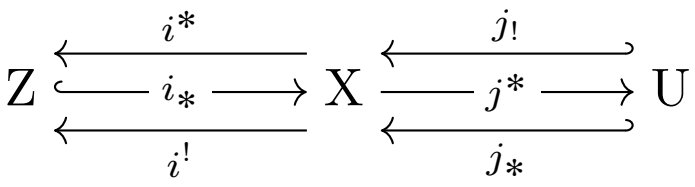
    \[\begin{tikzcd}[ampersand replacement=\&,cramped]
	{\cat{Z}} \&\& {\cat{X}} \&\& {\cat{U}}
	\arrow["{i_*}"{description}, hook, from=1-1, to=1-3]
	\arrow["{i^*}"', shift right=3, from=1-3, to=1-1]
	\arrow["{i^!}", shift left=3, from=1-3, to=1-1]
	\arrow["{j^*}"{description}, from=1-3, to=1-5]
	\arrow["{j_!}"', shift right=3, hook', from=1-5, to=1-3]
	\arrow["{j_*}", shift left=3, hook', from=1-5, to=1-3]
\end{tikzcd}\]

We have $\hhc{i^*}=\hhc{j_!}=\hhc{X}$, this is because $i^*$ is a localization functor, and $j_!$ is fully-faithful in the recollement.
\end{remark}

\subsection{Relative Derivation and Automorphism Group}
\begin{kong}
    For an associative $k$-algebra $R$, the non-commutative cotangent complex $\cotan{R}$  is defined as the fiber of the multiplication map in the derived category of $R$-bimodules: $$ \cotan{R} \lraf{:=} R \otimes^{\mathbb{L}}_k R \xrightarrow{m} R $$
    Given a morphism $f:\rts$, we have the following adjunction between bimodules:
\[\begin{tikzcd}
	{D(R^e)} && {D(S^e)}
	\arrow["{f_!:=-\otimes_{R^e}S^e}", shift left=3, from=1-1, to=1-3]
	\arrow["{f^!:=\text{res}}", from=1-3, to=1-1]
\end{tikzcd}\]

Hence we get the following fiber sequence in $D(S^e)$:
$$f_! \cotan{R} \lra \cotan{S} \lraf{:=} \cotan{S/R} $$

Where the cofiber $\cotan{S/R}$ is the relative cotangent complex, then we can use these to define the derived derivation:
\end{kong}

\begin{definition}\label{derivation}
We define the complex of derived $R$-derivation valued in bimodule $M$ as:
     $$ \der{R,M} := \operatorname{RHom}_{R^e}(\mathbb{L}_R, M), $$

We write the $\der{R,R}$ as the $\der{R}$ regard $R$ as $R$-bimodule, and the complex of derived $S$-derivation relative to base $R$ as:
$$\derr{S}:=\rh_{S^e}(\cotan{S/R}, S)$$ 

\end{definition}

\begin{remark}
    The terminology derived derivation complex for $\der{R}$ is justified by examining its zeroth cohomology. Taking the 0-th cohomology of the complex yields:
 $$H^0(\der{R}) \cong \operatorname{Hom}_{R^e}(H_0(\mathbb{L}_R), R)= \operatorname{Hom}_{R^e}(\Omega^1_R, R)$$

 Where $\Omega^1_R$ is the 1-st noncommutative differential form, we know
 $\operatorname{Hom}_{R^e}(\Omega^1_R, R) \cong  \operatorname{Der}(R)$ is the usual derivation.
\end{remark}

\begin{kong}
    There is an important fiber sequence that relates derived derivation with Hochschild cohomology complex, we call it Qullien sequence:
 \begin{equation}
     M \ra \der{R,M} \ra \hhc{R,M}[1] 
 \end{equation}
 Which induced by applying $\rh_{R^e}(,M)$ to the fiber sequence $\cotan{R} \ra R \otimes^{\mathbb{L}}_k R \xrightarrow{m} R$
\end{kong}

\begin{kong}
Now consider our relative setting, given an algebra morphism $f: R \to S$, the target algebra $S$ naturally inherits the structure of an $R$-bimodule via $f$, hence we can consider the complex of $f$-derivations $\der{R,S}$, notes there are two natural maps into the relative complex $\der{R;S}$:
\begin{enumerate}
    \item The pushforward map $f_*: \der{R} \ra \der{R;S}$, given by $f_*(\xi) = f \circ \xi$.
    \item The pullback map $f^*: \der{S} \ra \der{R;S}$, to see $f^*$ exists.
 Thus we can write the $\der{R,S}$ as:
 $$\der{R,S}=\rh_{R^e}(\cotan{R},S)\simeq \rh_{R^e}(\cotan{R},f^!S)\simeq \rh_{S^e}(f_!\cotan{R},S)$$
    
Since $\der{S}=\rh_{S^e}(\cotan{S},S)$, we know $f^*: \der{S} \ra \der{R;S}$ is given by precomposition with $f_!\cotan{R}\ra \cotan{S}$.

These two morphisms and the definition of $\hhc{\rts}$ motivate us to give the following definition:
\end{enumerate}
\end{kong}

\begin{definition}\label{relder}
  For algebra morphism $f:R \ra S$, we define the relative derivation $\der{\rts}$ as a fiber product of chain complexes: $$\der{\rts}:=  \der{R} \mathop{\times}\limits_{\der{R;S}}\der{S}$$
\end{definition}

As a fiber product object, it's natural to consider the Sudoku diagram of $\der{\rts}$:

\begin{proposition}\label{sudokuder}[Sudoku Diagram for Relative Derivations]
Let $f: R \to S$ be an algebra morphism, we have a $3\times 3$ diagram in which all rows and columns are fiber sequences:
\begin{equation*}
\begin{tikzcd}
    \der{\rts} \arrow[r, "p_S"] \arrow[d, "p_R"'] & \der{S} \arrow[r] \arrow[d, "f^*"] & \der{R,S/R} \arrow[d] \\
    \der{R} \arrow[r, "f_*"'] \arrow[d] & \der{R;S} \arrow[r] \arrow[d] & \der{R,S/R} 
    \arrow[d] \\
    \derr{S}[1] \arrow[r] &\derr{S}[1] \arrow[r] & 0
\end{tikzcd}
\end{equation*}
\end{proposition}

\begin{proof}
    There are two terms remain to be computed: $\operatorname{cofiber}(f^*)$ and $\operatorname{cofiber}(f_*)$, the rest part follows from the property of Sudoku diagram, first we apply the $\rh_{S^e}(-, S)$ to the fiber sequence: $f_! \cotan{R} \lra \cotan{S} \ra \cotan{S/R} $, we get:
    $$\textbf{Der}_R(S)\ra \op{\textbf{Der}(S)}\ra \rh_{S^e}(f_!\cotan{R}, S)\simeq \rh_{R^e}(\cotan{R},f^!S))=\der{R,S} $$

We use $f^! S=S$ since $f^!$ is given by restriction, thus we know the $\operatorname{cofiber}(f^*) \simeq \der{R,S}[1]$, then apply the $\rh_{R^e}(\cotan{R},-)$ to the fiber sequence of $R$-bimodules: $R\ra S \ra S/R$, we get $$\der{R}\ra \der{R,S} \ra \der{R,S/R}$$

We find $\operatorname{cofiber}(f_*)=\der{R,S/R}$, hence finish the proof.
\end{proof}

From our construction, we know there is an evident morphism:
\[
\der{\rts} \ra \hhc{\rts}[1],
\]
we know both are fiber-product project, by \ref{fibsudo}, we can consider the fiber and extend to Sudoku diagram as following:

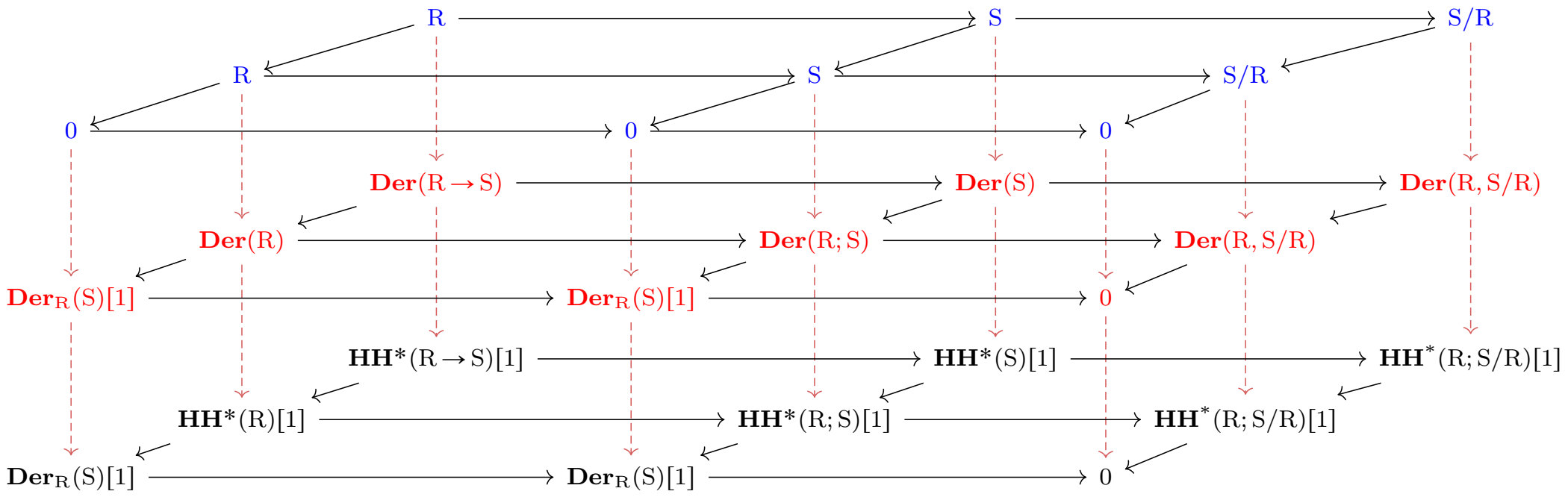
\begin{figure}[htbp]\label{bigd}
    \centering
    \begin{adjustbox}{angle=0, max size={\textwidth}{\textheight}}
        \begin{tikzcd}[
            ampersand replacement=\&,
            column sep=tiny,
            row sep=tiny,
            every cell/.append style={font=\footnotesize}
        ]
            \&\& {\cat{\textcolor{blue}{R}}} \&\&\& {\cat{\textcolor{blue}{S}}} \&\&\& {\cat{\textcolor{blue}{S/R}}} \\
            \& {\cat{\textcolor{blue}{R}}} \&\&\& {\cat{\textcolor{blue}{S}}} \&\&\& {\cat{\textcolor{blue}{S/R}}} \\
            \textcolor{blue}{0} \&\&\& \textcolor{blue}{0} \&\&\& \textcolor{blue}{ 0} \\
            \&\& {\cat{\textcolor{red}{\textbf{Der}(R\ra S)}}} \&\&\& \cat{\textcolor{red}{\textbf{Der}(S)}}  \&\&\& \cat{\textcolor{red}{\op{\textbf{Der}(R,S/R)}}} \\
            \& \cat{\textcolor{red}{\textbf{Der}(R)}} \&\&\& \cat{\textcolor{red}{\textbf{Der}(R;S)}} \&\&\& \cat{\textcolor{red}{\op{\textbf{Der}(R,S/R)}}} \\
            \cat{\textcolor{red}{\op{\textbf{Der}_{R}(S)}[1]}} \&\&\& \cat{\textcolor{red}{ \op{\textbf{Der}_{R}(S)[1]} }} \&\&\& \textcolor{red}{0} \\
            \&\& \rhh[1] \&\&\& \hhc{S}[1] \&\&\& \cat{\hhc{R;S/R}}[1] \\
            \& \hhc{R}[1] \&\&\& \hhc{R;S}[1] \&\&\& \cat{\hhc{R;S/R}[1]} \\
            \op{\textbf{Der}_{R}(S)[1]} \&\&\& \op{\textbf{Der}_{R}(S)[1]} \&\&\& 0
            \arrow[from=1-3, to=1-6]
            \arrow[from=1-3, to=2-2]
            \arrow[color={rgb,255:red,214;green,92;blue,92}, dashed, from=1-3, to=4-3]
            \arrow[from=1-6, to=1-9]
            \arrow[from=1-6, to=2-5]
            \arrow[color={rgb,255:red,214;green,92;blue,92}, dashed, from=1-6, to=4-6]
            \arrow[from=1-9, to=2-8]
            \arrow[color={rgb,255:red,214;green,92;blue,92}, dashed, from=1-9, to=4-9]
            \arrow[from=2-2, to=2-5]
            \arrow[from=2-2, to=3-1]
            \arrow[color={rgb,255:red,214;green,92;blue,92}, dashed, from=2-2, to=5-2]
            \arrow[from=2-5, to=2-8]
            \arrow[from=2-5, to=3-4]
            \arrow[color={rgb,255:red,214;green,92;blue,92}, dashed, from=2-5, to=5-5]
            \arrow[from=2-8, to=3-7]
            \arrow[color={rgb,255:red,214;green,92;blue,92}, dashed, from=2-8, to=5-8]
            \arrow[from=3-1, to=3-4]
            \arrow[color={rgb,255:red,214;green,92;blue,92}, dashed, from=3-1, to=6-1]
            \arrow[from=3-4, to=3-7]
            \arrow[color={rgb,255:red,214;green,92;blue,92}, dashed, from=3-4, to=6-4]
            \arrow[color={rgb,255:red,214;green,92;blue,92}, dashed, from=3-7, to=6-7]
            \arrow[from=4-3, to=4-6]
            \arrow[from=4-3, to=5-2]
            \arrow[color={rgb,255:red,214;green,92;blue,92}, dashed, from=4-3, to=7-3]
            \arrow[from=4-6, to=4-9]
            \arrow[from=4-6, to=5-5]
            \arrow[color={rgb,255:red,214;green,92;blue,92}, dashed, from=4-6, to=7-6]
            \arrow[from=4-9, to=5-8]
            \arrow[color={rgb,255:red,214;green,92;blue,92}, dashed, from=4-9, to=7-9]
            \arrow[from=5-2, to=5-5]
            \arrow[from=5-2, to=6-1]
            \arrow[color={rgb,255:red,214;green,92;blue,92}, dashed, from=5-2, to=8-2]
            \arrow[from=5-5, to=5-8]
            \arrow[from=5-5, to=6-4]
            \arrow[color={rgb,255:red,214;green,92;blue,92}, dashed, from=5-5, to=8-5]
            \arrow[from=5-8, to=6-7]
            \arrow[color={rgb,255:red,214;green,92;blue,92}, dashed, from=5-8, to=8-8]
            \arrow[from=6-1, to=6-4]
            \arrow[color={rgb,255:red,214;green,92;blue,92}, dashed, from=6-1, to=9-1]
            \arrow[from=6-4, to=6-7]
            \arrow[color={rgb,255:red,214;green,92;blue,92}, dashed, from=6-4, to=9-4]
            \arrow[color={rgb,255:red,214;green,92;blue,92}, dashed, from=6-7, to=9-7]
            \arrow[from=7-3, to=7-6]
            \arrow[from=7-3, to=8-2]
            \arrow[from=7-6, to=7-9]
            \arrow[from=7-6, to=8-5]
            \arrow[from=7-9, to=8-8]
            \arrow[from=8-2, to=8-5]
            \arrow[from=8-2, to=9-1]
            \arrow[from=8-5, to=8-8]
            \arrow[from=8-5, to=9-4]
            \arrow[from=8-8, to=9-7]
            \arrow[from=9-1, to=9-4]
            \arrow[from=9-4, to=9-7]
        \end{tikzcd}
    \end{adjustbox}
\end{figure}

\begin{lemma}\label{derrandhhs}
    Assume $\rts$ admits a non-degenerate relative noncommutative orientation of dimension $n$, there is an isomorphism:

    $$\derr{S}\simeq \hh{S}[1-d]$$
\end{lemma}

\begin{proof}
Consider the following diagram of fiber sequences:
    \[\begin{tikzcd}[ampersand replacement=\&,cramped]
	{\derr{S}}[-1] \& {\hhc{\rts}} \& {\hhc{R}} \\
	{\hh{S}[-d]} \& {\hh{\rts}[-d]} \& {\hh{C}[1-d]}
	\arrow[from=1-1, to=1-2]
	\arrow[" ",from=1-1, to=2-1]
	\arrow[from=1-2, to=1-3]
	\arrow["\simeq",from=1-2, to=2-2]
	\arrow["\simeq", from=1-3, to=2-3]
	\arrow[from=2-1, to=2-2]
	\arrow[from=2-2, to=2-3]
\end{tikzcd}\]

The non-degenerate relative noncommutative orientation makes two right arrows to be isomorphism, hence the left vertical arrow is also an isomorphism.
\end{proof}

\begin{proposition}\label{h0der}
There is an isomorphism:
$$\mathrm{H}^0(\textbf{Der}(\rts)) \cong \pull{H^0(\textbf{Der}(R))}{H^0(\textbf{Der}(S))}{H^0(\textbf{Der}(R;S)}$$
\end{proposition}

\begin{proof}
The argument is similar to the proof of
Proposition~\ref{hh0}.
By Definition~\ref{relder}, we have a fiber sequence
\[
\der{\rts}
\longrightarrow
\der{R}\oplus\der{S}
\xrightarrow{\,f_*-f^*\,}
\der{R;S}
\]
The associated long exact sequence therefore gives
\[
0\longrightarrow H^0(\der{\rts})
\longrightarrow H^0(\der{R})\oplus H^0(\der{S})
\xrightarrow{\,f_*-f^*\,}H^0(\der{R;S})
\]
Thus $H^0(\der{\rts})$ is precisely the space of pairs
$(\alpha,\beta)$ satisfying $f\circ\alpha=\beta\circ f$,
which is the claimed fiber product.
\end{proof}

\begin{proposition}\label{relqullien}[\textbf{Relative Qullien sequence}]

There is a fiber sequence of complexes:

\begin{equation*}
    R \ra \der{\rts} \ra \hhc{\rts}[1]
\end{equation*}
Therefore induce the following long exact sequences:

\begin{equation*}
\begin{aligned}
&0\ra \hhzc{\rts}\ra \mathrm{H^0}(R) \ra \mathrm{H^0}(\der{R\ra S})  \\
&\quad \ra \hhoc{\rts}\ra \mathrm{H^1}(R) \ra \mathrm{H^1}(\der{R\ra S}) \ra \dots
\end{aligned}
\end{equation*}    

In particular, the map in degree zero is
\[
\Delta_{\mathrm{ad}}:R\longrightarrow
\mathrm{H}^0(\der{\rts}),
\qquad
r\longmapsto
\bigl(\operatorname{ad}_r,\operatorname{ad}_{f(r)}\bigr),
\]
where $\operatorname{ad}_x(y)=xy-yx$.
\end{proposition}
\begin{proof}
The fiber sequence is the corresponding column of
the Sudoku diagram \ref{bigd}. Taking cohomology gives the above long exact sequence.

To identify $\Delta_{\mathrm{ad}}$, let $p_R$ and $p_S$
be the canonical projections from $\der{\rts}$ to
$\der{R}$ and $\der{S}$, respectively.
The Sudoku diagram \ref{bigd} gives the following
commutative squares in degree zero:
\[
\begin{tikzcd}[column sep=large, row sep=large]
R
    \arrow[r, equal]
    \arrow[d, "\Delta_{\mathrm{ad}}"']
&
R
    \arrow[d, "\operatorname{ad}"]
\\
H^0(\der{\rts})
    \arrow[r, "H^0(p_R)"']
&
H^0(\der{R})
\end{tikzcd}
\]
Here the right vertical map is the absolute Quillen map,
which sends $r$ to $\operatorname{ad}_r$.
Thus
\[
H^0(p_R)\bigl(\Delta_{\mathrm{ad}}(r)\bigr)
=\operatorname{ad}_r
\]

Similarly, we have
\[
\begin{tikzcd}[column sep=large, row sep=large]
R
    \arrow[r, "f"]
    \arrow[d, "\Delta_{\mathrm{ad}}"']
&
S
    \arrow[d, "\operatorname{ad}"]
\\
H^0(\der{\rts})
    \arrow[r, "H^0(p_S)"']
&
H^0(\der{S})
\end{tikzcd}
\]
Reading this square gives
\[
H^0(p_S)\bigl(\Delta_{\mathrm{ad}}(r)\bigr)
=\operatorname{ad}_{f(r)}
\]

By Proposition~\ref{h0der}, an element of
$H^0(\der{\rts})$ is determined by its two components.
Consequently,
\[
\Delta_{\mathrm{ad}}(r)
=
\bigl(\operatorname{ad}_r,
      \operatorname{ad}_{f(r)}\bigr),
\]
where $\operatorname{ad}_x(y)=xy-yx$. And one can directly check these components are compatible, since for every $a\in R$, $f\bigl(\operatorname{ad}_r(a)\bigr)
=f(ra-ar)
=f(r)f(a)-f(a)f(r)
=\operatorname{ad}_{f(r)}(f(a))$
\end{proof}

\begin{kong}
Now We discuss two cases when there is an injection:
\begin{itemize}
    \item $\hzc{\der{\rts}} \hookrightarrow \hzc{\der{R}}$
    \item $\hzc{\der{\rts}} \hookrightarrow \hzc{\der{S}}$
\end{itemize}   
\end{kong}

\begin{kong}\label{derinjtar}

Using the fiber sequence of relative derivations

\[
\der{\rts} \longrightarrow \der{S} \longrightarrow \der{R;S/R}
\]
we obtain the long exact sequence in cohomology:
\[
\begin{aligned}
&0\ra H^{-1}(\der{R;S/R}) \longrightarrow H^0(\der{\rts})  \\
&\quad \longrightarrow H^0(\der{S}) \longrightarrow H^0(\der{R;S/R}) \ra \dots
\end{aligned}
\]

Hence the projection $H^0(\der{\rts}) \longrightarrow H^0(\der{S})$ is injective if and only if $H^{-1}(\der{R;S/R}) = 0$, since the derived cofiber $S/R$ has $H^{-1}(S/R) = \ker(f)$, we have $H^{-1}(\der{R;S/R}) \cong \operatorname{Der}(R;\ker(f))$,
the derivations of $R$ with values in $\ker(f)$ as an $R$-bimodule. Therefore, we obtain the equivalent condition:

$$H^0(\der{\rts}) \hookrightarrow H^0(\der{S}) \quad \iff \quad \operatorname{Der}(R;\ker(f)) = 0$$
\end{kong}

\begin{proposition}\label{finjective1}
If $f:R\to S$ is injective, projection to the target derivation gives
\[
\aut{f}\xrightarrow{\sim}
\left\{\delta_S\in H^0(\der{S})
\ \middle|\ 
\delta_S(\operatorname{Im}(f))\subseteq\operatorname{Im}(f)\right\}
\]
\end{proposition}

\begin{proof}
By Proposition~\ref{autderivationpairs}, an element of $\aut{f}$ is a
pair $(\delta_R,\delta_S)$ satisfying $\delta_S\circ f=f\circ\delta_R$.
Since $f$ is injective, this identity determines $\delta_R$ from $\delta_S$.
Thus the projection
\[
p_S:\aut{f}\hookrightarrow H^0(\der{S}),
\qquad (\delta_R,\delta_S)\longmapsto\delta_S
\]
is injective, as in \ref{derinjtar}. The same identity shows that
$\delta_S$ preserves $\operatorname{Im}(f)$. Conversely, if $\delta_S$
preserves $\operatorname{Im}(f)$, its restriction to this subalgebra
defines the required derivation of $R$ via $R\simeq\operatorname{Im}(f)$.
\end{proof}

\begin{proposition}\label{fsurjective}
Let $f:R\ra S$ be a surjective morphism of $k$-algebras and put
$I=\ker(f)$. There are canonical identifications
\[
\aut{f}
\cong
\left\{\delta_R\in H^0(\der{R})
\ \middle|\ \delta_R(I)\subseteq I\right\}
\]
Thus an infinitesimal automorphism of $f$ is uniquely determined
by a derivation of $R$ that preserves $I$.
\end{proposition}
\begin{proof}
By Propositions~\ref{h0der} and~\ref{autderivationpairs},
elements in $\aut{f}$ are identified with the pair
$(\delta_R,\delta_S)$ satisfying
\[
f\circ\delta_R=\delta_S\circ f
\]
For $r\in I$, this equality gives
$f(\delta_R(r))=\delta_S(f(r))=0$, so $\delta_R(I)\subseteq I$.
Moreover, since $f$ is surjective, the equality
\[
\delta_S(f(r))=f(\delta_R(r))\qquad(r\in R)
\]
uniquely determines $\delta_S$ from $\delta_R$.

Conversely, let $\delta_R$ be a derivation of $R$ preserving $I$.
Using $S\cong R/I$, define
\[
\delta_S:S\longrightarrow S,
\qquad f(r)\longmapsto f(\delta_R(r))
\]
This is well defined: if $f(r)=f(r')$, then $r-r'\in I$,
and hence $\delta_R(r-r')\in I$.
It is $k$-linear, and for $r,r'\in R$ the Leibniz rule gives
\[
\begin{aligned}
\delta_S\bigl(f(r)f(r')\bigr)
&=f\bigl(\delta_R(rr')\bigr)\\
&=f(\delta_R(r))f(r')+f(r)f(\delta_R(r'))\\
&=\delta_S(f(r))f(r')+f(r)\delta_S(f(r'))
\end{aligned}
\]
Surjectivity of $f$ shows that $\delta_S$ is a derivation of $S$.
The pair $(\delta_R,\delta_S)$ is compatible by construction, proving the claim.
\end{proof}
Now let's discuss what happen if $f$ admits noncommutative orientation/Calabi-Yau structure, first recall an algebra $R$ is said to be smooth if $R$ is dualizable object in $D(R^e)$ i.e prefect regarded as an $R$-bimodule.
\begin{proposition}
Let $f: R \to S$ be a morphism of smooth algebras, there exists a fiber sequence:
\begin{equation*}
    \hh{R, S/R} \longrightarrow \hh{\rts} \longrightarrow \rh_{S^e}(S^!, \mathbb{L}_{S/R})[1]
\end{equation*}
\end{proposition}

\begin{proof}

Note the morphism $\hh{R}\ra \hh{S}$ factors through as:
\[
\hh{R} \xrightarrow{u} \hh{R, S} \xrightarrow{v} \hh{S},
\]
by the octahedral axiom (TR4), we know there is a fiber sequence:

$$\operatorname{cofib}(u)\ra \operatorname{cofib}(vu)\ra\operatorname{cofib}(v) $$

By definition $\operatorname{cofib}(vu) = \hh{\rts}$, and $\operatorname{cofib}(u)= \hh{R, S/R}$, it remains to compute the $\operatorname{cofib}(v)$, we have
$$ \hh{R, S} = R \otimes_{R^e}^{\mathbb{L}} S = R \otimes_{R^e}^{\mathbb{L}} S^e\otimes_{S^e}^{\mathbb{L}} S$$

Note $R \otimes_{R^e}^{\mathbb{L}} S^e \simeq S \otimes_R^{\mathbb{L}} R \otimes_R^{\mathbb{L}} S \simeq S \otimes_R^{\mathbb{L}} S$, we find:
$$ \hh{R, S} \simeq (S \otimes_R^{\mathbb{L}} S)\otimes_{S^e}^{\mathbb{L}}S $$

Applying  $- \otimes_{S^e}^{\mathbb{L}} S$ to the $ \mathbb{L}_{S/R} \longrightarrow S \otimes_R^{\mathbb{L}} S \longrightarrow S  $ , we obtain the fiber sequence:
$$  \mathbb{L}_{S/R}\otimes_{S^e}^{\mathbb{L}}S \longrightarrow \hh{R, S} \longrightarrow \hh{S} $$
which identifies $ \mathbb{L}_{S/R}\otimes_{S^e}^{\mathbb{L}}S [1] \simeq \operatorname{cofib}(v)$.

The smoothness assumption on $S$ is to guarantee that $S$ is a dualizable object in $\mathrm{D}(S^e)$, where the dual is $S^! := \rh_{S^e}(S, S^e)$, we have the following equivalence:

$$ \mathbb{L}_{S/R}\otimes_{S^e}^{\mathbb{L}}S [1] \simeq \rh_{S^e}(S^!, \mathbb{L}_{S/R})[1] $$

We get the fiber sequence:

\begin{equation*}
    \hh{R, S/R} \longrightarrow \hh{\rts} \longrightarrow \rh_{S^e}(S^!, \mathbb{L}_{S/R})[1] \qedhere
\end{equation*}
\end{proof}

\begin{remark}\label{crt}
Choosing a relative class of degree $d$ $\theta: k \to \hh{\rts}[-d]$, consider the composition of the sequence:

$$ k \xrightarrow{\ \theta\ } \hh{\rts}[-d] \longrightarrow \rh_{S^e}(S^!, \mathbb{L}_{S/R})[1-d] $$
 
We write the corresponding bimodule morphism:
$$ \hat{\theta}: S^![d-1] \longrightarrow \mathbb{L}_{S/R} $$

Translating the condition of relative Calabi-Yau structure into algebra morphism, we know the left vertical arrow in diagram \eqref{lcy} is an isomorphism, which tells us:
 If $f^*$ carries a left relative Calabi-Yau structure of dimension $d$, then the above $\hat{\theta}: S^![d-1] \longrightarrow \mathbb{L}_{S/R}$ is an equivalence.

 In particular, it induces an isomorphism: $\op{\textbf{Der}_R(S)}[1] \simeq \hh{S}[-d] $
\end{remark}

\begin{example}\label{ccex}
Recall in the remark \ref{ncorcy}, we discussed that a Calabi-Yau structure induces a non-commutative 
orientation.

We computed in the example \ref{cex}, for $\Delta :k\ra k\times k$ be the diagonal embedding $\lambda \mapsto (\lambda, \lambda)$ where $k$ is a field. We have:

$$\hhc{k\raf{\Delta} k\times k } \simeq \hhc{k} \simeq k $$

We clam $\Delta$ admits a relative noncommutative orientation, first we have:
\[
\hh{k\raf{\Delta} k\times k}
\simeq
\op{cofib}\bigl(k\xrightarrow{\Delta}k\times k\bigr)
\simeq
k
\]

It's clear $\hh{\Delta}$ is concentrated in degree zero with trivial circle action, and we write the noncommutative orientation class as $[1]\in \op{HC}^{-}_0(\Delta)$, and use the same notation for its underlying Hochschild class. We know the cap morphism is an equivalence: 
\[
\begin{aligned}
\theta\cap-:\hhc{\Delta}\simeq k
&\longrightarrow
\hh{\Delta}\simeq k
\end{aligned}
\]
 
Hence the dimension of the noncommutative orientation is zero. Suppose that $\Delta$ admits a relative Calabi--Yau structure of dimension $0$.

On the other hand, set $S=k\times k$. By Remark~\ref{crt}, the same structure gives an equivalence
\[
S^![d-1]\simeq\cotan{S/k}
\]
Since $S$ is a nonzero finitely generated projective $S^e$-module by Example~\ref{cex}, its dual $S^!$ is nonzero and concentrated in degree zero. The multiplication map $S\otimes_k S\to S$ is surjective, so its fiber $\cotan{S/k}$ is its kernel in degree zero. This kernel contains the nonzero element $(1,0)\otimes(0,1)$. Comparing degrees now gives $d=1$, a contradiction.
\end{example}

\begin{proposition}
  Assume that $R$ and $S$ are smooth, and $f$ admits relative Calabi-Yau structure of dimension $d$, then for any $S$-bimodule $M$, there is a long exact sequence connecting Hochschild cohomology and homology:
        \[ \dots \to \mathrm{HH}^n(S, M) \to \mathrm{HH}^n(R, M) \to \mathrm{HH}_{d-1-n}(S, M) \to \mathrm{HH}^{n+1}(S, M) \to \dots \]    
\end{proposition}
\begin{proof}

Applying $\rh_{S^e}(-,M)$ to the following fiber sequence:
\[
\mathbb{L}_{S/R}
\longrightarrow S\otimes_R^{\mathbb{L}}S
\xrightarrow{\mu}S
\longrightarrow \mathbb{L}_{S/R}[1]
\]

We get the following:
\[
\hhc{S,M}
\longrightarrow \hhc{R,M}
\longrightarrow \rh_{S^e}(\mathbb{L}_{S/R},M)
\longrightarrow \hhc{S,M}[1]
\]
Here the identification of the second term follows from the adjunction:
\[
\begin{aligned}
\rh_{S^e}(S\otimes_R^{\mathbb{L}}S,M)
&\simeq
\rh_{S^e}(S^e\otimes_{R^e}^{\mathbb{L}}R,M)\\
&\simeq \rh_{R^e}(R,M)
=\hhc{R,M}
\end{aligned}
\]

The given relative left Calabi--Yau structure induces an
equivalence of $S$-bimodules $S^![d-1]\simeq\mathbb{L}_{S/R}$, this gives us:
\[
\begin{aligned}
\rh_{S^e}(\mathbb{L}_{S/R},M)
&\simeq \rh_{S^e}(S^![d-1],M)\\
&\simeq \rh_{S^e}(S^!,M)[1-d]\\
&\simeq \hh{S,M}[1-d]
\end{aligned}
\]

For the last equivalence, we use the property of smoothness of $S$:
\(
\rh_{S^e}(S^!,M)
\simeq S\otimes_{S^e}^{\mathbb{L}}M
=\hh{S,M}
\). Then taking cohomology of the fiber sequence gives us the long exact sequence.
\end{proof}
 
\clearpage
\section{Low degree interpretation}\label{sectionlowdegrees}

\subsection{The n-th Cocycle}
First we discuss the $n$-th Cocycle of $\rhh$.
\begin{proposition}\label{gscone}\label{gscomparison}
Let $f\colon R\ra S$ be a morphism of associative algebras. Consider the map of Hochschild cochain complexes
\[
\Phi=f_*-f^*\colon C^\bullet(R,R)\oplus C^\bullet(S,S)\longrightarrow C^\bullet(R,S)
\]
Then $\operatorname{Cone}(\Phi)[-1]$ is a cochain model for $\hhc{\rts}$. Its differential is
\begin{equation}\label{differential}
    d_{GS}(\alpha,\beta,\gamma)
    =(d_R\alpha,d_S\beta,-d_{R,S}\gamma-\Phi(\alpha,\beta))
\end{equation}
\end{proposition}

\begin{proof}
By the upper left square in Lemma~\ref{sudoku}, $\hhc{\rts}$ is the pullback of the maps represented on cochains by $f_*$ and $f^*$. In $\mathrm{D}(k)$ the pullback of these maps is the fiber of their difference, hence
\[
\hhc{\rts}\simeq\operatorname{fib}(\Phi)\simeq\operatorname{Cone}(\Phi)[-1]
\]
The cone differential gives \eqref{differential}.
\end{proof}

\begin{remark}
Gerstenhaber and Schack defined a cohomology theory for diagrams of associative $k$-algebras indexed by a small category \cite{gerstenhaber1983diagrams}. Their bicomplex combines the Hochschild differential with the simplicial differential coming from strings of composable arrows in the indexing category. Take the indexing category to be two objects with one nonidentity arrow, we get our $\hhc{\rts}$. In honor of Gerstenhaber and Schack, we write this differential $d_{GS}$ as the \emph{G-S differential}.
\end{remark}

\begin{kong}\label{construction}
   \textbf{(Relative $n$-th cochain)} By the above proposition, we can write our $\hhc{\rts}$ as an explicit complex:
\[\begin{tikzcd}[ampersand replacement=\&,cramped]
	{\hhc{\rts}:} \& {C^0{(f)}} \& {C^1{(f)}} \& {C^2{(f)}} \& {...}
	\arrow["d_{GS}^0", from=1-2, to=1-3]
	\arrow["d_{GS}^1", from=1-3, to=1-4]
	\arrow[from=1-4, to=1-5]
\end{tikzcd}\]

where $C^n(f)$ denotes the n-th cochain: $$C^n(f) := C^n(R, R) \oplus C^n(S, S) \oplus C^{n-1}(R, S)$$ an element in $ C^n(f)$ is a triple $ (\alpha, \beta, \gamma)$, where: $\alpha \in \text{Hom}_k(R^{\otimes n}, R)$, $\beta \in \text{Hom}_k(S^{\otimes n}, S)$, and $\gamma \in \text{Hom}_k(R^{\otimes n-1}, S)$, the differential $d_{GS}^n : C^n (f) \to C^{n+1} (f)$ is induced by the mapping cone structure and shift by $[-1]$,  for a triple $(\alpha, \beta, \gamma) \in  C^n (f)$, the differential is given by:

\begin{equation*}
    d_{GS}^n (\alpha, \beta, \gamma) = \left( d_R^n(\alpha), d_S^n(\beta), -d_{R,S}^{n-1}(\gamma) - \Phi(\alpha, \beta) \right) \in C^{n+1} (f)
\end{equation*}

where $d_R$, $d_S$ and $d_{R,S}$ are the Hochschild differentials on $C^\bullet(R,R)$, $C^\bullet(S,S)$ and $C^\bullet(R,S)$, respectively, and $\Phi(\alpha, \beta) \in C^n(R, S)$ is the  map defined by $ \Phi(\alpha, \beta)=f_* \alpha - f^*\beta$, concretely we have:
    \[
    \Phi(\alpha, \beta)(r_1, \dots, r_n) = f(\alpha(r_1, \dots, r_n)) - \beta(f(r_1), \dots, f(r_n)) 
    \]
We omit the superscript indicating the cochain degree when it is clear from the context.
\end{kong}

\begin{kong}\label{cocycle}

\textbf{(Cocycle condition)} We denote the $n$-th cocycle as $Z^n(f)$, by definition $(\alpha, \beta, \gamma)$ is a cocycle means:

\begin{equation}
    d_{GS}(\alpha, \beta, \gamma) = 0 \iff
    \begin{cases}
        d_R \alpha = 0, \\
        d_S \beta = 0, \\
        d_{R,S} \gamma = f^* \beta - f_* \alpha 
    \end{cases}
\end{equation}
\textbf{Degree 0}: since there is no $C^{-1}(R;S)$, we write element as $(\alpha, \beta, 0)$, where $\alpha \in R$ and $\beta \in S$, and $$d_{GS} (\alpha, \beta, 0)=0 \Leftrightarrow \alpha \in Z(R), \beta \in Z(S) \quad \text{s.t} \quad  \beta = f(\alpha)$$

\textbf{Degree 1:}
An element is $(\alpha, \beta, \gamma)$ where $\alpha: R \to R$, $\beta: S \to S$ are linear maps, and $\gamma \in S$ is an element. The cocycle condition $d_{GS} (\alpha, \beta, \gamma) = 0$ implies $\alpha \in \hzc{\der{R}}$ and $\beta \in \hzc{\der{S}} $ with the relation:
    $$\beta \circ f - f \circ \alpha = d_{R,S}(\gamma) = [\gamma, f(-)]$$
    
\textbf{Degree 2:}
An element $(\alpha, \beta, \gamma) \in C^* (f)$ with $d_{GS} (\alpha, \beta, \gamma) = 0$ yields $\alpha \in Z^2(R)$ and $\beta \in Z^2(S)$ which are Hochschild 2-cocycle, with the relation:

\[
\beta(f(a),f(b))-f(\alpha(a,b))
=
f(a)\gamma(b)-\gamma(ab)+\gamma(a)f(b)
\]

\end{kong}
\begin{lemma}\label{degreeonezerothird}
Up to coboundary, every class in $\hhoc{f}$ can be chosen as  $[(\alpha,\beta,0)]$.
\end{lemma}

\begin{proof}
Since $\gamma\in C^0(R,S)=S$, we may regard it as a zero-cochain
of $S$, so that $(0,\gamma)\in C^0(f)=R\oplus S$.
The relative differential gives
\[
d_{GS}(0,\gamma)=(0,d_S\gamma,\gamma),
\]
hence for cocycle $(\alpha,\beta,\gamma)$ is equivalent to $(\alpha,\beta,\gamma)-d_{GS}(0,\gamma)
=(\alpha,\beta-d_S\gamma,0)$, thus up coboundary, we can choose the third component as zero. 
\end{proof}

\subsection{Degree 0: relative center}
\begin{kong}
    In the absolute case, It's well known that for an associate algebra $R$, the $0$-th cohomology group is isomorphic to the center of $R$: $$\hhzc{R}\cong Z(R)$$

    In particular, when $R$ is commutative, we have $\hhzc{R}=R$, it can be obtained via some computation of bar complex, now we discuss the interpretation of $\hhzc{\rts}$:
\end{kong}

\begin{proposition}\label{hh0extension}
The $0$-th relative Hochschild cohomology group $\hhzc{R \ra S}$ fits into the following short exact sequence, exhibiting it as an extension:
$$ 0 \ra \cat{Ker}(f) \cap Z(R) \ra \hhzc{R \ra S} \ra f(Z(R)) \cap Z(S) \ra 0 $$
\end{proposition}

\begin{proof}
From the fundamental long exact sequence:

$$0 \ra \mathrm{HH}^{-1}(R;S/R) \ra \hhzc{R\ra S} \ra \hhzc{S} \raf{\pi} \hhzc{R;S/R} \ra \hhoc{R\ra S} \ra ..$$

There is a short exact sequence:

$$ 0 \ra \mathrm{HH}^{-1}(R;S/R) \ra \hhzc{\rts} \ra \op{Ker}(\pi) \ra 0$$

We computed $ \mathrm{HH}^{-1}(R; S/R) \cong \cat{Ker}(f) \cap Z(R) $ in \ref{hh-1} before, now it remains to compute the $\op{Ker}(\pi)$, from the Sudoku diagram \ref{bigd}, there is a commutative diagram:
\[\begin{tikzcd}[ampersand replacement=\&,cramped]
	{\hhc{S}} \& {\hhc{R;S/R}} \\
	{\hhc{R;S}} \& {\hhc{R;S/R}}
	\arrow[from=1-1, to=1-2]
	\arrow[from=1-1, to=2-1]
	\arrow[from=1-2, to=2-2]
	\arrow[from=2-1, to=2-2]
\end{tikzcd}\]

 Which means $\hhc{S} \ra \hhc{R;S/R}$ factors through $\hhc{R;S}$, and the morphism $\hhzc{S} \ra \hhzc{R;S/R}$ factors through the $\hhzc{R;S}$, recall that $\hhzc{S} = Z(S)$ and $\hhzc{R; S} = S^R = \{y \in S \mid y \cdot f(r) = f(r) \cdot y, \forall r \in R\}$.

We have the following commutative diagram:
\[\begin{tikzcd}[ampersand replacement=\&, cramped]
	{\hhzc{S} = Z(S)} \& {\hhzc{R;S} = S^R} \\
	\& {\hhzc{R;S/R}}
	\arrow["i", hook, from=1-1, to=1-2]
	\arrow["\delta", from=1-2, to=2-2]
	\arrow[from=1-1, to=2-2]
\end{tikzcd}\]
An element $x \in Z(S)$ lies in the kernel of the total composition if and only if its image under inclusion satisfies $i(x) \in \cat{Ker}(\delta)$, and we can compute  $\cat{Ker}(\delta)$ using the following long exact sequence:
$$ \dots \ra \hhzc{R} \xrightarrow{\ f_*\ } \hhzc{R;S} \xrightarrow{\ \delta\ } \hhzc{R;S/R} \ra \dots $$
 
By the exactness of this sequence, the kernel of the boundary map $\delta$ is strictly equal to the image of $f_*$, which is exactly $f(Z(R))$, since $x$ is taken from the domain $Z(S)$, the kernel of the map $\hhzc{S} \ra \hhzc{R;S/R}$ is precisely the intersection of these two sets:
$$ \cat{Ker}(\pi) = f(Z(R)) \cap Z(S) $$

Combine all these together, we find the desired short exact sequence:
$$ 0 \ra \cat{Ker}(f) \cap Z(R) \ra \hhzc{R \ra S} \ra f(Z(R)) \cap Z(S) \ra 0 $$
\end{proof}

\begin{definition}
   Given $f:R\ra S$, we define the relative center $$Z_f(R) = \{ r \in Z(R) \mid f(r) \in Z(S) \}$$
\end{definition}

\begin{proposition}\label{hh0}
There are canonical identifications between the following three objects:
\begin{enumerate}
    \item The $0$-th cohomology group: $\hhzc{R \ra S}$.
    \item The fiber product :
    $\pull{\hhzc{R}}{\hhzc{S}}{\hhzc{R;S}}$
    \item The relative center: $Z_f(R)$.
\end{enumerate}
\end{proposition}

\begin{proof}
$(1)\Leftrightarrow (2)$  
Consider the long exact sequence:
  $$\dots \to 0 \to \op{HH}^0(R \to S) \to \op{HH}^0(R) \oplus \op{HH}^0(S) \xrightarrow{\Phi^0} \op{HH}^0(R, S) \to \op{HH}^1(R \to S) \to \dots$$

  Since $\op{HH}^{-1}(R, S)$ is zero, we know $\hhzc{\rts} \simeq \op{Ker}(\Phi)$
  $$\op{HH}^0(R \to S) \cong \ker(\Phi) = \{ (r, s) \in \op{HH}^0(R) \oplus \op{HH}^0(S) \mid \Phi(r, s) = 0 \}$$
   
  where $\Phi(r, s) = 0$ means $r \in \hhzc{R}, s\in \hhzc{S}$ have common image in $\hhzc{R;S}$, by definition it's the fiber product $\pull{\hhzc{R}}{\hhzc{S}}{\hhzc{R,S}}$.

$(1)\Leftrightarrow (3)$ By \ref{derivation_seq}, we have:
$$ 0 \ra \hhzc{R \ra S} \ra \hhzc{R} \xrightarrow{\ \rho\ } H^0(\cat{\textbf{Der}}_R(S))\ra \dots $$

By Sudoku diagram \ref{sudoku}, there is a commutative diagram:
$$\pullb{\hhc{R}}{\derr{S}}{\hhc{R;S}}{\derr{S}}$$

Which tells us that $\hhzc{R}\ra H^0(\cat{\textbf{Der}}_R(S))$ factors through the $\hhzc{R;S}$, hence we can write $\rho = \delta \circ f_*$, where $f_*: \hhzc{R} \ra \hhzc{R;S}$, given by $r \mapsto f(r)$, and $\delta: \hhzc{R;S} \ra H^0(\cat{\textbf{Der}}_R(S))$ naturally assigns to any relative center element $s \in S^R$ its induced inner derivation $\text{ad}_s$, defined by $\text{ad}_s(x) = sx - xs$. Since $s \in S^R$, this derivation is strictly $R$-linear.

Composing these maps, the action of $\rho$ on any central element $r \in Z(R)$ is explicitly given by the induced inner derivation on $S$:
$$ \rho(r)(x) = \text{ad}_{f(r)}(x) = f(r)x - xf(r), \quad \text{for all } x \in S $$

By the exactness of the derivation sequence, the relative cohomology $\hhzc{R \ra S}$ is canonically identified with the kernel of $\rho$. An element $r \in Z(R)$ lies in $\cat{Ker}(\rho)$ if and only if its induced inner derivation vanishes identically on $S$. This requires $f(r)x = xf(r)$ for all $x \in S$, which is strictly equivalent to stating that $f(r)$ belongs to the absolute center $Z(S)$. 

Therefore, the kernel of $\rho$ precisely reconstructs the relative center subalgebra:
$$ \hhzc{R \ra S} \cong \cat{Ker}(\rho) = \{r \in Z(R) \mid f(r) \in Z(S)\} = Z_f(R) $$
\end{proof}

\begin{remark}

By the above proposition, we know if $f$ is surjective or $S$ is
commutative, we have $$\hhzc{\rts} \cong Z(R)=\hhzc{R}$$
 
And for the injective map with $Z(S)\subseteq f(R)$ like the diagonal map $k \ra M_2(k)$, we have $$\hhzc{\rts} \cong Z(S)=\hhzc{S}$$
\end{remark}

\subsection{Degree 1: outer infinitesimal automorphism}

\begin{kong}
In the absolute case, the first Hochschild cohomology group $\hhoc{R}$ is isomorphic to the outer derivations $\text{Out}(R) = \text{Der}(R)/\text{Inn}(R)$, which classifies the infinitesimal automorphisms of $A$ up to conjugation by units. In this subsection, we establish a parallel description for the  $\hhoc{\rts}$, note we can always compute the cohomology group in a long exact sequence as an extension of the coming image and kernel after, but for $\hhoc{\rts}$, the better way to understand it using vertical long exact sequence, recall we always assume $R$ lives in heart in this section, hence $\mathrm{H^0}(R)=R$, and $\mathrm{H^i}(R)=0 \quad \forall i \geq 1$, the long exact sequence from \ref{relqullien} gives us:

$$\begin{aligned}
&0\ra \hhzc{\rts}\ra R \ra \mathrm{H^0}(\der{R\ra S})  \\
&\quad \ra \hhoc{\rts}\ra 0 \ra \mathrm{H^1}(\der{R\ra S}) \ra \dots
\end{aligned}$$

We find $\mathrm{H^i}(\der{R\ra S}) \simeq \mathrm{HH^{i+1}(\rts)}$ when $i \geq 1$, it suggests us to compute $\hhoc{\rts}$ as the quotient of $\mathrm{H^0}(\der{R\ra S})$, and to understand $\mathrm{H^0}(\der{R\ra S})$ first, we need more perpetration works:
\end{kong}

\begin{definition}
Let $R$ be an associative $k$-algebra and let $k[\varepsilon] = k[x]/(x^2)$ denote the ring of dual numbers. An \textbf{infinitesimal automorphism} of $R$ is a $k[\varepsilon]$-algebra automorphism $\phi_{\varepsilon}: R[\varepsilon] \to R[\varepsilon]$ such that $\phi$ reduces to the identity modulo $\varepsilon$. That is, the following diagram commutes:
\[
\begin{tikzcd}
R[\varepsilon] \arrow[r, "\phi_{\varepsilon}"] \arrow[d, "\pi"] & R[\varepsilon] \arrow[d, "\pi"] \\
R \arrow[r, "id_R"] & R
\end{tikzcd}
\]
where $\pi: R[\varepsilon] \to R$ is the natural projection $a + \varepsilon b \mapsto a$, we write the group of infinitesimal automorphisms $\op{Aut}_{\varepsilon}(R)$
\end{definition}

\begin{remark}\label{autoisderivation}
For any such automorphism $\phi$, since $\pi(\phi(r)) = r$, we can uniquely write $\phi(r) = r + \varepsilon \cdot d(r)$ for a $k$-linear map $d: R \to R$, from $\phi(rs) = \phi(r)\phi(s)$, expanding both sides, we find $d(rs) = r \cdot d(s) + d(r) \cdot s$ i.e $d$ is a derivation, conversely, each derivation $d$ defines an automorphism via set $\phi_d(r)=r+\varepsilon \cdot d(r)$, there is a isomorphism between $\op{Aut}_{\varepsilon}(R)$ with $\mathrm{H^0}(\textbf{Der}(R))$ as Abelian group.
\end{remark}

\begin{definition} 
Given an algebra morphism $f: R \ra S$, we can extend $f$ to $k[\varepsilon]$-linear morphism: $f_{\varepsilon}: R[\varepsilon]\ra S[\varepsilon]$, and the \textbf{infinitesimal automorphism} of $f$ is a pair $(\phi_\varepsilon, \psi_\varepsilon)\in \op{Aut}_{\varepsilon}(R) \times  \op{Aut}_{\varepsilon}(S)$ satisfying the compatibility condition making the following diagram commutes:

\[\begin{tikzcd}
	{R[\varepsilon]} & {S[\varepsilon]} \\
	{R[\varepsilon]} & {S[\varepsilon]}
	\arrow["{f_{\varepsilon}}", from=1-1, to=1-2]
	\arrow["{\phi_\varepsilon}"', from=1-1, to=2-1]
	\arrow["{\psi_\varepsilon}", from=1-2, to=2-2]
	\arrow["{f_{\varepsilon}}"', from=2-1, to=2-2]
\end{tikzcd}\]

i.e $\psi_\varepsilon \circ f_\varepsilon = f_\varepsilon \circ \phi_\varepsilon$, and we denote the group of such infinitesimal automorphisms by $\text{Aut}_{\varepsilon}(f)$.
\end{definition}

\begin{proposition}\label{autderivationpairs}
There are canonical identifications between the following three objects:
\begin{enumerate}
    \item $\text{Aut}_{\varepsilon}(\rts)$
    \item $\mathrm{H}^0(\textbf{Der}(\rts))$
    \item $\pull{H^0(\textbf{Der}(R))}{H^0(\textbf{Der}(S))}{H^0(\textbf{Der}(R;S)}$
\end{enumerate}
\end{proposition}

\begin{proof}
Let $(\phi_\varepsilon, \psi_\varepsilon) \in \text{Aut}_{\varepsilon}(f)$, by the \ref{autoisderivation}, we know $(\phi_\varepsilon, \psi_\varepsilon)$ corresponding to a pair $(\delta_R, \delta_S) \in \mathrm{H^0}(\textbf{Der}(R)) \times \mathrm{H^0}(\textbf{Der}(S))$, since $\varepsilon^2=0$, and compatibility condition $\psi_\varepsilon \circ f_\varepsilon = f_\varepsilon \circ \phi_\varepsilon$ is equivalent to say for  $\forall r \in R$: 

\[
(\id{S} + \varepsilon \delta_S)(f(r)) = f((\id{R} + \varepsilon \delta_R)(r)) 
\]

Expanding both sides, we obtain: $f(r) + \varepsilon. \delta_S(f(r)) = f(r) + \varepsilon f(\delta_R (r))$, this simplifies to the equation $\delta_S \circ f = f \circ \delta_R$, which tells
\[
(\delta_R, \delta_S) \in H^0(\cat{Der}(R)) \times_{H^0(\cat{Der}(R,S))} H^0(\cat{Der}(S)),
\]
the converse is tautological as above, we know $\text{Aut}_{\varepsilon}(\rts) \simeq H^0(\operatorname{Der}(\rts))$. 
\end{proof}

\begin{definition}
Given $r \in R$, we can consider the infinitesimal automorphism:
\[
(ad_r,ad_{f(r)})\in \text{Aut}_{\varepsilon}(\rts)
\]
given by inner derivation of $r$ and $f(r)$, we write all such infinitesimal automorphisms as inner infinitesimal automorphism $\text{InnAut}_{\varepsilon}(\rts)$, and denote the outer infinitesimal automorphism as $$ \text{OutAut}_{\varepsilon}(\rts):= \text{Aut}_{\varepsilon}(\rts)/\text{InnAut}_{\varepsilon}(\rts)$$
\end{definition}

\begin{remark}
    Given an inner derivation $ad_s = [s, -]$, we have an automorphism: $r\mapsto r  + \varepsilon(sr - rs) = (1 + \varepsilon s) r (1 + \varepsilon s)^{-1} $, it is an automorphism given by conjugation  with a unit $1 + \varepsilon s \in (R[\varepsilon])^\times$, thus we know inner derivation is corresponding to the infinitesimal automorphism given by conjugation a unit.
\end{remark}

\begin{proposition}\label{hh1}
  There is an isomorphism:  $$\hhoc{\rts}\simeq\text{OutAut}_{\varepsilon}(\rts)$$
\end{proposition}

\begin{proof}
    
 Using above description, we write $\mathrm{H^0}(\der{R\ra S})=\{(\delta_R,\delta_S)\in \mathrm{H^0}(\textbf{Der}(R))\times \mathrm{H^0}(\textbf{Der}(S)) \mid \delta_S \circ f= f\circ\delta_R\}$, we claim $\Delta_{ad}: R \ra \mathrm{H}^0(\der{\rts})$ sends $r \mapsto (ad_r, ad_{f(r)})$, to show this is well-defined, first we need to check $ad_{f(r)} \circ f= f\circ ad_r$, note $ad_{f(r)} \circ f(a)=[f(r), f(a)]=f[r,a]=f\circ ad_r(a), \forall a\in R$, then need to show $\operatorname{Ker(d)}\simeq \hhzc{\rts}$, by definition $r \in \operatorname{Ker(d)}$ if $(ad_r, ad_{f(r)})=(0,0)$, an inner derivation $ad_r$ given by $r$ is zero derivation iff $r$ lives in center $Z(R)$, hence this conditions tells us both $r$ and $f(r)$ live in center i.e $r \in Z_f(R) \simeq \hhzc{\rts}$ by \ref{hh0}.

$$ 0\ra \hhzc{\rts}\ra R \lraf{\Delta_{ad}} \mathrm{H^0}(\der{R\ra S}) \ra \hhoc{\rts}\ra 0  $$ 
\end{proof}

When $R$ and $S$ are commutative, the description of $\hhoc{\rts}$ in Proposition~\ref{hh1} simplifies. Both $\operatorname{ad}_r$ and $\operatorname{ad}_{f(r)}$ vanish for every $r\in R$, so a degree-one class is determined by a unique pair of derivations $(\delta_R,\delta_S)$ satisfying $\delta_S\circ f=f\circ\delta_R$.

\begin{corollary}\label{commutativecohomology}
    Let $f:R \ra S$ be a morphism between commutative $k$-algebras, then we have $\hhzc{\rts}=R$ and $\aut{\rts}=\hhoc{\rts}$.
\end{corollary}

\begin{proof}
By Proposition~\ref{hh0},
\[
\hhzc{\rts}\cong Z_f(R)
=\{r\in Z(R)\mid f(r)\in Z(S)\}=R,
\]
since $R$ and $S$ are commutative.

For degree $1$, the relative Quillen sequence of
Proposition~\ref{relqullien} gives
\[
R\xrightarrow{\Delta_{\mathrm{ad}}}
\mathrm{H}^0(\der{\rts})
\longrightarrow\hhoc{\rts}\longrightarrow0,
\qquad
\Delta_{\mathrm{ad}}(r)
=\bigl(\operatorname{ad}_r,\operatorname{ad}_{f(r)}\bigr)
\]
Here the sequence ends in zero because $R$ is concentrated
in degree $0$. Commutativity implies that both inner derivations
vanish, so $\Delta_{\mathrm{ad}}=0$. Exactness therefore identifies
$\mathrm{H}^0(\der{\rts})$ with $\hhoc{\rts}$.
Combining this with Proposition~\ref{autderivationpairs}, we obtain
\[
\aut{\rts}\cong\mathrm{H}^0(\der{\rts})
\cong\hhoc{\rts}
\]
\end{proof}

\begin{kong}
    We are interested in the following two cases when the relative $1$-st cohomology group embedding into the absolute $1$-st cohomology group:
    \begin{enumerate}
        \item $\hhoc{\rts} \hookrightarrow \hhoc{S}$
        \item $\hhoc{\rts} \hookrightarrow \hhoc{R}$
    \end{enumerate}
thus we can characterize $\hhoc{\rts}$ as the subgroup with some special properties, for the first case, consider the fundamental long exact sequence of relative Hochschild cohomology \ref{sequence}:
$$ \dots \ra \hhzc{R\ra S} \ra \hhzc{S} \ra \hhzc{R;S/R} \ra \hhoc{R\ra S} \ra \hhoc{S}\ra ..$$

Let's compute the close-related term $\hhzc{R;S/R}$ first:
\end{kong}

\begin{lemma}\label{hzrs/r}
    There is a short exact sequence exhibits $\hhzc{R;S/R}$ as an extension:
$$0\ra S^R/f(Z(R)) \ra \hhzc{R;S/R} \ra \operatorname{Ker}(\hhoc{R}\ra \hhoc{R;S}) \ra 0$$
    
\end{lemma}

\begin{proof}
    Consider the long exact sequence induced from fiber sequence
\[
\hhc{R}\ra \hhc{R;S} \ra \hhc{R;S/R}
\]
from \ref{bigd}, we get:
    $$\dots \ra \hhzc{R} \ra \hhzc{R;S} \raf{d_1} \hhzc{R;S/R} \raf{d_2} \hhoc{R} \ra \hhoc{R;S} \ra \dots $$

    We know $\hhoc{R;S/R}/\operatorname{Ker}(d_2)= \operatorname{Im}(d_2)$, from the exactness of sequence:  $\operatorname{Im}(d_2)=\operatorname{Ker}(\hhoc{R}\ra \hhoc{R;S})$ and
\[
\operatorname{Ker}(d_2)=\operatorname{Im}(d_1)= \hhzc{R;S}/\operatorname{Im}(\hhzc{R})=S^R/f(Z(R)),
\]
and in other words, we have following short exact sequence:
    $$0\ra S^R/f(Z(R)) \ra \hhzc{R;S/R} \ra \operatorname{Ker}(\hhoc{R}\ra \hhoc{R;S}) \ra 0$$

\end{proof}

\begin{kong}\label{hh0rs/r0}
\textbf{Criterion for $\hhzc{R;S/R}=0$.} The group $\hhzc{R;S/R}$ has two different sources, the first term $S^R/f(Z(R))$ records those elements of $S$ which commute with $f(R)$ but do not come from central elements of $R$, and the second term $\ker\bigl(\hhoc{R} \to \hhoc{R;S} \bigr)$ consists of outer derivations of $R$ which become inner after extending their values to $S$, concretely, a class $[\delta]\in \hhoc{R}$ lies in this kernel precisely when there exists an element $s\in S$ such that $f(\delta(r))=sf(r)-f(r)s$ for all $r\in R$.

Consequently, $\hhzc{R;S/R}=0$ is equivalent to:

\begin{enumerate}
       \item $S^R=f(Z(R))$, elements of $S$ which commute with $f(R)$ all come from central elements of $R$.
       \item $\hhoc{R} \ra \hhoc{R;S}$ is injective, only inner derivations become inner derivation after extending their values to $S$. 
   \end{enumerate}
\end{kong}

\begin{kong}\label{injtar}
\textbf{Criterion for $\hhoc{\rts} \hookrightarrow \hhoc{S}$.}
Although $\hhzc{R;S/R}$ vanishes in some examples, this condition is stronger than what is needed to ensure that the natural map $\hhoc{\rts} \ra \hhoc{S}$ is injective, from the long exact sequence:

$$\dots \ra \hhzc{R\ra S} \ra \hhzc{S} \ra \hhzc{R;S/R} \ra \hhoc{R\ra S} \ra \hhoc{S}\ra ..$$

We see $\hhoc{R} \ra \hhoc{R;S}$ is injective if and only if $\hhzc{S}\ra \hhzc{R;S/R}$ is surjective, we claim this morphism is given by the following composition:
$$Z(S) \hookrightarrow S^R \ra S^R/f(Z(R)) \hookrightarrow  \hhzc{R;S/R} $$

From the extension sequence \ref{hzrs/r} of $\hhzc{R;S/R}$:

$$0\ra S^R/f(Z(R)) \ra \hhzc{R;S/R} \ra \operatorname{Ker}(\hhoc{R}\ra \hhoc{R;S}) \ra 0$$

We know the image $\hhzc{S}\ra \hhzc{R;S/R}$ lands into the left part of extension, it is surjective on $S^R/f(Z(R))$, which means $Z(S)+f(Z(R))=S^R$, so now the criterion for $\hhoc{\rts} \hookrightarrow \hhoc{S}$ is 
\begin{enumerate}
    \item $S^R=Z(S)+f(Z(R))$
    \item $\hhoc{R} \ra \hhoc{R;S}$
\end{enumerate}

This is weaker than above criterion \ref{hh0rs/r0}, before we ask elements of $S$ which commute with $f(R)$ all come from central elements of $R$, but now we also allow the central elements of $S$.
\end{kong}

\begin{kong}
   We describe an import case, when $\rts$ is injective, now the derived cofiber $S/R$ is not a complex,
\end{kong}

For another injection case, we have the following proposition:
\begin{proposition}
   There is an inclusion: $\hhoc{\rts} \hookrightarrow \hhoc{R}$ if and only if every $\delta \in \hzc{\derr{S}}$ is of the form $ad_{f(z)}$ for some $z \in Z(R)$.
\end{proposition}

\begin{proof}
    Consider the fiber sequence $\hhc{\rts}\ra \hhc{R} \ra \derr{S}$ in \ref{bigd}, we have the induced long exact sequence:

$$\dots \ra \hhzc{R} \ra \hzc{\derr{S}} \ra \hhoc{\rts} \lraf{P_R} \hhoc{R} \ra \dots$$

Hence we know
\[
\operatorname{Ker}(P_R) \simeq \operatorname{Coker}(\hhzc{R}\ra \hzc{\derr{S}}),
\]
hence we find $\operatorname{Ker}(P_R)=0$ precisely when $\hhzc{R}\ra \hzc{\derr{S}}$ is surjective, using the commutative diagram from \ref{bigd}:
$$\pullb{\hhc{R}}{\hhc{R;S}}{\derr{S}}{\derr{S}}$$

Thus we know $\hhzc{R}\ra \hzc{\derr{S}}$ factors through $\hhzc{R;S}$, defined as the following composition:
 \begin{align*}
     \hhzc{R}=Z(R)&\ra \hhzc{R;S}=S^R \ra \hzc{\derr{S}}\\z &\mapsto f(z) \mapsto ad_{f(z)}
 \end{align*}

\end{proof}

\begin{lemma}\label{infinitesimalautomorphismslie}
The  $\text{Aut}_{\varepsilon}(f)$ is a Lie algebra under
the componentwise commutator
\[
[(\alpha_1,\beta_1),(\alpha_2,\beta_2)]
=
\bigl([\alpha_1,\alpha_2],[\beta_1,\beta_2]\bigr)
\]
\end{lemma}

\begin{proof}
By Proposition~\ref{autderivationpairs}, it suffices to check that the commutator of two compatible pairs of derivations is again compatible. Let $f\alpha_i=\beta_i f$ for $i=1,2$. Then
\[
f[\alpha_1,\alpha_2]
=f\alpha_1\alpha_2-f\alpha_2\alpha_1
=\beta_1\beta_2f-\beta_2\beta_1f
=[\beta_1,\beta_2]f
\]
Thus $([\alpha_1,\alpha_2],[\beta_1,\beta_2])$ is a compatible pair of derivations.
\end{proof}

\subsection{Degree 2: relative deformation}


Let $R$ be an associative $k$ algebra with multiplication denoted by $a \cdot b$. Let $\widetilde{R} = R \otimes_k k[\varepsilon]$ be the extension of scalars to the ring of dual numbers.

\begin{definition}[Infinitesimal Deformation of an Algebra]
An \textbf{infinitesimal deformation} of $R$ is following data:
\begin{enumerate}
    \item  A $k[\varepsilon]$-bilinear product $\ast$ such that $(\widetilde{R}, \ast)$ is $k[\varepsilon]$-associative algebra.
    
    \item The product reduces to the original multiplication modulo $\varepsilon$:
    \[
    a * b \equiv a \cdot b \pmod \varepsilon, \quad \forall a, b \in R
    \]
\end{enumerate}
\end{definition}

We denote this quotient as $\pi_R: \widetilde{R}\ra R$.

\begin{kong}\label{twocyc}
Since elements of $\widetilde{R}$ are of the form $a + \varepsilon a'$, let's compute $*$ product of two elements as $$(a + \varepsilon a') * (b + \varepsilon b')= (a * b) + \varepsilon(a * b') + \varepsilon(a' * b) $$
 
By the second condition of infinitesimal deformation, we know for two elements $r_1, r_2 \in R$, we can write $r_1 * r_2 = r_1 \cdot r_2 + \varepsilon \alpha(r_1, r_2)$, where  $\alpha: R \times R \to R$ is a $k$-bilinear map, we use this formula to expand the RHS of above equation:
\begin{align*}
    \dots &= \Big( a \cdot b + \varepsilon \alpha(a, b) \Big) + \varepsilon \Big( a \cdot b' + \varepsilon \alpha(a, b') \Big) + \varepsilon \Big( a' \cdot b + \varepsilon \alpha(a', b) \Big)\\&= a \cdot b + \varepsilon \Big( a \cdot b' + a' \cdot b + \alpha(a, b) \Big)
\end{align*}

We know the deformation is completely determined by its restriction to $R \times R$, hence all determined by $k$-bilinear map $\alpha: R \times R \to R$, by expanding two sides, we see the associativity of the deformed product $(a*b)*c=a*(b*c)$ is equivalent to:
\[
a \cdot \alpha(b, c) - \alpha(a \cdot b, c) + \alpha(a, b \cdot c) - \alpha(a, b) \cdot c = 0
\]

Which is exactly the condition of $\alpha$ being a Hochschild $2$-cocycle, consequently, infinitesimal deformations $(\widetilde{R}, \ast)$ are in one-to-one correspondence with Hochschild $2$-cocycle $Z^2(R)$ written as $\alpha_R$.
\end{kong}

\begin{remark}
Hence there is no infinitesimal deformation for the path algebra due to the 2-terms small complex resolution, we provide a  example of a non-trivial infinitesimal deformation. Let $R = k[x, y]$ be the polynomial ring in two variables, we define
the deformed product $*$ on $R[\varepsilon]$ is given by:
\[
f * g = fg + \varepsilon \left( \frac{\partial f}{\partial x}\frac{\partial g}{\partial y} - \frac{\partial f}{\partial y}\frac{\partial g}{\partial x} \right)
\]

one can check the cocycle condition using Jacobi identity, to show the deformation is non-trivial, we compute \begin{align*}
x * y &= xy + \varepsilon(1 \cdot 1 - 0 \cdot 0) = xy + \varepsilon, \\
y * x &= yx + \varepsilon(0 \cdot 0 - 1 \cdot 1) = yx - \varepsilon
\end{align*}

Which means this deformed algebra is non-commutative, but the original algebra $k[x,y]$ is commutative, hence it's an non-trivial deformation, the corresponding class in $\hhtwoc{R}$ is nonzero, the HKR theorem identifies $\hhtwoc{R}$ with $\bigwedge^2 \cat{Der}(R)$ (polyvector fields), this deformation corresponds to the bivector field $\partial_x \wedge \partial_y$.
\end{remark}

Now we consider a morphism of algebras $f: R \to S$. An infinitesimal deformation of the arrow $f$ involves simultaneous deformations of the domain $R$, the codomain $S$, and the map $f$ itself, we call it \textbf{Relative Infinitesimal Deformation}.

\begin{definition}
An infinitesimal deformation of a morphism $f: R \to S$ is a triple 
$$((\widetilde{R}, \ast_R), (\widetilde{S}, \ast_S), \widetilde{f})$$ 
where $(\widetilde{R}, \ast_R)$ and $(\widetilde{S}, \ast_S)$ are infinitesimal deformations of the algebras $R$ and $S$ respectively, and $\widetilde{f}: \widetilde{R} \to \widetilde{S}$ is an algebra morphism respecting the deformed multiplications which lifts $f$ such that the following diagram commutes:
\[
\begin{tikzcd}
\widetilde{R} \arrow[r, "\widetilde{f}"] \arrow[d, "\pi_R"'] & \widetilde{S} \arrow[d, "\pi_S"] \\
R \arrow[r, "f"'] & S
\end{tikzcd}
\]
We denote the set of infinitesimal deformations of the morphism $f$ by $\cat{Def}_{\varepsilon}(\rts)$.
 
And we say two infinitesimal deformations $((\widetilde{R},\ast_R), (\widetilde{S},\ast_S), \widetilde{f})$ \newline and $((\widetilde{R}',\ast'_R), (\widetilde{S}',\ast'_S), \widetilde{f}')$ are \textbf{equivalent} if there exist $k[\varepsilon]$-algebra isomorphisms $\phi: \widetilde{R} \xrightarrow{\sim} \widetilde{R}'$ and $\psi: \widetilde{S} \xrightarrow{\sim} \widetilde{S}'$ such that they reduce to the identity modulo $\varepsilon$, i.e., $\phi \equiv \operatorname{id}_R \pmod \varepsilon$ and $\psi \equiv \operatorname{id}_S \pmod \varepsilon$, and the following diagram commutes:
$$\begin{tikzcd}
    \widetilde{R} \arrow[r, "\phi"] \arrow[d, "\widetilde{f}"'] & \widetilde{R}' \arrow[d, "\widetilde{f}'"] \\
    \widetilde{S} \arrow[r, "\psi"] & \widetilde{S}'
\end{tikzcd} $$

\end{definition}

\begin{remark}
There is a natural group structure on $\cat{Def}_{\varepsilon}(\rts)$, recall the underlying modules are always $\widetilde{R}$ and $\widetilde{S}$, the difference is the multiplication, we consider two infinitesimal deformations of $f: \rts$:  
$$\mathcal{D} =((\widetilde R,\ast_R),(\widetilde S,\ast_S),\widetilde f) \quad \mathcal{D'}=((\widetilde R,\ast'_R),(\widetilde S,\ast'_S),\widetilde f')$$

We define the sum of these two deformations as:
$$ \mathcal D+\mathcal D':=((\widetilde R,\ast_R^+),(\widetilde S,\ast_S^+),\widetilde{f}^+)$$
where $x\ast_R^+ y:= x\ast_R y+x\ast'_R y-x\cdot_R y $ and  $u\ast_S^+ v := u\ast_S v+u\ast'_S v-u\cdot_S v $ for $x,y\in \widetilde R$ and $u,v\in \widetilde S$, and we define $$\widetilde f^+ := \widetilde f+\widetilde f'-f\otimes \id{k[\epsilon]}$$
as $k[\varepsilon]$-linear maps from $\widetilde R$ to $\widetilde S$, by definition, it's clear that $(\widetilde R,\ast_R^+)$ and $(\widetilde S,\ast_S^+)$ are deformation of $R$ and $S$, and $\widetilde{f}^+$ reduces to $f$ after mod $\varepsilon$,, so it remains to check $\widetilde{f}^+$ is an algebra morphism from $(\widetilde{R}, \ast_R^+)$ to $(\widetilde{S}, \ast_S^+)$.

Utilizing the equivalent parametrization derived above, \newline let $\mathcal{D}$ correspond to $(\alpha_R, \alpha_S, \gamma)$ and $\mathcal{D}'$ correspond to $(\alpha'_R, \alpha'_S, \gamma')$. For any elements $a, b \in R$, we evaluate the left-hand side of the homomorphism condition:
\begin{align*}
\widetilde{f}^+(a \ast_R^+ b) &= \widetilde{f}^+\big(ab + \varepsilon(\alpha_R(a,b) + \alpha'_R(a,b))\big) \\
&= f(ab) + \varepsilon(\gamma(ab) + \gamma'(ab)) + \varepsilon f(\alpha_R(a,b) + \alpha'_R(a,b))
\end{align*}
Next, we evaluate the right-hand side using the sum multiplication $\ast_S^+$ and the relation $\varepsilon^2 = 0$:
\begin{align*}
\widetilde{f}^+(a) \ast_S^+ \widetilde{f}^+(b) &= \big( f(a) + \varepsilon(\gamma(a) + \gamma'(a)) \big) \ast_S^+ \big( f(b) + \varepsilon(\gamma(b) + \gamma'(b)) \big) \\
&= f(a)f(b) + \varepsilon \big( f(a)(\gamma(b) + \gamma'(b)) + (\gamma(a) + \gamma'(a))f(b) \big) \\
&\quad + \varepsilon \big( \alpha_S(f(a),f(b)) + \alpha'_S(f(a),f(b)) \big)
\end{align*}
Since $f$ is an algebra homomorphism, the degree zero terms agree ($f(ab) = f(a)f(b)$). Equating the $\varepsilon$-coefficients and rearranging the terms, the condition $\widetilde{f}^+(a \ast_R^+ b) = \widetilde{f}^+(a) \ast_S^+ \widetilde{f}^+(b)$ is equivalent to:
\begin{align*}
&\Big( f(\alpha_R(a,b)) - \alpha_S(f(a),f(b)) - d_{R,S}\gamma(a,b) \Big) \\
+ &\Big( f(\alpha'_R(a,b)) - \alpha'_S(f(a),f(b)) - d_{R,S}\gamma'(a,b) \Big) = 0
\end{align*}
Since $\mathcal{D}$ and $\mathcal{D}'$ are both valid infinitesimal deformations, they individually satisfy the cocycle conditions, making each bracketed term equal to zero. This concludes the verification that $\widetilde{f}^+$ is an algebra homomorphism.
\end{remark}

\begin{theorem}\label{hh2}
Let $f: R \to S$ be a morphism of associative $k$-algebras, there is an isomorphism:

$$\text{Def}_{\varepsilon}(\rts) \cong Z^2(\rts)$$

Where $Z^2(\rts)$ is the 2-cocycle of relative Hochschild complex, and there is a correspondence between the equivalence class of deformation with second relative Hochschild cohomology group:
$$\text{Def}_{\varepsilon}(\rts) /_\sim  \simeq \hhtwoc{\rts}$$
\end{theorem}

\begin{proof}
Given $(\widetilde{R},\widetilde{S},\widetilde{f}) \in \text{Def}_{\varepsilon}(\rts)$, as we explain in \ref{twocyc}, denote the corresponding Hochschild 2-cocycle of deformation $\widetilde{R}$ and $\widetilde{S}$ as $\alpha$ and $\beta$, for $a,b \in R$ and $x,y \in S$, we have $a *_R b = ab + \varepsilon \alpha(a, b)$, and $x *_S y = xy + \varepsilon \beta(x, y)$, since $\widetilde{f}(a *_R b) = \widetilde{f}(a) *_S \widetilde{f}(b)$, expand both side, we found

\[
\widetilde{f}(ab) + \varepsilon \widetilde{f}(\alpha(a, b)) =\widetilde{f}(a). \widetilde{f}(b) + \varepsilon \beta(\widetilde{f}(a), \widetilde{f}(b))
\]

Since $\widetilde{f}(a) \equiv f(a) \pmod \varepsilon$, we may write $\widetilde{f}(a) = f(a) + \varepsilon \gamma(a)$, where $\gamma \in C^1(R,S)$ is 1-cochains, then the above sequence becomes:

\[
f(ab) + \varepsilon \gamma(ab) + \varepsilon f(\alpha(a, b)) =f(a). f(b) + f(a).\varepsilon \gamma(b)+ \varepsilon \gamma(a). f(b) + \varepsilon \beta(f(a), f(b))
\]

Comparing the coefficients of $\varepsilon$, we obtain
\[
\begin{aligned}
f(\alpha(a,b))-\beta(f(a),f(b))
&=f(a)\gamma(b)-\gamma(ab)+\gamma(a)f(b)\\
&=(d_{R,S}\gamma)(a,b)
\end{aligned}
\]
Thus
\[
d_{R,S}(-\gamma)=f^*\beta-f_*\alpha,
\]
so the corresponding relative $2$-cocycle is
$(\alpha,\beta,-\gamma)$.
Conversely, a relative $2$-cocycle $(\alpha,\beta,\gamma)$
determines an infinitesimal deformation with products
\[
a*_R b=ab+\varepsilon\alpha(a,b),
\qquad
x*_S y=xy+\varepsilon\beta(x,y),
\]
and morphism $\widetilde f=f-\varepsilon\gamma$.

We can use this data to build an infinitesimal deformation on $f$, which is tautological as above, hence we established the correspondence between $$\text{Def}_{\varepsilon}(\rts) \cong Z^2(\rts)$$

Then let $\mathcal{D}_1$ and $\mathcal{D}_2$ be two infinitesimal deformations of $f$, with $\widetilde f_i=f+\varepsilon\gamma_i$ and corresponding relative $2$-cocycles $(\alpha_1,\beta_1,-\gamma_1)$ and $(\alpha_2,\beta_2,-\gamma_2)$, we claim deformations $\mathcal{D}_1$ and $\mathcal{D}_2$ are equivalent if and only if their representing 2-cocycles differ by exactly a relative 1-coboundary:

$$(\alpha_2,\beta_2,-\gamma_2)-(\alpha_1,\beta_1,-\gamma_1)=d_{GS}^1(\Gamma)$$

Where $\Gamma \in C^1(f)$ is a $1$-th cochains, suppose the equivalence is given via a pair of $k[\varepsilon]$-algebra isomorphisms $(\phi, \psi)$. Since $\phi$ and $\psi$ must reduce to the identity modulo $\varepsilon$, they can be parameterized by $k$-linear maps $h_R \in C^1(R, R)$ and $h_S \in C^1(S, S)$ as follows:
\[
\phi(r) = r + \varepsilon h_R(r), \quad \forall r \in R,
\]
\[
\psi(s) = s + \varepsilon h_S(s), \quad \forall s \in S
\]
We take $\Gamma=(-h_R,-h_S,0)\in C^1(f)$ and will show that
\[
(\alpha_2,\beta_2,-\gamma_2)-(\alpha_1,\beta_1,-\gamma_1)
=d_{GS}^1(-h_R,-h_S,0)
\]

Since $\phi:\widetilde{R}_1 \rightarrow \widetilde{R}_2$ is an algebra homomorphism, it satisfy $\phi(a \ast_1 b) = \phi(a) \ast_2 \phi(b)$ for all $a, b \in R$, evaluating the left-hand side yields:
\[
\phi(ab + \varepsilon \alpha_1(a,b)) = ab + \varepsilon \alpha_1(a,b) + \varepsilon h_R(ab)
\]
Evaluating the right-hand side, we get:
\begin{align*}
(a + \varepsilon h_R(a)) \ast_2 (b + \varepsilon h_R(b)) &= ab + \varepsilon \big(a h_R(b) + h_R(a) b\big) + \varepsilon \alpha_2(a,b)
\end{align*}

Equating the coefficients of $\varepsilon$, we obtain
\[
\begin{aligned}
\alpha_2(a,b)-\alpha_1(a,b)
&=h_R(ab)-a h_R(b)-h_R(a)b\\
&=-(d_Rh_R)(a,b)
\end{aligned}
\]
Thus $\alpha_2-\alpha_1=-d_Rh_R$. Similarly, using $\psi$ gives
$\beta_2-\beta_1=-d_Sh_S$.

Recall the equivalence of deformations also requires $\widetilde{f}_2 \circ \phi = \psi \circ \widetilde{f}_1$, for any element $a \in R$, we evaluate the left-hand side:
\begin{align*}
\widetilde{f}_2(\phi(a)) &=\widetilde{f}_2(a + \varepsilon h_R(a)) \\
&= f(a) + \varepsilon \gamma_2(a) + \varepsilon f(h_R(a))
\end{align*}
Evaluating the right-hand side yields:
\begin{align*}
\psi(\widetilde{f}_1(a)) &= \psi(f(a) + \varepsilon \gamma_1(a)) \\
&= f(a) + \varepsilon \gamma_1(a) + \varepsilon h_S(f(a))
\end{align*}
Equating the $\varepsilon$-coefficients gives the condition for the morphism deformation:
\[
\gamma_2(a) + f(h_R(a)) = \gamma_1(a) + h_S(f(a)),
\]
which cleanly rearranges to:
\[
\gamma_2(a) - \gamma_1(a) = h_S(f(a)) - f(h_R(a))
\]

Combining these identities gives
\[
\begin{aligned}
&(\alpha_2,\beta_2,-\gamma_2)-(\alpha_1,\beta_1,-\gamma_1)\\
&\qquad=\bigl(-d_Rh_R,-d_Sh_S,f\circ h_R-h_S\circ f\bigr)\\
&\qquad=d_{GS}^1(-h_R,-h_S,0)
\end{aligned}
\]
Hence equivalent deformations determine the same relative Hochschild cohomology class.

Conversely, suppose that
\[
(\alpha_2,\beta_2,-\gamma_2)-(\alpha_1,\beta_1,-\gamma_1)
=d_{GS}^1(h_R,h_S,s),\qquad s\in S
\]
Since $d_S^2=0$ and $(d_Ss)\circ f=d_{R,S}s$, we have
\[
d_{GS}^1(h_R,h_S,s)
=d_{GS}^1(h_R,h_S-d_Ss,0)
\]
Reversing the preceding calculations shows that
\[
\phi=\operatorname{id}_R-\varepsilon h_R,
\qquad
\psi=\operatorname{id}_S-\varepsilon(h_S-d_Ss)
\]
are algebra homomorphisms satisfying
$\widetilde f_2\circ\phi=\psi\circ\widetilde f_1$.
Their inverses are obtained by changing the minus signs to plus signs,
since $\varepsilon^2=0$. Thus they define an equivalence between the two deformations.

Consequently, taking the quotient by these equivalence classes leaves us exactly with the cohomology group:
$$\text{Def}_{\varepsilon}(\rts) /_\sim  \simeq \hhtwoc{\rts}$$
\end{proof}

\begin{kong}\label{nodeformationatst}
Next, we discuss how the morphism $f:R\to S$ deforms when
$\hhtwoc{R}=\hhtwoc{S}=0$. In this case, every relative infinitesimal
deformation class admits a representative with undeformed source and target
algebras, whose corresponding relative $2$-cocycle has the form $(0,0,-\gamma)$.
The cocycle condition gives
\[
d_{R,S}\gamma(a,b)
=f(a)\gamma(b)-\gamma(ab)+\gamma(a)f(b)=0
\]
Thus $\gamma$ is an $f$-derivation, and such representatives are parametrized
by $\hzc{\der{R,S}}$ via $\widetilde f=f+\varepsilon\gamma$.

Now assume two deformations $f + \varepsilon \gamma$ and $f + \varepsilon \gamma'$ are equivalent, with the undeformed products on $\widetilde{R}=R\otimes_k k[\varepsilon]$ and $\widetilde{S}=S\otimes_k k[\varepsilon]$, we find $\phi$ and $\psi$ are infinitesimal automorphism respect $R$ and $S$, so we write $\phi = \operatorname{id}_R + \varepsilon \xi$ and $\psi = \operatorname{id}_S + \varepsilon \eta$, where $\xi \in \hzc{\der{R}}$ and $\eta \in \hzc{\der{S}}$, the equivalence condition requires: $\psi \circ \widetilde{f} = \widetilde{f}' \circ \phi$, we evaluate both sides on an arbitrary element $a \in R$, we expand the left-hand side:
$$\begin{aligned} 
(\psi \circ \widetilde{f})(a) &= \psi \big( f(a) + \varepsilon \gamma(a) \big) \\
&= f(a) + \varepsilon \gamma(a) + \varepsilon \eta(f(a)) \\
&= f(a) + \varepsilon \big( \gamma(a) + \eta(f(a)) \big)
\end{aligned}$$Similarly, for the right-hand side:$$\begin{aligned}
(\widetilde{f}' \circ \phi)(a) &= \widetilde{f}' \big( a + \varepsilon \xi(a) \big) \\
&= f(a) + \varepsilon f(\xi(a)) + \varepsilon \gamma'(a) \\
&= f(a) + \varepsilon \big( \gamma'(a) + f(\xi(a)) \big)
\end{aligned}$$

Comparing the $\varepsilon$ part, we obtain that the two relative deformations are equivalent if and only if:\[
\gamma'-\gamma=\eta\circ f-f\circ\xi
\]
In terms of the corresponding relative cocycles, this is
\[
(0,0,-\gamma')-(0,0,-\gamma)=d_{GS}^1(-\xi,-\eta,0)
\]

Thus we could express the whole second cohomology group as: 
$$\hhtwoc{\rts} \cong \frac{\hzc{\der{R,S}}}{\big\{ \eta\circ f-f\circ\xi \mid \xi\in\hzc{\der{R}},\ \eta\in\hzc{\der{S}} \big\}}$$
\end{kong}

\clearpage
\section{Algebra Structure}\label{sectionalgebrastructure}

The relative Deligne conjecture asserts that $\hhc{\rts}$ is an $E_2$-algebra \cite{br23}. While its proof relies heavily on abstract $\infty$-categorical machinery, the existence of an $E_2$-algebra structure has profound implications: it guarantees that $\hhc{\rts}$ is equipped with a cup product and a Gerstenhaber bracket satisfying specific compatibility conditions. However, the abstract nature of this proof leaves the explicit forms of these operations completely opaque. Therefore, the goal of this section is to bridge this gap by providing explicit, concrete constructions for the algebraic structures predicted by the relative Deligne conjecture.

Let's review the proof of relative Deligne conjecture first:

\begin{lemma}\label{unitendomorphismalgebra}
Let $\mathcal E$ be a monoidal object of $\lca$ with unit $\mathbf 1_{\mathcal E}$. Then $\underline{\op{End}}_{\mathcal E}(\mathbf 1_{\mathcal E})$ is canonically an $E_2$-algebra in $\A$. This construction is functorial for $\A$-linear monoidal functors in $\lca$.
\end{lemma}

\begin{proof}
We follow \cite[\S~2.1.2]{br23}. An object of $(\lca)_{\A/}$ is a pair $(\mathcal C,x)$ consisting of a presentable $\A$-linear category and a distinguished object. Consider the adjunction
\[
\op{Alg}_{E_1}(\A)\ \rightleftarrows\ (\lca)_{\A/}
\]
The left adjoint sends $R$ to its category of right modules $(\op{RMod}_R(\A),R)$. The right adjoint sends $(\mathcal C,x)$ to $\underline{\op{End}}_{\mathcal C}(x)$. Indeed, a colimit-preserving $\A$-linear functor from $\op{RMod}_R(\A)$ to $\mathcal C$ equipped with an identification of the image of $R$ with $x$ amounts to a left $R$-action on $x$.

The left adjoint is symmetric monoidal, so its right adjoint is lax monoidal and hence sends associative algebra objects to associative algebra objects. Now $(\mathcal E,\mathbf 1_{\mathcal E})$ is an associative algebra object in $(\lca)_{\A/}$. Applying the right adjoint gives
\[
\underline{\op{End}}_{\mathcal E}(\mathbf 1_{\mathcal E})
\in\op{Alg}_{E_1}\!\bigl(\op{Alg}_{E_1}(\A)\bigr)\simeq\op{Alg}_{E_2}(\A)
\]
where the equivalence is Dunn additivity \cite[Theorem~5.1.2.2]{ha}.
\end{proof}

\begin{proposition}[Relative Deligne Conjecture]
$\hhc{\ctd}$ has $E_2$-algebra structure.
\end{proposition}

\begin{proof}
By definition
\[
\hhc{\ctd}=\underline{\op{End}}_{\mathcal E_F}(\id{F})
\]
Here $\mathcal E_F$ is the endomorphism category of $F$ in $\op{LaxArr}(\lca)$ defined in Definition~\ref{laxarrowendomorphisms}. Applying Lemma~\ref{unitendomorphismalgebra} to $(\mathcal E_F,\id{F})$ gives the claimed $E_2$-algebra structure in $\A$.
\end{proof}

\subsection{Relative Cup product}

For a single algebra $R$, the cup product of $\alpha_1\in C^i(R,R)$ and $\alpha_2\in C^j(R,R)$ is given by
\[
(\alpha_1\cup\alpha_2)(r_1,\ldots,r_{i+j})
=\alpha_1(r_1,\ldots,r_i)\,\alpha_2(r_{i+1},\ldots,r_{i+j})
\]
It makes the Hochschild cochains a differential graded algebra, and the induced product on cohomology is graded commutative \cite{Gerstenhaber1963}. For $f:R\to S$, Construction~\ref{cuppro} uses the ordinary cup products on $R$ and $S$ for the first two components and gives the mixed component explicitly. Proposition~\ref{hhdga} proves the differential graded algebra identities, and Proposition~\ref{grcomm} proves graded commutativity on cohomology.

Recall the element in n-th cochains $C^n(f)$ is a triple $(\alpha, \beta, \gamma) \in C^n(R, R) \oplus C^n(S, S) \oplus C^{n-1}(R, S)$:
 
To see where the third component comes from, first take cocycles $x_1=(\alpha_1,\beta_1,\gamma_1)\in Z^i(f)$ and $x_2=(\alpha_2,\beta_2,\gamma_2)\in Z^j(f)$. By the cocycle condition in \ref{cocycle}, we have $d_{R,S}\gamma_\ell=f^*\beta_\ell-f_*\alpha_\ell$ for $\ell=1,2$. If the first two components of $x_1\cup x_2$ are the ordinary cup products, its third component $\gamma_{12}$ must satisfy
\[
\begin{aligned}
d_{R,S}\gamma_{12}
&= f^*(\beta_1\cup\beta_2)-f_*(\alpha_1\cup\alpha_2)\\
&= (f^*\beta_1-f_*\alpha_1)\cup f^*\beta_2
   + f_*\alpha_1\cup(f^*\beta_2-f_*\alpha_2)\\
&= (d_{R,S}\gamma_1)\cup f^*\beta_2
   + f_*\alpha_1\cup d_{R,S}\gamma_2
\end{aligned}
\]
The middle line comes from adding and subtracting $f_*\alpha_1\cup f^*\beta_2$. Since $f^*\beta_2$ is a cocycle, the first term in the last line is $d_{R,S}(\gamma_1\cup f^*\beta_2)$. For the second term, $f_*\alpha_1$ is a cocycle of degree $i$, so the Leibniz rule gives
\[
d_{R,S}(f_*\alpha_1\cup\gamma_2)=(-1)^i f_*\alpha_1\cup d_{R,S}\gamma_2
\]
Thus we may take $\gamma_{12}=\gamma_1\cup f^*\beta_2+(-1)^i f_*\alpha_1\cup\gamma_2$. We use this formula for arbitrary cochains in the following construction.

\begin{construction}[relative cup product]\label{cuppro}
    We define the relative cup product:  \morphism{\cup}{ C^i(f) \times  C^j(f)}{ C^{i+j}(f)}{(\alpha_1, \beta_1, \gamma_1) \cup (\alpha_2, \beta_2, \gamma_2)}{(\alpha_1 \cup \alpha_2, \beta_1 \cup \beta_2, \gamma_1 \cup f^*(\beta_2) + (-1)^i f_*(\alpha_1) \cup \gamma_2 )}
  
   where $f^*\beta=\beta\circ f^{\otimes j}$ for $\beta\in C^j(S,S)$ and $f_*\alpha=f\circ\alpha$. Explicitly, the third component sends $(r_1, r_2,..,r_{i+j-1})$ to  $$\gamma_1(r_1, \dots, r_{i-1}) \cdot \beta_2(f(r_i), \dots, f(r_{i+j-1}))  + (-1)^i f\Bigl(\alpha_1(r_1, \dots, r_i)\Bigr) \cdot \gamma_2(r_{i+1}, \dots, r_{i+j-1})$$

\end{construction}

\begin{proposition}\label{hhdga}
    $(\hhc{\rts}, \cup)$ is a differential graded algebra, where $\cup$ is the relative cup product defined in \ref{cuppro}.
\end{proposition}

\begin{proof}

Let $x_\ell=(\alpha_\ell,\beta_\ell,\gamma_\ell)$ for $\ell=1,2,3$, with $x_1\in C^i(f)$, $x_2\in C^j(f)$ and $x_3\in C^k(f)$. The first two components of the two bracketings agree by associativity of the ordinary cup products on $R$ and $S$. Write $(\cdot)_3$ for the third component. Applying Construction~\ref{cuppro} twice gives
\[
\begin{aligned}
\bigl((x_1\cup x_2)\cup x_3\bigr)_3
&=\bigl(\gamma_1\cup f^*\beta_2+(-1)^i f_*\alpha_1\cup\gamma_2\bigr)\cup f^*\beta_3\\
&\quad+(-1)^{i+j}f_*(\alpha_1\cup\alpha_2)\cup\gamma_3\\[3pt]
\bigl(x_1\cup(x_2\cup x_3)\bigr)_3
&=\gamma_1\cup f^*(\beta_2\cup\beta_3)\\
&\quad+(-1)^i f_*\alpha_1\cup
  \bigl(\gamma_2\cup f^*\beta_3+(-1)^j f_*\alpha_2\cup\gamma_3\bigr)
\end{aligned}
\]
Since $f_*$ and $f^*$ preserve cup products, both expressions expand to
\[
\begin{aligned}
&\gamma_1\cup f^*\beta_2\cup f^*\beta_3\\
&\quad+(-1)^i f_*\alpha_1\cup\gamma_2\cup f^*\beta_3\\
&\quad+(-1)^{i+j}f_*\alpha_1\cup f_*\alpha_2\cup\gamma_3
\end{aligned}
\]
This proves associativity on cochains. The unit is $e=(1_R,1_S,0)\in C^0(f)$. Indeed, for $x=(\alpha,\beta,\gamma)$ the first two components of $e\cup x$ and $x\cup e$ are $\alpha$ and $\beta$. Their third components are $f_*(1_R)\cup\gamma=\gamma$ and $\gamma\cup f^*(1_S)=\gamma$, respectively, since $f(1_R)=1_S$.

It remains to verify the Leibniz rule $$\begin{aligned}
&d((\alpha_1, \beta_1, \gamma_1) \cup (\alpha_2, \beta_2, \gamma_2)) \\
&\quad = d((\alpha_1, \beta_1, \gamma_1)) \cup  (\alpha_2, \beta_2, \gamma_2) \\
&\quad + (-1)^i (\alpha_1, \beta_1, \gamma_1) \cup  d((\alpha_2, \beta_2, \gamma_2))
\end{aligned}$$ component-wise. the first two components involving $d_R$ and $d_S$ satisfy the Leibniz rule due to the properties of Hochschild differentials \cite[Remark 1.3.3.]{witherspoon2019hochschild}

Recall $d (\alpha, \beta, \gamma) = \left( d_R(\alpha), d_S(\beta), -d_{R,S}(\gamma) - \Phi(\alpha, \beta) \right)$, and the $\gamma$-component of differential $d(\alpha, \beta, \gamma)$ is $-d_{R,S}(\gamma) - \Phi(\alpha, \beta) = -d_{R,S}(\gamma) - f_*\alpha +f^* \beta$ where $$\begin{aligned}
(d_{R,S}(\gamma))(r_1, \dots, r_{n+1}) &= f(r_1)\gamma(r_2, \dots, r_{n+1}) \quad + \sum_{i=1}^{n} (-1)^i \gamma(r_1, \dots, r_i r_{i+1}, \dots, r_{n+1}) \\
&\quad + (-1)^{n+1} \gamma(r_1, \dots, r_n)f(r_{n+1})
\end{aligned}$$

We compute the $\gamma$-component of LHS using the standard Leibniz rule for $d_{R,S}$ and expanding $\Phi$:
\begin{align*}
    \text{LHS}_{\gamma}
    &=d(\alpha_1 \cup \alpha_2, \beta_1 \cup \beta_2, \gamma_1 \cup f^*(\beta_2) + (-1)^i f_*(\alpha_1) \cup \gamma_2)_{\gamma}\\
    &= -d_{R,S}(\gamma_1 \cup f^*(\beta_2) + (-1)^i f_*(\alpha_1) \cup \gamma_2) - \Phi( \alpha_1 \cup \alpha_2, \beta_1 \cup \beta_2)\\ 
    &= -d_{R,S}(\gamma_1) \cup f^*(\beta_2) + (-1)^i \gamma_1 \cup d_{R,S}(f^*(\beta_2)) + (-1)^{i+1} f_*(d_R \alpha_1) \cup \gamma_2\\
    &\quad  - f_*(\alpha_1) \cup d_{R,S}(\gamma_2) -  f_*(\alpha_1) \cup f_*(\alpha_2) + f^*(\beta_1) \cup f^*(\beta_2)
\end{align*}

For the $\gamma$-component of the right hand side:
\begin{align*}
        \text{RHS}_\gamma &= (-d_{R,S}(\gamma_1) - \Phi(\alpha_1, \beta_1) )\cup f^*(\beta_2) + (-1)^{i+1} f_*(d_R(\alpha_1)) \cup \gamma_2 \\& + (-1)^i \gamma_1 \cup f^*(d_S(\beta_2)) - f_*(\alpha_1) \cup (d_{R,S}(\gamma_2) + \Phi(\alpha_2, \beta_2))\\ 
        &= -d_{R,S}(\gamma_1) \cup f^*(\beta_2) - f_*(\alpha_1) \cup f^*(\beta_2)  \\
&\quad +f^*(\beta_1) \cup f^*(\beta_2) + (-1)^{i+1} f_*(d_R(\alpha_1)) \cup \gamma_2\\
        & + (-1)^i \gamma_1 \cup f^*(d_S(\beta_2))- f_*(\alpha_1) \cup d_{R,S}(\gamma_2)  \\
&\quad - f_*(\alpha_1) \cup f_*(\alpha_2) + f_*(\alpha_1) \cup f^*(\beta_2) \\
        &=-d_{R,S}(\gamma_1) \cup f^*(\beta_2) + f^*(\beta_1) \cup f^*(\beta_2) + (-1)^{i+1} f_*(d_R(\alpha_1)) \cup \gamma_2 \\
        & + (-1)^i \gamma_1 \cup f^*(d_S(\beta_2))- f_*(\alpha_1) \cup d_{R,S}(\gamma_2) - f_*(\alpha_1) \cup f_*(\alpha_2)
    \end{align*}

Note that $d_{R,S}(f^*\beta) = f^*(d_S\beta)$ and $d_{R,S}(f_*\alpha) = f_*(d_R\alpha)$, comparing the left hand side and right hand side, both contain six terms and exactly same, hence Leibniz rule holds, we know  $\hhc{\rts}$ is a differential graded algebra.
\end{proof}

Next, we aim to show that upon passing to cohomology, $\op{HH}^{\bullet}(\rts)$ becomes a graded commutative algebra, a result we will formally prove in proposition $\ref{grcomm}$. For cocycles $(\alpha_1,\beta_1,\gamma_1)\in Z^i(f)$ and $(\alpha_2,\beta_2,\gamma_2)\in Z^j(f)$, it suffices to find a cochain $H$ satisfying$$(\alpha_1, \beta_1, \gamma_1) \cup (\alpha_2, \beta_2, \gamma_2) - (-1)^{ij} (\alpha_2, \beta_2, \gamma_2) \cup (\alpha_1, \beta_1, \gamma_1) = dH$$In the absolute case, the commutativity of cohomology classes is governed by the circle product, which naturally provides the solutions for the first two components of $H$. Consequently, computing the final component of $dH$ inevitably involves evaluating the action of the Hochschild differential on these circle products. Therefore, before proceeding to the actual proof, we must establish the following preparatory results:

\begin{kong} 
The circle product $\alpha_1 \circ \alpha_2 \in C^{i+j-1}(R)$ of two Hochschild cochains $\alpha_1 \in C^{i}(R)$ and $\alpha_2 \in C^{j}(R)$ is defined as insertion of $\alpha_2$ into $\alpha_1$: $$\begin{aligned}
&(\alpha_1 \circ \alpha_2)(r_1, \dots, r_{i+j-1}) \\
&\quad = \sum_{k=1}^{i} (-1)^{(j-1)(k-1)} \alpha_1\bigl(r_1, \dots, r_{k-1}, \alpha_2(r_k, \dots, r_{k+j-1}), r_{k+j}, \dots, r_{i+j-1}\bigr)
\end{aligned}$$

In our setting, given $(\alpha, \beta, \gamma) \in C^i(f)$, there are two ways to do the insertion, insert $\alpha$ into $\gamma$ written as $\gamma \circ \alpha$, or insert $\gamma$ into $\beta$ written as $\beta  \circ \gamma$, both are defined in similar way with slightly difference. 
\end{kong}

\begin{definition}
    Let $f: R \to S$ be an algebra morphism. for the cochains $\alpha \in C^{|\alpha|}(R,R)$, $\beta \in C^{|\beta|}(S,S)$ and $\gamma \in C^{|\gamma|}(R;S)$, we define the circle products as follows:

    \begin{enumerate}
        \item The circle product $\gamma \circ \alpha \in C^{|\gamma|+|\alpha|-1}(R, S)$ is defined for any $r_1, \dots, r_{|\gamma|+|\alpha|-1} \in R$ by:
        \begin{equation*}
\begin{aligned}
&(\gamma \circ \alpha)(r_1, \dots) \\
&\quad = \sum_{k=1}^{|\gamma|} (-1)^{(k-1)(|\alpha|-1)} \gamma \left( r_1, \dots, r_{k-1}, \alpha(r_k, \dots, r_{k+|\alpha|-1}), r_{k+|\alpha|}, \dots \right)
\end{aligned}
        \end{equation*}

        \item The circle product $\beta \circ \gamma \in C^{|\beta|+|\gamma|-1}(R, S)$ is defined for any $r_1, \dots, r_{|\beta|+|\gamma|-1} \in R$ by:
        \begin{equation*}
\begin{aligned}
&(\beta \circ \gamma)(r_1, \dots) \\
&\quad = \sum_{k=1}^{|\beta|} (-1)^{(k-1)(|\gamma|-1)} \beta \left( f(r_1), \dots, f(r_{k-1}), \gamma(r_k, \dots, r_{k+|\gamma|-1}), f(r_{k+|\gamma|}), \dots \right)
\end{aligned}
        \end{equation*}
    \end{enumerate}

 While $\gamma \circ \alpha$ is defined directly, the definition of $\beta \circ \gamma$ is more subtle. We evaluate $\gamma$ on the arguments $(r_k,\dots, r_{k+|\gamma|-1})$, but for all remaining arguments $r_i$, we must apply the morphism $f$ first, so $\beta$ can get the right kind of inputs.
\end{definition}

By definition we have the following relation:

\begin{equation}\label{circ}
    f_*(\alpha_1 \circ \alpha_2)=f_*(\alpha_1) \circ \alpha_2 \quad\quad f^*(\beta_1 \circ \beta_2)= \beta_1 \circ f^*\beta_2
\end{equation}

\begin{definition}\label{relativemultipleinsertion}
Let $\beta\in C^{|\beta|}(S,S)$ and
$\gamma_a\in C^{|\gamma_a|}(R,S)$ for $1\leq a\leq m$.
The ordered multiple insertion
\[
\beta\{\gamma_1,\ldots,\gamma_m\}_f
\in C^{|\beta|+|\gamma_1|+\cdots+|\gamma_m|-m}(R,S)
\]
is obtained by inserting $\gamma_1,\ldots,\gamma_m$, in this
order, into distinct slots of $\beta$, filling the remaining
slots with $f$.

More explicitly, let $u_0,\ldots,u_m$ count the copies of $f$
before, between, and after the inserted cochains. Put
\[
i_a=u_0+\cdots+u_{a-1}+\sum_{b=1}^{a-1}|\gamma_b|,
\]
the number of $R$-inputs preceding $\gamma_a$. Then
\[
\beta\{\gamma_1,\ldots,\gamma_m\}_f
=
\sum_{\substack{u_0,\ldots,u_m\geq0\\
                u_0+\cdots+u_m=|\beta|-m}}
(-1)^{\sum_{a=1}^m(|\gamma_a|-1)i_a}
\beta\bigl(
f^{\otimes u_0}\otimes\gamma_1\otimes f^{\otimes u_1}
\otimes\cdots\otimes\gamma_m\otimes f^{\otimes u_m}
\bigr)
\]
Here $\beta$ is composed with the displayed tensor product
of maps. Zero-arity cochains are allowed, and
$f^{\otimes0}=\operatorname{id}_k$.
The insertion is zero if $m>|\beta|$. For zero or one insertion,
\[
\beta\{\}_f=f^*\beta,
\qquad
\beta\{\gamma\}_f=\beta\circ\gamma
\]
\end{definition}

Where the interaction between the Hochschild differential and the circle product is given by the following formula:

\begin{lemma}\label{formulaone}
Let $\alpha \in C^i(R, R)$ and $\gamma \in C^{j}(R, S)$, then the Hochschild differential of their circle product $\gamma \circ \alpha \in C^{i+j-1}(R;S)$ is given by:
\begin{equation*}
    d_{R,S}(\gamma \circ \alpha) = (-1)^{|\alpha|-1}(d_{R,S}\gamma) \circ \alpha+ \gamma \circ d_R \alpha +(-1)^{|\alpha|}(f_*\alpha \cup \gamma - (-1)^{|\alpha||\gamma|} \gamma \cup f_*\alpha)
\end{equation*}
\end{lemma}

\begin{proof}
    See Appendix \ref{appendix}.
\end{proof}

We can also insert $\gamma$ into $\beta$. The proof of the corresponding identity is similar.
\begin{proposition}\label{formulafour}
 Let $\beta \in C^i(S, S)$ and $\gamma \in C^{j}(R, S)$, then the Hochschild differential of their circle product $\beta \circ \gamma \in C^{i+j-1}(R;S)$ is given by:

\begin{equation*} 
d_{R,S}(\beta \circ \gamma) = (-1)^{|\gamma|-1} (d_S\beta) \circ \gamma + \beta \circ d_{R,S}\gamma + (-1)^{|\gamma|} \left( \gamma \cup f^*\beta - (-1)^{|\beta|\cdot|\gamma|} f^*\beta \cup \gamma \right) 
\end{equation*}
\end{proposition}

\begin{remark}\label{formulatwo}
    We consider the following special case of the above formula: 

\begin{enumerate}
    \item \textbf{Identity morphism}: \\
    In this case $f = \text{Id}_R$ and $R=S$, and $\alpha$, $\gamma$ are both Hochschild cochains of $R$, the formula relates the differential of the circle product on the $\hhc{R}$:
    \begin{equation*}
        d(\gamma \circ \alpha) = (-1)^{i-1}(d\gamma) \circ \alpha + \gamma \circ d\alpha + (-1)^i \left( \alpha \cup \gamma - (-1)^{ij} \gamma \cup \alpha \right)
    \end{equation*}
    This the formula proved in the original paper of Gerstenhaber \cite{Gerstenhaber1963}.
    \item \textbf{Component Cocycles} \\
    Assuming $\alpha$, $\beta$ and $\gamma$ are cocycles, the differential terms on the RHS vanish, leaving only the boundary of the cup product terms:
    \begin{equation}\label{formulacocycle}
       \begin{cases}
           d(\gamma \circ \alpha) = (-1)^{|\alpha|} \left( f_*\alpha \cup \gamma - (-1)^{|\alpha|\cdot|\gamma|} \gamma \cup f_*\alpha \right)\\
           d(\beta \circ \gamma) = (-1)^{|\gamma|} \left( \gamma \cup f^*\beta - (-1)^{|\beta|\cdot|\gamma|} f^*\beta \cup \gamma \right)
       \end{cases} 
    \end{equation}
    This implies that the circle product of two cocycles is not necessarily a cocycle, its failure to be closed is measured by the graded commutator of their cup products.

    \item \textbf{Cocycles} + \textbf{identity morphism}  \\
    When $f = \text{Id}_R$ and both $\alpha, \gamma$ are cocycles, the equation reduces to the fundamental relation proving the graded commutativity of Hochschild cohomology class:
    \begin{equation*}
        d(\gamma \circ \alpha) = (-1)^{|\alpha|} \left( \alpha \cup \gamma - (-1)^{|\alpha|\cdot|\gamma|} \gamma \cup \alpha \right)
    \end{equation*}
    Passing to cohomology classes (where boundaries are zero), this yields the graded commutativity relation:
    \[
        [\alpha] \cup [\gamma] = (-1)^{|\alpha|\cdot|\gamma|} [\gamma] \cup [\alpha]
    \]
\end{enumerate}
\end{remark}

\begin{lemma}\label{formulacocycletwo}
    Given $(\alpha_1, \beta_1, \gamma_1) \in Z^i(f)$ and $(\alpha_2, \beta_2, \gamma_2) \in Z^j(f)$, then:
    \begin{equation*}
       \begin{cases}
\begin{aligned}
d(\gamma_1 \circ \alpha_2) &= (-1)^{|\alpha_2|-1}( f^*\beta_1 -f_* \alpha_1) \circ \alpha_2  \\
&\quad +(-1)^{|\alpha_2|} \left( f_*\alpha_2 \cup \gamma_1 - (-1)^{|\alpha_2|\cdot|\gamma_1|} \gamma_1 \cup f_*\alpha_2 \right)
\end{aligned} \\
\begin{aligned}
d(\beta_1 \circ \gamma_2) &=  \beta_1 \circ (f^* \beta_2 -f_* \alpha_2)  \\
&\quad + (-1)^{|\gamma_2|} \left( \gamma_2 \cup f^*\beta_1 - (-1)^{|\beta_1|\cdot|\gamma_2|} f^*\beta_1 \cup \gamma_2 \right)
\end{aligned}
       \end{cases} 
    \end{equation*}
\end{lemma}

\begin{proof}
Using cocycle condition \ref{cocycle} to simplify the equations \ref{formulaone} and \ref{formulafour}.
\end{proof}

\begin{proposition}\label{grcomm}
    $\op{HH}^{\bullet}(\rts)$ is a graded commutative algebra.
\end{proposition}

\begin{proof}
   Since the multiplication has the Leibniz rule by \ref{hhdga}, the multiplication of two cocycles is always a cocycle, so it induces a multiplication: $Z^i(f) \times  Z^j(f) \ra Z^{i+j}(f)$, thus it's natural to define the multiplication of the class to be class of multiplication, we have:

\morphism{\cup}{ \op{HH}^i(f) \times  \op{HH}^j(f)}{ \op{HH}^{i+j}(f)}{[(\alpha_1, \beta_1, \gamma_1)] \cup [(\alpha_2, \beta_2, \gamma_2)]}{[(\alpha_1 \cup \alpha_2, \beta_1 \cup \beta_2, \gamma_1 \cup f^*(\beta_2) + (-1)^i f_*(\alpha_1) \cup \gamma_2 )]}

To show
$[(\alpha_1, \beta_1, \gamma_1)] \cup [(\alpha_2, \beta_2, \gamma_2)] = (-1)^{ij} [(\alpha_2, \beta_2, \gamma_2)] \cup [(\alpha_1, \beta_1, \gamma_1)]$, it's equivalent to show at cochains level, there exist a $H_{((\alpha_1,\beta_1, \gamma_1),(\alpha_2,\beta_2, \gamma_2))} \in C^{i+j-1}(f)$ s.t
$$(\alpha_1, \beta_1, \gamma_1) \cup (\alpha_2, \beta_2, \gamma_2) - (-1)^{ij} (\alpha_2, \beta_2, \gamma_2) \cup (\alpha_1, \beta_1, \gamma_1)= d H_{((\alpha_1,\beta_1, \gamma_1),(\alpha_2,\beta_2, \gamma_2))}$$

To construct such a $H$, we compute the left hand side first: $$\text{LHS}=( \alpha_1 \cup \alpha_2 - (-1)^{ij} \alpha_2 \cup \alpha_1,\quad  \beta_1 \cup \beta_2 - (-1)^{ij} \beta_2 \cup \beta_1, \quad  \Gamma ) $$ 

And the $\Gamma$ is computed as:
$$\Gamma= \gamma_1 \cup f^*(\beta_2) + (-1)^i f_*(\alpha_1) \cup \gamma_2 - (-1)^{ij} \gamma_2 \cup f^*(\beta_1) - (-1)^{j(i+1)} f_*(\alpha_2) \cup \gamma_1$$

Now assume $H=(x,y,z)\in C^{i+j-1}(f)$, then we know
\[
dH=d(x,y,z)=(d_R  x, d_S y, -d_{R,S} z- f_*x + f^* y)
\]

we have three equations:
\begin{equation*}
    \begin{cases}
        d_R(x) = \alpha_1 \cup \alpha_2 - (-1)^{ij} \alpha_2 \cup \alpha_1 \\[1em]
        d_S(y) = \beta_1 \cup \beta_2 - (-1)^{ij} \beta_2 \cup \beta_1 \\[1em]
        -d_{R,S}(z) - f_*(x) + f^*(y) = \Gamma
    \end{cases}
\end{equation*}

By remark \ref{formulatwo} (3), we find:

$$\alpha_1 \cup \alpha_2 - (-1)^{ij} \alpha_2 \cup \alpha_1 = (-1)^{i}    d_R(\alpha_2 \circ \alpha_1)  $$
we can solve the equation directly by setting $x=(-1)^{i} (\alpha_2 \circ \alpha_1)$, for the same reason we set $y=(-1)^{i} (\beta_2 \circ \beta_1)$.

Note the solution of $x,y$ are not unique, but the solution of $z$ depends on the choice of $x$, $y$, we use the following as the solution of $x,y$: 
 
$$x = (-1)^{ij+j+1} (\alpha_1 \circ \alpha_2) \quad \quad y = (-1)^{ij+j+1} (\beta_1 \circ \beta_2) $$

 substituting the values of $x$ and $y$ into the third equation above, and use the \ref{circ}, we obtain:

\begin{align*}
    d(z) &= -\Gamma - f_*(x) + f^*(y) \\
     &= -\biggl(\gamma_1 \cup f^*(\beta_2) + (-1)^i f_*(\alpha_1) \cup \gamma_2  \\
&\quad - (-1)^{ij} \gamma_2 \cup f^*(\beta_1) - (-1)^{j(i+1)} f_*(\alpha_2) \cup \gamma_1\biggr)\\
    & -(-1)^{ij+j+1}f_* (\alpha_1) \circ \alpha_2 + (-1)^{ij+j+1} \beta_1 \circ f^* \beta_2
\end{align*}

The idea of finding a solution $z$ is to write the RHS as the Hochschild differential $d$ of something, then the something is the $z$ we want, by the Leibniz rule, we have:
$$d(\gamma_1 \cup \gamma_2)= d(\gamma_1) \cup \gamma_2 + (-1)^{i-1} \gamma_1 \cup d(\gamma_2)$$

using the cocycle condition for the $\gamma$-component \ref{cocycle}, we know $d \gamma = f^* \beta - f_* \alpha$, so the above equation becomes:
    \begin{equation}\label{equationthree}
        d(\gamma_1 \cup \gamma_2)= (f^* \beta_1 - f_* \alpha_1) \cup \gamma_2 + (-1)^{i-1} \gamma_1 \cup (f^* \beta_2 - f_* \alpha_2)
    \end{equation}

To apply the above formula on the RHS of $d(z)$, we should keep all the terms where $\gamma_2$ on the right of cup or $\gamma_1$ on the left of cup, so we apply the formula \ref{formulacocycletwo}  to $- (-1)^{ij} \gamma_2 \cup f^*(\beta_1) - (-1)^{j(i+1)} f_*(\alpha_2) \cup \gamma_1 $ to change the order, we have the following:
\begin{align*}
    f_*(\alpha_2) \cup \gamma_1 &= (-1)^{|\alpha_2|} d(\gamma_1 \circ \alpha_2) + ( f^*\beta_1 -f_* \alpha_1) \circ \alpha_2 + (-1)^{|\alpha_2||\gamma_1|} \gamma_1 \cup f_*\alpha_2\\
    &=(-1)^{j} d(\gamma_1 \circ \alpha_2) + (f^*\beta_1 - f_*\alpha_1) \circ \alpha_2 + (-1)^{(i-1)j} \gamma_1 \cup f_*\alpha_2
\end{align*}

\begin{align*}
    \gamma_2 \cup f^*(\beta_1) &= (-1)^{|\gamma_2|} d(\beta_1 \circ \gamma_2) + (-1)^{|\gamma_2|+1} \beta_1 \circ (f^* \beta_2 - f_* \alpha_2)  \\
&\quad + (-1)^{|\beta_1||\gamma_2|} f^*\beta_1 \cup \gamma_2\\
    &= (-1)^{j-1} d(\beta_1 \circ \gamma_2) + (-1)^{j} \beta_1 \circ (f^* \beta_2 - f_* \alpha_2)  \\
&\quad + (-1)^{i(j-1)} f^*\beta_1 \cup \gamma_2
\end{align*}

Substituting the above into RHS of $d(z)$, we find: 

\begin{align*}
    d(z)&= -\biggl(\gamma_1 \cup f^*(\beta_2) + (-1)^i f_*(\alpha_1) \cup \gamma_2 \\
    &- (-1)^{ij} \underbrace{\bigl( (-1)^{j-1} d(\beta_1 \circ \gamma_2) + (-1)^{j} \beta_1 \circ (f^* \beta_2 - f_* \alpha_2) + (-1)^{i(j-1)} f^*\beta_1 \cup \gamma_2 \bigr)}_{\gamma_2 \cup f^*(\beta_1)}\\
    & - (-1)^{j(i+1)} \cdot \bigl(\underbrace{(-1)^{j} d(\gamma_1 \circ \alpha_2) +  (f^*\beta_1 - f_*\alpha_1) \circ \alpha_2 + (-1)^{(i-1)j} \gamma_1 \cup f_*\alpha_2}_{f_*(\alpha_2) \cup \gamma_1} \bigr) \biggr)\\
    & -(-1)^{ij+j+1}f_* (\alpha_1) \circ \alpha_2 + (-1)^{ij+j+1} \beta_1 \circ f^* \beta_2\\
    &= -(-1)^{ij+j} d(\beta_1 \circ \gamma_2) + (-1)^{j(i+1)} (-1)^{j} d(\gamma_1 \circ \alpha_2)\\
    &-\biggl(\gamma_1 \cup f^*(\beta_2) + (-1)^i f_*(\alpha_1) \cup \gamma_2  + (-1)^{ij+j} \beta_1 \circ ( f_* \alpha_2) + (-1)^{i+1} f^*\beta_1 \cup \gamma_2\\
    &  - (-1)^{j(i+1)} (f^*\beta_1) \circ \alpha_2 - \gamma_1 \cup f_*\alpha_2\biggr)
\end{align*}

By definition $(f^*\beta_1) \circ \alpha_2 = \beta_1 \circ ( f_* \alpha_2)$ both send $(r_1, r_2, \dots )$ to
\[
\sum \beta(f(r_1),\dots,  f\alpha_2(r_i,\dots),\dots ),
\]
We further note that their signs differ by $-1$, so we can eliminate these two terms, and apply the \ref{equationthree} to the above formula:

\begin{align*}
    d(z)&= -(-1)^{ij+j} d(\beta_1 \circ \gamma_2) + (-1)^{j(i+1)} (-1)^{j} d(\gamma_1 \circ \alpha_2)\\
    &- (-1)^{i-1} \biggl( (f^*\beta_1-f_*\alpha_1)  \cup \gamma_2 + (-1)^{i-1} \gamma_1 \cup (f^*\beta_2 -f_*\alpha_2)   \biggr)\\
    &=  -(-1)^{ij+j} d(\beta_1 \circ \gamma_2) + (-1)^{j(i+1)} (-1)^{j} d(\gamma_1 \circ \alpha_2) - (-1)^{i-1} d(\gamma_1 \cup \gamma_2)
\end{align*}

Hence we find the solution:
    $$z=  -(-1)^{ij+j} \beta_1 \circ \gamma_2 + (-1)^{ij}  \gamma_1 \circ \alpha_2 + (-1)^{i} \gamma_1 \cup \gamma_2$$

Which shows the multiplication on cocycle is graded commutative up to a boundary $d(H)$, where:

\begin{equation}\label{solution}
\begin{aligned}
&H_{((\alpha_1,\beta_1, \gamma_1),(\alpha_2,\beta_2, \gamma_2))} \\
&\quad =( (-1)^{ij+j+1} (\alpha_1 \circ \alpha_2),  (-1)^{ij+j+1} (\beta_1 \circ \beta_2),  \\
&\quad -(-1)^{ij+j} \beta_1 \circ \gamma_2 + (-1)^{ij}  \gamma_1 \circ \alpha_2 + (-1)^{i} \gamma_1 \cup \gamma_2)
\end{aligned}
\end{equation}

thus $\op{HH}^{\bullet}(\rts)$ is a graded commutative algebra.
\end{proof}

\subsection{Relative Gerstenhaber bracket}

For $\alpha_1\in C^i(R,R)$ and $\alpha_2\in C^j(R,R)$, let $\alpha_1\circ\alpha_2$ be the circle product, which is the signed sum of insertions of $\alpha_2$ into $\alpha_1$. The Gerstenhaber bracket is
\[
[\alpha_1,\alpha_2]_G
=\alpha_1\circ\alpha_2-(-1)^{(i-1)(j-1)}\alpha_2\circ\alpha_1
\]
It gives $\op{HH}^\bullet(R)[1]$ a graded Lie bracket \cite{Gerstenhaber1963}. Construction~\ref{relativebracket} uses the same antisymmetrization for the relative circle product. Lemma~\ref{relativebracketdifferential} shows that the bracket descends to cohomology, and Proposition~\ref{relativegradedlie} proves the graded Jacobi identity on $\op{HH}^\bullet(f)[1]$.

For a relative cochain $x=(\alpha,\beta,\gamma)\in C^i(f)$,
$i$ denotes its cochain degree, while $|x|=i-1$ denotes its degree in
$C^\bullet(f)[1]$. Thus $\alpha,\beta$ have Hochschild degree $i$ and
$\gamma$ has Hochschild degree $i-1$. We retain the differential
\[
d(\alpha,\beta,\gamma)
=(d_R\alpha,d_S\beta,-d_{R,S}\gamma-f_*\alpha+f^*\beta)
\]

\begin{construction}[Relative Gerstenhaber Bracket]\label{relativebracket}
    From the above remark, given $(\alpha_1,\beta_1, \gamma_1) \in C^i(f),  (\alpha_2,\beta_2, \gamma_2)\in C^j(f) $, we can use the term $H_{((\alpha_1,\beta_1, \gamma_1),(\alpha_2,\beta_2, \gamma_2))}$ see \ref{solution} controlling the homotopy commutativity to construct the bracket:

We define the \textbf{relative circle product} $(\alpha_1,\beta_1, \gamma_1) \rcirc (\alpha_2,\beta_2, \gamma_2)$ as following:

$$\begin{aligned}
(\alpha_1,\beta_1, \gamma_1) \rcirc (\alpha_2,\beta_2, \gamma_2)&:=(-1)^{ij+j+1} H(x,y) \\&= \Big( \alpha_1\circ\alpha_2,\, \beta_1\circ\beta_2,\, \beta_1\circ\gamma_2  \\
&\quad + (-1)^{j+1}\gamma_1\circ\alpha_2 + (-1)^{(i-1)(j-1)}\gamma_1\cup\gamma_2 \Big) 
\end{aligned}$$

The relative Gerstenhaber bracket on the $\hhc{\rts}$ is defined as: 
$$\begin{aligned}
&[(\alpha_1,\beta_1, \gamma_1),(\alpha_2,\beta_2, \gamma_2)]_{RG} \\
&\quad := (\alpha_1,\beta_1, \gamma_1) \rcirc (\alpha_2,\beta_2, \gamma_2) \\
&\quad -(-1)^{(i-1)(j-1)}(\alpha_2,\beta_2, \gamma_2) \rcirc (\alpha_1,\beta_1, \gamma_1)
\end{aligned}$$

The relative Gerstenhaber bracket is defined by the rule:
\[
[(\alpha_1, \beta_1, \gamma_1), (\alpha_2, \beta_2, \gamma_2)]_{RG} = (A, B, \Gamma)
\]

Where the first two component $A$, $B$  are given by Gerstenhaber bracket with a sign:
\begin{align*}
    A = [\alpha_1, \alpha_2]_G \quad    B= [\beta_1, \beta_2]_G
\end{align*}

and the mixed component $\Gamma$ is given by:
\[
\begin{aligned}
\Gamma = \;& \beta_1\circ\gamma_2 - (-1)^{(i-1)(j-1)}\beta_2\circ\gamma_1 + (-1)^{j+1}\gamma_1\circ\alpha_2 \\
& + (-1)^{ij-j+1}\gamma_2\circ\alpha_1 + (-1)^{(i-1)(j-1)}\gamma_1\cup\gamma_2 - \gamma_2\cup\gamma_1
\end{aligned}
\]
\end{construction}

Lemma~\ref{relativebracketdifferential} below establishes the differential
compatibility of $[-,-]_{RG}$.

\begin{remark}\label{deg1bracket}
This complicated relative Gerstenhaber bracket defined in Construction \ref{relativebracket} admits a simplification in degree 1. For degree $1$ relative Hochschild cochains $x = (\alpha_1, \beta_1, \gamma_1)$ and $y = (\alpha_2, \beta_2, \gamma_2)$ in $C^1(f)$, we have $i = 1$ and $j = 1$. Substituting these degrees into the general formula, the skew-symmetry sign is $(-1)^{(1-1)(1-1)} = 1$.

For the first two components, in deg $1$, the Gerstenhaber bracket strictly degenerate to the standard commutator:
\begin{align*}
    A &= [\alpha_1, \alpha_2]_G = [\alpha_1, \alpha_2] \\
    B &= [\beta_1, \beta_2]_G = [\beta_1, \beta_2]
\end{align*}

For the third component $\Gamma$, since the homotopies $\gamma_1, \gamma_2 \in S$ are strictly $0$-cochains (elements of the algebra $S$), they lack the "slots" required to compose with other operations. By the definition of the Gerstenhaber circle product, insertions into $0$-cochains vanish identically, yielding $\gamma_1 \circ \alpha_2 = 0$ and $\gamma_2 \circ \alpha_1 = 0$. 

Meanwhile, the action of the $1$-cochains $\beta$ on the $0$-cochains $\gamma$ is precisely ordinary evaluation, i.e., $\beta \circ \gamma = \beta(\gamma)$. Furthermore, the cup product of $0$-cochains reduces precisely to the associative multiplication in $S$. Substituting these into the formula for $\Gamma$, we obtain:
\begin{align*}
    \Gamma = \beta_1(\gamma_2) - \beta_2(\gamma_1) + [\gamma_1, \gamma_2]
\end{align*}

Combining these components, the relative Gerstenhaber bracket on degree-one cochains takes the explicit form:
\begin{equation}\label{degonerg}
    [(\alpha_1, \beta_1, \gamma_1), (\alpha_2, \beta_2, \gamma_2)]_{RG} = \Big( [\alpha_1, \alpha_2], \quad [\beta_1, \beta_2], \quad \beta_1(\gamma_2) - \beta_2(\gamma_1) + [\gamma_1, \gamma_2] \Big)
\end{equation}
\end{remark}

\begin{lemma}\label{relativebracketdifferential}
For $x=(\alpha_1,\beta_1,\gamma_1)\in C^i(f)$ and
$y=(\alpha_2,\beta_2,\gamma_2)\in C^j(f)$, the relative Gerstenhaber bracket satisfies
\[
d[x,y]_{RG}=(-1)^{j-1}[dx,y]_{RG}+[x,dy]_{RG}
\]
\end{lemma}

\begin{proof}
The $R$- and $S$-components follow from the ordinary Hochschild identities
\begin{align*}
d_R[\alpha_1,\alpha_2]_G
&=(-1)^{j-1}[d_R\alpha_1,\alpha_2]_G+[\alpha_1,d_R\alpha_2]_G,\\
d_S[\beta_1,\beta_2]_G
&=(-1)^{j-1}[d_S\beta_1,\beta_2]_G+[\beta_1,d_S\beta_2]_G,
\end{align*}
see \cite[Lemma~1.4.3(iii)]{witherspoon2019hochschild}.
For the third component, recall that
\[
d(\alpha,\beta,\gamma)
=(d_R\alpha,d_S\beta,-d_{R,S}\gamma-f_*\alpha+f^*\beta)
\]
Substituting $dx$ and $dy$ into the bracket definition, noting that their cochain degrees are $i+1$ and $j+1$, gives
\begin{align*}
&\bigl[(-1)^{j-1}[dx,y]_{RG}+[x,dy]_{RG}\bigr]_\gamma \\
&\quad =(-1)^{j-1}(d_S\beta_1)\circ\gamma_2-(-1)^{j(i-1)}(d_S\beta_2)\circ\gamma_1\\
&\quad+(-1)^j\gamma_1\circ d_R\alpha_2+(-1)^{j(i+1)}\gamma_2\circ d_R\alpha_1\\
&\quad-\beta_1\circ(d_{R,S}\gamma_2+f_*\alpha_2-f^*\beta_2)
 +(-1)^{(i-1)(j-1)}\beta_2\circ(d_{R,S}\gamma_1+f_*\alpha_1-f^*\beta_1)\\
&\quad-(d_{R,S}\gamma_1+f_*\alpha_1-f^*\beta_1)\circ\alpha_2
 +(-1)^{(i-1)(j-1)}(d_{R,S}\gamma_2+f_*\alpha_2-f^*\beta_2)\circ\alpha_1\\
&\quad-(-1)^{(i-1)(j-1)}(d_{R,S}\gamma_1+f_*\alpha_1-f^*\beta_1)\cup\gamma_2
  \\
&\quad -(-1)^{j(i-1)}\gamma_1\cup(d_{R,S}\gamma_2+f_*\alpha_2-f^*\beta_2)\\
&\quad+(-1)^{j-1}\gamma_2\cup(d_{R,S}\gamma_1+f_*\alpha_1-f^*\beta_1)
 +(d_{R,S}\gamma_2+f_*\alpha_2-f^*\beta_2)\cup\gamma_1
\end{align*}
Expanding the parentheses, the cross terms involving $\alpha$ and $\beta$ cancel because
\[
(f^*\beta_1)\circ\alpha_2=\beta_1\circ(f_*\alpha_2),
\qquad
(f^*\beta_2)\circ\alpha_1=\beta_2\circ(f_*\alpha_1)
\]
Using $f_*(\alpha_1\circ\alpha_2)=(f_*\alpha_1)\circ\alpha_2$ and
$f^*(\beta_1\circ\beta_2)=\beta_1\circ(f^*\beta_2)$, together with their versions with the indices interchanged, the remaining terms without $\gamma$ become
\begin{align*}
&-(f_*\alpha_1)\circ\alpha_2
 +(-1)^{(i-1)(j-1)}(f_*\alpha_2)\circ\alpha_1 +\beta_1\circ(f^*\beta_2)
 -(-1)^{(i-1)(j-1)}\beta_2\circ(f^*\beta_1)\\
&\qquad=-f_*[\alpha_1,\alpha_2]_G+f^*[\beta_1,\beta_2]_G
\end{align*}
Next, Proposition~\ref{formulafour}, with $\deg\gamma_2=j-1$, combines the terms involving $\beta_1$ and $\gamma_2$ as
\begin{align*}
&(-1)^{j-1}(d_S\beta_1)\circ\gamma_2-\beta_1\circ d_{R,S}\gamma_2 +(-1)^{(i-1)(j-1)}(f^*\beta_1)\cup\gamma_2
 -(-1)^{j-1}\gamma_2\cup(f^*\beta_1)\\
&\qquad=-d_{R,S}(\beta_1\circ\gamma_2)
\end{align*}
Likewise, Lemma~\ref{formulaone}, with $\deg\gamma_1=i-1$, gives
\begin{align*}
&-(d_{R,S}\gamma_1)\circ\alpha_2+(-1)^j\gamma_1\circ d_R\alpha_2 +(f_*\alpha_2)\cup\gamma_1
 -(-1)^{j(i-1)}\gamma_1\cup(f_*\alpha_2)\\
&\qquad=-(-1)^{j+1}d_{R,S}(\gamma_1\circ\alpha_2)
\end{align*}
Similarly, the terms involving $\beta_2,\gamma_1$ and $\gamma_2,\alpha_1$ combine into
\[
(-1)^{(i-1)(j-1)}d_{R,S}(\beta_2\circ\gamma_1)
\quad\text{and}\quad
-(-1)^{ij-j+1}d_{R,S}(\gamma_2\circ\alpha_1),
\]
respectively. Finally, the terms involving only $\gamma_1,\gamma_2$ combine by the cup-product Leibniz rule:
\begin{align*}
&-(-1)^{(i-1)(j-1)}(d_{R,S}\gamma_1)\cup\gamma_2
 -(-1)^{j(i-1)}\gamma_1\cup d_{R,S}\gamma_2  \\
&\quad +(d_{R,S}\gamma_2)\cup\gamma_1
 +(-1)^{j-1}\gamma_2\cup d_{R,S}\gamma_1\\
&\qquad=-d_{R,S}\bigl((-1)^{(i-1)(j-1)}\gamma_1\cup\gamma_2
 -\gamma_2\cup\gamma_1\bigr)
\end{align*}
Substituting these equalities back into the expansion yields
\begin{align*}
&\bigl[(-1)^{j-1}[dx,y]_{RG}+[x,dy]_{RG}\bigr]_\gamma
 =-f_*[\alpha_1,\alpha_2]_G+f^*[\beta_1,\beta_2]_G\\
&\quad-d_{R,S}(\beta_1\circ\gamma_2)
 +(-1)^{(i-1)(j-1)}d_{R,S}(\beta_2\circ\gamma_1)\\
&\quad-(-1)^{j+1}d_{R,S}(\gamma_1\circ\alpha_2)
 -(-1)^{ij-j+1}d_{R,S}(\gamma_2\circ\alpha_1)\\
&\quad-d_{R,S}\bigl((-1)^{(i-1)(j-1)}\gamma_1\cup\gamma_2-\gamma_2\cup\gamma_1\bigr)
 =[d[x,y]_{RG}]_\gamma
\end{align*}
The last equality is the definition of the relative differential and bracket.
This proves the identity.
\end{proof}

\begin{kong}
Now we assume $x$ and $y$ are cocycles, thus 
\[
d[x,y]_{RG}=(-1)^{j-1}[dx,y]_{RG}+[x,dy]_{RG}=0
\]
Thus $[x,y]_{RG}$ is a cocycle. If $x=du$ and $dy=0$, the same formula gives
\[
[du,y]_{RG}=(-1)^{j-1}d[u,y]_{RG}
\]
Hence changing the first cocycle by a coboundary changes the bracket by a coboundary. Graded skew-symmetry gives the same conclusion for the second variable. The bracket therefore descends to relative Hochschild cohomology.
\morphism{[-,-]_{RG}}{\op{HH}^i(f)\times\op{HH}^j(f)}{\op{HH}^{i+j-1}(f)}{([x],[y])}{\bigl[[x,y]_{RG}\bigr]}
\end{kong}

We now verify the graded Jacobi identity with our sign conventions.

\begin{proposition}\label{relativegradedlie}
The pair $(\op{HH}^\bullet(f)[1],[-,-]_{RG})$
is a graded Lie algebra.
\end{proposition}

\begin{proof}
By Lemma~\ref{relativebracketdifferential}, the bracket descends to cohomology. It is graded skew-symmetric by construction. For cocycles $x=(\alpha_1,\beta_1,\gamma_1)$, $y=(\alpha_2,\beta_2,\gamma_2)$ and $z=(\alpha_3,\beta_3,\gamma_3)$ of degrees $i,j,k$, consider their graded Jacobiator
\[
\begin{aligned}
J={}&(-1)^{(i-1)(k-1)}[[x,y]_{RG},z]_{RG}\\
 &+(-1)^{(j-1)(i-1)}[[y,z]_{RG},x]_{RG}\\
 &+(-1)^{(k-1)(j-1)}[[z,x]_{RG},y]_{RG}
\end{aligned}
\]
Its first two components vanish by the ordinary Gerstenhaber Jacobi identity. We will find a cochain $\eta$ such that $J_\gamma=-d_{R,S}\eta$.

\smallskip\noindent\textbf{Step 1.} We identify the terms of $J_\gamma$ involving $d_{R,S}\gamma_2$. Expand $J_\gamma$ by Construction~\ref{relativebracket}. First collect just the terms with outer cochain $\beta_1$ involving $\gamma_3$ and either $\beta_2$ or $\alpha_2$. After removing the common sign $(-1)^{(i-1)(k-1)}$, we obtain
\begin{equation}\label{jacobiatormixedcomponent}
\begin{aligned}
&(\beta_1\circ\beta_2)\circ\gamma_3-\beta_1\circ(\beta_2\circ\gamma_3)\\
&\quad-(-1)^{(j-1)(k-2)}\bigl((\beta_1\circ\gamma_3)\circ\alpha_2
-\beta_1\circ(\gamma_3\circ\alpha_2)\bigr)
\end{aligned}
\end{equation}
In the first difference the insertions of $\gamma_3$ inside $\beta_2$ cancel. In the second the insertions of $\alpha_2$ inside $\gamma_3$ cancel. Fix two distinct slots of $\beta_1$ and put $\gamma_3$ in the later slot. In the earlier slot the first difference inserts $f^*\beta_2$ and the second subtracts $f_*\alpha_2$. After removing the common insertion sign, the two terms combine as follows, with every omitted slot filled by $f$
\[
\begin{aligned}
 &\beta_1(\ldots,f^*\beta_2,\ldots,\gamma_3,\ldots)
 -\beta_1(\ldots,f_*\alpha_2,\ldots,\gamma_3,\ldots)\\
 &=\beta_1(\ldots,d_{R,S}\gamma_2,\ldots,\gamma_3,\ldots)
\end{aligned}
\]
Here we used multilinearity and the cocycle condition $f^*\beta_2-f_*\alpha_2=d_{R,S}\gamma_2$. If $\gamma_3$ occupies the earlier slot, the same subtraction occurs in the later slot.

Put $q=j-1$ and $r=k-1$. If $a,b,c$ slots remain before, between and after the two insertions, blocks of arities $s,t$ start after $a$ and $a+s+b$ inputs. Thus the insertion sign from Definition~\ref{relativemultipleinsertion} is $(-1)^{\sigma(s,t)}$, where $\sigma(s,t)=(s-1)a+(t-1)(a+s+b)$. Summing the two orders gives the expansion of \eqref{jacobiatormixedcomponent}
\[
\begin{aligned}
 &\sum_{\substack{a+b+c=i-2\\a,b,c\geq0}}
 (-1)^{\sigma(q+1,r)}
 \beta_1(f^{\otimes a},d_{R,S}\gamma_2,f^{\otimes b},\gamma_3,f^{\otimes c})\\
 &\quad+\sum_{\substack{a+b+c=i-2\\a,b,c\geq0}}
 (-1)^{q(r-1)+\sigma(r,q+1)}
 \beta_1(f^{\otimes a},\gamma_3,f^{\otimes b},d_{R,S}\gamma_2,f^{\otimes c})
\end{aligned}
\]
\smallskip\noindent\textbf{Step 2.} We construct $\eta$ by putting $\gamma_2$ in the slot occupied by $d_{R,S}\gamma_2$ and keeping $\gamma_3$ in place. Including both orders and the cyclic permutations, take
\begin{equation}\label{jacobiatorprimitive}
\begin{aligned}
\eta_{123}
 &=\sum_{\substack{a+b+c=i-2\\a,b,c\geq0}}(-1)^{\sigma(q,r)}
 \beta_1(f^{\otimes a},\gamma_2,f^{\otimes b},\gamma_3,f^{\otimes c})\\
\eta&=\sum_{\mathrm{cyc}}(-1)^{i(k-1)}
 \bigl(\eta_{123}+(-1)^{jk}\eta_{132}\bigr)
 \in C^{i+j+k-4}(R,S)
\end{aligned}
\end{equation}
Here $\eta_{132}$ interchanges $\gamma_2,\gamma_3$ and their arities, and the cyclic sum also permutes $i,j,k$. For instance, if $i=2$ and $j=k=1$, only $\beta_1$ has two slots and the entire formula reads $\eta=\beta_1(\gamma_2,\gamma_3)-\beta_1(\gamma_3,\gamma_2)$.

\smallskip\noindent\textbf{Step 3.} We verify that $J_\gamma=-d_{R,S}\eta$. Expand $d_{R,S}\eta_{123}$ by the Hochschild differential, grouping terms according to the position of the multiplication. The terms involving $d_S\beta_1$ vanish since $x$ is a cocycle. Differentiating the first or second inserted block gives the ordered insertion of $(d_{R,S}\gamma_2,\gamma_3)$ or $(\gamma_2,d_{R,S}\gamma_3)$ with respective factors $(-1)^{r-1}$ and $1$ in addition to the insertion signs. For the first block this follows from $\sigma(q+1,r)-\sigma(q,r)=a+r-1$ and its starting position after $a$ inputs. For the second, $\sigma(q,r+1)-\sigma(q,r)=a+q+b$ is exactly its starting offset. Applying these rules to both orders in \eqref{jacobiatorprimitive} recovers, in $-d_{R,S}\eta$, the two sums above with the common Jacobiator sign restored, as well as the terms with $d_{R,S}\gamma_3$.

It remains to compare the cup products. In $d_{R,S}\eta_{123}$ the boundary terms come from joining the two blocks, or from a block at the left or right end. With the same insertion signs their sum is
\[
\begin{aligned}
 &(-1)^{r(q-1)}\bigl(\beta_1\circ(\gamma_2\cup\gamma_3)
       -\gamma_2\cup(\beta_1\circ\gamma_3)\bigr)\\
 &\qquad-(-1)^{r(i+q)}(\beta_1\circ\gamma_2)\cup\gamma_3
\end{aligned}
\]
In $J_\gamma$ these three terms occur in $[[y,z]_{RG},x]_{RG}$, $[[z,x]_{RG},y]_{RG}$ and $[[x,y]_{RG},z]_{RG}$, respectively. Construction~\ref{relativebracket} gives the displayed coefficients multiplied by $-(-1)^{i(k-1)}$, as required by \eqref{jacobiatorprimitive}. Interchanging the blocks and taking cyclic permutations accounts for the other ordered cup terms. The terms involving only cup products cancel by associativity. Those with two source insertions cancel by the ordinary insertion identity, and those with one source insertion into a cup product cancel upon separating insertions into its two factors. This exhausts the terms of $J_\gamma$. Consequently
\begin{equation}\label{jacobiatorboundary}
J=(0,0,-d_{R,S}\eta)=d_{GS}(0,0,\eta)
\end{equation}
Thus the graded Jacobi identity holds on $\op{HH}^\bullet(f)[1]$.
\end{proof}

\begin{example}
Let $f:k\to M_2(k)$ be the diagonal map, write $E_{ab}$ for the standard matrix units, and set
\[
x=(0,\operatorname{id}_S,0),\qquad
y=(0,0,E_{12}),\qquad
z=(0,0,E_{21})\in C^1(f)
\]
By the degree-one formula of the bracket defined in
Construction~\ref{relativebracket}, writing
$w=(0,0,E_{11}-E_{22})$,
 \[
\begin{aligned}
[x,y]_{RG}
&=\bigl(
[0,0],\,
[\operatorname{id}_S,0],\,
\operatorname{id}_S(E_{12})-0(0)+[0,E_{12}]
\bigr)\\
&=(0,0,E_{12})=y
\end{aligned}
\]

Similarly we have:
\[
[x,z]_{RG}=z,\qquad
[y,z]_{RG}=w,\qquad
[x,w]_{RG}=w
\]
Since $x,y,z$ have degree zero in $\hhc{f}[1]$,
their Jacobiator is: 
$$\begin{aligned}
&[[x,y]_{RG},z]_{RG} +[[y,z]_{RG},x]_{RG} +[[z,x]_{RG},y]_{RG} \\
&\quad =[y,z]_{RG}+[w,x]_{RG}+[-z,y]_{RG}=w \neq 0
\end{aligned}$$

Thus in general the relative Gerstenhaber bracket does not satisfy the graded Jacobi identity on $\hhc{f}[1]$.
\end{example}

\subsection{Relative Cap Product}
For $c=r_0\otimes\cdots\otimes r_n\in C_n(R)$ and $\alpha\in C^i(R,R)$ with $i\leq n$, our convention for the ordinary cap product is
\[
c\cap\alpha
=r_0\alpha(r_1,\ldots,r_i)\otimes r_{i+1}\otimes\cdots\otimes r_n
\]
This action is compatible with the Hochschild differentials and satisfies $(c\cap\alpha)\cap\beta=c\cap(\alpha\cup\beta)$. Thus $\op{HH}_\bullet(R)$ is a right module over $\op{HH}^\bullet(R)$ (compare \cite[\S1.5]{witherspoon2019hochschild} for a different sign convention). Construction~\ref{relcapconstruction} gives the cap product for $f:R\to S$. Proposition~\ref{relcapcompat} proves the corresponding differential identity in part~(1) and the right module law in part~(2).

\begin{kong}
    Recall we have established the relative cap product in the \ref{relcap} as:
    \begin{align*}
        \hhc{\ctd}&\lraf{\theta\cap-} \hh{\ctd}[-d]\\
        \alpha &\mapsto \theta \cap \alpha := \operatorname{cTr}(\alpha)[-d](\theta)
    \end{align*}

On cohomology, capping with a degree-$d$ class gives a map
\[
\mathrm{HH}^{n}(\ctd)\xrightarrow{\theta\cap-}\mathrm{HH}_{d-n}(\ctd),
\]
which is an isomorphism when the class is non-degenerate. For an algebra morphism $f:R\to S$, the relative cap product has the form:
\[
\cap_{\mathrm{rel}}:C_n(f)\otimes C^i(f)\longrightarrow C_{n-i}(f),
\qquad \theta\otimes x\longmapsto\theta\cap_{\mathrm{rel}}x
\]

Our goal is to find a formula for the above cap product.
\end{kong}

\begin{construction}\label{relcapconstruction}
    
Fix a relative chain
$\theta=(r,s)\in C_n(f)=C_{n-1}(R)\oplus C_n(S)$ and let
$x=(\alpha,\beta,\gamma)\in C^i(f)$,. Capping with $\theta$ gives the map
\[
\theta\cap_{\mathrm{rel}}-:C^i(f)\longrightarrow
C_{n-i}(f)=C_{n-i-1}(R)\oplus C_{n-i}(S)
\]
Thus $\theta\cap_{\mathrm{rel}}-$ can be represented as $3\times2$ matrix, we set it as following:
$$\begin{pmatrix}
(-1)^i(r\cap-)&0\\
0&(s\cap-)\\
0&-(r\cap_f-)
\end{pmatrix}$$

Concretely, we have:
\begin{equation}\label{capformula}
\begin{aligned}
\theta\cap_{\mathrm{rel}}(\alpha,\beta,\gamma)
=\bigl((-1)^i r\cap\alpha,\;s\cap\beta-r\cap_f\gamma\bigr)
\end{aligned}
\end{equation}

Where the term $r\cap_f\gamma
=f(r_0)\gamma(r_1,\ldots,r_{i-1})\otimes f(r_i)\otimes\cdots\otimes f(r_{n-1})$ for $r=r_0 \otimes r_1...\otimes r_{n-1}$, in particular $\gamma=0$ for $i=0$, and $\theta\cap_{\mathrm{rel}}x=0$ for $i>n$.
\end{construction}

The next proposition shows the $\cap_{\mathrm{rel}}$ is compatible with relative cup product $\cup_{rel}$ and $b_{rel}$, the proof is nothing but direct computation.
\begin{proposition}\label{relcapcompat}
Let $x\in C^i(f)$, $y\in C^j(f)$, and
$\theta=(r,s)\in C_n(f)$. The relative cap product defined above
satisfies
\begin{enumerate}
    \item $b_{\text{rel}}(\theta\cap_{\mathrm{rel}}x) =(-1)^i\bigl((b_{\text{rel}}\theta)\cap_{\mathrm{rel}}x
             -\theta\cap_{\mathrm{rel}}(dx)\bigr)$
    \item $(\theta\cap_{\mathrm{rel}}x)\cap_{\mathrm{rel}}y =\theta\cap_{\mathrm{rel}}(x\cup_{rel}y)$        
\end{enumerate}

\end{proposition}

\begin{proof}
For $(1)$, let's prove it by direct computation of each component, write $x=(\alpha,\beta,\gamma)$, where
$\alpha\in C^i(R,R)$, $\beta\in C^i(S,S)$, and
$\gamma\in C^{i-1}(R,S)$. Recall the differential is given by
$d(\alpha,\beta,\gamma)=(d_R\alpha,d_S\beta,
-d_{R,S}\gamma-f_*\alpha+f^*\beta)$ and $b_{\text{rel}}\theta=(-b_Rr,b_Ss-f_*r)$, thus the $R$-component of the RHS of $(1)$ can be computed as:

 $$[(-1)^i\bigl((b_{\text{rel}}\theta)\cap_{\mathrm{rel}}x -\theta\cap_{\mathrm{rel}}(dx)\bigr)]_{R}=-(b_Rr)\cap\alpha+r\cap d_R\alpha $$
 
Here $\deg(dx)=i+1$, so \eqref{capformula} gives
$[\theta\cap_{\mathrm{rel}}(dx)]_R=(-1)^{i+1}r\cap d_R\alpha$.

Using the absolute version of differential of cap product formula: \cite[Proposition~4.3]{Kowalzig2015}, we know $-(b_Rr)\cap\alpha+r\cap d_R\alpha = (-1)^{i+1}b_R(r\cap\alpha)$, which is exactly the $R$-component of $b_{\text{rel}}(\theta\cap_{\mathrm{rel}}x)$.

Now we compute the $S$-component of RHS of $(1)$, by definition we have:

\begin{align*}
&[(-1)^i\bigl( (b_{\text{rel}}\theta)\cap_{\mathrm{rel}}x-\theta\cap_{\mathrm{rel}}(dx)\bigr)]_S \\
= &(-1)^i\Bigl((b_Ss-f_*r)\cap\beta-(-b_Rr)\cap_f\gamma-s\cap d_S\beta
\notag\\
&\qquad\qquad
+r\cap_f(-d_{R,S}\gamma-f_*\alpha+f^*\beta)
\Bigr)
\notag\\
={}&(-1)^i\Bigl(
(b_Ss)\cap\beta-(f_*r)\cap\beta
+(b_Rr)\cap_f\gamma-s\cap d_S\beta
\notag\\
&\qquad\qquad
-r\cap_f d_{R,S}\gamma
-r\cap_f(f_*\alpha)
+r\cap_f(f^*\beta)
\Bigr)
\notag\\
={}&(-1)^i\Bigl(
(b_Ss)\cap\beta-s\cap d_S\beta
+(b_Rr)\cap_f\gamma
\notag\\
&\qquad\qquad
-r\cap_f d_{R,S}\gamma
-r\cap_f(f_*\alpha)
\Bigr)
\end{align*}
In the last equality, we used $(f_*r)\cap\beta=r\cap_f(f^*\beta)$, we compute the $S$-component of LHS of $(1)$ by definition:
\begin{align*}
[b_{\text{rel}}(\theta\cap_{\mathrm{rel}}x)]_S
&=b_S(s\cap\beta-r\cap_f\gamma)
-f_*\bigl((-1)^i r\cap\alpha\bigr)\\
&=b_S(s\cap\beta)-b_S(r\cap_f\gamma)
-(-1)^i f_*(r\cap\alpha)
\\&=(-1)^i\Bigl( (b_Ss)\cap\beta-s\cap d_S\beta
+(b_Rr)\cap_f\gamma  \\
&\quad -r\cap_f d_{R,S}\gamma-r\cap_f(f_*\alpha)
\Bigr)
\end{align*}

Here we use the ordinary cap differential identity and its mixed version,
\[
b_S(r\cap_f\gamma)=(-1)^{i-1}
\bigl((b_Rr)\cap_f\gamma-r\cap_f d_{R,S}\gamma\bigr),
\]
together with $f_*(r\cap\alpha)=r\cap_f(f_*\alpha)$.
These identities follow from the tensor definitions. The mixed formula
uses $\deg\gamma=i-1$. This proves $(1)$.

For $(2)$, write $x=(\alpha_1,\beta_1,\gamma_1)$ and
$y=(\alpha_2,\beta_2,\gamma_2)$. The ordinary cap--cup identity gives
\begin{align*}
[(\theta\cap_{\mathrm{rel}}x)\cap_{\mathrm{rel}}y]_R
&=(-1)^{i+j}(r\cap\alpha_1)\cap\alpha_2\\
&=(-1)^{i+j}r\cap(\alpha_1\cup\alpha_2)
=[\theta\cap_{\mathrm{rel}}(x\cup_{rel}y)]_R
\end{align*}
For the $S$-component, the relative cap formula and bilinearity give
\begin{align*}
[(\theta\cap_{\mathrm{rel}}x)\cap_{\mathrm{rel}}y]_S
&=(s\cap\beta_1-r\cap_f\gamma_1)\cap\beta_2
  -(-1)^i(r\cap\alpha_1)\cap_f\gamma_2\\
&=(s\cap\beta_1)\cap\beta_2
  -(r\cap_f\gamma_1)\cap\beta_2
  -(-1)^i(r\cap\alpha_1)\cap_f\gamma_2
\end{align*}
Using the ordinary cap--cup identity
\[
(s\cap\beta_1)\cap\beta_2=s\cap(\beta_1\cup\beta_2),
\]
we obtain
\[
[(\theta\cap_{\mathrm{rel}}x)\cap_{\mathrm{rel}}y]_S
=s\cap(\beta_1\cup\beta_2)
 -(r\cap_f\gamma_1)\cap\beta_2
 -(-1)^i(r\cap\alpha_1)\cap_f\gamma_2
\]

For the second term, let $r=r_0\otimes\cdots\otimes r_{n-1}$.
Since $\deg\gamma_1=i-1$, the tensor definitions give
\begin{align*}
(r\cap_f\gamma_1)\cap\beta_2
&=f(r_0)\gamma_1(r_1,\ldots,r_{i-1})
  \beta_2(f(r_i),\ldots,f(r_{i+j-1}))\\
&\qquad\otimes f(r_{i+j})\otimes\cdots\otimes f(r_{n-1})\\
&=r\cap_f(\gamma_1\cup f^*\beta_2),
\end{align*}
where the last equality uses $f^*\beta_2=\beta_2\circ f^{\otimes j}$.
Substituting this identity yields
\[
[(\theta\cap_{\mathrm{rel}}x)\cap_{\mathrm{rel}}y]_S
=s\cap(\beta_1\cup\beta_2)
 -r\cap_f(\gamma_1\cup f^*\beta_2)
 -(-1)^i(r\cap\alpha_1)\cap_f\gamma_2
\]

For the remaining term, since $\deg\gamma_2=j-1$, we have
\begin{align*}
(r\cap\alpha_1)\cap_f\gamma_2
&=f\bigl(r_0\alpha_1(r_1,\ldots,r_i)\bigr)
  \gamma_2(r_{i+1},\ldots,r_{i+j-1})\\
&\qquad\otimes f(r_{i+j})\otimes\cdots\otimes f(r_{n-1})\\
&=f(r_0)f\bigl(\alpha_1(r_1,\ldots,r_i)\bigr)
  \gamma_2(r_{i+1},\ldots,r_{i+j-1})\\
&\qquad\otimes f(r_{i+j})\otimes\cdots\otimes f(r_{n-1})\\
&=r\cap_f(f_*\alpha_1\cup\gamma_2)
\end{align*}
Here we used the multiplicativity of $f$ and
$f_*\alpha_1=f\circ\alpha_1$.
Consequently,
\begin{align*}
[(\theta\cap_{\mathrm{rel}}x)\cap_{\mathrm{rel}}y]_S
&=s\cap(\beta_1\cup\beta_2)
  -r\cap_f(\gamma_1\cup f^*\beta_2)
  -(-1)^i r\cap_f(f_*\alpha_1\cup\gamma_2)\\
&=s\cap(\beta_1\cup\beta_2)
  -r\cap_f\bigl(\gamma_1\cup f^*\beta_2
               +(-1)^i f_*\alpha_1\cup\gamma_2\bigr)\\
&=[\theta\cap_{\mathrm{rel}}(x\cup_{rel}y)]_S,
\end{align*}
by the definition of the relative cup product, together with the $R$-component calculation, this proves $(2)$.
\end{proof}

\begin{remark}\label{relcaprightmodule}
With the same notation as above, proposition~\ref{relcapcompat}(2) is the exactly the right module law:
\[
(\theta\cap_{\mathrm{rel}}x)\cap_{\mathrm{rel}}y
=\theta\cap_{\mathrm{rel}}(x\cup_{rel}y)
\]
Thus relative chains carry a right action of the cup algebra, with a cochain
of degree $i$ lowering the chain degree by $i$.
Fixing $x$, we can write this action on chain row vectors as:
\[
\theta\cap_{\mathrm{rel}}x:=\theta M_x,
\qquad
M_x=\begin{pmatrix}
(-1)^i(-\cap\alpha)&-(-\cap_f\gamma)\\
0&(-\cap\beta)
\end{pmatrix}
\]
Therefore the module law can be also written as:
\[
M_{x\cup_{rel}y}=M_xM_y
\]
\end{remark}

\begin{remark}\label{relcapdgmodule}
Proposition~\ref{relcapcompat}(1) takes the standard DG module form after adjusting the sign of the chain differential. Place $C_n(f)$ in cohomological degree $-n$ and set
\[
d_M|_{C_n(f)}:=(-1)^{n+1}b_{\mathrm{rel}}
\]
For $\theta\in C_n(f)$ and $x\in C^i(f)$, the chain $\theta\cap_{\mathrm{rel}}x$ has homological degree $n-i$ and hence cohomological degree $i-n$, so
\begin{align*}
d_M(\theta\cap_{\mathrm{rel}}x)
&=(-1)^{n-i+1}b_{\mathrm{rel}}(\theta\cap_{\mathrm{rel}}x)\\
&=(-1)^{n+1}\bigl((b_{\mathrm{rel}}\theta)\cap_{\mathrm{rel}}x
                 -\theta\cap_{\mathrm{rel}}dx\bigr)\\
&=(d_M\theta)\cap_{\mathrm{rel}}x
  +(-1)^n\theta\cap_{\mathrm{rel}}dx
\end{align*}
This is the graded Leibniz rule for a right DG module. Thus, with the differential $d_M$ on $\hh{\rts}$, the cap product is a morphism of complexes
\[
\hh{\rts}\otimes\hhc{\rts}\longrightarrow\hh{\rts}
\]
Together with Proposition~\ref{relcapcompat}(2), this makes
$(\hh{\rts},d_M)$ a right DG module over
$(\hhc{\rts},d,\cup_{\mathrm{rel}})$.

And the cap product induces a well-defined right action on homology:
\[
\op{HH}_n(f)\otimes\op{HH}^i(f)\longrightarrow\op{HH}_{n-i}(f),
\qquad [\theta]\otimes[x]\longmapsto[\theta\cap_{\mathrm{rel}}x]
\]
\end{remark}

\clearpage

\subsection{Relative BV Operator}

For a $d$-dimensional Calabi--Yau algebra $R$ with fundamental class $\theta$, the absolute BV operator is obtained by transporting the Connes operator through cap product duality. In degree $i$ the three maps are
\[
\op{HH}^i(R)\xrightarrow{\theta\cap-}\op{HH}_{d-i}(R)
\xrightarrow{B_R}\op{HH}_{d-i+1}(R)
\xrightarrow{(\theta\cap-)^{-1}}\op{HH}^{i-1}(R)
\]
The resulting operator squares to zero and generates the Gerstenhaber bracket \cite[Theorem~3.4.3(ii)]{ginzburg2007calabi}. For a morphism $f$ with a noncommutative orientation, Lemma~\ref{relativemixedcomplex} gives the relative mixed complex and Proposition~\ref{relativecycliclifting} characterizes the classes that lift to negative cyclic homology. Construction~\ref{relativebvtransfer} transports $(-1)^iB_{\mathrm{rel}}$ in degree $i$. This gives $\Delta_{\mathrm{rel}}^2=0$. A direct proof that $\Delta_{\mathrm{rel}}$ generates $[-,-]_{RG}$ for general $f$ is the question at the end of this subsection. Proposition~\ref{pq-bv-identity} verifies the identity for $\pq$ when $Q$ is finite and connected and is neither $A_1$ nor $A_2$.

By \cite[Theorem~4.1.7]{br23}, a noncommutative relative
orientation $\theta$ equips the relative Hochschild cochain complex with a framed $E_2$-algebra structure.Then by \cite[Theorem~4.5]{Get94}, the homology operad of the
framed little $2$-disks operad is the BV operad:
\[
H_*(fE_2;k)\cong\mathrm{BV}
\]
Consequently, the framed $E_2$-structure induces a BV-algebra
structure on $\op{HH}^{\bullet}(\rts)$, the goal of this subsection is to construct the BV operator $\Delta_{\text{rel}}$ on the $\op{HH}^{\bullet}(\rts)$.

\begin{definition}\label{relativebvdefinition}
A \textbf{BV algebra} is a triple $(A, \cdot, \Delta)$ consisting of:
\begin{enumerate}
    \item A graded commutative algebra $(A, \cdot)$.
    \item A linear operator $\Delta: A^\bullet \to A^{\bullet-1}$ satisfying two conditions:
    \begin{itemize}
        \item $\Delta^2 = 0$.
        \item  The failure of $\Delta$ from being a derivation defines a bracket $\{-, -\}$:
        \begin{equation} \label{bvid}
        \{a, b\} := (-1)^{|a|}\Delta(ab) - (-1)^{|a|}(\Delta a)b - a(\Delta b)
        \end{equation}
        This induced bracket $\{-, -\}$ must satisfy the Poisson identity (making $\textbf{A}$ a Gerstenhaber algebra).
    \end{itemize}
\end{enumerate}
\end{definition}

We need to construct the relative Connes operator on $\hh{\rts}$ first, later we will use it to construct the $\Delta_{\text{rel}}$:

\begin{kong}\label{ordinaryconnes}
The Connes operator is the explicit model for the $S^1$ action on Hochschild homology complex, for an algebra $R$, the Connes operator is defined as:
\[
B = (1 - t) s N :C_n(R) \to C_{n+1}(R)
\]

For a chain $a_0 \otimes \cdots \otimes a_n \in C_n(R)$, where 
\begin{align*}
    t(a_0 \otimes \cdots \otimes a_n) &= (-1)^n (a_n \otimes a_0 \otimes \cdots \otimes a_{n-1}) \\
    s(a_0 \otimes \cdots \otimes a_n) &= 1 \otimes a_0 \otimes \cdots \otimes a_n
\end{align*}

And $N=\text{id} + t + t^2 + \cdots + t^n$, this Connes operator satisfies two crucial properties:
\begin{itemize}
    \item $B^2 = 0$
    \item $bB + Bb = 0$
\end{itemize}

where we use $b$ to denote the Hochschild boundary here, we know $(\hh{R},b,B)$ is a mixed complex.
In the unnormalized Hochschild chain complex, these conventions give
\[
\begin{aligned}
B_R(z)
&=1\otimes z+z\otimes1,\\
B_R(x\otimes y)
&=1\otimes x\otimes y-1\otimes y\otimes x\\
&\qquad-y\otimes1\otimes x+x\otimes1\otimes y
\end{aligned}
\]
\end{kong}

\begin{definition}\label{relativeconnes}
    We define the induced Connes operator $B_{\text{rel}}$ on the $\hh{\rts}$ component-wise: 

\[
B_{\text{rel}} = \begin{pmatrix} -B_R & 0 \\ 0 & B_S \end{pmatrix}
\]

Where $B_R$ and $B_S$ are Connes operator on $\hh{R}$ and $\hh{S}$, we have 
$$  B_{\mathrm{rel}}:C_d(f)\ra c_{d+1}(f)$$ Where $B_{\text{rel}}(r, s) := \left( -B_R(r), B_S(s) \right)$, the relative Connes operator $B_{\text{rel}}$ also induces the operator on homology group, we define the induced operator $B_{\text{rel}}: \op{HH}_n(R \to S) \to \op{HH}_{n+1}(R \to S)$ by its action on a homology class $[z]$:
\[
B_{\text{rel}}([z]) := [B_{\text{rel}}(z)]
\]

it's easy to see $B_{\text{rel}}$ well-defined, it maps cycles to cycles and is independent of the choice of representative.

\end{definition}

We need to check $B_{\text{rel}}$ make $\hh{\rts}$ into a mixed complex, let $b_{\text{rel}}$ denote the induced differential on the cone $$b_{\text{rel}} \begin{pmatrix} r \\ s \end{pmatrix} = \begin{pmatrix} -b_R & 0 \\ -f_* & b_S \end{pmatrix} \begin{pmatrix} r \\ s \end{pmatrix} = \begin{pmatrix} -b_R(r) \\ b_S(s) - f_*(r) \end{pmatrix}$$

\begin{lemma}\label{relativemixedcomplex}
$(\hh{\rts}, b_{\text{rel}}, B_{\text{rel}})$ is a mixed complex.
\end{lemma}

\begin{proof}
 
We need now check that
$b_{\text{rel}} B_{\text{rel}}+B_{\text{rel}} b_{\text{rel}}=0$:
\begin{align*}
    b_{\text{rel}}(B_{\text{rel}}(r, s)) &= b_{\text{rel}}(-B_R r, B_S s) \\
    &= \left( -b_R(-B_R r), \quad b_S(B_S s) - f_*(-B_R r) \right) \\
    &= \left( b_R B_R r, \quad b_S B_S s + f_* B_R r \right)
\end{align*}
\begin{align*}
    B_{\text{rel}}(b_{\text{rel}}(r, s)) &= B_{\text{rel}}(-b_R r, b_S s - f_* r) \\
    &= \left( -B_R(-b_R r), \quad B_S(b_S s - f_* r) \right) \\
    &= \left( B_R b_R r, \quad B_S b_S s - B_S f_* r \right)
\end{align*}
Summing the two results:
\begin{itemize}
    \item First component: $b_R B_R r + B_R b_R r = 0$.
    \item Second component: $(b_S B_S s + B_S b_S s) + (f_* B_R r - B_S f_* r)$.
\end{itemize}

Since $f_*$ commutes with the operator $s$ and $t$, hence $f_* B_R =B_S f_* $, and $b_S B_S s + B_S b_S s=0$, we know the second component is also zero.
\end{proof}

\begin{kong}\label{relativeorientation}

Our next goal is to express circle invariant in the $\hh{\rts}$, since the homotopy fixed points are the homotopy limit over $BS^1$, and limits
commute with limits, and in a stable category, fiber sequences are also cofiber sequences, so
\[
\hcm{\rts}:= \hh{\rts}^{hS^1}
\simeq\operatorname{cofib}\bigl(
(\hh{R})^{hS^1}\xrightarrow{f_*}(\hh{S})^{hS^1}\bigr)
\]
By \cite[Theorem~2.1 and Lemma~2.2]{hoyois2015circle}, for $A=R,S$
there is a natural equivalence
\[
(\hh{A})^{hS^1}
\simeq\bigl(\hh{A}[[u]],b_A+uB_A\bigr),\qquad |u|=-2
\]
By naturality, the same construction applies to the mapping cone, giving
\[
\hcm{\rts}:=\bigl(\hh{f}\bigr)^{hS^1}
\simeq\bigl(\hh{f}[[u]],b_{\mathrm{rel}}+uB_{\mathrm{rel}}\bigr),\qquad |u|=-2
\]

Using the identification  
\[
(\hh{f}[[u]])_m=\prod_{j\geq0}C_{m+2j}(f)
\]

A chain $c_0 +u c_1 + u^2 c_2+.. \in (\hh{f}[[u]])_m$ can be written as $(c_0,c_1,c_2,\ldots)$. And any chain $c\in C_m(f)$ can be viewed as a constant power series $(c,0,0,\ldots)$. And we can express the differential of relative negative cyclic chain as:
\begin{equation}\label{necdiff}
    (b_{\mathrm{rel}}+uB_{\mathrm{rel}})(c_0,c_1,c_2,\ldots)
=
\bigl(
b_{\mathrm{rel}}c_0,\,
b_{\mathrm{rel}}c_1+B_{\mathrm{rel}}c_0,\,
b_{\mathrm{rel}}c_2+B_{\mathrm{rel}}c_1,\,
\ldots
\bigr)
\end{equation}

\end{kong}
\begin{definition}
Let $[\theta]\in\op{HH}_d(f)$.
A \textbf{negative cyclic lift} of $[\theta]$ is a formal power series
\[
\bar{\theta}
=\theta_0+u\theta_1+u^2\theta_2+\cdots
\in(\hh{f}[[u]])_d,
\qquad
\theta_i\in C_{d+2i}(f),\qquad |u|=-2,
\]
such that $\bar{\theta}$ is a negative cyclic cycle i.e $(b_{\mathrm{rel}}+uB_{\mathrm{rel}})\bar{\theta}=0$, and $
[\theta_0]=[\theta]\in \op{HH}_d(f)$. Its homology class $[\bar{\theta}]\in\op{HC}^{-}_d(f)$ maps to
$[\theta]$ under evaluation at $u=0$.
\end{definition}

\begin{proposition}\label{relativecycliclifting}
A class $[\theta]\in\op{HH}_d(f)$ lifts to $\op{HC}^{-}_d(f)$
if and only if the constant power series
 $B_{\mathrm{rel}}\theta $ is a negative cyclic boundary in $\hcm{f}$.
\end{proposition}
\begin{proof}

Let $\theta\in C_d(f)$ be a cycle representing $[\theta]$, suppose that $[\theta]$ admits a negative cyclic lift, up to boundary, we may assume the lift is:
\[
\bar{\theta}=\theta +u\theta_1+u^2\theta_2+\cdots,
\qquad \theta_i\in C_{d+2i}(f)
\]
To show $B_{\mathrm{rel}}\theta$ is a boundary, we need to find a chain $\alpha \in(\hh{f}[[u]])_{d+2}$ such that $(b_{\mathrm{rel}}+uB_{\mathrm{rel}})\alpha=B_{\mathrm{rel}}\theta$.
We claim that $$\alpha= -\left( \theta_1 + u \theta_2 + u^2 \theta_3+.. \right)=(-\theta_1, -\theta_2, -\theta_3,...)$$

is the desired chain, by the formula (\ref{necdiff}) we have:
\[
\begin{aligned}
(b_{\mathrm{rel}}+uB_{\mathrm{rel}})(-\theta_1, -\theta_2, -\theta_3,...)
&=-\bigl(
b_{\mathrm{rel}}\theta_1,\,
b_{\mathrm{rel}}\theta_2+B_{\mathrm{rel}}\theta_1,\,
b_{\mathrm{rel}}\theta_3+B_{\mathrm{rel}}\theta_2,\,
\ldots
\bigr) 
\end{aligned}
\]

Since $\bar{\theta}$ is a cycle i.e $(b_{\mathrm{rel}}+uB_{\mathrm{rel}})\bar{\theta}=0$, again by the formula (\ref{necdiff}) we have:
\[
b_{\mathrm{rel}}\theta_1+ B_{\mathrm{rel}}\theta=0,
\qquad
b_{\mathrm{rel}}\theta_{i+1}+B_{\mathrm{rel}}\theta_i=0
\quad(i\geq1)
\]

Thus we find $(b_{\mathrm{rel}}+uB_{\mathrm{rel}})(-\theta_1, -\theta_2, -\theta_3,...)= B_{\mathrm{rel}}\theta$

The converse is tautological, suppose that $B_{\mathrm{rel}}\theta=(b_{\mathrm{rel}}+uB_{\mathrm{rel}})\alpha$ is a negative cyclic boundary, write $\alpha=(\theta_1, \theta_2, \cdots)$
where each chains $\theta_i\in C_{d+2i}(f)$ for $i\geq1$. We can set $\theta_0=\theta$ and
$\bar{\theta}=\theta_0 -u\theta_1 -u^2\theta_2-\cdots =(\theta, -\theta_1, -\theta_2,\cdots)$.

It's easy to check $\bar{\theta}$ is a cycle:

\[
\begin{aligned}
(b_{\mathrm{rel}}+uB_{\mathrm{rel}})(\theta, -\theta_1, -\theta_2,\cdots)&=(b_{\mathrm{rel}}+uB_{\mathrm{rel}}) (\theta,0,0..)- u.(b_{\mathrm{rel}}+uB_{\mathrm{rel}})(\theta_1, \theta_2,..)\\
&=(0,B_{\mathrm{rel}}\theta,0,..)-(0,B_{\mathrm{rel}}\theta,0,..)=0
\end{aligned}
\]
Thus $\bar{\theta}$ is a negative cyclic cycle of degree $d$
with constant term $\theta$, and hence gives a lift of $[\theta]$.
\end{proof}

\begin{construction}\label{relativebvtransfer}
Given a noncommutative orientation class
$\theta\in\op{HC}^{-}_d(f)$, write $\theta$ also for its image
in $\op{HH}_d(f)$.
Define the degree $-1$ operator
\[
\Delta_{\mathrm{rel}}:
\op{HH}^i(f)\longrightarrow\op{HH}^{i-1}(f)
\]
by the commutative diagram
\begin{equation}\label{relativebvtransferformula}
\begin{tikzcd}[
  ampersand replacement=\&,
  column sep=large,
  row sep=large
]
\op{HH}^i(f)
  \arrow[r, "\Delta_{\mathrm{rel}}"]
  \arrow[d, "\theta\cap_{\mathrm{rel}}-"']
\& \op{HH}^{i-1}(f) \\
\op{HH}_{d-i}(f)
  \arrow[r, "(-1)^iB_{\mathrm{rel}}"']
\& \op{HH}_{d-i+1}(f)
  \arrow[u, "{(\theta\cap_{\mathrm{rel}}-)^{-1}}"']
\end{tikzcd}
\end{equation}
Thus
\[
\Delta_{\mathrm{rel}}x
=(-1)^i(\theta\cap_{\mathrm{rel}}-)^{-1}
B_{\mathrm{rel}}(\theta\cap_{\mathrm{rel}}x),
\qquad x\in\op{HH}^i(f)
\]

It's also useful to write the above as:

\begin{equation}\label{bve}
  (\theta\cap_{\mathrm{rel}}-) \Delta_{\mathrm{rel}}x
=(-1)^i B_{\mathrm{rel}}(\theta\cap_{\mathrm{rel}}x)
\end{equation}

To describe this construction explicitly, choose a cycle
$(r,s)$ representing the underlying Hochschild class of
$\theta$, and let
$x=[(\alpha,\beta,\gamma)]\in\op{HH}^i(f)$.
By the relative cap formula,
\[
\theta\cap_{\mathrm{rel}}x
=
\bigl[
\bigl(
(-1)^i r\cap\alpha,\,
s\cap\beta-r\cap_f\gamma
\bigr)
\bigr]
\]
Since $B_{\mathrm{rel}}(r,s)=(-B_Rr,B_Ss)$, we obtain
\begin{align*}
(-1)^i B_{\mathrm{rel}}
(\theta\cap_{\mathrm{rel}}x)
&=
(-1)^i
\bigl[
\bigl(
(-1)^{i+1}B_R(r\cap\alpha),\,
B_S(s\cap\beta-r\cap_f\gamma)
\bigr)
\bigr]\\
&=
\bigl[
\bigl(
-B_R(r\cap\alpha),\,
(-1)^i B_S(s\cap\beta-r\cap_f\gamma)
\bigr)
\bigr]
\end{align*}
Consequently,
\[
\Delta_{\mathrm{rel}}[(\alpha,\beta,\gamma)]
=
(\theta\cap_{\mathrm{rel}}-)^{-1}
\bigl[
\bigl(
-B_R(r\cap\alpha),\,
(-1)^i B_S(s\cap\beta-r\cap_f\gamma)
\bigr)
\bigr],
\]
where the inverse is taken in degree $i-1$.
All three maps in the construction are defined on homology
or cohomology, so the result is independent of the chosen
representatives. Moreover,
$\Delta_{\mathrm{rel}}^2=0$ follows from
$B_{\mathrm{rel}}^2=0$.
\end{construction}
\begin{remark}
In this construction, the circle action on relative Hochschild
chains is transported through the orientation equivalence to
relative Hochschild cohomology. This explains the origin of
the expected BV operator. However, directly verifying that $\Delta_{\mathrm{rel}}$
generates the relative Gerstenhaber bracket is hard, we have the following question:
\end{remark}

\begin{question}
How to give a proof of BV identity \eqref{bvid} for $\Delta_{\mathrm{rel}}$ ?
\end{question}

For the preprojective algebra morphism $\pq$ case, Proposition~\ref{pq-bv-identity} verifies directly that $\Delta_{\mathrm{rel}}$ generates the relative Gerstenhaber bracket.

\clearpage
\section{Preprojective Algebra Morphism}\label{sectionpreprojective}
In this section we compute the relative Hochschild cohomology of the preprojective algebra morphism $\pq$ for a finite connected quiver $Q$ other than $A_1$ or $A_2$. We describe the Lie bracket on $\hhoc{\pq}$ in terms of the necklace Lie algebra $\nq$, compute the relative cup and cap products, and show that the BV operator generates the relative Gerstenhaber bracket.

\subsection{Preprojective Algebra Morphism}

\begin{kong}
    
Preprojective algebra is an important object in the study of representation theory, it has applications to quiver varieties \cite{Nakajima1994}, quantum groups \cite{Lusztig1991}, cluster algebras \cite{GeissLeclercSchroer2006}, and the deformation theory of Kleinian singularities \cite{CrawleyBoeveyHolland1998}. Our definition of preprojective algebra morphism can be regarded as a relative version for that, let's review the definition to fix the notation.

Let $Q=(Q_0,Q_1)$ be a finite quiver, and the double quiver $\overline Q$ is obtained by adjoining an arrow $a^*:t(a)\to s(a)$ for each $a\in Q_1$, the triple quiver $\widetilde Q$ is obtained from $\overline Q$ by adjoining
a loop $h_i:i\to i$ at each vertex. Write $e_i$ for the vertex idempotents, and denote the \textbf{preprojective elements} as:
\[
\mu=\sum_{a\in Q_1}[a,a^*]
\]
And $\mu_i=e_i\mu e_i$ denotes the preprojective element at vertex $i$.
\end{kong}

\begin{definition}\label{preprojectivealgebras} 
\begin{enumerate}
\item The \textbf{preprojective algebra} of $Q$ is
\[
\Pi(Q):=\kq/(\mu),
\]
path algebra $\kq$ quotient the two-sided ideal generated by
the preprojective elements.

\item The \textbf{derived preprojective algebra} of $Q$ is the
differential graded path algebra
\[
\Pi^{\mathrm{der}}(Q):=(k\widetilde Q,d),\qquad
 d(a)=d(a^*)=0,\qquad d(h_i)=\mu_i
\]

Where the arrows have the cohomological degrees $|a|=|a^*|=0$ and $|h_i|=-1$, it extends to all paths by the graded Leibniz rule
$d(xy)=d(x)y+(-1)^{|x|}x\,d(y)$.
This is the dg model in
\cite[equation~(20)]{davisonpurity}. Its degree-zero cohomology
is the ordinary preprojective algebra:
\[
H^0\bigl(\Pi^{\mathrm{der}}(Q)\bigr)\cong\Pi(Q)
\]
\end{enumerate}
\end{definition}

\begin{definition}\label{preprojectivemorphism}
For a finite quiver $Q$, the \textbf{preprojective algebra morphism} is the $kQ_0$-algebra morphism
\[
\pq:\prod_{i\in Q_0}k[t_i]\longrightarrow\kq,
\qquad e_i\longmapsto e_i,\qquad t_i\longmapsto\mu_i
\]
\end{definition}

\begin{example}
Suppose that $Q$ has one vertex and $n$ loops $a_1,\ldots,a_n$.

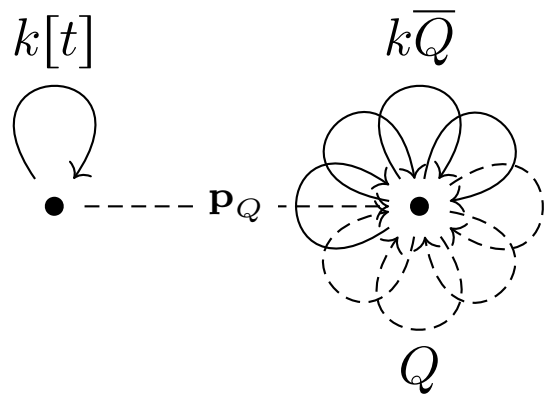
\[\begin{tikzcd}[ampersand replacement=\&,cramped]
{k[t]} \&\& {\kq} \\
	{\bullet } \&\& \bullet \\
	 \&\& {Q}
	\arrow[from=2-1, to=2-1, loop, in=55, out=125, distance=10mm]
	\arrow["\textbf{p}_Q"{description}, dashed, from=2-1, to=2-3]
	\arrow[from=2-3, to=2-3, loop, in=55, out=125, distance=10mm]
	\arrow[from=2-3, to=2-3, loop, in=10, out=80, distance=10mm]
	\arrow[from=2-3, to=2-3, loop, in=145, out=215, distance=10mm]
	\arrow[from=2-3, to=2-3, loop, in=100, out=170, distance=10mm]
	\arrow[dashed, from=2-3, to=2-3, loop, in=190, out=260, distance=10mm]
	\arrow[dashed, from=2-3, to=2-3, loop, in=235, out=305, distance=10mm]
	\arrow[dashed, from=2-3, to=2-3, loop, in=280, out=350, distance=10mm]
	\arrow[dashed, from=2-3, to=2-3, loop, in=325, out=35, distance=10mm]
\end{tikzcd}\]

In this case $\kq$ is the free algebra on $2n$ generators and $\pq$ is given by
\[
\begin{aligned}
\pq:k[t]&\longrightarrow k\langle a_1,\ldots,a_n,a_1^*,\ldots,a_n^*\rangle\\
t&\longmapsto\sum_{i=1}^n[a_i,a_i^*]
\end{aligned}
\]
\end{example}

\begin{remark}\label{preprojectivepushout}
The relation between preprojective algebra and preprojective algebra morphism is encoded in the following pushout diagram:
\[
\begin{tikzcd}[ampersand replacement=\&,column sep=large,row sep=large]
{\displaystyle\prod_{i\in Q_0}k[t_i]} \& k\overline Q \\
\prod_{i\in Q_0}k.e_i \& \Pi(Q)
\arrow["\textbf{p}_Q",from=1-1,to=1-2]
\arrow[" t_i \mapsto 0 ",from=1-1,to=2-1]
\arrow[from=1-2,to=2-2]
\arrow[from=2-1,to=2-2]
\end{tikzcd}
\]

The preprojective algebra morphism records the defining relations of the preprojective algebra, taking its pushout along evaluation at zero imposes these relations, thus we know by the universal property this pushout recovers \(\Pi(Q)\), evaluation at other parameters similarly yields the deformed preprojective algebras. 

Moreover the derived pushout of the diagram is isomorphic to the
derived preprojective algebra $\Pi^{\mathrm{der}}(Q)$, to see the above isomorphism, following the computation in \cite[Section~5.3.2]{quimod}, for each $i\in Q_0$, we resolve $ke_i$ as a dg algebra under $k[t_i]$ by the semi-free dg algebra
$\bigl(k\langle t_i,h_i\rangle,d\bigr)$, where the degree and the differential is given by $|t_i|=0 $ $ |h_i|=-1$ and $
d(t_i)=0$, $d(h_i)=t_i$, then taking the product, we get a resolution of $\prod_{i\in Q_0}k.e_i$ by $\prod_{i\in Q_0}k\langle t_i,h_i\rangle$, then we compute the following ordinary pushout:
\[
\begin{tikzcd}[ampersand replacement=\&,column sep=large,row sep=huge]
{\displaystyle\prod_{i\in Q_0}k[t_i]} \& \kq \\
{\displaystyle\prod_{i\in Q_0} k\langle t_i,h_i\rangle}
\& {(k\widetilde Q,d)=\Pi^{\mathrm{der}}(Q)}
\arrow["\pq", "{t_i\mapsto\mu_i}"',from=1-1,to=1-2]
\arrow["{t_i\mapsto t_i}"',from=1-1,to=2-1]
\arrow["i",from=1-2,to=2-2]
\arrow["j",from=2-1,to=2-2]
\end{tikzcd}
\]
All maps preserve the vertex idempotents, and $i$ sends each
arrow $a,a^*$ to the same arrow in $\widetilde Q$.
The pushout identifies $j(t_i)=i(\mu_i)$, hence in its
bottom-right dg algebra,
\[
d\bigl(j(h_i)\bigr)=j\bigl(d(h_i)\bigr)=j(t_i)=i(\mu_i)
\]

This is $d(h_i)=\mu_i$, which is exactly the differential in Definition~\ref{preprojectivealgebras}. Combing all these generators and relations, we find the pushout is exactly $\Pi^{\mathrm{der}}(Q)$.
\end{remark}

When $Q$ is connected and non-Dynkin, the preprojective algebra $\Pi(Q)$ carries a $2$-Calabi--Yau structure, this has a relative analogue for arbitrary finite quivers:

\begin{lemma}\label{preprojectiveinjectivityandcenter}
Let $Q$ be a finite quiver:
\begin{enumerate}
\item The preprojective algebra morphism $\textbf{p}_Q$ carries a relative $2$-Calabi--Yau structure.
\item The morphism $\pq$ is injective if and only if $Q$ has no
isolated vertices.
\end{enumerate}
\end{lemma}
\begin{proof}
For (1), the preprojective algebra morphism $\pq$ is the relative $2$-Calabi--Yau completion of the vertex algebra inclusion $\prod_{i\in Q_0}ke_i\to kQ$ by \cite[Proposition~5.38]{quimod}, from the general theorem of relative Calabi-Yau completion \cite[Theorem~7.1]{rcyc}, $\pq$ carries a relative $2$-Calabi--Yau structure.

For (2), if $i$ is an isolated vertex, then $\mu_i=0$ and the
nonzero element $t_i$ lies in the kernel of $\pq$.
Conversely, suppose that $Q$ has no isolated vertices. For each $i$ choose an arrow $b\in\overline Q_1$ ending at $i$, with $(a^*)^*=a$. The path $bb^*$ occurs in $\mu_i$ with coefficient $\pm1$, so $(bb^*)^m$ occurs in $\mu_i^m$ with coefficient $\pm1$ for every $m\geq1$. Thus $e_i,\mu_i,\mu_i^2,\ldots$ are nonzero and have distinct lengths. It follows that $k[t_i]\to e_i(\kq)e_i$ is injective. Since the vertex idempotents are orthogonal, $\pq$ is injective.
\end{proof}

We next compute the intersection of $\operatorname{Im}(\pq)$ with the commutator space. For connected quivers which are neither Dynkin nor extended Dynkin, this follows from \cite[Corollary~8.6.2(i)]{CrawleyBoeveyEtingofGinzburg2007}. The following direct argument applies to every finite connected quiver other than $A_2$.

\begin{proposition}\label{preprojectivecommutatorintersection}
Let $Q$ be a finite connected quiver whose underlying graph
is not $A_2$. Then
\[
\operatorname{Im}(\pq)\cap[\kq,\kq]=k\mu
\]
Here $[\kq,\kq]$ denotes the $k$-linear span of commutators.
\end{proposition}
\begin{proof}
If $Q=A_1$, then $\kq=k$ and $\mu=0$. Assume henceforth that $Q\neq A_1$. Since $\operatorname{Im}(\pq)=\bigoplus_{i\in Q_0}k[\mu_i]$, we may write
\[
x=\sum_{i\in Q_0}P_i(\mu_i)
=\sum_{m\geq0}\sum_{i\in Q_0}c_{i,m}\mu_i^m,
\qquad \mu_i^0=e_i
\]
Suppose that $x\in[\kq,\kq]$. In the cyclic quotient $\kq/[\kq,\kq]$, we have $[x]=0$. Comparing path lengths gives $c_{i,0}=0$ for every $i$ and
\begin{equation}\label{cf}
\sum_{i\in Q_0}c_{i,m}[\mu_i^m]=0
\qquad(m\geq1)
\end{equation}
For an arrow $a:j\to i$ with $i\neq j$, the two paths $(aa^*)^m$ and $(a^*a)^m$ represent the same necklace. They occur in $\mu_i^m$ and $\mu_j^m$ with coefficients $1$ and $(-1)^m$, respectively. Comparing the coefficient of this necklace in \eqref{cf} gives
\[
c_{i,m}+(-1)^m c_{j,m}=0
\]
By connectedness, all $c_{i,1}$ have a common value $\lambda$. For each $m\geq2$, it suffices to show that $c_{i,m}=0$ at one vertex.

Fix $m\geq2$. We choose two distinct arrows $b,c\in\overline Q_1$ ending at the same vertex $i$. If $Q$ has a loop $a$ at $i$, take $b=a$ and $c=a^*$. Otherwise, since $Q$ is connected and is neither $A_1$ nor $A_2$, some vertex is incident to two distinct edges. Take the arrows on these edges pointing towards that vertex. Writing $j=s(b)$ and $\ell=s(c)$, we obtain

\[
j \underset{b^*}{\overset{b}{\rightleftarrows}}
\boldsymbol{i}
\underset{c}{\overset{c^*}{\rightleftarrows}} \ell
\]

The paths from $i$ through $j$ and $\ell$ and back to $i$ are $bb^*$ and $cc^*$, respectively. The vertices $j$ and $\ell$ may coincide. In the loop case the two paths are $aa^*$ and $a^*a$.

Let $\varepsilon_b,\varepsilon_c\in\{1,-1\}$ be the coefficients of these paths in $\mu_i$, and let $R_i$ be the sum of the remaining terms. Then
\[
\mu_i^m=(\varepsilon_b bb^*+\varepsilon_c cc^*+R_i)^m
\]
Taking $bb^*$ from $m-1$ factors and $cc^*$ from the remaining factor gives the necklace
\[
[w_i]=[(bb^*)^{m-1}cc^*]
\]

The $m$ paths
\[
(bb^*)^r(cc^*)(bb^*)^{m-1-r},
\qquad 0\leq r<m,
\]
are distinct because the unique block $cc^*$ occupies a different position in each word. Moving the first $r$ blocks to the end gives the same word $cc^*(bb^*)^{m-1}$ in every case, so all $m$ paths represent $[w_i]$. Each has coefficient
$\varepsilon_b^{m-1}\varepsilon_c$ in $\mu_i^m$. These paths are precisely the even cyclic rotations of $w_i$, all based at $i$. An odd cyclic rotation, when divided
into blocks of length two, contains $b^*c$ or $c^*b$.
Since $b\neq c$, such a block is not an arrow followed
by its reverse, so this rotation cannot occur in the
expansion of any $\mu_j^m$. 

Therefore, the coefficient of this necklace in $[\mu_i^m]$
is $m\varepsilon_b^{m-1}\varepsilon_c$, and its coefficient
in $[\mu_j^m]$ is zero for $j\neq i$.
Comparing its coefficient in
$\sum_j c_{j,m}[\mu_j^m]=0$ gives
\[
m\varepsilon_b^{m-1}\varepsilon_c\,c_{i,m}=0
\]
Since $k$ has characteristic zero, $c_{i,m}=0$. The relation above now gives $c_{j,m}=0$ for every vertex $j$. Hence
\[
x=\lambda\sum_{i\in Q_0}\mu_i=\lambda\mu
\]
Conversely, $\mu=\pq((t_i)_{i\in Q_0})=\sum_{a\in Q_1}[a,a^*]$ belongs to the intersection.
\end{proof}

\begin{remark}\label{singleedgeintersection}
For $Q=A_2$, each vertex has only one path of length two returning to it, so the choice of $b,c$ in Proposition~\ref{preprojectivecommutatorintersection} is impossible. Write $a:j\to i$ for the unique arrow. Then $\mu_i=aa^*$ and $\mu_j=-a^*a$. Since $(aa^*)^m$ and $(a^*a)^m$ are cyclic rotations of one another, we obtain only $c_{i,m}+(-1)^m c_{j,m}=0$. For instance, when $m=2$ we have
\[
\mu_i^2-\mu_j^2=(aa^*)^2-(a^*a)^2=[aa^*a,a^*]
\]
This element belongs to $\operatorname{Im}(\pq)\cap[\kq,\kq]$. It is nonzero because the two paths are based at different vertices. It has length four, whereas $\mu$ has length two, so it does not belong to $k\mu$. Thus $\mu_i^2-\mu_j^2$ gives the strict inclusion
\[
k\mu\subsetneq\operatorname{Im}(\pq)\cap[\kq,\kq]
\]
Lemma~\ref{atwocommutatorintersection} computes the full intersection for $Q=A_2$.
\end{remark}

\subsection{Automorphism Group and Necklace Lie Algebra}\label{automorphismsandnecklaces}

By the relative $2$-Calabi--Yau duality recalled in Remark~\ref{smallderivations}, we can compute $\hhc{\pq}$ using the small complex in Proposition~\ref{smodel}. However, this computation yields groups whose structure is hard to understand. Since we also interested in the automorphism group and its structure, we will use the long exact sequence established earlier to compute $\hhc{\pq}$. We begin with the following result on the automorphism group:

\begin{proposition}\label{autktt}
Let $Q$ be a connected quiver that is neither $A_1$ nor $A_2$, we have
\[
\operatorname{Aut}_{\varepsilon}(\pq)
\xrightarrow{\sim}
\left\{
\delta\in\hzc{\der{\kq}}
\ \middle|\ 
\delta(\mu_i)=\lambda\mu_i \quad\text{for some }\lambda\in k \right\}
\]
\end{proposition}
\begin{proof}
For any non-$A_1$ connected quiver $Q$, it has no isolated vertices, hence $\pq$ is injective by Lemma~\ref{preprojectiveinjectivityandcenter}(2).
Proposition~\ref{finjective1} therefore gives
\[
\operatorname{Aut}_{\varepsilon}(\pq)
\cong
\left\{
\delta\in\hzc{\der{\kq}}
\ \middle|\
\delta\bigl(\operatorname{Im}(\pq)\bigr)
\subseteq\operatorname{Im}(\pq)
\right\}
\]

Thus for $\delta \in \operatorname{Aut}_{\varepsilon}(\pq)$, we have $\delta(\mu) \in \operatorname{Im}(\mathbf p_Q)$. On the other hand, we know $\mu =\sum_{a\in Q_1}[a,a^*]$,
the Leibniz rule gives
\[
\begin{aligned}
\delta(\mu) =\sum_{a\in Q_1}
\bigl([\delta(a),a^*]+[a,\delta(a^*)]\bigr)
\in[\kq,\kq]
\end{aligned}
\]

Thus we have:
\[
    \delta(\mu) \in [\kq,\kq] \cap \operatorname{Im}(\mathbf p_Q)
\]

Since $Q\neq A_2$, Proposition~\ref{preprojectivecommutatorintersection}
gives $\delta(\mu)=\lambda\mu$ for some $\lambda\in k$.

To pass from $\mu$ to $\mu_i=e_i\mu e_i$, write $(\alpha,\delta)$
for the compatible pair of derivations from Proposition~\ref{autderivationpairs},
so that $\delta\circ\pq=\pq\circ\alpha$.
For any quiver, the source $R=\prod_{j\in Q_0}k[t_j]$ is commutative.
Thus $\alpha(e_i)=\alpha(e_i^2)=2e_i\alpha(e_i)$.
Multiplying by $e_i$ gives $e_i\alpha(e_i)=0$, hence $\alpha(e_i)=0$.
Since $\pq(e_i)=e_i$, we obtain
\[
\delta(e_i)=\delta(\pq(e_i))=\pq(\alpha(e_i))=0
\qquad (i\in Q_0)
\]
The Leibniz rule now gives $\delta(\mu_i)=e_i\delta(\mu)e_i=\lambda\mu_i$
for every $i\in Q_0$.
\end{proof}

Since $\mu\neq0$, the common scalar $\lambda$ in Proposition~\ref{autktt} is unique. We therefore have a linear map
\[
\chi:\aut{\pq}\longrightarrow k,\qquad \delta\longmapsto\lambda
\]
To split $\chi$, consider the $kQ_0$-derivation $\delta_E$ of $\kq$ given by
\[
\delta_E(e_i)=0\quad(i\in Q_0),\qquad \delta_E(q)=\frac12q\quad(q\in\overline Q_1)
\]

\begin{lemma}\label{automorphismsplitting}
Let $Q$ be a finite connected quiver other than $A_1$ or $A_2$. The sequence
\begin{equation*}\tag{\ref*{automorphismsplitting}a}\label{spseq}
0\longrightarrow\operatorname{Ker}(\chi)
\longrightarrow\aut{\pq}\xrightarrow{\chi}k\longrightarrow0
\end{equation*}
is a split short exact sequence of Lie algebras with section $\lambda\mapsto\lambda\delta_E$. In particular,
\[
\aut{\pq}\cong\operatorname{Ker}(\chi)\rtimes k,
\qquad
\operatorname{Ker}(\chi)=
\bigl\{\delta\in\operatorname{Der}_{kQ_0}(\kq)\mid\delta(\mu)=0\bigr\}
\]
where $1\in k$ acts on $\operatorname{Ker}(\chi)$ by $[\delta_E,-]$.
\end{lemma}

\begin{proof}
By Lemma~\ref{infinitesimalautomorphismslie}, the bracket on $\aut{\pq}$ is the commutator. For $\delta_1,\delta_2\in\aut{\pq}$ with $\chi(\delta_j)=\lambda_j$, we have
\[
[\delta_1,\delta_2](\mu)=(\lambda_2\lambda_1-\lambda_1\lambda_2)\mu=0
\]
Thus $\chi$ is a Lie algebra homomorphism to the abelian Lie algebra $k$. Since each $\mu_i$ is homogeneous of length two, $\delta_E(\mu_i)=\mu_i$. Hence $\chi(\delta_E)=1$, and $\lambda\mapsto\lambda\delta_E$ is a Lie algebra section. Every $\delta\in\aut{\pq}$ therefore decomposes uniquely as
\[
\delta=\bigl(\delta-\chi(\delta)\delta_E\bigr)+\chi(\delta)\delta_E
\]
with the first summand in $\operatorname{Ker}(\chi)$. This gives the stated semidirect product.

By the proof of Proposition~\ref{autktt}, every $\delta\in\operatorname{Ker}(\chi)$ annihilates the vertex idempotents and $\mu$. Conversely, if a $kQ_0$-derivation $\delta$ annihilates $\mu$, then $\delta(\mu_i)=e_i\delta(\mu)e_i=0$ for every $i$. Thus $\delta$ preserves $\operatorname{Im}(\pq)$ and belongs to $\operatorname{Ker}(\chi)$.
\end{proof}

It remains to identify the Lie algebra $\operatorname{Ker}(\chi)$ and to compute the action of $\delta_E$ on it. Both questions admit explicit answers in terms of the necklace Lie algebra of $Q$.

The necklace Lie algebra originates in Kontsevich's formal noncommutative
symplectic geometry \cite{kontsevich1993formal}.
Its quiver version was developed by Ginzburg \cite{ginzburg2001noncommutative} and
Bocklandt--Le Bruyn \cite{bl}, connecting cyclic words
with symplectic derivations and the geometry of quiver varieties.

\begin{definition}
Let $Q$ be a finite quiver, the \textbf{necklace Lie algebra} of $Q$ is
\[
\nq:=\kq/[\kq,\kq],
\]
whose elements are linear combinations of closed paths modulo cyclic
rotation, equipped with the bracket
\begin{equation*}\label{neck}
[u,v]_{\nq}
=
\sum_{a\in Q_1}
\left(
\frac{\partial u}{\partial a}_{cyc}
\frac{\partial v}{\partial a^*}_{cyc}
-
\frac{\partial u}{\partial a^*}_{cyc}
\frac{\partial v}{\partial a}_{cyc}
\right)
\pmod{[\kq,\kq]}
\end{equation*}
Here, for a closed path $w=w_1\cdots w_m$ and an arrow
$q\in\overline Q_1$, the \textbf{cyclic derivative} is
\[
\frac{\partial w}{\partial q}_{cyc}
:=
\sum_{\substack{1\le r\le m\\w_r=q}}
w_{r+1}\cdots w_mw_1\cdots w_{r-1},
\]
with empty paths interpreted as the corresponding vertex idempotents
and $\frac{\partial e_i}{\partial q}_{cyc}=0$.
This bracket defines a Lie algebra structure.
See \cite[Section~6.4]{vandenbergh2008double}. And the quotient
\[
\overline{\nq}
:=
\nq\Big/\bigoplus_{i\in Q_0}k[e_i]
\]
is called the \textbf{reduced necklace Lie algebra}, where the necklace bracket induces a quotient Lie bracket $[-,-]_{\overline{\nq}}$, computed by taking the bracket of necklace in $\nq$ and then passing to $\overline{\nq}$. For a quiver with one vertex, this reduces to $\overline{\nq}=\nq/k$.
\end{definition}

\begin{example}
Suppose $a\in Q_1$ is a loop. Take $u=[a^2]$ and $v=[(a^*)^2]$ in $\nq$. Then
\[
\frac{\partial u}{\partial a}_{\mathrm{cyc}}=2a,
\qquad \frac{\partial v}{\partial a^*}_{\mathrm{cyc}}=2a^*,
\qquad \frac{\partial u}{\partial a^*}_{\mathrm{cyc}}
=\frac{\partial v}{\partial a}_{\mathrm{cyc}}=0
\]
We multiply the cyclic derivatives in $\kq$ and then take the necklace class. Thus
\[
[u,v]_{\nq}=(2a)(2a^*)-0=4aa^*\pmod{[\kq,\kq]}
\]
\end{example}

We have $\hhz{\kq}=\nq$, and the small resolution in Appendix~\ref{appendixx} gives $\op{HH}_i(\kq)=0$ for $i\geq2$. To see how $\hho{\kq}$ enters the computation of $\operatorname{Ker}(\chi)$, recall that $\delta(\mu)$ is a sum of commutators. Since the Hochschild boundary sends $p\otimes q$ to $[p,q]$, we can express $\delta(\mu)=0$ as the condition that a Hochschild $1$-chain is a cycle. We first describe $\hho{\kq}$ in terms of necklaces. See also \cite[Section~6.1]{keller2011deformed}.

\begin{lemma}\label{hhonenq}
For every finite quiver $Q$, there is an isomorphism of $k$-modules
\[
\hho{\kq}\cong\overline{\nq}
\]
\end{lemma}

\begin{proof}
By \ref{small}, the small Hochschild chain complex of $\kq$ is
\[
\kq\otimes_{(kQ_0)^e}k\overline Q_1
\xrightarrow{\ b\ }\bigoplus_{i\in Q_0}e_i(\kq)e_i,
\qquad b(p\otimes a)=pa-ap
\]
Fix a total path length $m\geq1$. Multiplication $p\otimes a\mapsto pa$ identifies the length-$m$ part of the degree-one term with the space spanned by closed paths of length $m$. Indeed, each such word can be written uniquely as $pa$ by separating its rightmost arrow.

Let $\tau(pa)=ap$ be cyclic rotation. Under this identification $b=1-\tau$, so $\hho{\kq}$ consists in length $m$ of the invariants under $\tau$, whereas $\overline{\nq}$ consists of the coinvariants. The sum $1+\tau+\cdots+\tau^{m-1}$ sends a necklace to an invariant. Explicitly, the two maps are
\[
\begin{aligned}
\overline{\nq}&\longrightarrow\ker b\\
[q_1\cdots q_m]&\longmapsto
\sum_{r=1}^{m}(q_{r+1}\cdots q_mq_1\cdots q_{r-1})\otimes q_r
\end{aligned}
\]
and
\[
\begin{aligned}
\ker b&\longrightarrow\overline{\nq}\\
\sum_{p,a}\lambda_{p,a}\,p\otimes a
&\longmapsto\frac{1}{m}\sum_{p,a}\lambda_{p,a}[pa]
\end{aligned}
\]
On an invariant, all $m$ rotations give the same vector. In the cyclic quotient, they all give the same class. Thus the factor $1/m$ makes the two maps inverse, even when some rotations coincide. Taking the direct sum over $m\geq1$ proves the lemma.
\end{proof}

\begin{definition}\label{explicitnecklaceaut}
Let $Q$ be a finite quiver.
\begin{enumerate}
\item For $\delta\in\operatorname{Der}_{kQ_0}(\kq)$, we define the \textbf{Hochschild $1$-chain associated to $\delta$} in the small complex of Lemma~\ref{hhonenq} by
\begin{equation*}\tag{\ref*{explicitnecklaceaut}a}\label{necklacechain}
w(\delta)=\sum_{a\in Q_1}
\bigl(\delta(a^*)\otimes a-\delta(a)\otimes a^*\bigr)
\end{equation*}
\item For $u\in\nq$, the \textbf{necklace derivation} $X_u$ is the $kQ_0$-derivation of $\kq$ determined by
\begin{equation*}\tag{\ref*{explicitnecklaceaut}b}\label{xu}
X_u(a)=-\frac{\partial u}{\partial a^*}_{\mathrm{cyc}},
\qquad
X_u(a^*)=\frac{\partial u}{\partial a}_{\mathrm{cyc}},
\qquad a\in Q_1
\end{equation*}
Since the cyclic derivatives of the vertex classes vanish, $X_u$ depends only on the image of $u$ in $\overline{\nq}=\nq/kQ_0$.
\end{enumerate}
The cyclic derivatives in \eqref{xu} take values in $\kq$. For example, if $abac$ is a closed path with $a,b,c$ distinct arrows, then
\[
\frac{\partial(abac)}{\partial a}_{\mathrm{cyc}}=bac+cab
\]
Here $bac$ and $cab$ are distinct paths in $\kq$.
\end{definition}

\begin{proposition}\label{necklacecorrespondence}
Let $Q$ be a finite connected quiver other than $A_1$ or $A_2$. The maps in Definition~\ref{explicitnecklaceaut} induce mutually inverse isomorphisms of Lie algebras
\[
\begin{tikzcd}[column sep=huge]
\operatorname{Ker}(\chi)
\arrow[r,shift left=.65ex,"{w(-)}"]
& \overline{\nq} \arrow[l,shift left=.65ex,"{X_{(-)}}"]
\end{tikzcd}
\]
\end{proposition}

\begin{proof}
\noindent\textbf{Step 1.} We express the condition $\delta(\mu)=0$ in terms of the Hochschild boundary $b$ of Lemma~\ref{hhonenq}. We claim that the following diagram commutes and that $w(-)$ is an isomorphism of $k$-modules
\[
\begin{tikzcd}[column sep=large,row sep=large]
\operatorname{Der}_{kQ_0}(\kq)
\arrow[r,"{w(-)}","\sim"'] \arrow[d,"{\delta\mapsto-\delta(\mu)}"']
& \kq\otimes_{(kQ_0)^e}k\overline Q_1 \arrow[d,"b"] \\
\displaystyle\bigoplus_{i\in Q_0}e_i(\kq)e_i \arrow[r,equal]
& \displaystyle\bigoplus_{i\in Q_0}e_i(\kq)e_i
\end{tikzcd}
\]
By the decomposition in Lemma~\ref{hhonenq}, every $1$-chain has a unique expression
\[
\sum_{a\in Q_1}\bigl(p_a\otimes a+q_a\otimes a^*\bigr)
\]
For $a:i\to j$, we have $p_a\in e_i(\kq)e_j$ and $q_a\in e_j(\kq)e_i$. Thus the assignments
\[
\delta(a^*)=p_a,\qquad \delta(a)=-q_a
\]
respect the endpoints of the arrows and extend uniquely by the Leibniz rule to a $kQ_0$-derivation $\delta$ of $\kq$. By \eqref{necklacechain}, $w(\delta)$ is the given $1$-chain. This proves that $w(-)$ is bijective.

To check commutativity, we use $b(p\otimes q)=pq-qp$ and the Leibniz rule to obtain
\[
\begin{aligned}
b(w(\delta))
&=\sum_{a\in Q_1}\bigl([\delta(a^*),a]-[\delta(a),a^*]\bigr)\\
&=-\sum_{a\in Q_1}\delta([a,a^*])=-\delta(\mu)
\end{aligned}
\]
Thus $w(\delta)$ is a cycle if and only if $\delta(\mu)=0$.

\smallskip
\noindent\textbf{Step 2.} We take the kernels of the two vertical maps. By Lemma~\ref{automorphismsplitting}, the kernel on the left is $\operatorname{Ker}(\chi)$. On the right, $\ker b=\hho{\kq}$ since the small complex has no term in degree $2$. Applying Lemma~\ref{hhonenq} gives
\[
\operatorname{Ker}(\chi)
\xrightarrow[\sim]{w(-)}\ker b=\hho{\kq}\cong\overline{\nq}
\]
We also write $w(\delta)$ for the resulting \textbf{necklace of the derivation} $\delta$. If the chain $w(\delta)$ is homogeneous of total path length $m\geq 1$, Lemma~\ref{hhonenq} gives
\begin{equation*}\tag{\ref*{necklacecorrespondence}a}\label{explicitnecklacecycle}
w(\delta)=\frac{1}{m}\sum_{a\in Q_1}
\bigl(\delta(a^*)a-\delta(a)a^*\bigr)
\quad\text{in }\overline{\nq}
\end{equation*}
To identify the inverse, recall that Lemma~\ref{hhonenq} sends a reduced necklace $u\in\overline{\nq}$ to the cycle
\[
\sum_{a\in Q_1}\left(
\frac{\partial u}{\partial a}_{\mathrm{cyc}}\otimes a
+\frac{\partial u}{\partial a^*}_{\mathrm{cyc}}\otimes a^*\right)
\]
By \eqref{xu}, the two coefficients are $X_u(a^*)$ and $-X_u(a)$, respectively. Thus the cycle is precisely $w(X_u)$ by \eqref{necklacechain}, which proves that $X_{(-)}$ is the inverse of $w(-)$.

\smallskip
\noindent\textbf{Step 3.} We show that $w(-)$ takes the commutator of derivations to the reduced necklace bracket. By Step~2, any two elements of $\operatorname{Ker}(\chi)$ can be written uniquely as $X_u$ and $X_v$ for $u,v\in\overline{\nq}$.

For any finite quiver $Q$, Bocklandt and Le Bruyn prove in \cite[Theorem~4.2]{bl} that over $\mathbb C$
\[
[X_u,X_v]=X_{[u,v]_{\nq}}\qquad(u,v\in\nq)
\]
The identity holds over $k$ as well, since for basis necklaces both sides take each arrow to an integral linear combination of paths. As $X_u$ depends only on the reduced class of $u$, we obtain for $u,v\in\overline{\nq}$
\[
w([X_u,X_v])
=w\bigl(X_{[u,v]_{\overline{\nq}}}\bigr)
=[u,v]_{\overline{\nq}}
=[w(X_u),w(X_v)]_{\overline{\nq}}
\]
\end{proof}

\begin{remark}\label{necklaceextension}
In the proof of Proposition~\ref{necklacecorrespondence}, we used connectedness and the exclusion of $A_1$ and $A_2$ only to apply Lemma~\ref{automorphismsplitting} in Step~2. For any finite quiver $Q$, the maps $w(-)$ and $X_{(-)}$ still identify the $kQ_0$-derivations annihilating $\mu$ with $\overline{\nq}$ as Lie algebras. Composing $X_{(-)}$ with the quotient map $\nq\to\overline{\nq}$ gives the short exact sequence of Lie algebras
\begin{equation*}\tag{\ref*{necklaceextension}a}\label{necklaceexactsequence}
0\longrightarrow kQ_0\longrightarrow\nq
\xrightarrow{u\mapsto X_u}
\bigl\{\delta\in\operatorname{Der}_{kQ_0}(\kq)\mid\delta(\mu)=0\bigr\}
\longrightarrow 0
\end{equation*}
In particular, $X_u(\mu_i)=e_iX_u(\mu)e_i=0$ for every $i\in Q_0$.
\end{remark}

\begin{proposition}\label{autsemi}
Let $Q$ be a finite connected quiver other than $A_1$ or $A_2$. There is a Lie algebra isomorphism
\[
\Phi:\aut{\pq}\xrightarrow{\sim}\overline{\nq}\rtimes_{\widetilde{\delta}_E} k
\]
For $u,v\in\overline{\nq}$ and $\lambda,\nu\in k$, the bracket on the right is
\[
[(u,\lambda),(v,\nu)]
=\Bigl([u,v]_{\overline{\nq}}
+\lambda\widetilde{\delta}_E(v)-\nu\widetilde{\delta}_E(u),\,0\Bigr)
\]
where $\widetilde{\delta}_E(u)=\delta_E(u)-u$. For a homogeneous necklace of length $m>0$, this gives $\widetilde{\delta}_E(u)=(m/2-1)u$.
\end{proposition}

\begin{proof}
Combining Lemma~\ref{automorphismsplitting} and Proposition~\ref{necklacecorrespondence}, we obtain
\begin{equation}\label{phi}
\Phi:\aut{\pq}\xrightarrow{\sim}\overline{\nq}\rtimes k,
\qquad X_u+\lambda\delta_E\longmapsto(u,\lambda)
\end{equation}
It remains to compute the induced action of $1\in k$ on $\overline{\nq}$, given by
\[
\widetilde{\delta}_E(u)=w([\delta_E,X_u])
\]

Let $u$ be a homogeneous necklace of length $m>0$. By \eqref{xu}, every term of $X_u(q)$ has length $m-1$ for $q\in\overline Q_1$. Thus
\[
\begin{aligned}
[\delta_E,X_u](q)
&=\delta_E(X_u(q))-X_u(\delta_E(q))\\
&=\left(\frac{m-1}{2}-\frac12\right)X_u(q)\\
&=\left(\frac m2-1\right)X_u(q)
\end{aligned}
\]
Since both derivations annihilate the vertex idempotents, we obtain
\begin{equation}
\widetilde{\delta}_E(u)=w([\delta_E,X_u])
=\left(\frac m2-1\right)u=\delta_E(u)-u
\end{equation}
The last equality extends by linearity to every $u\in\overline{\nq}$.
\end{proof}

The following lemma can be viewed as the noncommutative analogue of the classical identity in Poisson geometry
\[
\{f,g\}=H_f(g)
\]

\begin{lemma}\label{necklaceaction}
For $u\in\nq$, let $X_u$ be the derivation associated to its class in $\overline{\nq}$ by \eqref{xu}. Then for every $v\in\nq$ we have
\[
[u,v]_{\nq}=X_u(v)
\qquad\text{in }\nq
\]
\end{lemma}

\begin{proof}
Since $X_u$ is a derivation, it preserves $[\kq,\kq]$ and hence acts on $\nq$ by $X_u([p])=[X_u(p)]$.
Both sides vanish for $v=[e_i]$. By linearity, it remains to consider a necklace $v=[q_1\cdots q_m]$ of positive length.
The Leibniz rule and cyclic rotation give
\[
\begin{aligned}
X_u(v)
&=\sum_{r=1}^m [q_1\cdots q_{r-1}X_u(q_r)q_{r+1}\cdots q_m]\\
&=\sum_{r=1}^m [X_u(q_r)q_{r+1}\cdots q_mq_1\cdots q_{r-1}]
\end{aligned}
\]
For each $q\in\overline Q_1$, summing the remaining paths $q_{r+1}\cdots q_mq_1\cdots q_{r-1}$ over all $r$ with $q_r=q$ gives the cyclic derivative of $v$ with respect to $q$.
Grouping the terms according to $q_r$ and substituting \eqref{xu}, we obtain
\begin{align*}
X_u(v)
&=\sum_{a\in Q_1}\left[
X_u(a)\frac{\partial v}{\partial a}_{\mathrm{cyc}}
+X_u(a^*)\frac{\partial v}{\partial a^*}_{\mathrm{cyc}}
\right]\\
&=\sum_{a\in Q_1}\left[
\frac{\partial u}{\partial a}_{\mathrm{cyc}}
\frac{\partial v}{\partial a^*}_{\mathrm{cyc}}
-\frac{\partial u}{\partial a^*}_{\mathrm{cyc}}
\frac{\partial v}{\partial a}_{\mathrm{cyc}}
\right]\\
&=[u,v]_{\nq}\qedhere
\end{align*}
\end{proof}

By Lemma~\ref{necklaceaction}, a necklace $u$ is central precisely when $X_u$ acts trivially on all necklaces. Theorem~\ref{necklaceinnercriterion}, therefore reduces the computation of the center to determining which of the derivations $X_u$ are inner.

\begin{proposition}\label{necklacecenter}
Let $Q$ be a finite connected quiver. Write $[p]$ for the class of $p\in\kq$ in $\nq$. Then
\[
\mathfrak c:=Z(\nq)=\operatorname{span}_k
\bigl\{[e_i],\,[\mu_i^r]\mid i\in Q_0,\ r\geq 1\bigr\}
\]
Equivalently, $\mathfrak c$ is the image of $\operatorname{Im}(\pq)$ in $\nq$. If $\overline{\mathfrak c}$ denotes its image in $\overline{\nq}=\nq/kQ_0$, then
\[
\overline{\nq}/\overline{\mathfrak c}\cong\nq/\mathfrak c
\]
\end{proposition}

\begin{proof}
\noindent\textbf{Step 1.} First we characterize central necklaces by their derivations.
For $u\in\nq$ and $p\in\kq$, Lemma~\ref{necklaceaction} gives $[u,[p]]_{\nq}=[X_u(p)]$. Thus $u$ is central precisely when $X_u(p)\in[\kq,\kq]$ for every $p\in\kq$. By Theorem~\ref{necklaceinnercriterion} in Appendix~\ref{appendixinnerderivations}, this is equivalent to $X_u=\operatorname{ad}_h$ for some $h\in\kq$.

\smallskip
\noindent\textbf{Step 2.} We next determine the possible form of $h$.
Suppose $X_u=\operatorname{ad}_h$. By Definition~\ref{explicitnecklaceaut} and Remark~\ref{necklaceextension}, $X_u(e_i)=0$ and $X_u(\mu_i)=0$ for every $i$. Hence $h$ commutes with every $e_i$. Since $1=\sum_i e_i$, we have
\[
h=\sum_{i\in Q_0}h_i,\qquad h_i=e_ihe_i,\qquad [h_i,\mu_i]=e_i[h,\mu_i]e_i=0
\]
We show that $h_i\in k[\mu_i]$, where the unit is $e_i$. If $i$ is isolated, then $e_i(\kq)e_i=ke_i$. Otherwise $\mu_i$ is nonzero and homogeneous of length two. Thus each homogeneous part $g$ of $h_i$ commutes with $\mu_i$. The part of length zero lies in $ke_i$, so suppose $g\ne0$ has positive length.

Order the arrows of $\overline Q$ and compare words of the same length lexicographically. Let $w$ be the largest word in $g$. The largest word in $\mu_i$ is $bb^*$ for some arrow $b$ of $\overline Q$, where $(a^*)^*=a$. All the paths involved are based at $i$, so both products $g\mu_i$ and $\mu_i g$ are formed by concatenation. Their leading words are $wbb^*$ and $bb^*w$, respectively, and hence
\[
wbb^*=bb^*w
\]
If $w$ has at least two letters, its first two letters must be $bb^*$. Writing $w=bb^*w'$ and cancelling this common prefix gives $w'bb^*=bb^*w'$. A one-letter remainder would have to be $b$ by the first letter and $b^*$ by the last, which is impossible since $b\ne b^*$. Repeating the cancellation therefore gives $w=(bb^*)^r$ for some $r\geq1$.

The leading word of $\mu_i^r$ is also $(bb^*)^r$, so choose a scalar $c$ to cancel this word in $g-c\mu_i^r$. The remainder still commutes with $\mu_i$ and is homogeneous of length $2r$. If it were nonzero, the same comparison would force its leading word to be $(bb^*)^r$, whose coefficient we have just cancelled. Hence $g=c\mu_i^r$. Summing the homogeneous parts gives $h_i=P_i(\mu_i)$ for some $P_i(t_i)\in k[t_i]$.

\smallskip
\noindent\textbf{Step 3.} Finally, we recover $u$ from $h$ up to a linear combination of the vertex classes.
Write $h_i=\sum_{r\geq0}c_{i,r}\mu_i^r$ with $\mu_i^0=e_i$.
For $r\geq1$, put $g=\mu_i^{r-1}$. Since $g\mu=\mu_i^r$, cyclic rotation in \eqref{explicitnecklacecycle} gives
\begin{equation}\label{innernecklaceformula}
\begin{aligned}
w(\operatorname{ad}_g)
&=\frac{1}{2r}\sum_{a\in Q_1}\bigl([g,a^*]a-[g,a]a^*\bigr)\\
&=\frac{1}{r}\sum_{a\in Q_1}g(a^*a-aa^*)=-\frac{1}{r}[\mu_i^r]
\end{aligned}
\end{equation}
By Remark~\ref{necklaceextension}, $w(-)$ and $X_{(-)}$ are mutually inverse on the reduced necklace space. Thus in $\overline{\nq}=\nq/kQ_0$ we have
\[
u+kQ_0=w(X_u)=w(\operatorname{ad}_h)
=-\sum_{i\in Q_0}\sum_{r\geq0}\frac{c_{i,r}}{r+1}[\mu_i^{r+1}]
\]
By exactness of \eqref{necklaceexactsequence}, the kernel of $u\mapsto X_u$ is $kQ_0$, so this determines $u$ up to a linear combination of the vertex classes $[e_i]$.

Conversely, $X_{[e_i]}=0$ and \eqref{innernecklaceformula} gives $X_{[\mu_i^r]}=-r\operatorname{ad}_{\mu_i^{r-1}}$, so Step~1 shows that all these classes are central. They span the image of $\operatorname{Im}(\pq)$ in $\nq$, and the last isomorphism follows from $kQ_0\subseteq\mathfrak c$.
\end{proof}

\subsection{Computation of Relative Hochschild Cohomology Group}
After the long preparation, we can start to compute the relative Hochschild cohomology group of $\textbf{p}_Q$:
\begin{lemma}\label{relativeproduct}
Let $f_i:R_i\ra S_i$ be morphisms of $k$-algebras for $i=1,2$,
and let
\[
f=f_1\times f_2:
R_1\times R_2\longrightarrow S_1\times S_2
\]
Then there is a natural equivalence
\[
\hhc{f}\simeq\hhc{f_1}\times\hhc{f_2}
\]
\end{lemma}

\begin{proof}
Write $R=R_1\times R_2$ and $S=S_1\times S_2$, and let
$e_1=(1,0)$ and $e_2=(0,1)$ be the central idempotents of $R$.
By \cite[Chapter~X, Theorem~6.2]{MacLaneHomology}, for every
$R$-bimodule $M$, we have
\[
\op{HH}^{n}(R;M)
\cong
\op{HH}^{n}(R_1;e_1Me_1)
\oplus
\op{HH}^{n}(R_2;e_2Me_2)
\]
Applying the corresponding decomposition of Hochschild cochain
complexes to $M=R,S$, and similarly to $S$, gives
\[
\begin{aligned}
\hhc{R}&\simeq\hhc{R_1}\times\hhc{R_2},\\
\hhc{S}&\simeq\hhc{S_1}\times\hhc{S_2},\\
\hhc{R,S}&\simeq\hhc{R_1,S_1}\times\hhc{R_2,S_2}
\end{aligned}
\]
Here $e_iRe_i=R_i$ and $e_iSe_i=S_i$, where the action of
$R$ on $S$ is induced by $f=f_1\times f_2$.
The maps $f_*$ and $f^*$ also decompose componentwise.
Since pullbacks commute with finite products, we obtain
\[
\begin{aligned}
\hhc{f}
&\simeq\prod_{i=1}^{2}
\left(\hhc{R_i}\mathop{\times}\limits_{\hhc{R_i,S_i}}\hhc{S_i}\right)\\
&\simeq\hhc{f_1}\times\hhc{f_2}
\end{aligned}
\]
\end{proof}

\begin{proposition}\label{computation}
Let $Q$ be a finite connected quiver other than $A_1$ or $A_2$, and let $\mathfrak c=Z(\nq)$. As $k$-modules, we have
\[
\op{HH}^i(\pq)\cong
\begin{dcases}
k & i=0,\\
(\nq/\mathfrak c)\oplus k & i=1,\\
\nq/\mathfrak c & i=2,\\
0 & i\geq3
\end{dcases}
\]
\end{proposition}

\begin{proof}
\noindent\textbf{Degrees 0 and 1.} We compute both groups from the relative Quillen sequence of Proposition~\ref{relqullien}
\[
0\longrightarrow\hhzc{\pq}\longrightarrow\prod_{i\in Q_0}k[t_i]
\xrightarrow{\Delta_{\mathrm{ad}}}\aut{\pq}
\longrightarrow\hhoc{\pq}\longrightarrow0
\]
By Lemma~\ref{preprojectiveinjectivityandcenter}(2), $\pq$ is injective. We therefore identify each compatible pair with its target derivation as in Proposition~\ref{autktt}. For $r=(P_i(t_i))_{i\in Q_0}$ we then have
\[
\Delta_{\mathrm{ad}}(r)=\operatorname{ad}_{\pq(r)}
=\operatorname{ad}_{\sum_iP_i(\mu_i)}
\]
This derivation kills every $\mu_j$ since $\operatorname{Im}(\pq)$ is commutative. Hence its image under \eqref{phi} has zero second component.

To compute the first component, write $P_i(t_i)=\sum_{s\geq0}c_{i,s}t_i^s$ and let $G_i$ be the unique polynomial with $G_i'=P_i$ and $G_i(0)=0$. Since $k$ has characteristic zero,
\[
G_i(t_i)=\sum_{s\geq0}\frac{c_{i,s}}{s+1}t_i^{s+1}
\]
Applying \eqref{innernecklaceformula} term by term, with $\mu_i^0=e_i$, gives
\begin{equation}\label{innernecklaceimage}
\Phi\bigl(\Delta_{\mathrm{ad}}(r)\bigr)
=\left(-\left[\sum_{i\in Q_0}G_i(\mu_i)\right],0\right)
\quad\text{in }\overline{\nq}\rtimes k
\end{equation}

We first take the kernel. Since each $G_i$ has zero constant term, the sum in \eqref{innernecklaceimage} has no component of length zero. Its reduced necklace class therefore vanishes precisely when the sum lies in $[\kq,\kq]$. By Proposition~\ref{preprojectivecommutatorintersection}, this is equivalent to
\[
\sum_{i\in Q_0}G_i(\mu_i)=\lambda\mu
=\pq\bigl((\lambda t_i)_{i\in Q_0}\bigr)
\qquad\text{for some }\lambda\in k
\]
Injectivity of $\pq$ gives $G_i(t_i)=\lambda t_i$ for every $i$, or equivalently $P_i(t_i)=\lambda$ for every $i$. Thus $\hhzc{\pq}=\ker\Delta_{\mathrm{ad}}\cong k$.

We next take the cokernel. The $G_i$ range independently over all polynomials with zero constant term. By \eqref{innernecklaceimage} and Proposition~\ref{necklacecenter},
\[
\Phi(\operatorname{Im}\Delta_{\mathrm{ad}})
=\operatorname{span}_k\{([\mu_i^s],0)\mid i\in Q_0,\ s\geq1\}
=\overline{\mathfrak c}\times\{0\}
\]
Consequently,
\[
\hhoc{\pq}\cong(\overline{\nq}/\overline{\mathfrak c})\oplus k
\cong(\nq/\mathfrak c)\oplus k
\]

\noindent\textbf{Degree 2.} The relative $2$-Calabi--Yau structure of Lemma~\ref{preprojectiveinjectivityandcenter}(1) identifies $\hhtwoc{\pq}$ with $\hhz{\pq}$. The cofiber sequence defining relative Hochschild homology gives
\[
\hhz{\prod_{i\in Q_0}k[t_i]}
\xrightarrow{(\pq)_*}\hhz{\kq}
\longrightarrow\hhz{\pq}\longrightarrow0
\]
Since $\prod_{i\in Q_0}k[t_i]$ is commutative and
$\hhz{\kq}=\nq$, the first map is
\[
(\pq)_*:\prod_{i\in Q_0}k[t_i]\longrightarrow\nq,
\qquad
(P_i(t_i))_{i\in Q_0}\longmapsto\sum_{i\in Q_0}P_i(\mu_i)
\]
Here the constant term of $P_i$ is multiplied by $e_i$. By Proposition~\ref{necklacecenter}, the image is exactly $\mathfrak c$. Thus
\[
\hhtwoc{\pq}\cong\hhz{\pq}\cong\nq/\mathfrak c
\]

\noindent\textbf{Higher degrees.} The relative Hochschild chain complex is the cofiber of a map between complexes concentrated in nonnegative homological degrees. Hence the same relative $2$-Calabi--Yau structure gives
\[
\op{HH}^i(\pq)\cong\op{HH}_{2-i}(\pq)=0\qquad(i\geq3)\qedhere
\]
\end{proof}

We now identify the Lie bracket on the degree-one group in Proposition~\ref{computation}.

\begin{theorem}\label{necklie}
Let $Q$ be a finite connected quiver other than $A_1$ or $A_2$. There is a Lie algebra isomorphism
\[
\hhoc{\pq}\cong(\nq/\mathfrak c)\rtimes_{\widetilde{\delta}_E}k
\]
Under this identification, for $u,v\in\nq/\mathfrak c$ and $\lambda,\nu\in k$, the relative Gerstenhaber bracket is
\[
[(u,\lambda),(v,\nu)]_{RG}
=\Bigl([u,v]_{\nq/\mathfrak c}
+\lambda\widetilde{\delta}_E(v)-\nu\widetilde{\delta}_E(u),\,0\Bigr)
\]
where $\widetilde{\delta}_E(u)=\delta_E(u)-u$.
\end{theorem}

\begin{proof}
By Lemma~\ref{degreeonezerothird}, we may represent every degree-one class by a compatible pair $(\alpha,\beta,0)$. For $(u,\lambda)$, choose a lift of $u$ to $\overline{\nq}$ and denote its necklace derivation by $X_u$. By \eqref{phi} we can take $\beta=X_u+\lambda\delta_E$. Compatibility gives $\pq(\alpha(t_i))=\beta(\mu_i)=\lambda\mu_i$ for every $i$. Since $\pq$ is injective, we obtain the representative
\[
\left(\left(\lambda t_i\frac{\partial}{\partial t_i}\right)_{i\in Q_0},
X_u+\lambda\delta_E,\,0\right)
\]
By \eqref{degonerg}, the relative Gerstenhaber bracket of two such representatives is their componentwise commutator. The source derivations commute, and Proposition~\ref{autsemi} computes the commutator of the target derivations in $\overline{\nq}\rtimes k$.

By the proof of Proposition~\ref{computation}, we quotient by $\overline{\mathfrak c}\times\{0\}$. This is a Lie ideal since $\overline{\mathfrak c}$ is central in $\overline{\nq}$ and
\[
\widetilde{\delta}_E([\mu_i^s])=(s-1)[\mu_i^s]
\qquad(i\in Q_0,\ s\geq1)
\]
Thus the bracket of Proposition~\ref{autsemi} descends to the stated bracket on $(\nq/\mathfrak c)\rtimes_{\widetilde{\delta}_E}k$.
\end{proof}

\begin{remark}[\textbf{Action of $\operatorname{HH}^1$ on $\operatorname{HH}^2$}]\label{necklacemixedbracket}
For $Q$ as in Theorem~\ref{necklie}, the degree $-1$ relative
Gerstenhaber bracket gives an action
\[
[-,-]_{RG}:\hhoc{\pq}\otimes\hhtwoc{\pq}
\longrightarrow\hhtwoc{\pq}
\]
Under the identifications of Proposition~\ref{computation}, for
$w_1,w_2\in\nq/\mathfrak c$ and $\lambda\in k$, it is
\[
[(w_1,\lambda),w_2]_{RG}
=[w_1,w_2]_{\nq/\mathfrak c}
+\lambda\widetilde{\delta}_E(w_2)
\]

To compute this action, we may work with the bar complexes over
the separable vertex algebra $kQ_0$, as in \ref{small}.
Since both path algebras have vanishing Hochschild cohomology
in degree two, every degree-two class has a representative
$(0,0,\gamma)$, where $\gamma$ is a $\pq$-derivation with
$\gamma(e_j)=0$ for all $j\in Q_0$.
It is determined by the values
$\gamma(t_j)\in e_j\kq e_j$.
The degree-two identification can be written as
\[
[(0,0,\gamma)]\longmapsto
\left[\sum_{j\in Q_0}\gamma(t_j)\right]\in\nq/\mathfrak c
\]
Indeed, source derivations contribute the classes
$\sum_jP_j(\mu_j)$, which span $\mathfrak c$ by
Proposition~\ref{necklacecenter}.
Target derivations contribute the sums of their values on the
$\mu_j$, hence their values on $\mu$.
By the Leibniz rule these span precisely the commutators in
$\bigoplus_j e_j\kq e_j$: varying one arrow at a time produces
each commutator $[a,p]$ with $a\in\overline Q_1$ and $ap$ closed,
and every closed commutator is a sum of such terms.
Thus summing the values and taking necklace classes gives the
stated quotient.

Choose a representative $x=(\alpha,\beta,0)$ for $(w_1,\lambda)$ as in the proof of Theorem~\ref{necklie}, with $\beta=\delta+\lambda\delta_E$ and $[w(\delta)]=w_1$.
Choose $(0,0,\gamma)$ representing $w_2$.
Construction~\ref{relativebracket} gives
\[
[x,(0,0,\gamma)]_{RG}
=(0,0,\beta\circ\gamma-\gamma\circ\alpha)
\]
Since $\alpha(t_j)=\lambda t_j$, we obtain
\[
\begin{aligned}
\sum_{j\in Q_0}(\beta\circ\gamma-\gamma\circ\alpha)(t_j)
&=\beta\!\left(\sum_{j\in Q_0}\gamma(t_j)\right)
-\lambda\sum_{j\in Q_0}\gamma(t_j)\\
&=\delta\!\left(\sum_{j\in Q_0}\gamma(t_j)\right)
+\lambda(\delta_E-\operatorname{id})
\!\left(\sum_{j\in Q_0}\gamma(t_j)\right)
\end{aligned}
\]
Passing to $\nq/\mathfrak c$ and using Lemma~\ref{necklaceaction}
gives the displayed action formula.
It is independent of the necklace representatives because
$\mathfrak c$ is central and $\widetilde{\delta}_E$ preserves it.
\end{remark}

\subsection{Relative cap product and BV structure}

Throughout this subsection, let $Q$ be a finite connected quiver
which is neither $A_1$ nor $A_2$, and put
$R=\prod_{i\in Q_0}k[t_i]$.
We use the unnormalized bar complexes over the separable vertex
algebra $kQ_0$, as in \ref{small}. Thus
\[
C_m(\kq)=\kq\otimes_{(kQ_0)^e}
(\kq)^{\otimes_{kQ_0}m},
\qquad
C_0(\kq)\cong\bigoplus_{i\in Q_0}e_i(\kq)e_i,
\]
and similarly for $R$. All tensors below are taken in these complexes.
In particular, $1=\sum_i e_i$ inserts the appropriate vertex
idempotent. The projection from the ordinary bar complex commutes
with $b$ and $B$ and is a quasi-isomorphism because $kQ_0$ is
separable. The cap formulas apply to cochains relative to $kQ_0$.
We retain the degenerate terms in the Connes operator.

\begin{kong}[\textbf{CY class for $\pq$}]\label{maincapcycle}
By Lemma~\ref{preprojectiveinjectivityandcenter}, $\pq$ carries a
relative $2$-Calabi--Yau structure. Consider the chains
\[
\rho=\sum_{i\in Q_0}e_i\otimes t_i,
\qquad
\sigma=\sum_{a\in Q_1}
(1\otimes a^*\otimes a-1\otimes a\otimes a^*)
\]
We have $b_R\rho=0$. Using
$b_{\kq}(1\otimes p\otimes q)
=p\otimes q-1\otimes pq+q\otimes p$, we obtain
\begin{align*}
b_{\kq}\sigma
&=\sum_{a\in Q_1}
\bigl(-1\otimes a^*a+1\otimes aa^*\bigr)\\
&=1\otimes\mu
=\sum_{i\in Q_0}e_i\otimes\mu_i
=(\pq)_*\rho
\end{align*}
Consequently,
\[
b_{\mathrm{rel}}(\rho,\sigma)
=\bigl(-b_R\rho,b_{\kq}\sigma-(\pq)_*\rho\bigr)=0
\]
The connecting map sends $[(\rho,\sigma)]$ to
\[
[\rho]=(dt_i)_{i\in Q_0}
\in\op{HH}_1(R)\cong\bigoplus_{i\in Q_0}k[t_i]\,dt_i,
\]
so this relative class is nonzero. The relative Calabi--Yau
isomorphism and Proposition~\ref{computation} give
$\op{HH}_2(\pq)\cong\op{HH}^0(\pq)\cong k$.
Thus, after rescaling the relative Calabi--Yau structure, its
underlying Hochschild class is represented by
\begin{equation}
\theta=(\rho,\sigma)
=\left(\sum_{i\in Q_0}e_i\otimes t_i,\;
\sum_{a\in Q_1}
(1\otimes a^*\otimes a-1\otimes a\otimes a^*)\right)
\end{equation}
\end{kong}

\begin{kong}
Capping with this class gives the isomorphism
\[
[\theta]\cap_{\mathrm{rel}}-:
\op{HH}^i(\pq)\xrightarrow{\sim}\op{HH}_{2-i}(\pq)
\]
We compute it in each degree using \eqref{capformula}:
\[
\theta\cap_{\mathrm{rel}}(\alpha,\beta,\gamma)
=\bigl((-1)^i\rho\cap\alpha,\;
\sigma\cap\beta-\rho\cap_{\pq}\gamma\bigr)
\]
\begin{itemize}
\item \textbf{Deg 0.}
The group $\op{HH}^0(\pq)\cong k$ is generated by
$1_{\pq}=(1_R,1_{\kq},0)$. Since
$\theta\cap_{\mathrm{rel}}1_{\pq}=\theta$, this map sends
$c$ to $c[\theta]$.

\item \textbf{Deg 1.}
By the proof of Theorem~\ref{necklie}, a class $(u,\lambda)$ has a
representative $x=(\alpha,\beta,0)$ with
\[
\alpha=\left(\lambda t_i\frac{\partial}{\partial t_i}\right)_{i\in Q_0},
\qquad
\beta=X_u+\lambda\delta_E
\]
Here we choose a representative of $u$ in $\overline{\nq}$ to define
$X_u$, and both derivations annihilate the vertex idempotents.
For a degree-one cochain $\varphi$, the cap formula is
\[
(c_0\otimes\cdots\otimes c_m)\cap\varphi
=c_0\varphi(c_1)\otimes c_2\otimes\cdots\otimes c_m
\]
Its source component is therefore
\[
-\rho\cap\alpha
=-\sum_{i\in Q_0}e_i\alpha(t_i)
=-\lambda\sum_{i\in Q_0}t_i
\]
For the second component, we obtain
\begin{equation}\label{seco}
\begin{aligned}
\sigma\cap\beta
&=\sum_{a\in Q_1}
\bigl(\beta(a^*)\otimes a-\beta(a)\otimes a^*\bigr)\\
&=\sum_{a\in Q_1}
\bigl(X_u(a^*)\otimes a-X_u(a)\otimes a^*\bigr)
+\frac{\lambda}{2}\sum_{a\in Q_1}
(a^*\otimes a-a\otimes a^*)
\end{aligned}
\end{equation}
Thus the cap class is represented by
\[
\theta\cap_{\mathrm{rel}}x
=\left(-\lambda\sum_{i\in Q_0}t_i,\;
\sigma\cap(X_u+\lambda\delta_E)\right)
\]

\item \textbf{Deg 2.}
As in Remark~\ref{necklacemixedbracket},
we may choose a representative $(0,0,\gamma)$, where
$\gamma:R\to\kq$ is a $kQ_0$-relative $\pq$-derivation.
It is determined by the elements
$\gamma(t_i)\in e_i(\kq)e_i$, since
\[
\gamma(e_i)=0,\qquad
\gamma(t_i^m)=\sum_{r=0}^{m-1}
\mu_i^r\gamma(t_i)\mu_i^{m-1-r}
\quad(m\geq1),\qquad \mu_i^0=e_i
\]
Write $z=\sum_{i\in Q_0}\gamma(t_i)$. Under the identification
$\op{HH}^2(\pq)\cong\nq/\mathfrak c$, the cocycle
$(0,0,\gamma)$ represents the class of $z$.
Only the mixed cap contributes, so
\[
\theta\cap_{\mathrm{rel}}(0,0,\gamma)
=\left(0,-\sum_{i\in Q_0}e_i\gamma(t_i)\right)
=(0,-z)
\]
Hence the degree-two cap map is $z\mapsto-z$ in
$\op{HH}_0(\pq)\cong\nq/\mathfrak c$.
\end{itemize}

The relative cap isomorphisms are therefore
\begin{equation}\label{captable}
\begin{aligned}
\theta\cap_{\mathrm{rel}}-:\quad
\op{HH}^0(\pq)\cong k
&\longrightarrow \op{HH}_2(\pq)
\\
c&\longmapsto c[\theta]
\\[1em]
\theta\cap_{\mathrm{rel}}-:\quad
\op{HH}^1(\pq)
\cong(\nq/\mathfrak c)\rtimes_{\widetilde{\delta}_E}k
&\longrightarrow \op{HH}_1(\pq)
\\
(u,\lambda)
&\longmapsto
\left[\left(-\lambda\sum_{i\in Q_0}t_i,\,
\sigma\cap(X_u+\lambda\delta_E)\right)\right]
\\[1em]
\theta\cap_{\mathrm{rel}}-:\quad
\op{HH}^2(\pq)\cong\nq/\mathfrak c
&\longrightarrow
\op{HH}_0(\pq)\cong\nq/\mathfrak c
\\
z&\longmapsto -z
\end{aligned}
\end{equation}
Here $c,\lambda\in k$ and $u,z\in\nq/\mathfrak c$.
For $u\in\nq/\mathfrak c$, choose a representative
$\widetilde u\in\overline{\nq}$ and write $X_u=X_{\widetilde u}$.
By Proposition~\ref{necklacecenter} and \eqref{innernecklaceformula},
changing this representative changes $X_u$ by an inner derivation
of the form $\operatorname{ad}_{\sum_iP_i(\mu_i)}$.
This lies in $\operatorname{Im}(\Delta_{\mathrm{ad}})$, as computed
in Proposition~\ref{computation}, so the cohomology class and its
cap image are independent of this choice.

The second component of the degree-one cap map in \eqref{captable} is given by \eqref{seco}.
\end{kong}

\begin{remark}\label{capone}
Comparing \eqref{seco} with \eqref{necklacechain}, we obtain $\sigma\cap\delta=w(\delta)$ for every $\delta\in\operatorname{Der}_{kQ_0}(\kq)$, where we view the small complex inside the bar complex. In particular, capping with $\sigma$ realizes the isomorphism in Step~2 of the proof of Proposition~\ref{necklacecorrespondence}
\[
\operatorname{Ker}(\chi)\xrightarrow{\sim}\hho{\kq},
\qquad \delta\longmapsto[\sigma\cap\delta]
\]
\end{remark}

\begin{proposition}\label{pq-cup-product}
Under the identifications of Proposition~\ref{computation}, the relative
cup product in positive degrees is determined by
\begin{equation}\label{pq-cup-values}
\begin{aligned}
\cup:\quad \op{HH}^1(\pq)\times\op{HH}^1(\pq)
&\longrightarrow\op{HH}^2(\pq)\cong\nq/\mathfrak c,\\
\bigl((u,\lambda),(v,\nu)\bigr)
&\longmapsto [u,v]_{\nq/\mathfrak c}
+\lambda\delta_E(v)-\nu\delta_E(u)
\end{aligned}
\end{equation}
Here $u,v\in\nq/\mathfrak c$ and $\lambda,\nu\in k$.
Degree-zero classes act by scalar multiplication, and products of
positive-degree classes whose degrees sum to more than $2$ vanish.
\end{proposition}

\begin{proof}
Choose representatives of $u,v$ in $\overline{\nq}$ and write $X_u,X_v$
for the corresponding derivations, as in the discussion following
\eqref{captable}. Put
\[
\begin{aligned}
\alpha_1&=\left(\lambda t_i\frac{\partial}{\partial t_i}\right)_{i\in Q_0},&
\alpha_2&=\left(\nu t_i\frac{\partial}{\partial t_i}\right)_{i\in Q_0},\\
\beta_1&=X_u+\lambda\delta_E,&
\beta_2&=X_v+\nu\delta_E
\end{aligned}
\]
By Lemma~\ref{degreeonezerothird}, the classes $(u,\lambda)$ and
$(v,\nu)$ are represented by the degree-one cocycles
$x=(\alpha_1,\beta_1,0)$ and $y=(\alpha_2,\beta_2,0)$.
Construction~\ref{cuppro} gives
\[
x\cup y=(\alpha_1\cup\alpha_2,\beta_1\cup\beta_2,0),
\qquad
(\beta_1\cup\beta_2)(p,q)=\beta_1(p)\beta_2(q)
\]
Using the relative cycle $\theta=(\rho,\sigma)$ of
\ref{maincapcycle}, formula~\eqref{capformula} therefore yields
\[
\theta\cap_{\mathrm{rel}}(x\cup y)
=\left(0,\sum_{a\in Q_1}
\bigl(\beta_1(a^*)\beta_2(a)
-\beta_1(a)\beta_2(a^*)\bigr)\right)
\]
Indeed, $\rho$ has chain degree $1$, so its cap with the degree-two
cochain $\alpha_1\cup\alpha_2$ vanishes, and the mixed component is zero.
Since the degree-two cap isomorphism in \eqref{captable} sends $z$ to
$-z$, the cup product corresponds to
\[
\sum_{a\in Q_1}\bigl(
\beta_1(a)\beta_2(a^*)-\beta_1(a^*)\beta_2(a)
\bigr)
\qquad\text{in }\nq/\mathfrak c
\]
Substituting the formulas for $X_u,X_v$ from \ref{xu} and
$\delta_E(a)=\frac12a$, $\delta_E(a^*)=\frac12a^*$, this becomes
\begin{align*}
&[u,v]_{\nq/\mathfrak c}
+\frac{\lambda}{2}\sum_{a\in Q_1}\left(
 a\frac{\partial v}{\partial a}_{\mathrm{cyc}}
+a^*\frac{\partial v}{\partial a^*}_{\mathrm{cyc}}\right)\\
&\qquad-\frac{\nu}{2}\sum_{a\in Q_1}\left(
 \frac{\partial u}{\partial a}_{\mathrm{cyc}}a
+\frac{\partial u}{\partial a^*}_{\mathrm{cyc}}a^*\right)
+\frac{\lambda\nu}{4}\mu
\end{align*}
All terms in this display are taken in $\nq/\mathfrak c$.
The last term vanishes because $\mu$ is a sum of commutators.
For a homogeneous necklace $w$ of length $m$, cyclic rotation gives
\[
\frac12\sum_{a\in Q_1}\left(
 a\frac{\partial w}{\partial a}_{\mathrm{cyc}}
+a^*\frac{\partial w}{\partial a^*}_{\mathrm{cyc}}\right)
=\frac m2w=\delta_E(w)
\qquad\text{in }\nq
\]
Each of the $m$ occurrences of a letter contributes one cyclic rotation
of $w$. The same equality holds with each letter placed on the right
of its cyclic derivative. By linearity, the two sums above give
$\lambda\delta_E(v)$ and $-\nu\delta_E(u)$, proving
\eqref{pq-cup-values}. This expression is independent of the chosen
representatives: the necklace bracket descends to $\nq/\mathfrak c$,
and $\delta_E$ preserves $\mathfrak c$, since
$\delta_E(e_i)=0$ and $\delta_E(\mu_i^r)=r\mu_i^r$ for every vertex $i$.

Finally, $c\in\op{HH}^0(\pq)=k$ is represented by $(c1_R,c1_{\kq},0)$,
so Construction~\ref{cuppro} identifies its cup action with scalar
multiplication. The remaining vanishing statements follow from
Proposition~\ref{computation}.
\end{proof}

We now compute the relative BV operator.

\begin{proposition}\label{pq-bv-degrees}
The relative BV operator is
given in each degree by
\begin{equation}\label{pq-bv-values}
\begin{aligned}
\Delta_{\mathrm{rel}}:\quad
\op{HH}^0(\pq)\cong k
&\longrightarrow \op{HH}^{-1}(\pq)=0,
\\
c&\longmapsto 0,
\\[1em]
\Delta_{\mathrm{rel}}:\quad
\op{HH}^1(\pq)
\cong(\nq/\mathfrak c)\rtimes_{\widetilde{\delta}_E}k
&\longrightarrow \op{HH}^0(\pq)\cong k,
\\
(u,\lambda)&\longmapsto -\lambda,
\\[1em]
\Delta_{\mathrm{rel}}:\quad
\op{HH}^2(\pq)\cong\nq/\mathfrak c
&\longrightarrow
\op{HH}^1(\pq)
\cong(\nq/\mathfrak c)\rtimes_{\widetilde{\delta}_E}k,
\\
z&\longmapsto (-z,0)
\end{aligned}
\end{equation}
Here $c,\lambda\in k$ and $u,z\in\nq/\mathfrak c$.
\end{proposition}

\begin{proof}
Degree zero is clear. We compute the other two degrees using \eqref{bve}.

\smallskip
\noindent\textbf{Degree 1.} It suffices to compute the first component of the relative $2$-cycle. Indeed, the long exact sequence in relative Hochschild homology gives
\[
\op{HH}_2(\kq)\longrightarrow\op{HH}_2(\pq)
\xrightarrow{\partial}\op{HH}_1(R),
\qquad \partial[(r,s)]=[r]
\]
Since $\op{HH}_2(\kq)=0$ by \ref{small}, the map $\partial$ is injective. By \eqref{captable}, the first component of $\theta\cap_{\mathrm{rel}}(u,\lambda)$ is $-\lambda\sum_i t_i$. The first component of $B_{\mathrm{rel}}$ is $-B_R$ by Definition~\ref{relativeconnes}. In the unnormalized complex, \ref{ordinaryconnes} gives
\[
B_R\left(\sum_i t_i\right)
=\rho+\sum_i t_i\otimes e_i,
\qquad b_R(t_i\otimes e_i\otimes e_i)=t_i\otimes e_i
\]
Consequently,
\[
\begin{aligned}
\partial B_{\mathrm{rel}}\bigl(\theta\cap_{\mathrm{rel}}(u,\lambda)\bigr)
&=\lambda\left[B_R\left(\sum_i t_i\right)\right]\\
&=\lambda[\rho]=\partial\bigl(\lambda[\theta]\bigr)
\end{aligned}
\]
Injectivity of $\partial$ gives $B_{\mathrm{rel}}(\theta\cap_{\mathrm{rel}}(u,\lambda))=\lambda[\theta]$. The sign in \eqref{bve} is $-1$ in degree one. Since $\theta\cap_{\mathrm{rel}}1_{\pq}=[\theta]$, we obtain $\Delta_{\mathrm{rel}}(u,\lambda)=-\lambda$.

\smallskip
\noindent\textbf{Degree 2.} Choose a representative $z\in\bigoplus_i e_i(\kq)e_i$ of a class in $\nq/\mathfrak c$. By \eqref{captable} and Definition~\ref{relativeconnes},
\[
B_{\mathrm{rel}}(\theta\cap_{\mathrm{rel}} z)
=B_{\mathrm{rel}}[(0,-z)]=[(0,-B_{\kq}(z))]
\]
We compare $B_{\kq}(z)$ with $\sigma\cap X_z$ using the retraction $\tilde r$ of \eqref{mapsm} in Appendix~\ref{appendixx}. By linearity it suffices to take a closed path $z=q_1\cdots q_m$ of positive length, since the vertex classes lie in $\mathfrak c$. The formula for $\tilde r$ gives $\tilde r(z\otimes1)=0$ and
\[
\begin{aligned}
\tilde r B_{\kq}(z)
&=\tilde r(1\otimes z+z\otimes1)\\
&=\sum_{r=1}^{m}q_{r+1}\cdots q_mq_1\cdots q_{r-1}\otimes q_r\\
&=w(X_z)=\tilde r(\sigma\cap X_z)
\end{aligned}
\]
The third line follows from Proposition~\ref{necklacecorrespondence} and Remark~\ref{capone}, since $\tilde r$ restricts to the identity on the small complex. Both $1$-chains are cycles, and $\tilde r$ is a quasi-isomorphism. They therefore represent the same class in $\hho{\kq}$. Passing to relative homology gives
\[
B_{\mathrm{rel}}(\theta\cap_{\mathrm{rel}} z)
=[(0,-\sigma\cap X_z)]=\theta\cap_{\mathrm{rel}}(-z,0)
\]
The sign in \eqref{bve} is $+1$ in degree two, so $\Delta_{\mathrm{rel}}(z)=(-z,0)$.
\end{proof}

\begin{proposition}\label{pq-bv-identity}
Let $Q$ be a finite connected quiver which is neither $A_1$ nor $A_2$.
The operator
$\Delta_{\mathrm{rel}}$ of Proposition~\ref{pq-bv-degrees} equips
$(\op{HH}^{\bullet}(\pq),\cup)$ with a BV algebra structure and
generates the relative Gerstenhaber bracket. More precisely,
$\Delta_{\mathrm{rel}}^2=0$, and for homogeneous classes
$x\in\op{HH}^i(\pq)$ and $y\in\op{HH}^j(\pq)$, we have
\begin{equation}\label{pq-bv-identity-formula}
[x,y]_{RG}
=(-1)^i\Bigl(
\Delta_{\mathrm{rel}}(x\cup y)
-\Delta_{\mathrm{rel}}(x)\cup y
-(-1)^i x\cup\Delta_{\mathrm{rel}}(y)
\Bigr)
\end{equation}
\end{proposition}

\begin{proof}
We use the cup product of Proposition~\ref{pq-cup-product}, the bracket
of Theorem~\ref{necklie} and the remark following it, and the formulas
\eqref{pq-bv-values}:
\[
\Delta_{\mathrm{rel}}(c)=0,\qquad
\Delta_{\mathrm{rel}}(u,\lambda)=-\lambda,\qquad
\Delta_{\mathrm{rel}}(z)=(-z,0)
\]
In particular, $\Delta_{\mathrm{rel}}(1)=0$ and
\[
\Delta_{\mathrm{rel}}^2(u,\lambda)
=\Delta_{\mathrm{rel}}(-\lambda)=0,\qquad
\Delta_{\mathrm{rel}}^2(z)
=\Delta_{\mathrm{rel}}(-z,0)=0
\]
Together with Proposition~\ref{computation}, this proves
$\Delta_{\mathrm{rel}}^2=0$ in every degree.
We now verify \eqref{pq-bv-identity-formula}.

\textbf{Degrees $(1,1)$.}
Let $x=(u,\lambda)$ and $y=(v,\nu)$ belong to
$\op{HH}^1(\pq)$, where $u,v\in\nq/\mathfrak c$ and
$\lambda,\nu\in k$. The right-hand side of
\eqref{pq-bv-identity-formula} is
\begin{align*}
&-\Delta_{\mathrm{rel}}(x\cup y)
+\Delta_{\mathrm{rel}}(x)\cup y
-x\cup\Delta_{\mathrm{rel}}(y)\\
&=\bigl([u,v]_{\nq/\mathfrak c}
+\lambda\delta_E(v)-\nu\delta_E(u),\,0\bigr)
-\lambda(v,\nu)+\nu(u,\lambda)\\
&=\bigl([u,v]_{\nq/\mathfrak c}
+\lambda(\delta_E(v)-v)-\nu(\delta_E(u)-u),\,0\bigr)\\
&=\bigl([u,v]_{\nq/\mathfrak c}
+\lambda\widetilde{\delta}_E(v)
-\nu\widetilde{\delta}_E(u),\,0\bigr)
=[x,y]_{RG}
\end{align*}
Here the scalar component cancels because
$-\lambda\nu+\nu\lambda=0$, and we used
$\widetilde{\delta}_E=\delta_E-\operatorname{id}$
on $\nq/\mathfrak c$.

\textbf{Degrees $(1,2)$.}
Let $x=(u,\lambda)\in\op{HH}^1(\pq)$ and
$z\in\op{HH}^2(\pq)\cong\nq/\mathfrak c$.
Since $\op{HH}^3(\pq)=0$, we have $x\cup z=0$.
The right-hand side of \eqref{pq-bv-identity-formula} is therefore
\begin{align*}
&-\Delta_{\mathrm{rel}}(x\cup z)
+\Delta_{\mathrm{rel}}(x)\cup z
-x\cup\Delta_{\mathrm{rel}}(z)\\
&=-\lambda z-(u,\lambda)\cup(-z,0)\\
&=-\lambda z+[u,z]_{\nq/\mathfrak c}+\lambda\delta_E(z)\\
&=[u,z]_{\nq/\mathfrak c}+\lambda\widetilde{\delta}_E(z)
=[x,z]_{RG}
\end{align*}
The case of degrees $(2,1)$ follows by graded commutativity of the
cup product and graded skew-symmetry of the bracket.

\textbf{The remaining degrees.}
For degrees $(2,2)$, the bracket lies in $\op{HH}^3(\pq)=0$.
The cup product and the two products involving $\Delta_{\mathrm{rel}}$
also vanish by Proposition~\ref{computation}, so both sides are zero.
If $x=c\in\op{HH}^0(\pq)=k$, then $[c,y]_{RG}=0$,
$\Delta_{\mathrm{rel}}(c)=0$, and $k$-linearity gives
\[
\Delta_{\mathrm{rel}}(c\cup y)
-\Delta_{\mathrm{rel}}(c)\cup y
-c\cup\Delta_{\mathrm{rel}}(y)
=c\Delta_{\mathrm{rel}}(y)-c\Delta_{\mathrm{rel}}(y)=0
\]
The same argument applies when the second input is a scalar. Thus $\Delta_{\mathrm{rel}}$ is square-zero and generates the relative
Gerstenhaber bracket, proving the claim.
\end{proof}

\clearpage
\section{Exceptional cases}\label{sectionexceptionalcases}
The cases $Q=A_1$ and $Q=A_2$ must be treated separately.
For $A_1$, the morphism $\pq$ is not injective. For $A_2$, every
closed path at a vertex belongs to $k[\mu_i]$, and the comparison
map from relative to absolute Hochschild cohomology is an equivalence.
We compute the relative Hochschild cohomology groups in all degrees for both quivers.

\subsection{A1 quiver}
Here $Q$ has one vertex and no arrows, so
\[
\kq=k,\qquad \mu=0,\qquad
\pq:k[t]\longrightarrow k,\quad t\longmapsto0
\]

\begin{proposition}\label{aonecomputation}
For $Q=A_1$, we have
\[
\op{HH}^i(\pq)\cong
\begin{cases}
k[t],&i=0,\\
tk[t]\dfrac{\partial}{\partial t},&i=1,\\
0,&i\neq0,1
\end{cases}
\] 
\end{proposition}

\begin{proof}
Both $k[t]$ and $k$ are commutative, so
Corollary~\ref{commutativecohomology} gives
\[
\hhzc{\pq}=k[t],\qquad
\hhoc{\pq}\cong\aut{\pq}
\]
The morphism $\pq$ is surjective with kernel $I=(t)$.
By Proposition~\ref{fsurjective}, its infinitesimal automorphisms
are the derivations of $k[t]$ preserving $(t)$.
Every derivation of $k[t]$ has the form
$P(t)\frac{\partial}{\partial t}$, and it preserves $(t)$
if and only if its value $P(t)$ on $t$ belongs to $(t)$.
Consequently,
\[
\hhoc{\pq}\cong\aut{\pq}
\cong tk[t]\frac{\partial}{\partial t}
\]

The short exact sequence $0\to(t)\to k[t]\xrightarrow{\pq} k\to0$
identifies the derived cofiber $k/k[t]$ of \ref{S/R} with $(t)[1]$.
For every $i\geq2$, both $\op{HH}^{i-1}(k)$ and $\op{HH}^{i}(k)$ vanish.
The fundamental sequence of Corollary~\ref{sequence}(1) therefore gives
\[
\begin{aligned}
\op{HH}^i(\pq)
&\cong\op{HH}^{i-1}(k[t];k/k[t])\\
&\cong\op{HH}^{i-1}(k[t];(t)[1])
\cong\op{HH}^{i}(k[t];(t))=0
\end{aligned}
\]
The last equality follows from the length-one bimodule resolution of $k[t]$ in \ref{small}.

\end{proof}

\begin{remark}\label{aonelogarithmic}
Let $X=\mathbb A^1=\op{Spec}k[t]$ and $D=\{0\}$. Since $X$ is affine,
the logarithmic Hochschild--Kostant--Rosenberg isomorphism
\cite[Proposition~4.26 and Example~4.28]{LogarithmicHKR} gives
\[
\op{HH}_{\log}^i(X,D)\cong
\Gamma\!\left(X,\textstyle\bigwedge^i T_X(-\log D)\right)
\qquad (i\geq0)
\]
The sheaf of logarithmic $1$-forms and its dual are
\[
\Omega_X^1(\log D)=\mathcal O_X\,\frac{dt}{t},\qquad
T_X(-\log D)=\Omega_X^1(\log D)^\vee=\mathcal O_X\,t\frac{\partial}{\partial t}
\]
Since $T_X(-\log D)$ has rank one, we obtain:
\[
\op{HH}_{\log}^i(X,D)\cong
\begin{cases}
k[t],&i=0,\\
tk[t]\dfrac{\partial}{\partial t},&i=1,\\
0,&i\neq0,1
\end{cases}
\]
In degree one, these are precisely the derivations of $k[t]$ preserving $(t)$.
Comparing with Proposition~\ref{aonecomputation} for $Q=A_1$, we find
\[
\op{HH}^i(\pq)\cong\op{HH}_{\log}^i(\mathbb A^1,\{0\})
\]
It would be interesting to compare relative and logarithmic Hochschild cohomology in greater generality.
\end{remark}

\subsection{A2 quiver}
The following theorem explains why $A_2$ is exceptional among finite connected quivers.

\begin{theorem}\label{atwocomputation}
Let $Q$ be a finite connected quiver. The following conditions are equivalent.
\begin{enumerate}
\item[(1)] $Q=A_2$.
\item[(2)] For every $i\in Q_0$, the restriction of $\pq$ to the $i$-th factor is an isomorphism
\[
\left.\pq\right|_{k[t_i]}\colon k[t_i]\longrightarrow e_i(\kq)e_i,
\qquad 1\longmapsto e_i,\qquad t_i\longmapsto\mu_i
\]
\item[(3)] The canonical projection is an equivalence
\[
\hhc{\pq}\xrightarrow{\sim}\hhc{\kq}
\]
\end{enumerate}
\end{theorem}

\begin{proof}
We first show that $(1)$ implies $(2)$. For $Q=A_2$, let $a:1\to2$ be its unique arrow. Since $a$ and $a^*$ alternate, the
closed paths at vertices $1$ and $2$ are precisely the powers of $a^*a$
and $aa^*$, respectively. Since $\mu_1=-a^*a$ and $\mu_2=aa^*$, each
restriction sends the monomial basis of $k[t_i]$ to the path basis of
$e_i(\kq)e_i$ up to signs.

For $(2)\Rightarrow(3)$, recall the pullback of Lemma~\ref{sudoku}
\[
\begin{tikzcd}[row sep=large,column sep=large]
\hhc{\pq} \arrow[r] \arrow[d]
  & \hhc{\prod_{i\in Q_0} k[t_i]} \arrow[d,"{(\pq)_*}"] \\
\hhc{\kq} \arrow[r,"{(\pq)^*}"']
  & \hhc{\prod_{i\in Q_0} k[t_i];\kq}
\end{tikzcd}
\]
The two vertical maps have equivalent fibers. Thus the left vertical map is an equivalence if and only if the right one is.
By the product decomposition in the proof of Lemma~\ref{relativeproduct}, the right vertical map is the product of the maps
\[
\hhc{k[t_i]}\longrightarrow\hhc{k[t_i];e_i(\kq)e_i}
\qquad (i\in Q_0)
\]
induced by the restrictions in $(2)$ on coefficients. This proves $(2)\Rightarrow(3)$.

Finally, assume $(3)$. Each of these maps is an equivalence.
By the small resolution in \ref{small}, evaluation of derivations on $t_i$
identifies the induced map in degree one with
\[
k[t_i]\xrightarrow{\sim}
\frac{e_i(\kq)e_i}{[\mu_i,e_i(\kq)e_i]},
\qquad P(t_i)\longmapsto [P(\mu_i)]
\]
This excludes $A_1$, for which the map is evaluation at zero.
If $Q\neq A_2$, the proof of Proposition~\ref{preprojectivecommutatorintersection}
gives two distinct arrows $b,c\in\overline Q_1$ ending at the same vertex $i$.
The paths $bb^*$ and $cc^*$ remain linearly independent in the quotient.
Indeed, $\mu_i$ has length two, so the length-two part of the commutator
subspace in the denominator is $[\mu_i,ke_i]=0$.
But the length-two part of the image is spanned by $[\mu_i]$ alone.
This contradicts surjectivity and proves $(1)$.
\end{proof}

Let $Q=A_2$ with vertices $1,2$ and one arrow $a:1\to 2$. Its double has the form
\[
1 \underset{a^*}{\overset{a}{\rightleftarrows}} 2
\]
Thus the preprojective algebra morphism is
\[
\pq:k[t_1]\times k[t_2]\longrightarrow\kq,
\qquad t_1\longmapsto\mu_1=-a^*a,
\qquad t_2\longmapsto\mu_2=aa^*
\]

For $Q=A_2$, Remark~\ref{singleedgeintersection} shows why the conclusion of
Proposition~\ref{preprojectivecommutatorintersection} fails. We now compute the full intersection.

\begin{lemma}\label{atwocommutatorintersection}
Let $Q=A_2$ and put $z=aa^*+a^*a$. Then
\[
\operatorname{Im}(\pq)=k[z]e_1\oplus k[z]e_2
\]
and
\[
\operatorname{Im}(\pq)\cap[\kq,\kq]
=
\bigoplus_{m\geq 1}k\bigl((aa^*)^m-(a^*a)^m\bigr)
=
k[z]\mu
\]
\end{lemma}

\begin{proof}
The element $z$ commutes with $e_1,e_2$ and with both arrows, since
$za=aa^*a=az$ and $za^*=a^*aa^*=a^*z$. Thus $z$ is central.
Since $ze_1=a^*a$ and $ze_2=aa^*$, we have
\[
\pq\bigl(P_1(t_1),P_2(t_2)\bigr)=P_1(-z)e_1+P_2(z)e_2
\]
The polynomials vary independently and $e_1,e_2$ are orthogonal, giving the first equality.

In length zero the classes of $e_1,e_2$ are independent in $\nq$.
In length $2m$ with $m\geq1$, the two basis paths $z^me_1=(a^*a)^m$
and $z^me_2=(aa^*)^m$ represent the same nonzero necklace.
Thus the kernel of the projection to $\nq$ in this length is
\[
k\bigl((aa^*)^m-(a^*a)^m\bigr)=kz^m(e_2-e_1)=kz^{m-1}\mu
\]
Taking the direct sum over $m\geq1$ gives $k[z]\mu$.
\end{proof}

\begin{lemma}\label{atwoautomorphisms}
For $Q=A_2$, every element of $\aut{\pq}$ is uniquely determined by
\[
\delta_{U,V}(a)=Ua,\qquad \delta_{U,V}(a^*)=Va^*,\qquad U,V\in k[z]
\]
This gives an isomorphism of $k[z]$-modules
\begin{equation}\label{atwoautomorphismcoordinates}
\aut{\pq}\xrightarrow{\sim} k[z]\oplus k[z],\qquad
\delta_{U,V}\longmapsto(U,V)
\end{equation}
Moreover, $\delta_{U,V}(\mu)=(U+V)\mu$.
\end{lemma}

\begin{proof}
Since $\pq$ is injective, Proposition~\ref{finjective1} identifies
$\aut{\pq}$ with the derivations of $\kq$ preserving $\operatorname{Im}(\pq)$.
Such derivations annihilate $e_1,e_2$ by the argument in the proof of
Proposition~\ref{autktt}. Conversely, by Theorem~\ref{atwocomputation}(2),
\[
\operatorname{Im}(\pq)=e_1(\kq)e_1\oplus e_2(\kq)e_2
\]
Every $kQ_0$-derivation preserves both summands since
$\delta(e_iue_i)=e_i\delta(u)e_i$. Hence
\[
\aut{\pq}\cong\operatorname{Der}_{kQ_0}(\kq)
\]
By the universal property of the path algebra, any choice of images of
$a$ and $a^*$ with the same endpoints extends uniquely to a $kQ_0$-derivation. The paths from $1$ to $2$ are $z^ma$
and those from $2$ to $1$ are $z^ma^*$ for $m\geq0$. Thus
\[
e_2(\kq)e_1=k[z]a,\qquad e_1(\kq)e_2=k[z]a^*
\]
This proves \eqref{atwoautomorphismcoordinates}. Since $z$ is central by
Lemma~\ref{atwocommutatorintersection}, we obtain
\[
\delta_{U,V}(\mu)=[Ua,a^*]+[a,Va^*]=(U+V)\mu
\]
\end{proof}

\begin{proposition}\label{atworelativegroups}
Let $Q=A_2$ with arrow $a:1\to 2$, and let $z=aa^*+a^*a$. Then
\[
\op{HH}^i(\pq)\cong
\begin{cases}
k[z] & i=0\\
k[z]\mu\cong k[z] & i=1\\
0 & i\neq 0,1
\end{cases}
\]
In degree one, the two $k[z]$-module isomorphisms are given by
\[
[\delta]\longmapsto\delta(\mu),\qquad g(z)\mu\longmapsto g(z)
\]
\end{proposition}

\begin{proof}

In the coordinates of \eqref{atwoautomorphismcoordinates}, the relative
Quillen sequence of Proposition~\ref{relqullien} reads
\[
0\longrightarrow\hhzc{\pq}\longrightarrow k[t_1]\times k[t_2]
\xrightarrow{\Delta_{\mathrm{ad}}}k[z]\oplus k[z]
\longrightarrow\hhoc{\pq}\longrightarrow 0
\]
Let $r=(P_1(t_1),P_2(t_2))$ and put $W=P_2(z)-P_1(-z)$.
By Proposition~\ref{finjective1}, we identify $\Delta_{\mathrm{ad}}(r)$
with its target component $\operatorname{ad}_{\pq(r)}$.
Lemma~\ref{atwocommutatorintersection} gives
\[
\pq(r)=P_1(-z)e_1+P_2(z)e_2=P_1(-z)+We_2
\]
Since $z$ is central, $\operatorname{ad}_{\pq(r)}=W\operatorname{ad}_{e_2}$.
Using $a=e_2ae_1$ and $a^*=e_1a^*e_2$, we obtain
\[
\begin{aligned}
\operatorname{ad}_{\pq(r)}(a)&=W(e_2a-ae_2)=Wa\\
\operatorname{ad}_{\pq(r)}(a^*)&=W(e_2a^*-a^*e_2)=-Wa^*
\end{aligned}
\]
Reading off the coefficients of $a$ and $a^*$ as in \eqref{atwoautomorphismcoordinates} gives
\begin{equation}\label{atwoquillenmap}
\Delta_{\mathrm{ad}}(r)=(W,-W),\qquad W=P_2(z)-P_1(-z)
\end{equation}

\smallskip
\noindent\textbf{Degree 0.}
By \eqref{atwoquillenmap}, $r$ lies in the kernel precisely when $P_1(-z)=P_2(z)$.
Writing $P(z)$ for this common value gives
\[
\hhzc{\pq}\cong\ker\Delta_{\mathrm{ad}}
=\bigl\{(P(-t_1),P(t_2))\mid P\in k[z]\bigr\}\cong k[z]
\]

\smallskip
\noindent\textbf{Degree 1.}
We claim that $[(U,V)]=[(U+V,0)]$ in $\hhoc{\pq}$.
Indeed, every $W\in k[z]$ occurs in \eqref{atwoquillenmap} by taking
$r=(0,W(t_2))$. Thus $\operatorname{Im}(\Delta_{\mathrm{ad}})=k[z](1,-1)$,
and taking $W=V$ gives the claim. Since adding $(W,-W)$ preserves the sum,
the representative $(U+V,0)$ is unique. By Lemma~\ref{atwoautomorphisms}
we obtain
\[
\begin{aligned}
\hhoc{\pq}&\cong k[z]\mu\cong k[z]\\
{[(U,V)]}&\longmapsto \delta_{U,V}(\mu)=(U+V)\mu\longmapsto U+V
\end{aligned}
\]
The second map is the inverse of $g(z)\mapsto g(z)\mu$, which is injective since the nonzero elements $z^m\mu$ have distinct lengths.

\end{proof}

\clearpage
\section{Applications to quiver varieties}\label{sectionquivervarieties}
We use the description of $\hhoc{\pq}$ in Section~\ref{sectionpreprojective} to construct its Lie algebra action on the affine quiver variety $\mathcal M(Q,\mathbf d)$. We conclude with the explicit formula for $\Psi_{\mathbf1}$ on $\mathbb A^2$ and determine its image. We write $\op{Vect}(X):=\Gamma(X,T_X)$.

\begin{kong}
Let $Q=(Q_0,Q_1)$ be a finite quiver and $\mathbf d=(d_i)_{i\in Q_0}$ a dimension vector. Set $V_i=k^{d_i}$. The representation space is the affine space
\[
\op{Rep}_{\mathbf d}(kQ)
=
\bigoplus_{a_i \in Q_1}
\op{Hom}_k(V_{s(a_i)},V_{t(a_i)}) 
\]
For the path algebra of the doubled quiver $\kq$, it is
\[
\repd
=
\bigoplus_{a_i \in Q_1}(
\op{Hom}_k(V_{s(a_i)},V_{t(a_i)})\oplus 
\op{Hom}_k(V_{t(a_i)},V_{s(a_i)}))
\]

The group $G_{\mathbf d}:=\prod_{j\in Q_0}\op{GL}(V_j)$ acts by changes of bases at the vertices. For an arrow $a:i\to j$ we have
\[
(g\cdot A)_a=g_j A_a g_i^{-1}
\]
The trace pairing identifies $\mathfrak g_{\mathbf d}^*$ with $\bigoplus_{j\in Q_0}\op{End}_k(V_j)$ and $\repd$ with $T^*\op{Rep}_{\mathbf d}(kQ)$. The corresponding \textbf{moment map} is
\[
\mu_{\mathbf d}:
\repd
\longrightarrow\mathfrak{g}^*_{\mathbf d}
\]

Write $Q_1=\{a_1,\ldots,a_m\}$ and
$\bar Q_1=\{a_1,\ldots,a_m,a_1^*,\ldots,a_m^*\}$. Let
$A_i:V_{s(a_i)}\to V_{t(a_i)}$ and
$A_i^*:V_{t(a_i)}\to V_{s(a_i)}$
be the maps assigned to $a_i$ and $a_i^*$, respectively. We write

\[
A=(A_1,\ldots,A_m, A_1^*,\ldots,A_m^*) \in\repd
\]

The point $A$ determines a representation

\begin{equation}\label{roa}
\rho_A:k\overline Q
\longrightarrow
\operatorname{End}_k\left(\bigoplus_{j\in Q_0}V_j\right)
\end{equation}

Here $e_j$ acts by projection onto $V_j$ and each arrow acts by the corresponding matrix. In these coordinates

\begin{equation}\label{momap}
\mu_{\mathbf d}(A)=
\left(
\sum_{t(a_i)=j}A_iA_i^*
-
\sum_{s(a_i)=j}A_i^*A_i
\right)_{j\in Q_0}
\in
\bigoplus_{j\in Q_0}\op{End}_k(V_j)
\end{equation}

The source of $\pq$ in Definition~\ref{preprojectivemorphism} is the path algebra of the quiver on $Q_0$ with one loop $t_j$ at each vertex and no other arrows. Restriction along $\pq$ gives
\[
\pq^*:\repd\longrightarrow\op{Rep}_{\mathbf d}\left(\prod_{j\in Q_0} k[t_j]\right),\qquad \rho_A\longmapsto\rho_A\circ\pq
\]

\end{kong}

\begin{lemma}\label{pqmoment}
Under the trace pairing, $\pq^*$ is the moment map $\mu_{\mathbf d}$ of \eqref{momap}.
\end{lemma}
\begin{proof}
Choosing the image of each $t_j$ amounts to choosing an endomorphism of $V_j$. Hence
\[
\op{Rep}_{\mathbf d}\left(\prod_{j\in Q_0}k[t_j]\right)
\cong\bigoplus_{j\in Q_0}\op{End}_k(V_j)\cong\mathfrak g_{\mathbf d}^*
\]
For each $j\in Q_0$, the $j$-th component of $\pq^*(A)$ is
\[
(\rho_A\circ\pq)(t_j)=\rho_A(\mu_j)
=\sum_{t(a_i)=j}A_iA_i^*-\sum_{s(a_i)=j}A_i^*A_i
=\mu_{\mathbf d,j}(A)
\]
\end{proof}

\begin{definition}
The affine quiver variety at zero is
\[
\mathcal M(Q,\mathbf d):=\mu_{\mathbf d}^{-1}(0)\mathbin{/\!\!/}G_{\mathbf d}
=\op{Spec}\!\left(\mathcal O(\mu_{\mathbf d}^{-1}(0))^{G_{\mathbf d}}\right)
\]
By Definition~\ref{preprojectivealgebras} and Lemma~\ref{pqmoment}, a representation lies in the zero fiber precisely when it factors through $\Pi(Q)$. Thus $\mu_{\mathbf d}^{-1}(0)=\op{Rep}_{\mathbf d}(\Pi(Q))$.
\end{definition}

We recall two constructions from \cite{ginzburg2001noncommutative} and \cite{ginzburg2005lectures}.

\begin{definition}\label{vectorfieldofderivation}
Let $\rho_A$ be the representation in \eqref{roa}.
\begin{enumerate}
\item The \textbf{trace function} of a necklace $u=[p]\in\nq$ is
\[
F_u:\repd\longrightarrow\mathbb A^1,\qquad A\longmapsto\op{Tr}(\rho_A(p))
\]
This is independent of $p$ since the trace vanishes on commutators.
\item Since $\repd$ is a vector space, we have $T_A\repd\cong\repd$. A derivation $\delta\in\op{Der}_{kQ_0}(\kq)$ induces the \textbf{vector field}
\[
V_\delta(A)=\bigl(\rho_A(\delta(a_1)),\ldots,\rho_A(\delta(a_m)),
\rho_A(\delta(a_1^*)),\ldots,\rho_A(\delta(a_m^*))\bigr)
\]
Indeed, for $a:i\to j$ we have $\delta(a)=\delta(e_jae_i)=e_j\delta(a)e_i$, so each component has the required size. Its entries are polynomials in the entries of $A$ since paths act by matrix products. We can read off the $a_j$-component of $V_\delta(A)$ from the following square
\[
\begin{tikzcd}[row sep=large,column sep=large]
a_j \arrow[r,"\delta"] \arrow[d,"\rho_A"']
  & \delta(a_j) \arrow[d,"\rho_A"] \\
A_j \arrow[r,"V_\delta"'] & \rho_A(\delta(a_j))
\end{tikzcd}
\]
In the bottom row we apply $V_\delta$ to the matrix-valued coordinate function $A\mapsto A_j$ and evaluate at $A$. The same rule applies to $a_j^*$.
\end{enumerate}
\end{definition}

\begin{lemma}\label{traceandvectorfields}
Let $Q$ be a finite quiver and $\mathbf d$ a dimension vector.
\begin{enumerate}
\item Each $F_u$ is $G_{\mathbf d}$-invariant and thus defines a function on $\mathcal M(Q,\mathbf d)$, also denoted by $F_u$.
\item For $\delta,\delta'\in\op{Der}_{kQ_0}(\kq)$, the vector field $V_\delta$ is $G_{\mathbf d}$-equivariant and
\[
V_\delta(F_u)=F_{\delta(u)},\qquad [V_\delta,V_{\delta'}]=V_{[\delta,\delta']}
\]
Here $\delta([p])=[\delta(p)]$.
\item If $\delta$ preserves the two-sided ideal generated by the $\mu_i$, then $V_\delta$ descends to $\mathcal M(Q,\mathbf d)$. This passage preserves commutators. By abuse of notation, we also denote the induced vector fields on $\mu_{\mathbf d}^{-1}(0)$ and $\mathcal M(Q,\mathbf d)$ by $V_\delta$.
\end{enumerate}
\end{lemma}

\begin{proof}
For $(1)$ and $(2)$, the identity $\rho_{g\cdot A}(p)=g\rho_A(p)g^{-1}$ gives invariance after taking traces and equivariance after substituting $p=\delta(a)$ for each arrow $a$.
For the matrix-valued function $f_p(A):=\rho_A(p)$ we have
\begin{equation}\label{derivationevaluation}
V_\delta(f_p)=f_{\delta(p)}\qquad(p\in\kq)
\end{equation}
This holds on arrows and vertex idempotents by definition and extends to products by the Leibniz rule. For $u=[p]$, the left square below is \eqref{derivationevaluation} and the right square commutes by linearity of the trace
\[
\begin{tikzcd}[row sep=large,column sep=large]
p \arrow[r,mapsto] \arrow[d,"\delta"']
  & f_p \arrow[r,"\op{Tr}"] \arrow[d,"V_\delta"]
  & F_u \arrow[d,"V_\delta"] \\
\delta(p) \arrow[r,mapsto]
  & f_{\delta(p)} \arrow[r,"\op{Tr}"'] & F_{\delta(u)}
\end{tikzcd}
\]
Applying \eqref{derivationevaluation} twice gives
\[
[V_\delta,V_{\delta'}](f_a)=f_{\delta\delta'(a)-\delta'\delta(a)}=V_{[\delta,\delta']}(f_a)
\]
The entries of the $f_a$ generate the coordinate ring, proving the second identity.

For $(3)$, restriction of functions to the zero fiber gives the short exact sequence
\[
0\longrightarrow I\longrightarrow\mathcal O(\repd)
\xrightarrow{\op{res}}\mathcal O(\mu_{\mathbf d}^{-1}(0))
\longrightarrow 0
\]
Here $I$ is the defining ideal of the zero fiber. The scheme-theoretic zero fiber is cut out by the entries of the matrices $\mu_{\mathbf d,i}$, so
\[
I=\ker(\op{res})=
\bigl((\mu_{\mathbf d,i})_{rs}\mid i\in Q_0,\ 1\leq r,s\leq d_i\bigr)
\]
By hypothesis, each $\delta(\mu_i)$ is a sum of terms $p\mu_j q$ with $p,q\in\kq$. By \eqref{derivationevaluation},
\[
V_\delta(\mu_{\mathbf d,i})=V_\delta(f_{\mu_i})=f_{\delta(\mu_i)}
\]
The right-hand side is a sum of products $f_p f_{\mu_j} f_q$. Each entry of such a product is a linear combination of entries of $\mu_{\mathbf d,j}$ with coefficients in $\mathcal O(\repd)$. Thus $V_\delta$ sends every generator of $I$ into $I$, and the Leibniz rule gives $V_\delta(I)\subseteq I$.

If $h_1$ and $h_2$ have the same restriction to the zero fiber, then $h_1-h_2\in I$, so
\[
V_\delta(h_1)-V_\delta(h_2)=V_\delta(h_1-h_2)\in I
\]
It follows that $[h]\mapsto[V_\delta(h)]$ is well defined on $\mathcal O(\mu_{\mathbf d}^{-1}(0))\cong\mathcal O(\repd)/I$. This map inherits the Leibniz rule from $V_\delta$ and hence is a derivation. By equivariance it preserves the invariant subring $\mathcal O(\mathcal M(Q,\mathbf d))$. The left square records passage to the zero fiber and the right square records restriction to invariant functions
\[
\begin{tikzcd}[row sep=large,column sep=1.6em]
\mathcal O(\repd) \arrow[r,two heads] \arrow[d,"V_\delta"']
  & \mathcal O(\mu_{\mathbf d}^{-1}(0)) \arrow[d,"V_\delta"]
  & \mathcal O(\mathcal M(Q,\mathbf d)) \arrow[l,hook] \arrow[d,"V_\delta"] \\
\mathcal O(\repd) \arrow[r,two heads]
  & \mathcal O(\mu_{\mathbf d}^{-1}(0))
  & \mathcal O(\mathcal M(Q,\mathbf d)) \arrow[l,hook]
\end{tikzcd}
\]
Here we use $V_\delta$ also for the induced derivation on the zero fiber. Taking the quotient and restricting both commute with taking commutators.
\end{proof}

The following proposition may be well known to experts:
\begin{proposition}\label{necklacehamiltonian}
For $u\in\nq$, let $X_u$ be the necklace derivation of \eqref{xu}. We have
\[
V_{X_u}=H_{F_u}
\]
on $\repd$, and this vector field descends to the Hamiltonian vector field $H_{F_u}$ on $\mathcal{M}(Q,\mathbf d)$. Furthermore, for all $u,v\in\nq$,
\[
\{F_u,F_v\}=F_{[u,v]_{\nq}},
\qquad
[H_{F_u},H_{F_v}]=H_{F_{[u,v]_{\nq}}}
\]
both on $\repd$ and on $\mathcal{M}(Q,\mathbf d)$.
\end{proposition}

\begin{proof}
\noindent\textbf{Step 1.} On $\repd$ we use the conventions
\[
\omega_{\mathbf d}=\sum_{a_j\in Q_1}\op{Tr}(d_{\mathrm{dR}}A_j^*\wedge d_{\mathrm{dR}}A_j),
\qquad \iota_{H_F}\omega_{\mathbf d}=d_{\mathrm{dR}}F,\qquad \{F,G\}=H_F(G)
\]
Since $\omega_{\mathbf d}$ is nondegenerate, the map $V\mapsto\iota_V\omega_{\mathbf d}$ is injective. Thus, to prove $V_{X_u}=H_{F_u}$, it suffices to show that
\[
d_{\mathrm{dR}}F_u=\iota_{V_{X_u}}\omega_{\mathbf d}
\]
We compute the left-hand side. Differentiating the trace of a closed path one factor at a time and moving the differentiated factor to the end by cyclicity gives the cyclic derivatives. By \eqref{xu},
\[
\begin{aligned}
d_{\mathrm{dR}}F_u
&=\sum_{a_j\in Q_1}\op{Tr}\!\left(
\rho_A\!\left(\frac{\partial u}{\partial a_j}_{\mathrm{cyc}}\right)d_{\mathrm{dR}}A_j
+\rho_A\!\left(\frac{\partial u}{\partial a_j^*}_{\mathrm{cyc}}\right)d_{\mathrm{dR}}A_j^*\right)\\
&=\sum_{a_j\in Q_1}\op{Tr}\!\left(\rho_A(X_u(a_j^*))d_{\mathrm{dR}}A_j
-\rho_A(X_u(a_j))d_{\mathrm{dR}}A_j^*\right)\\
&=\iota_{V_{X_u}}\omega_{\mathbf d}
\end{aligned}
\]
For $u=[e_i]$ both sides vanish. Nondegeneracy of $\omega_{\mathbf d}$ gives $V_{X_u}=H_{F_u}$. In other words, the following square commutes
\[
\begin{tikzcd}[row sep=large,column sep=huge]
\nq \arrow[r,"{u\mapsto X_u}"] \arrow[d,"{u\mapsto F_u}"']
  & \op{Der}_{kQ_0}(\kq) \arrow[d,"{\delta\mapsto V_\delta}"] \\
\mathcal O(\repd) \arrow[r,"{F\mapsto H_F}"'] & \op{Vect}(\repd)
\end{tikzcd}
\]

\smallskip
\noindent\textbf{Step 2.} By Remark~\ref{necklaceextension}, $X_u(\mu_i)=0$ for every $i$. Hence Lemma~\ref{traceandvectorfields}(3) gives a descended vector field $V_{X_u}$. On invariant functions, $\op{res}$ is Poisson by Hamiltonian reduction \cite[Remark~6.4.2 and Theorem~6.4.3]{CrawleyBoeveyEtingofGinzburg2007} and surjective since $G_{\mathbf d}$ is reductive in characteristic zero. For every invariant function $h$ on $\repd$,
\[
V_{X_u}(\op{res}(h))=\op{res}(\{F_u,h\})=\{\op{res}(F_u),\op{res}(h)\}
\]
Since $\op{res}$ is surjective, this identifies $V_{X_u}$ with $H_{F_u}$ on the quotient.

\smallskip
\noindent\textbf{Step 3.} By Lemma~\ref{traceandvectorfields}(2) and Lemma~\ref{necklaceaction}, on $\repd$ we have
\[
\{F_u,F_v\}=V_{X_u}(F_v)=F_{X_u(v)}=F_{[u,v]_{\nq}}
\]
Applying $\op{res}$ gives the same formula on $\mathcal M(Q,\mathbf d)$. In both cases the Jacobi identity gives $[H_{F_u},H_{F_v}]=H_{\{F_u,F_v\}}$.
\end{proof}

\begin{remark}
On $\repd$, the trace map $u\mapsto F_u$ takes the necklace Lie bracket to the Poisson bracket by \cite[Proposition~3.5]{ginzburg2001noncommutative}.
Restriction of $G_{\mathbf d}$-invariant functions to $\mu_{\mathbf d}^{-1}(0)$ preserves the Poisson bracket by \cite[Theorem~6.4.3(i)--(ii) and \S11.2]{CrawleyBoeveyEtingofGinzburg2007}.
This gives the classical necklace action on the affine quotient. To obtain the action of $\hhoc{\pq}$ from Theorem~\ref{necklie}, we must pass to $\nq/\mathfrak c$ and include the direction $\delta_E$.
\end{remark}

\begin{theorem}\label{quiveraction}
Let $Q$ be a finite connected quiver other than $A_1$ or $A_2$. For every dimension vector $\mathbf d$ there is a Lie algebra homomorphism
\[
\Psi_{\mathbf d}:\hhoc{\pq}\longrightarrow\op{Vect}(\mathcal M(Q,\mathbf d)),\qquad
(u,\lambda)\longmapsto H_{F_u}+\lambda E
\]
Here $F_u$ is computed using any representative of $u$ in $\nq$, and $E$ is induced by $V_{\delta_E}(A)=\tfrac12 A$.
\end{theorem}

\begin{proof}
By the proof of Proposition~\ref{autktt}, every $\delta\in\aut{\pq}$ annihilates the vertex idempotents and satisfies $\delta(\mu_i)=\lambda\mu_i$ for all $i\in Q_0$ and some $\lambda\in k$. Thus $\delta$ preserves the two-sided ideal generated by the $\mu_i$. Lemma~\ref{traceandvectorfields}(2)--(3) therefore gives a Lie algebra action of $\aut{\pq}$ on $\mathcal M(Q,\mathbf d)$ by $\delta\mapsto V_\delta$.

By the proof of Proposition~\ref{computation} and Theorem~\ref{necklie}, the projection $\aut{\pq}\twoheadrightarrow\hhoc{\pq}$ is a Lie algebra homomorphism with kernel
\[
\op{Im}(\Delta_{\mathrm{ad}})=\{X_c\mid c\in\mathfrak c\}
\]
It remains to show that each $X_c$ acts trivially. By Proposition~\ref{necklacecenter}, $\mathfrak c$ is spanned by $[e_i]$ and $[\mu_i^r]$ for $i\in Q_0$ and $r\geq 1$. On the zero fiber we have
\[
F_{[e_i]}=d_i,\qquad F_{[\mu_i^r]}=\op{Tr}(\mu_{\mathbf d,i}^r)=0
\]
Thus $F_c$ is constant on $\mathcal M(Q,\mathbf d)$, so $V_{X_c}=H_{F_c}=0$ by Proposition~\ref{necklacehamiltonian}. Hence the action factors uniquely through $\hhoc{\pq}$
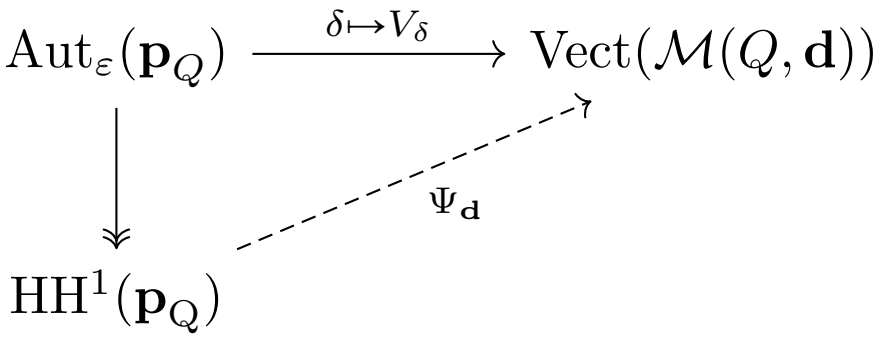
\[
\begin{tikzcd}[row sep=large,column sep=huge]
\aut{\pq} \arrow[r,"{\delta\mapsto V_\delta}"] \arrow[d,two heads]
  & \op{Vect}(\mathcal M(Q,\mathbf d)) \\
\hhoc{\pq} \arrow[ur,dashed,"\Psi_{\mathbf d}"'] &
\end{tikzcd}
\]
The class of $X_u+\lambda\delta_E$ acts by $V_{X_u}+\lambda V_{\delta_E}=H_{F_u}+\lambda E$, as claimed.
\end{proof}

\begin{example}
Let $Q$ have one vertex and one loop $a$, and take $\mathbf d=\mathbf1$. A representation is a pair of scalars $A=(x,y)$ assigned to $a,a^*$, respectively. Since $xy-yx=0$ and $\op{GL}_1$ acts trivially, $\mathcal M(Q,\mathbf1)=\mathbb A^2$.

For $u\in\nq/\mathfrak c$, choose a necklace representative and evaluate it at $a=x$, $a^*=y$ to obtain $F_u(x,y)$. Changing the representative adds only a constant to $F_u$ by the proof of Theorem~\ref{quiveraction}.

Write $H_{F_u}=P_1\partial_x+P_2\partial_y$. For $\omega=dy\wedge dx$, we have
\[
\begin{aligned}
\iota_{H_{F_u}}\omega
&=dy(H_{F_u})\,dx-dx(H_{F_u})\,dy=P_2\,dx-P_1\,dy\\
d_{\mathrm{dR}}F_u
&=\frac{\partial F_u}{\partial x}\,dx+\frac{\partial F_u}{\partial y}\,dy
\end{aligned}
\]
By definition, $\iota_{H_{F_u}}\omega=d_{\mathrm{dR}}F_u$. Comparing the coefficients of $dx$ and $dy$ gives $P_2=\partial_x F_u$ and $P_1=-\partial_y F_u$. Hence
\[
H_{F_u}=-(\partial_y F_u)\partial_x+(\partial_x F_u)\partial_y
\]
Substituting this expression and $E=\tfrac12(x\partial_x+y\partial_y)$ into the formula $\Psi_{\mathbf1}(u,\lambda)=H_{F_u}+\lambda E$ of Theorem~\ref{quiveraction}, we obtain
\[
\Psi_{\mathbf1}(u,\lambda)
=\left(-\frac{\partial F_u}{\partial y}+\frac{\lambda x}{2}\right)\partial_x
+\left(\frac{\partial F_u}{\partial x}+\frac{\lambda y}{2}\right)\partial_y
\]
For instance, the first two classes below give constant vector fields, while the last one gives $E$.
\[
\begin{array}{c|c|c}
(u,\lambda)&F_u(x,y)&\Psi_{\mathbf1}(u,\lambda)\\ \hline
(a,0)&x&\partial_y\\[2pt]
(a^*,0)&y&-\partial_x\\[2pt]
(a^2/2,0)&x^2/2&x\partial_y\\[2pt]
(aa^*,0)&xy&-x\partial_x+y\partial_y\\[2pt]
(0,1)&0&\tfrac12(x\partial_x+y\partial_y)
\end{array}
\]
\end{example}

We can describe the image of the $\op{Im}\Psi_{\mathbf1}$ as following:

\begin{proposition}\label{affineplaneoperations}
We have
\[
\op{Im}\Psi_{\mathbf1}
=\bigl\{Y\in\op{Vect}(\mathbb A^2)\mid \op{div}_\omega(Y)\in k\bigr\}
\]
\end{proposition}

\begin{proof}
Since Hamiltonian vector fields have zero divergence and $\op{div}_\omega(E)=1$, we have
\[
\op{div}_\omega\bigl(\Psi_{\mathbf1}(u,\lambda)\bigr)
=\op{div}_\omega(H_{F_u}+\lambda E)=\lambda
\]

Conversely, suppose that $\op{div}_\omega(Y)=\lambda\in k$. Then $Z=Y-\lambda E$ has zero divergence. Since $\omega$ is closed, Cartan's formula gives
\[
d_{\mathrm{dR}}(\iota_Z\omega)=\mathcal L_Z\omega=\op{div}_\omega(Z)\,\omega=0
\]

Since \(H^1_{\mathrm{dR}}(\mathbb A^2)=0\), the \(1\)-form \(\iota_Z\omega\) is closed if and only if it is exact, thus we know $\iota_Z\omega=d_{\mathrm{dR}}F$ for some $F\in k[x,y]$, so $Z=H_F$.

By the proof of Theorem~\ref{quiveraction}, central necklaces have constant trace. Thus the trace map induces
\[
\nq/\mathfrak c\twoheadrightarrow k[x,y]/k,\qquad
u\longmapsto F_u+k
\]
This map is surjective since $F_{[a^r(a^*)^s]}(x,y)=x^ry^s$ for all $r,s\geq 0$ and these monomials span $k[x,y]$.
Choose $u\in\nq/\mathfrak c$ mapping to $F+k$. Since $F_u-F$ is constant, we have $d_{\mathrm{dR}}F_u=d_{\mathrm{dR}}F$ and hence $H_{F_u}=H_F$. It follows that
\[
Y=H_F+\lambda E=H_{F_u}+\lambda E=\Psi_{\mathbf1}(u,\lambda)
\]
\end{proof}

\clearpage

\appendix
\section{Proof of Lemma \ref{formulaone}}\label{appendix}
Lemma \ref{formulaone} provides the general formula for the relative Hochschild differential acting on circle products. This formula is crucial for subsequently proving that $\op{HH}^{\bullet}(\rts)$ is a graded commutative algebra and for the explicit construction of the relative Gerstenhaber bracket. 

The underlying idea of the proof is straightforward: we explicitly expand both sides of the equation and verify their equality. However, since the actual expansion generates a massive number of terms, we systematically classify them into five distinct types (Type A through Type E) to facilitate comparison and recombination. Due to its considerable length, the detailed proof is deferred to this Appendix.
\begin{proposition}[Lemma \ref{formulaone}]
Let $\alpha \in C^i(R, R)$ and $\gamma \in C^{j}(R, S)$,\newline then the Hochschild differential of their circle product $\gamma \circ \alpha \in C^{i+j-1}(R;S)$ is given by:
\begin{equation*}
    d_{R,S}(\gamma \circ \alpha) = (-1)^{|\alpha|-1}(d_{R,S}\gamma) \circ \alpha+ \gamma \circ d_R \alpha +(-1)^{|\alpha|}(f_*\alpha \cup \gamma - (-1)^{|\alpha||\gamma|} \gamma \cup f_*\alpha)
\end{equation*}
\end{proposition}

\begin{proof}
We compute $d_{R,S}(\gamma \circ \alpha)$ directly from the definition, we have:

\begin{align*}
    d_{R,S}(\gamma \circ \alpha)(r_1, \dots, r_{i+j}) &= f(r_1)\cdot\gamma \circ \alpha(r_2, \dots, r_{i+j})  \\
    &\quad + \sum_{p=1}^{i+j-1} (-1)^p \gamma \circ \alpha(r_1, \dots, r_p r_{p+1}, \dots, r_{i+j}) \\
    &\quad + (-1)^{i+j}\gamma \circ \alpha(r_1, \dots, r_{i+j-1})\cdot f(r_{i+j}) 
\end{align*}

We observe that the computation of the middle term will split into three cases based on the position of the multiplication $r_p r_{p+1}$ (index $p$) and the position of the insertion of $\alpha$ (index $k$), by definition, we have:
\begin{align*}
     & \sum_{p=1}^{i+j-1} (-1)^p (\gamma \circ \alpha)\Bigl(r_1, \dots, r_p r_{p+1}, \dots, r_{i+j}\Bigr) \\[10pt]
    &= \sum_{k=1}^{j} (-1)^{(i-1)(k-1)} \Bigg[ 
        \sum_{p=1}^{k-1} (-1)^p \gamma\Bigl(r_1, \dots, \underbrace{r_p r_{p+1}}_{\text{Left of } \alpha}, \dots, r_{k}, \alpha(r_{k+1}, \dots), \dots, r_{i+j}\Bigr) \\
        &\quad + \sum_{p=k}^{k+i-1} (-1)^p \gamma\Bigl(r_1, \dots, r_{k-1}, \alpha(r_k, \dots, \underbrace{r_p r_{p+1}}_{\text{Inside } \alpha}, \dots, r_{k+i}), r_{k+i+1}, \dots, r_{i+j}\Bigr) \\
        &\quad + \sum_{p=k+i}^{i+j-1} (-1)^p \gamma\Bigl(r_1, \dots, \alpha(r_k, \dots, r_{k+i-1}), r_{k+i}, \dots, \underbrace{r_p r_{p+1}}_{\text{Right of } \alpha}, \dots, r_{i+j}\Bigr) 
    \Bigg] \\[10pt]
\end{align*}

We denote the terms where multiplication on left/right of $\alpha$ as $M_{\text{outside}}$, and multiplication on the inside as $M_{\text{inside}}$, and write $f(r_1)\cdot\gamma \circ \alpha(r_2, \dots, r_{i+j}) + (-1)^{i+j}\gamma \circ \alpha(r_1, \dots, r_{i+j-1})\cdot f(r_{i+j}) $ as $M_{\text{bound}}$
We have:
\begin{equation}\label{decomone}
    d_{R,S}(\gamma \circ \alpha) = M_{\text{outside}}  + M_{\text{inside}} +M_{\text{bound}}
\end{equation}
    
Let us compute the right hand side, note $(d_{R,S}\gamma) \circ \alpha \in C^{i+j}(R, S)$, by the definition of the circle product, we insert $\alpha$ into the arguments of $d_{R,S} \gamma$. Since $d_{R,S} \gamma$ takes $j+1$ arguments, there are $j+1$ places to insert $\alpha$.

\begin{align*}
    &((d_{R,S} \gamma) \circ \alpha)(r_1, \dots, r_{i+j}) \\
    &= \sum_{k=1}^{j+1} (-1)^{(i-1)(k-1)} (d_{R,S} \gamma)\Bigl( r_1, \dots, r_{k-1}, \alpha(r_k, \dots, r_{k+i-1}), r_{k+i}, \dots, r_{i+j} \Bigr) \\
    &= (d_{R,S} \gamma)\Bigl( \alpha(r_1, \dots, r_{i}), r_{i+1}, \dots, r_{i+j} \Bigr)  \\
    &\quad + \sum_{k=2}^{j} (-1)^{(i-1)(k-1)} (d_{R,S} \gamma)\Bigl( r_1, \dots, r_{k-1}, \alpha(r_k, \dots, r_{k+i-1}), r_{k+i}, \dots, r_{i+j} \Bigr)  \\
    &\quad + (-1)^{(i-1)j} (d_{R,S} \gamma)\Bigl( r_1, \dots, r_{j}, \alpha(r_{j+1}, \dots, r_{i+j}) \Bigr)
\end{align*}

Let us compute the left bound term and right bound term first, the left bound term is:

\begin{align*}
  T_{\text{Left bound}} &= (d_{R,S} \gamma)\Bigl( \alpha(r_1, \dots, r_{i}), r_{i+1}, \dots, r_{i+j} \Bigr) \\
    &= \underbrace{f_*\alpha \cup \gamma (r_1,\dots, r_{i+j} )}_{\text{Type A}} \\ 
    &\quad \underbrace{- \gamma\Bigl( \alpha(r_1, \dots, r_{i}) \cdot r_{i+1}, r_{i+2}, \dots \Bigr)}_{\text{Type D}} \\
    &\quad + \underbrace{\sum_{p=2}^{j} (-1)^p \gamma\Bigl( \alpha(r_1, \dots, r_{i}), \dots, r_{i+p-1}r_{i+p}, \dots \Bigr)}_{\text{Type E}} \\
    &\quad + \underbrace{(-1)^{j+1} \gamma(\alpha(r_1, \dots, r_{i}), \dots, r_{i+j-1}) f(r_{i+j})}_{\text{Type B}}
\end{align*}

When $k=j+1$, $\alpha$ is inserted at the last position:

\begin{align*} 
     T_{\text{Right bound}} &= \underbrace{(-1)^{(i-1)j} f(r_1) \gamma(r_2, \dots, \alpha(\dots))}_{\text{Type B}} \\
    &\quad + \underbrace{\sum_{p=1}^{j-1} (-1)^{(i-1)j + p} \gamma(\dots, r_p r_{p+1}, \dots, \alpha(\dots))}_{\text{Type E}} \\
    &\quad + \underbrace{(-1)^{ij} \gamma(r_1, \dots, r_j \cdot \alpha(\dots))}_{\text{Type C} } \\
    &\quad \underbrace{- (-1)^{ij} \gamma \cup f_*\alpha}_{\text{Type A}}
\end{align*}

In the middle term
\[
\sum\limits_{k=2}^{j} (-1)^{(i-1)(k-1)}(d_{R,S} \gamma)\Bigl( r_1, \dots, r_{k-1}, \alpha(r_k, \dots, r_{k+i-1}), r_{k+i}, \dots, r_{i+j} \Bigr),
\]
for each fixed $k$, we write  $T_k:=\allowbreak (d_{R,S} \gamma)\Bigl( r_1, \dots, r_{k-1}, \alpha(r_k, \dots, r_{k+i-1}), r_{k+i}, \dots, r_{i+j} \Bigr)$, we have:

$$\begin{aligned}
T_k &=  f(r_1) \gamma\Bigl( r_2, \dots, r_{k-1}, \alpha(r_k, \dots), \dots, r_{i+j} \Bigr) \\
&\quad + \sum_{p=1}^{k-2} (-1)^p \gamma\Bigl( \dots, \underbrace{r_p r_{p+1}}_{\text{ disjoint multiplication on left of } \alpha}, \dots, \alpha, \dots \Bigr) \\
&\quad  + (-1)^{k-1} \gamma\Bigl( \dots, r_{k-2}, \underbrace{r_{k-1} \cdot \alpha(r_k, \dots)}_{\text{left multiplication with } \alpha}, r_{k+i}, \dots \Bigr) \\
&\quad + (-1)^{k} \gamma\Bigl( \dots, r_{k-1}, \underbrace{\alpha(r_k, \dots) \cdot r_{k+i}}_{\text{right multiplication with } \alpha }, r_{k+i+1}, \dots \Bigr) \\
&\quad + \sum_{p=k+1}^{j} (-1)^p \gamma\Bigl( \dots, \alpha, \dots, \underbrace{r_{p+i-1} r_{p+i}}_{\text{disjoint multiplication on right of } \alpha \text{ }}, \dots \Bigr) \\
&\quad + (-1)^{j+1} \gamma\Bigl( r_1, \dots, \alpha(r_k, \dots), \dots, r_{i+j-1} \Bigr) f(r_{i+j}) 
\end{aligned}$$

Now we collect the disjoint multiplication terms and bound terms for each $k$ in the sum together written as $\Sigma_{\text{disjoint}}$, and collect those terms contain multiplication with $\alpha$ written as $\Sigma_{\text{joint}}$, we know:

$$\begin{aligned}
\Sigma_{\text{disjoint}} &= \sum_{k=2}^{j} (-1)^{(i-1)(k-1)} \Bigg( \\
&\qquad \underbrace{f(r_1) \gamma\Bigl( r_2, \dots, r_{k-1}, \alpha(r_k, \dots), \dots, r_{i+j} \Bigr)}_{\text{Type B}} \\
&\qquad + \underbrace{(-1)^{j+1} \gamma\Bigl( r_1, \dots, \alpha(r_k, \dots), \dots, r_{i+j-1} \Bigr) f(r_{i+j})}_{\text{Type B}}  \\
&\quad + \underbrace{\sum_{p < k-1} (-1)^p \gamma(\dots, r_p r_{p+1}, \dots, \alpha, \dots)}_{\text{Type E}} \\
&\quad + \underbrace{\sum_{p > k} (-1)^p \gamma(\dots,\alpha,\dots, r_{p+i-1} r_{p+i}, \dots)}_{\text{Type E}} \Bigg)
\end{aligned}$$

$$\begin{aligned}
\Sigma_{\text{joint}} &= \underbrace{ \sum_{k=2}^{j} (-1)^{i(k-1)} \gamma\Bigl( r_1, \dots, r_{k-1} \cdot \alpha(r_k, \dots), \dots \Bigr)}_{\text{Type C}} \\
&\quad + \underbrace{\sum_{k=2}^{j} (-1)^{ik - i + 1} \gamma\Bigl( r_1, \dots, \alpha(r_k, \dots) \cdot r_{k+i}, \dots \Bigr)}_{\text{Type D}}
\end{aligned}$$

$$T_{\text{Middle}}= \Sigma_{\text{disjoint}} +\Sigma_{\text{joint}}$$

We can sum those together 
$$((d_{R,S} \gamma) \circ \alpha)(r_1, \dots, r_{i+j}) = T_{\text{Left bound}} +  T_{\text{Right bound}} +\Sigma_{\text{disjoint}} +\Sigma_{\text{joint}}$$

In the above sum, we collect the same type in different terms together:
\begin{itemize}

    \item \textbf{Type A} consists of cup product:
     $$\text{Type A} = f_*\alpha \cup \gamma - (-1)^{ij} \gamma \cup f_*\alpha$$
    
    \item \textbf{Type B} consists of $f(r_1)$ or $f(r_{i+j})$:
    \begin{align*}
       &\text{Total Type B} \\
       &=(-1)^{j+1} \gamma(\alpha(r_1, \dots, r_{i}), \dots, r_{i+j-1}) f(r_{i+j}) \\
       &\quad + (-1)^{(i-1)j} f(r_1) \gamma(r_2, \dots, \alpha(\dots)) \\
       &\quad + \sum_{k=2}^{j} (-1)^{(i-1)(k-1)}\Bigg( f(r_1) \gamma\Bigl( r_2, \dots, r_{k-1}, \alpha(r_k, \dots), \dots, r_{i+j} \Bigr) \\
       &\qquad + (-1)^{j+1} \gamma\Bigl( r_1, \dots, \alpha(r_k, \dots), \dots, r_{i+j-1} \Bigr) f(r_{i+j}) \Bigg)\\
       &= \sum_{k=2}^{j+1} (-1)^{(i-1)(k-1)} f(r_1) \gamma\Bigl( r_2, \dots, r_{k-1}, \alpha(r_k, \dots), \dots, r_{i+j} \Bigr) \\
       &+ (-1)^{j+1} \sum_{k=1}^{j} (-1)^{(i-1)(k-1)}  \gamma\Bigl( r_1, \dots, \alpha(r_k, \dots), \dots, r_{i+j-1} \Bigr) f(r_{i+j}) \Bigg)\\
        &= (-1)^{i-1}f(r_1)\cdot \gamma \circ \alpha(r_2,\dots, r_{i+j}) \\
       &\quad + (-1)^{j+1}\gamma \circ \alpha(r_1, \dots, r_{i+j-1})\cdot f(r_{i+j}) 
    \end{align*}

    \item \textbf{Type C} consists of left multiplication with $\alpha$:
     
     $$\text{Type C} = \sum_{k=2}^{j+1} (-1)^{i(k-1)} \gamma\Bigl( r_1, \dots, r_{k-1} \cdot \alpha(r_k, \dots), \dots, r_{i+j} \Bigr)$$
     \item \textbf{Type D} consists of right multiplication with $\alpha$:
     $$\text{Type D} = \sum_{k=1}^{j} (-1)^{ik - i + 1} \gamma\Bigl( r_1, \dots, \alpha(r_k, \dots) \cdot r_{k+i}, \dots, r_{i+j} \Bigr)$$

     \item \textbf{Type E} consists of disjoint multiplication with $\alpha$:
     \begin{align*}
        \text{Type E}&=\sum_{k=2}^{j} (-1)^{(i-1)(k-1)} \Bigg( \\
        &\qquad \sum_{p < k-1} (-1)^p \gamma(\dots, r_p r_{p+1}, \dots, \alpha(r_k,..), \dots) \\
        &\qquad + \sum_{p > k} (-1)^p \gamma(\dots,\alpha(r_k,..),\dots, r_{p+i-1} r_{p+i}, \dots) \Bigg)  \\
        &+ \sum_{p=2}^{j} (-1)^p \gamma\Bigl( \alpha(r_1, \dots, r_{i}), \dots, r_{i+p-1}r_{i+p}, \dots \Bigr) \\
        &\quad + \sum_{p=1}^{j-1} (-1)^{(i-1)j + p} \gamma(\dots, r_p r_{p+1}, \dots, \alpha(r_{i+1},\dots))\\
        &=\sum_{k=1}^{j+1} (-1)^{(i-1)(k-1)} \Bigg( \\
        &\qquad \sum_{p < k-1} (-1)^p \gamma(\dots, r_p r_{p+1}, \dots, \alpha(r_k,..), \dots) \\
        &\qquad + \sum_{p > k} (-1)^p \gamma(\dots,\alpha(r_k,..),\dots, r_{p+i-1} r_{p+i}, \dots) \Bigg)\\
     \end{align*}
\end{itemize}

\begin{equation}\label{decomfour}
    (d_{R,S}\gamma) \circ \alpha = \text{Type A}+\text{Type B}+\text{Type C}+\text{Type D}+\text{Type E}
\end{equation}

We claim $M_{\text{outside}} = (-1)^{i-1} \text{Type E}$, the subtlety is about the sign, we compare the sign of the corresponding terms in both expressions, for the term where the multiplication occurs to the left of $\alpha$ ($p < k$):
$$ (-1)^{i-1} \text{Sign}_{\text{E}} = (-1)^{i-1} (-1)^{(i-1)(k-1)} \cdot (-1)^p = (-1)^{(i-1)(k-2)}\cdot (-1)^p = \text{Sign}_{\text{M}}$$

when $p > k$, we compute the sign as following:

    $$ (-1)^{i-1}\text{Sign}_{\text{E}} = (-1)^{i-1}(-1)^{(i-1)(k-1)} \cdot (-1)^q= (-1)^{(i-1)(k-1)} \cdot (-1)^{q+i-1} = \text{Sign}_{M}$$

In both cases, the terms in Type E differ from the terms in $M_{\text{outside}}$ by exactly the factor $(-1)^{i-1}$. Thus, we have the identity:
$$ M_{\text{outside}} = (-1)^{i-1} \text{Type E} $$
Comparing with the left hand side, we found the following:
\begin{equation}\label{decomtwo}
    (-1)^{i-1}\text{Type E}=M_{\text{outside}} \quad \quad (-1)^{i-1}\text{Type B}=M_{\text{bound}} 
\end{equation}

Next we claim the $(\gamma \circ d_R \alpha)$ can be obtained by Type C, Type D and $M_{\text{inside}}$,  by definition, we have:

$$\begin{aligned}
&(\gamma \circ d_R \alpha)(r_1, \dots, r_{j+i}) \\
&= \sum_{k=1}^{j} (-1)^{i(k-1)} \gamma \Biggl( r_1, \dots, (d_R \alpha)(r_k, \dots, r_{k+i}), \dots, r_{j+i} \Biggr)\\
&= \sum_{k=1}^{j} (-1)^{i(k-1)} \gamma \Biggl( r_1, \dots, \Bigg[  r_k \cdot \alpha(r_{k+1}, \dots, r_{k+i}) \\
& + \sum_{q=1}^{i} (-1)^q \alpha(r_k, \dots, r_{k+q-1} \cdot r_{k+q}, \dots, r_{k+i}) \\
&\quad + (-1)^{i+1} \alpha(r_k, \dots, r_{k+i-1}) \cdot r_{k+i} \Bigg], \dots, r_{j+i} \Biggr)\\
& = \underbrace{\sum_{k=1}^{j} (-1)^{i(k-1)} \gamma \Bigl( r_1, \dots, r_k \cdot \alpha(r_{k+1}, \dots, r_{k+i}), \dots, r_{i+j}\Bigr)}_{(\gamma \circ d_R \alpha)_{\text{left}}}\\
& + \underbrace{\sum_{k=1}^{j} (-1)^{ik+1} \gamma  \Bigl( r_1, \dots,  \alpha(r_k, \dots, r_{k+i-1}) \cdot r_{k+i} , \dots, r_{j+i} \Bigr)}_{(\gamma \circ d_R \alpha)_{\text{right}}}\\
& + \underbrace{\sum_{k=1}^{j} (-1)^{i(k-1)} \sum_{q=1}^{i} (-1)^q \gamma \Bigl( r_1, \dots, \alpha(\dots r_{k+q-1} r_{k+q} \dots), \dots \Bigr)}_{ (\gamma \circ d_R \alpha)_{\text{inside}}}
\end{aligned}$$

By computing the sign, we found the following: 
\begin{itemize}
   \item Note the last step is obtained by multiplying with $(-1)^{-2i}=1$:
    \begin{align*}
        -(-1)^{i-1} \text{Type C} &= \sum_{k=2}^{j+1} (-1)^i (-1)^{i(k-1)} \gamma\Bigl( r_1, \dots, r_{k-1} \cdot \alpha(r_k, \dots), \dots, r_{i+j} \Bigr)\\
        &= \sum_{k=1}^{j} (-1)^i (-1)^{ik} \gamma\Bigl( r_1, \dots, r_{k-1} \cdot \alpha(r_{k+1}, \dots), \dots, r_{i+j} \Bigr)\\
        &= (\gamma \circ d_R \alpha)_{\text{left}}
    \end{align*}

    \item Those two terms are directly same: $ -(-1)^{i-1}(\text{Type D})= (\gamma \circ d_R \alpha)_{\text{right}}$

    \item We also have:
    \begin{align*}
     &M_{\text{inside}} \\
     &=  \sum_{k=1}^{j} (-1)^{(i-1)(k-1)}  \sum_{p=k}^{k+i-1} (-1)^p \\
     &\qquad \gamma\Bigl(r_1, \dots, r_{k-1}, \alpha(r_k, \dots, r_p r_{p+1}, \dots, r_{k+i}), r_{k+i+1}, \dots, r_{i+j}\Bigr) \\
    &=^{(q:=p+1-k)} \sum_{k=1}^{j} (-1)^{(i-1)(k-1)} \sum_{q=1}^{i} (-1)^{q-1+k} \\
     &\qquad \gamma \Bigl( r_1, \dots, \alpha(\dots r_{k+q-1} r_{k+q} \dots), \dots \Bigr)\\
    &= \sum_{k=1}^{j} (-1)^{i(k-1)} \sum_{q=1}^{i} (-1)^q \gamma \Bigl( r_1, \dots, \alpha(\dots r_{k+q-1} r_{k+q} \dots), \dots \Bigr) \\
     &= (\gamma \circ d_R \alpha)_{\text{inside}}
        \\[10pt]
\end{align*}
\end{itemize}

Thus we can write:
\begin{equation}\label{decomthree}
    \gamma \circ d_R \alpha= -(-1)^{i-1}\text{Type C}  -(-1)^{i-1}\text{Type D})+ M_{\text{inside}}
\end{equation}

Combine all those together, we can finally prove our lemma:

The final formula is:
\begin{align*}
    d_{R,S}(\gamma \circ \alpha) &=^{(\ref{decomone})}M_{\text{outside}}  + M_{\text{inside}} +M_{\text{bound}}\\
    &=^{(\ref{decomtwo})} (-1)^{i-1}\text{Type E} + (-1)^{i-1}\text{Type B} + M_{\text{inside}}\\
    &=^{(\ref{decomthree})} (-1)^{i-1}\text{Type E} + (-1)^{i-1}\text{Type B} \\
    &\quad + (-1)^{i-1}\text{Type C} + (-1)^{i-1}\text{Type D} + \gamma \circ d_R \alpha\\
    &=^{(\ref{decomfour})} (-1)^{i-1}(d_{R,S}\gamma) \circ \alpha+ \gamma \circ d_R \alpha -(-1)^{i-1}\text{Type A}\\
    &= (-1)^{i-1}(d_{R,S}\gamma) \circ \alpha+ \gamma \circ d_R \alpha \\
    &\quad - (-1)^{i-1}f_*\alpha \cup \gamma - (-1)^{i(j+1)} \gamma \cup f_*\alpha
\end{align*}

Note $|\alpha|=i$, $|\gamma|=j$ we can rewrite the above as: $$d_{R,S}(\gamma \circ \alpha) = (-1)^{|\alpha|-1}(d_{R,S}\gamma) \circ \alpha+ \gamma \circ d_R \alpha +(-1)^{|\alpha|}(f_*\alpha \cup \gamma - (-1)^{|\alpha||\gamma|} \gamma \cup f_*\alpha)$$
\end{proof}

\clearpage
\section{Morphisms Between Small Hochschild Complexes}\label{appendixx}
Let $f:kQ\ra kQ'$ be a morphism of path algebras of finite quivers
with the same vertex set. We assume that $f$ fixes the vertex algebra
$S=kQ_0=kQ'_0$. Recall that
\[
\hh{f}\simeq\op{cof}\!\left(\hh{kQ}\xrightarrow{f_*}\hh{kQ'}\right)
\]
Both path algebras have small Hochschild complexes concentrated in
degrees $1$ and $0$. To compute $\hh{f}$, we also need the map between
these complexes. The point is that $f$ may send an arrow to a linear
combination of paths. We explain how to split each path into arrows
and then apply the construction to $\pq$.

\begin{kong}\label{small}
\textbf{The small resolution.}
Put $E=kQ_1$. Recall the projective bimodule resolution of $kQ$
from \cite[\S~6.1, (6.1.1)]{keller2011deformed}
\[
0\ra kQ\otimes_S E\otimes_S kQ
\xrightarrow{d}kQ\otimes_S kQ
\xrightarrow{\mathrm{mult}}kQ\ra0
\]
where $d(x\otimes a\otimes y)=xa\otimes y-x\otimes ay$.
Applying $-\otimes_{(kQ)^e}kQ$ gives the small Hochschild chain complex
\[
\hhs{kQ}=\left(kQ\otimes_{S^e}E\xrightarrow{b}kQ/[S,kQ]\right),
\qquad b(p\otimes a)=pa-ap
\]
Here $[S,kQ]$ is the span of the commutators $[s,x]$ with $s\in S$
and $x\in kQ$. Decomposing at the vertices gives
\[
\begin{aligned}
kQ\otimes_{S^e}E&\cong\bigoplus_{i,j\in Q_0}e_j(kQ)e_i\otimes_k e_iEe_j\\
kQ/[S,kQ]&\cong\bigoplus_{i\in Q_0}e_i(kQ)e_i
\end{aligned}
\]
Thus a basis tensor $p\otimes a$ in degree one has $pa$ closed.
No cyclic rotation relation is imposed in degree zero before taking homology.

Since $S=\prod_{i\in Q_0}ke_i$ is separable over $k$, the unnormalized
bar resolution over $S$, with degree-$n$ term
$kQ\otimes_S(kQ)^{\otimes_S n}\otimes_S kQ$, also computes ordinary
Hochschild homology and cohomology over $k$. Throughout this appendix, $\hh{kQ}$ denotes the
Hochschild chain complex obtained from this bar resolution.
\end{kong}

\begin{lemma}\label{smallretraction}
The inclusion $i$ of the small resolution into the bar resolution over
$S$ admits a retraction $r$ which is the identity in degree zero and
zero in degrees at least two. For a path $p=\alpha_1\cdots\alpha_m$,
its degree-one component is
\[
r(x\otimes p\otimes y)=\sum_{j=1}^m
x\alpha_1\cdots\alpha_{j-1}\otimes\alpha_j\otimes
\alpha_{j+1}\cdots\alpha_m y
\]
On Hochschild chains the induced retraction
$\tilde r:\hh{kQ}\ra\hhs{kQ}$ is a quasi-isomorphism, with
\begin{equation*}\tag{\ref*{smallretraction}a}\label{mapsm}
\tilde r(x\otimes p)=\sum_{j=1}^m
\alpha_{j+1}\cdots\alpha_m x\alpha_1\cdots\alpha_{j-1}\otimes\alpha_j
\end{equation*}
Each empty subpath denotes the corresponding vertex idempotent.
Both sums are zero for $p=e_i$.
\end{lemma}

\begin{proof}
The inclusion is the identity in degree zero and is induced by
$E\subseteq kQ$ in degree one. The formula for $r$ respects the
$S$-balancing relations since splitting a path at an arrow leaves its
endpoints unchanged.
To check the differential in degree one, observe that consecutive
terms cancel in the sum
\[
\begin{aligned}
d r(x\otimes p\otimes y)
&=\sum_{j=1}^m\bigl(x\alpha_1\cdots\alpha_j\otimes\alpha_{j+1}\cdots\alpha_m y
-x\alpha_1\cdots\alpha_{j-1}\otimes\alpha_j\cdots\alpha_m y\bigr)\\
&=xp\otimes y-x\otimes py=d_{\mathrm{bar}}(x\otimes p\otimes y)
\end{aligned}
\]
For composable paths $p,q$, the chosen arrow in $pq$ belongs to
$p$ or to $q$. Hence
\[
r(1\otimes pq\otimes1)
=r(1\otimes p\otimes1)q+p\,r(1\otimes q\otimes1)
\]
This is precisely the identity $r d_{\mathrm{bar}}=0$ in degree two.
Thus $r$ is a chain map, and $r i=\mathrm{id}$ since a single arrow
contributes just one term.

Both resolutions are projective and both maps lift the identity of
$kQ$. By the comparison theorem for projective resolutions,
$i r$ is chain homotopic to the identity. Applying
$-\otimes_{(kQ)^e}kQ$ preserves this homotopy, so the induced maps
are homotopy inverses. Finally, the identification
$[x\otimes a\otimes y]\mapsto yx\otimes a$ gives \eqref{mapsm}.
\end{proof}

\begin{construction}\label{smallchainmap}
We now return to $f:kQ\ra kQ'$. On bar chains $f_*$ applies $f$ to
each tensor factor. By Lemma~\ref{smallretraction}, we can compute the
induced map on the small complexes by following the three arrows
through the bar complexes
\[
\begin{tikzcd}[row sep=large,column sep=huge]
\hhs{kQ}\arrow[r,"{\tilde r\circ f_*\circ i}"]\arrow[d,"i"',"\sim"]
  &\hhs{kQ'}\\
\hh{kQ}\arrow[r,"f_*"']
  &\hh{kQ'}\arrow[u,"\tilde r"',"\sim"]
\end{tikzcd}
\]
Here $i$ also denotes the inclusion on Hochschild chains. Writing
$E'=kQ'_1$, we obtain the commutative square
\[
\begin{tikzcd}[row sep=large,column sep=huge]
kQ\otimes_{S^e}E\arrow[r,"b"]\arrow[d,"\tilde f"']
  & kQ/[S,kQ]\arrow[d,"f_0"]\\
kQ'\otimes_{S^e}E'\arrow[r,"{b'}"']
  & kQ'/[S,kQ']
\end{tikzcd}
\]
In degree zero $f_0([x])=[f(x)]$. In degree one we have
\[
\tilde f(x\otimes a)=\tilde r\bigl(f(x)\otimes f(a)\bigr)
\]
Thus if $f(a)=\sum_p c_p p$, we apply \eqref{mapsm} to each path
$p$ and sum with coefficients $c_p$. Paths of length zero contribute zero.

Taking the cone gives a model for $\hh{f}$ in homological degrees $2,1,0$
\[
kQ\otimes_{S^e}E\xrightarrow{d_2}
\bigl(kQ/[S,kQ]\bigr)\oplus\bigl(kQ'\otimes_{S^e}E'\bigr)
\xrightarrow{d_1} kQ'/[S,kQ']
\]
With our convention $b_{\mathrm{rel}}(r,s)=(-br,b's-f_*r)$, we have
\[
d_2(\xi)=\bigl(-b\xi,-\tilde f(\xi)\bigr),\qquad
d_1(x,\zeta)=b'\zeta-f_0(x)
\]
Indeed, $d_1d_2(\xi)=-b'\tilde f(\xi)+f_0b(\xi)=0$ by the square above.
\end{construction}

\begin{example}\label{smallpolynomialexample}
Consider $f:k[t]\ra k[x]$ given by $f(t)=x^m$ with $m\geq1$.
Each of the $m$ occurrences of $x$ gives the same term in \eqref{mapsm}, so
\[
\begin{aligned}
\tilde f(P(t)\otimes t)
&=\tilde r\bigl(P(x^m)\otimes x^m\bigr)\\
&=\sum_{j=1}^m x^{m-j}P(x^m)x^{j-1}\otimes x
=mx^{m-1}P(x^m)\otimes x
\end{aligned}
\]
Under the Hochschild--Kostant--Rosenberg identification in degree one,
this is the usual chain rule
\[
P(t)\,dt\longmapsto P(x^m)\,d(x^m)=mx^{m-1}P(x^m)\,dx
\]
\end{example}

We apply Construction~\ref{smallchainmap} to the preprojective algebra
morphism. Put $R=\prod_{i\in Q_0}k[t_i]$ and $S=kQ_0$. For $P=(P_i(t_i))_{i\in Q_0}\in R$, we have
$\pq(P)=\sum_i P_i(\mu_i)$, where $\mu_i^0=e_i$.

\begin{proposition}\label{smodel}
Let $Q$ be a finite quiver. The relative Hochschild homology complex
of $\pq:R\ra\kq$ is represented in degrees $2,1,0$ by
\[
R\xrightarrow{d_2}R\oplus\bigl(\kq\otimes_{S^e}k\overline Q_1\bigr)
\xrightarrow{d_1}\bigoplus_{i\in Q_0}e_i(\kq)e_i
\]
With $w(-)$ as in \eqref{necklacechain}, the differentials are
\[
d_2(P)=\bigl(0,w(\operatorname{ad}_{\pq(P)})\bigr),\qquad
d_1(P,\zeta)=b\zeta-\pq(P)
\]
\end{proposition}

\begin{proof}
The algebra $R$ is the path algebra of the quiver with one loop $t_i$
at each vertex $i$ and no other arrows. Its small differential is zero
since $[P_i(t_i),t_i]=0$. We identify its degree-one term with $R$ by
\[
R\xrightarrow{\sim}\bigoplus_{i\in Q_0} k[t_i]\otimes_k kt_i,
\qquad P\longmapsto\sum_{i\in Q_0}P_i(t_i)\otimes t_i
\]
The cone of Construction~\ref{smallchainmap} now gives the displayed
complex and the formula for $d_1$. It remains to compute the degree-one
map induced by $\pq$, since its negative is the second component of $d_2$.

Put $x=\pq(P)$. In $\kq\otimes_{S^e}\kq$ we have
\[
\sum_i P_i(\mu_i)\otimes\mu_i=x\otimes\mu
\]
Indeed, $P_i(\mu_i)\otimes\mu_j=0$ for $i\neq j$ by orthogonality of
the vertex idempotents. For each $a\in Q_1$, formula \eqref{mapsm} gives
\[
\begin{aligned}
\tilde r(x\otimes aa^*)&=a^*x\otimes a+xa\otimes a^*\\
\tilde r(x\otimes a^*a)&=ax\otimes a^*+xa^*\otimes a
\end{aligned}
\]
Subtracting the second line from the first and summing over $a\in Q_1$,
we obtain
\[
\begin{aligned}
\tilde r(x\otimes\mu)
&=\sum_{a\in Q_1}\bigl([a^*,x]\otimes a+[x,a]\otimes a^*\bigr)\\
&=-w(\operatorname{ad}_x)
\end{aligned}
\]
The minus sign in the cone cancels this sign, giving the formula for $d_2$.
\end{proof}

\begin{remark}\label{smallderivations}
We can read the $\aut{\pq}$ directly from this complex.
Recall from Step~1 of the proof of Proposition~\ref{necklacecorrespondence}
that every $1$-chain $\zeta$ of the small complex of $\kq$ is uniquely
of the form $w(\delta)$ for a $kQ_0$-derivation $\delta$ of $\kq$, and
$b(w(\delta))=-\delta(\mu)$. That step uses only the decomposition at
the vertices and applies to every finite quiver. In these coordinates
Proposition~\ref{smodel} becomes
\[
R\xrightarrow{d_2}R\oplus\operatorname{Der}_{kQ_0}(\kq)
\xrightarrow{d_1}\bigoplus_{i\in Q_0}e_i(\kq)e_i
\]
\[
d_2(P)=\bigl(0,\operatorname{ad}_{\pq(P)}\bigr),\qquad
d_1(P,\delta)=-\delta(\mu)-\pq(P)
\]

We first identify the cycles. Given $P=(P_i(t_i))_i$, let $\alpha$ be
the derivation of $R$ determined by $\alpha(t_i)=-P_i(t_i)$ for each $i$.
Since $\delta(e_i)=0$, we have $e_i\delta(\mu)e_i=\delta(\mu_i)$. Hence
\[
\begin{aligned}
d_1(P,\delta)=0
&\Longleftrightarrow \delta(\mu_i)=-P_i(\mu_i)=\pq(\alpha(t_i))
\quad\text{for every }i\in Q_0\\
&\Longleftrightarrow \delta\circ\pq=\pq\circ\alpha
\end{aligned}
\]
Indeed, the two maps are $\pq$-derivations. Both vanish on the $e_i$,
so it suffices to compare their values on the $t_i$. Conversely, in any compatible
pair $(\alpha,\delta)$, the derivation $\alpha$ kills the idempotents of
the commutative algebra $R$, so $\delta(e_i)=\delta(\pq(e_i))=0$.
Thus Proposition~\ref{autderivationpairs} gives an isomorphism
\[
\aut{\pq}\xrightarrow{\sim}\ker d_1,\qquad
(\alpha,\delta)\longmapsto\bigl((-\alpha(t_i))_{i\in Q_0},\delta\bigr)
\]

\end{remark}

\clearpage
\section{A Criterion for Derivation to be Inner}\label{appendixinnerderivations}

Our aim is to prove Theorem~\ref{necklaceinnercriterion}, which we use
in the computation of the center of $\nq$. The question is whether one
can recognize an inner derivation of $\kq$ by looking only at its
values on closed paths. We first treat the one-vertex case, where
closed paths are words in a free algebra, and then pass to $\kq$ by
fixing a vertex and considering the paths which return to it.

For an algebra $A$, write $[u]$ for the class of $u$ in
$A/[A,A]$, where $[A,A]$ is the $k$-linear span of the commutators.
We use the convention $\operatorname{ad}_h(u)=[h,u]=hu-uh$.
For $u\in k\langle S\rangle$, let $\deg u$ be the largest length of
a word occurring in $u$.

\begin{lemma}\label{longpowercommutator}
Let $S$ be a set, let $x\in S$, and let $u\in k\langle S\rangle$.
For every positive integer $N>\deg u$, we have
\[
[ux^N]=0
\quad\Longleftrightarrow\quad
u=[h,x]\quad\text{for some }h\in k\langle S\rangle
\]
\end{lemma}

\begin{proof}
Write $u=\sum_v c_vv$, where $v$ runs over words in $S$, and
suppose that $[ux^N]=0$. We compare the coefficients of necklaces.
For a pure power $v=x^r$, the only word of $u$ which contributes to
the necklace $[x^{N+r}]$ is $x^r$ itself. Thus $c_{x^r}=0$ for
every $r\geq 0$, including the constant term.

Every remaining word has a unique expression $x^a w x^b$, where $w$ begins and ends with a letter different from $x$, if there is no $x$ in the word, just set $a=b=0$. Put $s=a+b$.
After adjoining $x^N$ and passing to necklaces, we obtain
\[
[x^a w x^b x^N]=[w x^{N+s}]
\]
The block $x^{N+s}$ is the unique maximal block of $x$'s of length
at least $N$, since $|w|<N$. Reading immediately after this block
recovers $w$, and the length of the block recovers $s$. Thus the words
which contribute to this necklace are precisely
\[
v_j=x^j w x^{s-j},\qquad 0\leq j\leq s
\]
If $c_j$ denotes the coefficient of $v_j$ in $u$, it follows that
$\sum_{j=0}^{s}c_j=0$. For $0\leq j<s$, put
$g_j=x^j w x^{s-j-1}$. Since $v_j-v_{j+1}=[g_j,x]$, we get
\[
\sum_{j=0}^{s}c_jv_j
=
\sum_{j=0}^{s-1}(c_0+\cdots+c_j)(v_j-v_{j+1})
=
\left[\sum_{j=0}^{s-1}(c_0+\cdots+c_j)g_j,x\right]
\]
To see the first equality, expand the middle sum. For $s\geq 1$,
the coefficient of $v_0$ is $c_0$, and for $1\leq j<s$ the two
terms containing $v_j$ give the coefficient
\[
(c_0+\cdots+c_j)-(c_0+\cdots+c_{j-1})=c_j
\]
The coefficient of $v_s$ is $-(c_0+\cdots+c_{s-1})=c_s$,
since $\sum_{j=0}^{s}c_j=0$.
For $s=0$ the contribution is zero. For each pair $(w,s)$, put
\[
h_{w,s}:=\sum_{j=0}^{s-1}(c_0+\cdots+c_j)x^j w x^{s-j-1}
\]
where the empty sum gives $h_{w,0}=0$. The calculation above shows
that the contribution of this group to $u$ is $[h_{w,s},x]$.
Each word occurring in $u$ belongs to exactly one such group,
and only finitely many groups occur. Set $h=\sum_{(w,s)}h_{w,s}$.
By linearity of the commutator in its first argument, we obtain
\[
u=\sum_{(w,s)}[h_{w,s},x]
 =\left[\sum_{(w,s)}h_{w,s},x\right]=[h,x]
\]
 Conversely, if $u=[h,x]$, then
$ux^N=[hx^N,x]$, so $[ux^N]=0$.
\end{proof}

A single power $x^N$ leaves the ambiguity described in
Lemma~\ref{longpowercommutator}. With two distinct letters we can
recover the word itself.

\begin{lemma}\label{twopowersdetectwords}
Let $x,y\in S$ be distinct and let $f,g\in k\langle S\rangle$.
For every positive integer $N>\max(\deg f,\deg g)$, we have
\[
[fx^Ny^N]=[gx^Ny^N]\quad\Longrightarrow\quad f=g
\]
\end{lemma}

\begin{proof}
Consider a word $w$ of length less than $N$. In the necklace
$[wx^Ny^N]$, the displayed transition from $x$ to $y$ is uniquely
determined: it has at least $N$ consecutive $x$'s immediately before
it and at least $N$ consecutive $y$'s immediately after it. Indeed,
the displayed blocks belong to the unique cyclic runs of $x$'s and
$y$'s of length at least $N$, since $|w|<N$.

Starting at this transition, remove the $N$ letters $x$ immediately
before it and the $N$ letters $y$ immediately after it. Reading the
remaining letters from the end of the removed $y$-block recovers
$w$ as an ordinary word. Thus distinct words of length less than $N$
give distinct necklaces. Comparing their coefficients in
$[(f-g)x^Ny^N]$ gives $f=g$.
\end{proof}

\begin{proposition}\label{globalfreeinner}
Let $S$ be any set and let $\delta$ be a $k$-derivation of
$k\langle S\rangle$. Then $\delta$ is inner if and only if
\[
[\delta(u)]=0\qquad\text{for every }u\in k\langle S\rangle
\]
\end{proposition}

\begin{proof}
An inner derivation takes values in the commutator space. Conversely,
suppose that $[\delta(u)]=0$ for every $u$. If $|S|\leq 1$, the
algebra is commutative and the hypothesis gives $\delta=0$.
We may therefore fix distinct letters $x,y\in S$.

\textbf{Step 1.}
For a positive integer $N>\deg\delta(x)$, the Leibniz rule and
cyclic rotation give
\[
0=[\delta(x^{N+1})]
  =\sum_{j=0}^{N}[x^j\delta(x)x^{N-j}]
  =(N+1)[\delta(x)x^N]
\]

Lemma~\ref{longpowercommutator}
gives $\delta(x)=[h_x,x]$. Set
$\delta_0=\delta-\operatorname{ad}_{h_x}$. Then $\delta_0(x)=0$,
and $[\delta_0(u)]=0$ still holds for every $u$. Applying the same
argument to $\delta_0$ and $y^N$ with Lemma~\ref{longpowercommutator} gives
\[
\delta_0(y)=[h_y,y]
\qquad\text{for some }h_y\in k\langle S\rangle
\]

\textbf{Step 2.}
We claim that there is a polynomial $f(x)\in k[x]$ such that
$\delta_0(y)=[f(x),y]$. Choose positive integers
$p>\deg h_y$ and $L>p+\deg h_y$. On $k[y]$, the derivation
$\delta_0$ agrees with $\operatorname{ad}_{h_y}$, since they agree
on $y$. Thus for every $m\geq 1$ we have
\[
\delta_0(y^m)
=\sum_{r=0}^{m-1}y^r(h_y y-yh_y)y^{m-1-r}
=h_y y^m-y^m h_y
\]
since consecutive terms cancel. Also $\delta_0(x^m)=0$ because $\delta_0(x)=0$.
Applying the Leibniz rule to the first word gives
\[
\begin{aligned}
\delta_0(x^p y^L)
 &=\delta_0(x^p)y^L+x^p\delta_0(y^L)\\
 &=x^p(h_y y^L-y^L h_y)\\
 &=x^p h_y y^L-x^p y^L h_y
\end{aligned}
\]
In the cyclic quotient, $[x^p y^L h_y]=[h_y x^p y^L]$ by cyclic rotation.
Since $[\delta_0(u)]=0$ for every $u$, it follows that
\[
\begin{aligned}
0=[\delta_0(x^p y^L)]
 &=[x^p h_y y^L]-[h_y x^p y^L]\\
 &=\bigl[(x^p h_y-h_y x^p)y^L\bigr]
  =\bigl[[x^p,h_y]y^L\bigr]
\end{aligned}
\]
For the second word, the Leibniz rule gives an equality in the free algebra itself
\[
\begin{aligned}
\delta_0(y^p x^L)
 &=\delta_0(y^p)x^L+y^p\delta_0(x^L)\\
 &=(h_y y^p-y^p h_y)x^L\\
 &=[h_y,y^p]x^L=-[y^p,h_y]x^L
\end{aligned}
\]
Taking cyclic classes gives $0=[\delta_0(y^p x^L)]=-\bigl[[y^p,h_y]x^L\bigr]$.
Applying Lemma~\ref{longpowercommutator} to the two vanishing classes gives
\[
[x^p,h_y]\in[k\langle S\rangle,y],
\qquad
[y^p,h_y]\in[k\langle S\rangle,x]
\]
Here $[k\langle S\rangle,y]$ consists of the elements $by-yb$.
Every word with nonzero coefficient in such an element begins or
ends with $y$.

Suppose that a word $w$ occurring in $h_y$ is neither a pure power
of $x$ nor a pure power of $y$. The coefficient of $x^pw$ in
$[x^p,h_y]$ is the coefficient of $w$ in $h_y$. Indeed, $p>|w|$
and $w$ contains a letter different from $x$, so $x^pw$ cannot
occur in $h_yx^p$. Since $x^pw$ begins with $x$, the first
inclusion forces $w$ to end with $y$. Applying the same argument to
$y^pw$ and the second inclusion forces $w$ to end with $x$.
This is impossible. We conclude that $h_y=f(x)+q(y)$ for some
$f(x)\in k[x]$ and $q(y)\in k[y]$. Therefore
\[
\delta_0(y)=[h_y,y]=[f(x),y]
\]
as claimed.

\textbf{Step 3.}
To see why this suffices, put
$\delta_1=\delta_0-\operatorname{ad}_{f(x)}$. Since $f(x)$ commutes
with $x$, we have $\delta_1(x)=\delta_1(y)=0$. For any remaining
letter $z\in S$, choose a positive integer $N>\deg\delta_1(z)$.
Then
\[
0=[\delta_1(zx^Ny^N)]=[\delta_1(z)x^Ny^N]
\]
Lemma~\ref{twopowersdetectwords} gives $\delta_1(z)=0$. Thus
$\delta_1$ vanishes on every generator, which gives
$\delta=\operatorname{ad}_{h_x+f(x)}$. This argument allows $S$
to be infinite, since $N$ is chosen separately for each $z$.

\end{proof}

We now pass from words to paths. The idea is to determine the
derivation first on closed paths based at one vertex $o$. To
determine its value on an arrow $a:i\to j$, we then place $a$
inside a closed path based at $o$.

\begin{theorem}\label{necklaceinnercriterion}
Let $Q$ be a finite connected quiver and let $\delta$ be a
$k$-derivation of $\kq$. The following are equivalent.
\begin{enumerate}
\item $\delta$ is inner
\item $\delta(u)\in[\kq,\kq]$ for every $u\in\kq$
\item $\delta(c)\in[\kq,\kq]$ for every closed path $c$ in
      $\overline Q$
\end{enumerate}
\end{theorem}

\begin{proof}
The first condition implies the second, and the second implies the
third is obvious. Assume the third condition. Our goal is to construct an element whose
commutator agrees with $\delta$ on all vertices and arrows.

\noindent\textbf{Step 1.} First we reduce the problem to the case of a $kQ_0$-derivation.
Set
\[
\delta'=\delta-\operatorname{ad}_{\sum_{i\in Q_0}\delta(e_i)e_i}
\]
For each vertex $j$, the Leibniz rule applied to $e_je_i$ gives
\[
\begin{aligned}
\left[\sum_{i\in Q_0}\delta(e_i)e_i,e_j\right]
&=\delta(e_j)e_j-\sum_{i\in Q_0}e_j\delta(e_i)e_i\\
&=\delta(e_j)e_j-\sum_{i\in Q_0}\delta(e_je_i)e_i
  +\delta(e_j)\sum_{i\in Q_0}e_i\\
&=\delta(e_j)
\end{aligned}
\]
Thus $\delta'(e_j)=0$ for every $j$, so $\delta'$ is a $kQ_0$-derivation.
Since the correction acts by commutators, $[\delta'(c)]=[\delta(c)]=0$
in $\nq$ for every closed path $c$.

\smallskip
\noindent\textbf{Step 2.} We next show that $\delta'$ is inner on the corner $e_o(\kq)e_o$.
Fix a vertex $o$. Since $\delta'(e_o)=0$, we have
$\delta'(e_o u e_o)=e_o\delta'(u)e_o$ for every $u\in\kq$.
Thus $\delta'$ restricts to a derivation
\[
\left.\delta'\right|_{e_o(\kq)e_o}\colon e_o(\kq)e_o\longrightarrow e_o(\kq)e_o
\]
The corner $e_o(\kq)e_o$ is freely generated by
the nonempty paths from $o$ to $o$ which do not visit $o$ at an
intermediate vertex. Indeed, cutting a closed path at each return
to $o$ gives its unique factorization into these generators.

To apply Proposition~\ref{globalfreeinner} to this corner, we must
check where the cyclic class of $\delta'(c)$ vanishes. The inclusion
of the corner induces an injection
\[
\frac{e_o(\kq)e_o}{[e_o(\kq)e_o,e_o(\kq)e_o]}
\longrightarrow \nq
\]
Indeed, any cyclic rotation taking one path based at $o$ to another
such path cuts at an occurrence of $o$, so both pieces belong to
$e_o(\kq)e_o$.

Since $[\delta'(c)]=0$ in $\nq$ for every closed path $c$ based at $o$,
the restricted derivation acts trivially on the cyclic quotient of the corner. Proposition~\ref{globalfreeinner}
now gives $h_o\in e_o(\kq)e_o$ such that
\[
\delta'(c)=[h_o,c]
\qquad\text{for every }c\in e_o(\kq)e_o
\]

\smallskip
\noindent\textbf{Step 3.} We now use $h_o$ to construct an element $h_i\in e_i(\kq)e_i$ at each vertex $i$.
For each $i$, choose a shortest path $p_i:o\to i$ and a return
path $q_i:i\to o$, taking $p_o=q_o=e_o$. These paths exist since
$Q$ is connected and every arrow of $\overline Q$ has a reverse
arrow. The two paths form the following round trip
\[
\begin{tikzcd}[column sep=large]
o \arrow[r,"p_i"] & i \arrow[r,"q_i"] & o
\end{tikzcd}
\]
Applying Step~2 to the closed path $q_ip_i$
and expanding by the Leibniz rule gives
\[
q_i\bigl(\delta'(p_i)+p_i h_o\bigr)
=\bigl(h_o q_i-\delta'(q_i)\bigr)p_i
\]
We explain how this equality determines $h_i$. Every path $r$
occurring in $\delta'(p_i)+p_i h_o$ goes from $o$ to $i$, so
$|r|\geq |p_i|$ by the choice of $p_i$. The paths $q_i r$ are
distinct as $r$ varies, and every path on the right has right
factor $p_i$. It follows that $q_i r$ has right factor $p_i$.
Since $|r|\geq |p_i|$, this factor already lies in $r$.
Writing $r=\gamma p_i$, the remaining path $\gamma$ goes from $i$ to $i$.
Collecting these paths with their coefficients gives $h_i\in e_i(\kq)e_i$
such that
\[
\delta'(p_i)+p_i h_o=h_i p_i
\]
Substituting this expression into the preceding equality and
cancelling the common right factor $p_i$, we obtain
\[
\delta'(p_i)=h_i p_i-p_i h_o,\qquad
\delta'(q_i)=h_o q_i-q_i h_i
\]

\smallskip
\noindent\textbf{Step 4.} Finally, we show that $\delta'(a)=h_j a-a h_i$ for every arrow $a:i\to j$ in $\overline Q$.
Put $h=\sum_i h_i$ and $\partial=\delta'-\operatorname{ad}_h$.
The two formulas above say that $\partial(p_i)=\partial(q_i)=0$.
Moreover, $\partial$ vanishes on $e_o(\kq)e_o$, since on this
corner $\operatorname{ad}_h=\operatorname{ad}_{h_o}$.
For any arrow $a:i\to j$ in $\overline Q$, insert $a$ between $p_i$ and $q_j$
\[
\begin{tikzcd}[column sep=large]
o \arrow[r,"p_i"] & i \arrow[r,"a"] & j \arrow[r,"q_j"] & o
\end{tikzcd}
\]
The resulting path $q_jap_i$ is based at $o$. Hence
\[
0=\partial(q_jap_i)=q_j\partial(a)p_i
\]
Attaching $p_i$ and $q_j$ to distinct paths from $i$ to $j$ gives
distinct paths. Thus $\partial(a)=0$. The derivation $\partial$
also vanishes on the vertex idempotents, so it vanishes on the
generators of $\kq$. We conclude that $\delta'=\operatorname{ad}_h$
and hence $\delta=\operatorname{ad}_{\sum_{i\in Q_0}\delta(e_i)e_i+h}$.
\end{proof}

\begin{remark}
The only use of the double quiver in the proof of Theorem~\ref{necklaceinnercriterion}
is in Step~3. Since $Q$ is connected and $\overline Q$ has a reverse arrow for each
arrow of $Q$, we can choose a shortest directed path $p_i:o\to i$ and a directed
return path $q_i:i\to o$ for every vertex $i$. Any such return path works.
In Step~4 these choices place each arrow $a:i\to j$ in the closed path $q_jap_i$
based at $o$.

Thus the same proof applies to $kQ$ for any finite \textbf{strongly connected}
quiver $Q$, meaning that there is a directed path from each vertex to every other
vertex. For such a quiver, a $k$-derivation $\delta$ of $kQ$ is inner if and only
if $\delta(c)\in[kQ,kQ]$ for every closed path $c$ in $Q$. This applies, for
example, to the oriented cycle $1\to 2\to 3\to 1$.
\end{remark}
\clearpage
\printbibliography[heading=bibintoc]

\par\bigskip
\noindent\begin{minipage}{\linewidth}
  \small\raggedright
  {\normalsize\textsc{Xiangrui Shen}}\par\smallskip
  \begin{tabular}{@{}l@{\quad}l@{}}
    \textit{Affiliations} & Fudan University \\
    & Shanghai Institute for Mathematics and Interdisciplinary Sciences \\
    \textit{E-mail} & \href{mailto:xrshen25@m.fudan.edu.cn}{\texttt{xrshen25@m.fudan.edu.cn}}
  \end{tabular}
\end{minipage}
\end{document}